\documentclass[a4paper,reqno]{amsart}
\usepackage[T1]{fontenc}
\usepackage[english]{babel}
\usepackage{amsmath,amssymb,amsthm,mathtools}
\makeatletter
\newenvironment{leftdisplay}{%
  \@fleqntrue\@mathmargin=0pt\relax
  \renewenvironment{equation}{%
    \incr@eqnum\mathdisplay@push\st@rredfalse
    \global\@eqnswtrue\mathdisplay{equation}%
  }{\endmathdisplay{equation}\mathdisplay@pop\ignorespacesafterend}%
}{\ignorespacesafterend}
\makeatother
\usepackage{tikz}
\usepackage[linktocpage=true,colorlinks=true,linkcolor=blue,citecolor=red,urlcolor=green]{hyperref}
\theoremstyle{definition}
\newtheorem{definition}{Definition}[section]
\newtheorem{notation}[definition]{Notation}
\newtheorem*{remark}{Remark}
\newtheorem{numberedremark}[definition]{Remark}

\theoremstyle{plain}
\newtheorem{proposition}[definition]{Proposition}
\newtheorem{lemma}[definition]{Lemma}
\newtheorem{theorem}[definition]{Theorem}
\newtheorem{corollary}[definition]{Corollary}
\numberwithin{equation}{section}

\title{Additive-multiplicative double Poisson vertex algebras}
\author{Zhuyang Li}
\address{School of Mathematics, Sichuan University,
Chengdu 610064, China}
\email{lzyscdx2020@163.com}
\subjclass[2020]{Primary 17B69; Secondary 17B63, 17B70}
\keywords{Double Poisson vertex algebras,
differential-difference algebras,
representation algebras,
Poisson cohomology}
\begin{document}

\begin{abstract}
Motivated by double Poisson vertex algebras, double multiplicative Poisson vertex algebras and Poisson \(H\)-pseudoalgebras, we introduce additive-multiplicative double Poisson vertex algebras. Starting from an additive-multiplicative analogue of the graded Lie algebra governing double Lie algebra structures, we construct a graded Lie algebra whose Maurer--Cartan elements correspond bijectively to additive-multiplicative double Poisson vertex algebra structures.
\end{abstract}

\pagestyle{plain}
\maketitle
\tableofcontents

\section{Introduction}\label{sec:introduction}

A guiding principle in noncommutative geometry, formulated by Kontsevich and Rosenberg \cite{KR00}, is that geometric structures on associative algebras should induce corresponding structures on their schemes of finite-dimensional representations. In the context of noncommutative symplectic geometry \cite{K93,CEG07}, Van den Bergh \cite{VdB08} developed the theory of double Poisson algebras. For a unital associative algebra \(A\) over \(\mathbb C\) and an integer \(N\geq1\), denote by \(A_N\) the \textit{\(N\)-th representation algebra} of \(A\), i.e. the coordinate ring of the representation scheme \(\operatorname{Rep}_N(A)\), and by \(a_{ij}\) the matrix coordinates of \(a\in A\). A double Poisson bracket on \(A\) induces a Poisson bracket on \(A_N\) determined by
\[
\{a_{ij},b_{kl}\}
=
\{\!\{a,b\}\!\}_{kj,il},
\]
for \(a,b\in A\) and \(1\leq i,j,k,l\leq N\), where \(p_{kj,il}\coloneqq (p_{(1)})_{kj}(p_{(2)})_{il}\) for \(p=p_{(1)}\otimes p_{(2)}\in A^{\otimes2}\), with summation understood. The double Poisson bracket on \(A\) also induces a Lie bracket on the quotient vector space \(A/[A,A]\), where \([A,A]\) denotes the linear span of commutators in \(A\). For Poisson structures on moduli spaces of representations arising from \(H_0\)-Poisson structures, see \cite{CB11}.

Poisson vertex algebras (PVAs) provide an algebraic framework for Hamiltonian partial differential equations \cite{BDSK09}, and multiplicative Poisson vertex algebras (multiplicative PVAs) for Hamiltonian differential-difference equations \cite{DSKVW19,DSKVW20}. De Sole, Kac and Valeri \cite{DSKV15} introduced double Poisson vertex algebras (DPVAs) in the study of noncommutative Hamiltonian equations. The theory of double multiplicative Poisson vertex algebras (multiplicative DPVAs) was developed independently by Casati and Wang \cite{CW22} and by Fairon and Valeri \cite{FV23}.

In the commutative setting, Casati \cite{C15} introduced multidimensional PVAs on differential algebras with several commuting derivations, and Yang and Casati \cite{YC25} studied multidimensional multiplicative PVAs on difference algebras with several commuting shifts. In this paper, we develop a theory of DPVAs on associative algebras equipped with both commuting derivations and commuting shifts.

Let \(V\) be an \textit{associative differential-difference algebra} over \(\mathbb C\), i.e. a unital associative algebra equipped with commuting derivations \(\partial_1,\ldots,\partial_d\) and commuting algebra automorphisms \(S_1,\ldots,S_r\), where \(d,r\geq1\) and \(\partial_aS_b=S_b\partial_a\) for all \(a,b\). For \(\boldsymbol{\lambda}\coloneqq(\lambda_1,\ldots,\lambda_d)\) and \(\boldsymbol z\coloneqq(z_1,\ldots,z_r)\), an \textit{additive-multiplicative double Poisson vertex algebra structure} (additive-multiplicative DPVA structure) on \(V\) is a linear map
\[
\{\!\{-\,{}_{\boldsymbol{\lambda},\boldsymbol z}\,-\}\!\}:
V^{\otimes2}\longrightarrow
V^{\otimes2}[\boldsymbol{\lambda},\boldsymbol z^{\pm1}],
\]
satisfying additive and multiplicative sesquilinearity, the left and right Leibniz rules, skewsymmetry and the double Jacobi identity (see Definition~\ref{def:double-pva}).

The theory of Poisson \(H\)-pseudoalgebras developed by Bakalov and Wang \cite{BW25} encompasses both additive and multiplicative PVAs, with \(H=\mathbb C[\partial_1,\ldots,\partial_d]\otimes\mathbb C[\mathbb Z^r]\) in the additive-multiplicative case. In this setting, we construct a graded Lie algebra of cyclically skew-symmetric \(m\)-fold \((\boldsymbol{\lambda},\boldsymbol z)\)-brackets, \(m\geq1\), and local functionals on \(V\). The Maurer--Cartan elements of this graded Lie algebra with zero differential correspond bijectively to additive-multiplicative DPVA structures on \(V\).

The correspondence between multiplicative DPVAs and local lattice double Poisson algebras established in \cite[Proposition~3.14]{FV23} extends to the additive-multiplicative case. Write \(\boldsymbol{\partial}\coloneqq(\partial_1,\ldots,\partial_d)\) and \(\boldsymbol S\coloneqq(S_1,\ldots,S_r)\). By an \textit{additive double Poisson vertex algebra structure} (additive DPVA structure) on \((V,\boldsymbol{\partial})\) we mean the \(d\)-variable version of a DPVA in the sense of De Sole, Kac and Valeri \cite{DSKV15}, with double bracket taking values in \(V^{\otimes2}[\boldsymbol{\lambda}]\) (Definition~\ref{def:additive-double-pva}).

Taking the constant Laurent coefficient gives a bijection between additive-multiplicative DPVA structures on \(V\) and additive DPVA structures on \((V,\boldsymbol{\partial})\) that are equivariant and local with respect to the \(\mathbb Z^r\)-action given by \(\boldsymbol{S}^{\boldsymbol{\nu}}\coloneqq S_1^{\nu_1}\cdots S_r^{\nu_r}\). The mutually inverse assignments are given by
\[
\begin{aligned}
\{\!\{v_1\,{}_{\boldsymbol{\lambda}}\,v_2\}\!\}
&\coloneqq [\boldsymbol{z}^{\boldsymbol{0}}]\{\!\{v_1\,{}_{\boldsymbol{\lambda},\boldsymbol{z}}\,v_2\}\!\},\\
\{\!\{v_1\,{}_{\boldsymbol{\lambda},\boldsymbol{z}}\,v_2\}\!\}
&\coloneqq \sum_{\boldsymbol{\nu}\in\mathbb Z^r}
\boldsymbol{z}^{\boldsymbol{\nu}}\{\!\{\boldsymbol{S}^{\boldsymbol{\nu}}v_1\,{}_{\boldsymbol{\lambda}}\,v_2\}\!\},
\end{aligned}
\]
for \(v_1,v_2\in V\). Here equivariance means that
\[
\{\!\{\boldsymbol{S}^{\boldsymbol{\nu}}v_1\,{}_{\boldsymbol{\lambda}}\,\boldsymbol{S}^{\boldsymbol{\nu}}v_2\}\!\}
=\boldsymbol{S}^{\boldsymbol{\nu}}\bigl(\{\!\{v_1\,{}_{\boldsymbol{\lambda}}\,v_2\}\!\}\bigr),
\]
and locality means that, for each \(v_1,v_2\in V\), the bracket \(\{\!\{\boldsymbol{S}^{\boldsymbol{\nu}}v_1\,{}_{\boldsymbol{\lambda}}\,v_2\}\!\}\) vanishes for all but finitely many \(\boldsymbol{\nu}\in\mathbb Z^r\).

More generally, Proposition~\ref{prop:group-coefficient-correspondence} establishes the corresponding bijection for brackets with values in \(V^{\otimes2}[\boldsymbol{\lambda}]\otimes\mathbb C[G]\), where \(G=\mathbb Z^r/K\) and \(K\) is a subgroup of the kernel of the \(\mathbb Z^r\)-action on \(V\). In this case, equivariance and locality are taken with respect to the induced \(G\)-action.

For the free associative differential-difference algebra \(V\) on \(u_1,\ldots,u_\ell\), the master formula \eqref{eq:master-formula} generalizes those of \cite{DSKV15,CW22,FV23}: for any family \(p_{ij}\in V^{\otimes2}[\boldsymbol{\lambda},\boldsymbol{z}^{\pm1}]\), \(1\leq i,j\leq\ell\), it defines the unique double \((\boldsymbol{\lambda},\boldsymbol{z})\)-bracket on \(V\) satisfying \(\{\!\{u_i\,{}_{\boldsymbol{\lambda},\boldsymbol{z}}\,u_j\}\!\}=p_{ij}\). Skewsymmetry can be checked on pairs of generators and, for a skewsymmetric bracket, the double Jacobi identity on triples of generators (Theorem~\ref{thm:generator-criterion}). For an additive DPVA structure on \((V,\boldsymbol{\partial})\) that is equivariant with respect to the \(\mathbb Z^r\)-action, locality can likewise be checked on pairs of generators (Proposition~\ref{prop:locality-on-generators}).

As in the additive and multiplicative cases \cite{DSKV15,FV23}, for any additive-multiplicative DPVA \(V\) and \(N\geq1\), the representation algebra \(V_N\) carries an induced additive-multiplicative Poisson vertex algebra structure (additive-multiplicative PVA structure) (Theorem~\ref{thm:representation-pva}).

Bozec, Fairon and Moreau \cite[Theorem~4.7]{BFM25} established the compatibility of the jet algebra construction with the representation functor in the case \(d=1\), \(r=0\). For a unital double Poisson algebra \(A\), let \(\mathcal J_\infty^{(d)}A\) and \(\mathcal J_\infty^{(d),\mathrm{comm}}(A_N)\) be the associative and commutative jet algebras of \(A\) and \(A_N\), respectively, with \(d\) commuting derivations. Setting \(V=*_{\boldsymbol\nu\in\mathbb Z^r}\mathcal J_\infty^{(d)}A\), with \(\mathbb Z^r\) acting by translations of the indices, we obtain an additive-multiplicative DPVA structure on \(V\) extending the double Poisson bracket on \(A\) (Proposition~\ref{prop:poisson-jet-extensions}). The isomorphism
\[
\bigotimes_{\boldsymbol\nu\in\mathbb Z^r}
\mathcal J_\infty^{(d),\mathrm{comm}}(A_N)
\xrightarrow{\sim}V_N
\]
is natural in \(A\) and preserves the additive-multiplicative PVA structures obtained by extending the Poisson bracket on \(A_N\) (Proposition~\ref{prop:commutative-poisson-jet-extensions}) and by applying the representation functor to \(V\), respectively (Theorem~\ref{thm:poisson-functorial-jet-representation}).

For an associative differential-difference algebra \(V\), let
\[
\mathcal F(V)\coloneqq
\frac{V}{[V,V]+\sum_{a=1}^{d}\partial_aV+\sum_{b=1}^{r}(S_b-\operatorname{id}_V)V}
\]
be the \textit{space of local functionals}, and denote by \(\int:V\to\mathcal F(V)\) the quotient map. If \(V\) is an additive-multiplicative DPVA, then \(\mathcal F(V)\) is a Lie algebra acting on \(V\) by Hamiltonian vector fields \(Q_{\int f}\) (Proposition~\ref{thm:local-functional-lie-algebra}).

For the free associative differential-difference algebra \(V\) on \(u_1,\ldots,u_\ell\), double \((\boldsymbol{\lambda},\boldsymbol z)\)-brackets correspond bijectively to matrix differential-difference operators \(H(\boldsymbol{\partial},\boldsymbol S)\) via the identities
\[
H_{ij}(\boldsymbol{\lambda},\boldsymbol z)=\{\!\{u_j\,{}_{\boldsymbol{\lambda},\boldsymbol z}\,u_i\}\!\},
\]
for \(1\leq i,j\leq\ell\) (Proposition~\ref{prop:bracket-operator-matrix}). This correspondence restricts to a bijection between additive-multiplicative DPVA structures and Poisson structures on \(V\) (Definition~\ref{def:poisson-structure}). For a Poisson structure \(H(\boldsymbol{\partial},\boldsymbol S)\) and a Hamiltonian functional \(\int h\in\mathcal F(V)\), the Hamiltonian equations \eqref{eq:hamiltonian-equations} take the form
\[
\frac{du_i}{dt}=(H(\boldsymbol{\partial},\boldsymbol S)\boldsymbol{\delta}h)_i,
\qquad 1\leq i\leq\ell,
\]
where \(\boldsymbol{\delta}h\in V^\ell\) is given by the variational differential \eqref{eq:variational-differential} (cf.~\cite{DSKV15,CW22,FV23}).

For noncommutative difference Laurent polynomials with a single shift, Casati and Wang constructed a Schouten bracket on polyvector fields, including local functionals, by adjoining odd variables \cite[Proposition~4.9]{CW22}. They expressed Hamiltonian vector fields and characterized Poisson bivectors in terms of this bracket \cite[Proposition~4.10 and Theorem~4.13]{CW22}. For DPVAs with a single derivation, Zheng and Tan \cite[Theorem~3.1 and Corollary~3.1]{ZT} constructed a graded Lie algebra of cyclically skew-symmetric \(m\)-fold \(\lambda\)-brackets and local functionals and established the Maurer--Cartan correspondence.

Let \(V\) be an associative differential-difference algebra. For \(m\geq1\), denote by \(\operatorname{DLie}_{\lambda,z}^m(V)\) the space of linear maps
\[
P_m\colon V^{\otimes m}\longrightarrow
V^{\otimes m}[\boldsymbol\lambda_k,\boldsymbol z_k^{\pm1}]_{1\leq k<m}
\]
satisfying sesquilinearity and cyclic skewsymmetry, where \(\boldsymbol\lambda_k\coloneqq(\lambda_{k,1},\ldots,\lambda_{k,d})\) and \(\boldsymbol z_k\coloneqq(z_{k,1},\ldots,z_{k,r})\). Set \(\operatorname{DLie}_{\lambda,z}(V)\coloneqq\bigoplus_{m\geq1}\operatorname{DLie}_{\lambda,z}^m(V)\), graded by arity.

To define the insertions, we consider the quotient \(C_{m-1}^{\lambda,z}(V)\) of \(V^{\otimes m}[\boldsymbol\lambda_k,\allowbreak\boldsymbol z_k^{\pm1}]_{1\leq k\leq m}\) by the relations \(\sum_{k=1}^m\boldsymbol\lambda_k=-\boldsymbol\partial\) and \(\prod_{k=1}^m\boldsymbol z_k=\boldsymbol S^{-1}\), where the derivations and shifts act diagonally on \(V^{\otimes m}\) and are extended coefficientwise. For \(1\leq s\leq m\), the quotient map restricts to an isomorphism \(V^{\otimes m}[\boldsymbol\lambda_k,\boldsymbol z_k^{\pm1}]_{k\ne s}\xrightarrow{\sim}C_{m-1}^{\lambda,z}(V)\) (see \eqref{eq:higher-coefficient-quotient}--\eqref{eq:higher-coefficient-identification}). Taking \(s=m\), we identify the sesquilinear maps above with sesquilinear maps \(V^{\otimes m}\to C_{m-1}^{\lambda,z}(V)\) (see \eqref{eq:higher-sesquilinear-hom-identification}).

For related composition identities in properads and ribbon dioperads, see \cite{MV09} and \cite[Theorem~4.14]{Yeung22b}, respectively. The product \(\circ\) in \eqref{eq:higher-cyclic-product-definition} is a signed cyclic sum of insertions (cf. \cite[Definition~2.39 and Proposition~2.40]{LV25} and \cite[(3.4)]{ZT}). By Proposition~\ref{prop:higher-lie-admissibility}, this product is graded Lie-admissible on \(\operatorname{DLie}_{\lambda,z}(V)[1]\), with graded Lie bracket \([P_m,Q_n]\coloneqq P_m\circ Q_n-(-1)^{(m-1)(n-1)}Q_n\circ P_m\).

When both families of parameters and operators are omitted (\(d=r=0\)), the Maurer--Cartan elements of \(\operatorname{DLie}_{\lambda,z}(V)[1]\) equipped with zero differential correspond to double Lie algebra structures on the underlying vector space of \(V\) (see \cite[\S~2]{GK18}). In this case, for finite-dimensional \(V\), the product \(\circ\) and the bracket \([-,-]\) coincide with those of Xu and Bai \cite[(1) and (6)]{XB26}. For the cohomology of double Lie algebras, see \cite[\S~4.1.4]{FV25} and \cite{XB26}.

For \(m\geq1\), denote by \(\operatorname{DP}_{\lambda,z}^m(V)\) the subspace of \(\operatorname{DLie}_{\lambda,z}^m(V)\) consisting of maps satisfying the Leibniz rules, i.e. \textit{cyclically skew-symmetric \(m\)-fold \((\boldsymbol\lambda,\boldsymbol z)\)-brackets} (Definition~\ref{def:higher-double-brackets}). By Lemma~\ref{lem:hopf-bracket-leibniz}, the bracket restricts to a graded Lie bracket on \(\left(\bigoplus_{m\geq1}\operatorname{DP}_{\lambda,z}^m(V)\right)[1]\).

To extend the bracket to arity zero, we consider the face maps of the cyclic module \(C_\bullet^{\lambda,z}(V)\) (Lemma~\ref{lem:hopf-cyclic-module}). For \(m\geq2\), the insertion of \(f\in V\) into a map of arity \(m\) is defined by evaluating the map at \(f\) in one argument and applying a face map to its value (see \eqref{eq:hopf-basic-zero-contraction}). For \(m\geq1\) and \(P_m\in\operatorname{DP}_{\lambda,z}^m(V)\), the product \(P_m\circ f\) factors through \(\mathcal F(V)\) (Lemma~\ref{lem:hopf-zero-leibniz-closure}). Moreover, the isomorphism
\[
H_0(C_\bullet^{\lambda,z}(V),b)\xrightarrow{\sim}\mathcal F(V)
\]
is induced by the quotient map \(\int:V\to\mathcal F(V)\) (Proposition~\ref{prop:hopf-cyclic-local-functionals}). In particular, the identity \(\int b=0\) is used in proving the graded Jacobi identity involving an element of arity two and two local functionals (Lemma~\ref{lem:hopf-jacobi-two-zero}).

Set \(\operatorname{DP}_{\lambda,z}^0(V)\coloneqq\mathcal F(V)\) and \(\operatorname{DP}_{\lambda,z}^{\bullet}(V)\coloneqq\bigoplus_{m\geq0}\operatorname{DP}_{\lambda,z}^m(V)\), graded by arity. Theorem~\ref{thm:mixed-all-arity-graded-lie} establishes a graded Lie bracket on \(\operatorname{DP}_{\lambda,z}^{\bullet}(V)[1]\). Its Maurer--Cartan elements with respect to zero differential, i.e. the elements \(p\in\operatorname{DP}_{\lambda,z}^2(V)\) satisfying \([p,p]=0\), are precisely the additive-multiplicative DPVA structures on \(V\) (Corollary~\ref{cor:hopf-dp-mc}).

For an additive-multiplicative DPVA structure \(p\) on \(V\) and \(f,g\in V\), although \([\int f,\int g]=0\) by \eqref{eq:hopf-zero-bracket}, we have
\[
[p,\textstyle\int f]=Q_{\int f},\qquad [[p,\textstyle\int f],\textstyle\int g]=\left\{\textstyle\int f,\textstyle\int g\right\},
\]
where \(\{-,-\}\) is the Lie bracket on \(\mathcal F(V)\) induced by \(p\) (see \eqref{eq:local-functional-action}, \eqref{eq:local-functional-bracket} and \eqref{eq:arity-two-local-functionals}).

For \(m\geq1\), denote by \(\operatorname{DP}_{\lambda}^m(V)\) the space of \textit{cyclically skew-symmetric \(m\)-fold \(\boldsymbol\lambda\)-brackets} on \((V,\boldsymbol\partial)\) (Definition~\ref{def:additive-higher-double-brackets}). As in the comparison of DPVA structures above, for \(p\in\operatorname{DP}_{\lambda,z}^m(V)\) we take the constant Laurent coefficient \(p_{\boldsymbol0}\coloneqq [\boldsymbol z_1^{\boldsymbol0}\cdots\boldsymbol z_{m-1}^{\boldsymbol0}]p\) (see \eqref{eq:higher-coefficient-extraction}). The assignment \(p\mapsto p_{\boldsymbol0}\) induces an embedding of graded Lie algebras
\[
\left(\bigoplus_{m\geq1}\operatorname{DP}_{\lambda,z}^m(V)\right)[1]
\hookrightarrow
\left(\bigoplus_{m\geq1}\operatorname{DP}_{\lambda}^m(V)\right)[1],
\]
whose image in arity \(m\) consists precisely of the maps in \(\operatorname{DP}_{\lambda}^m(V)\) that are equivariant and local with respect to \(\boldsymbol S\) (Theorem~\ref{thm:positive-mixed-graded-lie} and Definition~\ref{def:higher-shift-equivariance-locality}). For the comparison of polylinear maps over a Hopf algebra and its smash product with a group algebra, see \cite[Theorem~5.1 and Remark~5.2]{BDK01}.

In arity zero, set \(\operatorname{DP}_{\lambda}^0(V)\coloneqq V/([V,V]+\sum_{a=1}^d\partial_aV)\). The identity on \(V\) induces an isomorphism of vector spaces
\[
\bigl(\operatorname{DP}_{\lambda}^0(V)\bigr)_{\mathbb Z^r}
\xrightarrow{\sim}\mathcal F(V),
\]
where the left-hand side denotes the coinvariants with respect to the induced \(\mathbb Z^r\)-action. Writing \([f]_{\mathrm{add}}\) for the class of \(f\in V\) in \(\operatorname{DP}_{\lambda}^0(V)\), for \(m\geq2\) and \(p\in\operatorname{DP}_{\lambda,z}^m(V)\) we have
\[
([p,\textstyle\int f])_{\boldsymbol0}
=\sum_{\boldsymbol\nu\in\mathbb Z^r}[p_{\boldsymbol0},[\boldsymbol S^{\boldsymbol\nu}f]_{\mathrm{add}}],
\]
where the sum is finite upon evaluation at each \((m-1)\)-tuple of elements of \(V\) (Lemma~\ref{lem:mixed-zero-additive-comparison}).

Variational and operadic approaches to PVA cohomology were developed in \cite{DSK13,BDHK19}. For Poisson cohomology and deformations of Hamiltonian structures in the multidimensional differential and difference settings, see \cite{CCS17,CW20,CV25}. In the noncommutative setting, double Poisson cohomology was studied in \cite{PVW08}, and Fairon and Valeri \cite{FV25} developed cohomology theories for double Poisson algebras and DPVAs. Zheng and Tan \cite[Theorems~5.1 and~5.2]{ZT} described infinitesimal deformations of DPVA structures and obstructions to their extensions in terms of the second and third cohomology groups.

Given an additive-multiplicative DPVA structure \(p\) on \(V\), the twist of the graded Lie algebra \(\operatorname{DP}_{\lambda,z}^\bullet(V)[1]\) by \(p\) has differential \(d_p\coloneqq[p,-]\). We define the Poisson cohomology of \((V,p)\) by
\[
H^m(V,p)\coloneqq H^{m-1}(\operatorname{DP}_{\lambda,z}^\bullet(V)[1],d_p),
\qquad m\geq0
\]
(see Definition~\ref{def:poisson-cohomology}). The group \(H^0(V,p)\) consists of the local functionals whose Hamiltonian vector fields vanish, and \(H^1(V,p)\) is the space of evolutionary vector fields preserving \(p\), modulo the Hamiltonian vector fields.

With the multiplication, derivations and shifts on \(V\) fixed, \(H^2(V,p)\) parametrizes infinitesimal deformations of \(p\) up to \(\mathbb C[t]/(t^2)\)-algebra automorphisms of \(V\otimes\mathbb C[t]/(t^2)\) commuting with the derivations and shifts and reducing to the identity modulo \(t\). For \(n\geq2\), a deformation of \(p\) modulo \(t^n\) extends modulo \(t^{n+1}\) if and only if its obstruction class in \(H^3(V,p)\) vanishes.

Note that the method used to construct the graded Lie algebra in Section~\ref{sec:poisson-cohomology} applies more generally to associative module algebras over cocommutative Hopf algebras.

\textbf{Organization of the paper.} Section~\ref{sec:double-pva} introduces additive-multiplicative DPVAs and their relation to additive DPVAs. Section~\ref{sec:free-dd-algebras} establishes the master formula. Sections~\ref{sec:representation-spaces} and~\ref{sec:noncommutative-hamiltonian-formalism} deal with representation algebras and the noncommutative Hamiltonian formalism, respectively. Section~\ref{sec:poisson-cohomology} is devoted to graded Lie algebras, Poisson cohomology and the comparison with the additive case.

\section{Additive-multiplicative double Poisson vertex algebras}\label{sec:double-pva}

\subsection{Differential-difference algebras and notation}\label{sec:dd-algebras}

Unless a zero-parameter case is explicitly stated, we take \(d,r\geq1\). All tensor products are taken over \(\mathbb C\).

\begin{definition}\label{def:differential-difference-algebra}
An \textit{associative differential-difference algebra} is a unital associative \(\mathbb C\)-algebra \(V\) equipped with derivations \(\partial_a:V\to V\), \(1\leq a\leq d\), and algebra automorphisms \(S_b:V\to V\), \(1\leq b\leq r\), satisfying
\begin{equation}\label{eq:differential-difference-commutation}
\textup{(i)}\;[\partial_a,\partial_{a'}]=0,\qquad \textup{(ii)}\;S_bS_{b'}=S_{b'}S_b,\qquad \textup{(iii)}\;\partial_aS_b=S_b\partial_a
\end{equation}
for \(1\leq a,a'\leq d\) and \(1\leq b,b'\leq r\).
We call the automorphisms \(S_b\) the \textit{shifts}.

\end{definition}
Let \(V\) be an associative differential-difference algebra. For \(v_1,\ldots,v_n\in V\), write \(v_{[i,j]}\coloneqq v_i\otimes\cdots\otimes v_j\) for \(1\leq i\leq j\leq n\), and abbreviate \(v_{[1,n]}\) to \(v_{[n]}\). For an empty interval, set \(v_{[i,j]}\coloneqq 1\in V^{\otimes 0}=\mathbb C\). The derivations \(\partial_a\) and automorphisms \(S_b\) act on \(V^{\otimes n}\) by
\begin{equation}\label{eq:tensor-actions}
\begin{gathered}
\partial_a(v_{[n]})\coloneqq \sum_{j=1}^n v_{[j-1]}\otimes\partial_a(v_j)\otimes v_{[j+1,n]},\\
S_b(v_{[n]})\coloneqq S_b(v_1)\otimes\cdots\otimes S_b(v_n).
\end{gathered}
\end{equation}
With these operations, \(V^{\otimes n}\) is an associative differential-difference algebra.

For \(n\geq1\), the \textit{cyclic permutation} of the tensor factors induces an algebra automorphism \((-)^\sigma\) of \(V^{\otimes n}\) given by \((v_{[n]})^\sigma\coloneqq v_n\otimes v_{[n-1]}\).
This permutation commutes with the  actions of \(\partial_a\) and \(S_b\) on $V^{\otimes n}$ .

For \(p\in V^{\otimes n}\), we write \(p=p_{(1)}\otimes\cdots\otimes p_{(n)}\) in Sweedler notation, with summation understood. For \(n=2\), we have \(p^\sigma=p_{(2)}\otimes p_{(1)}\).

Write \(V^{\mathrm{op}}\) for the \textit{opposite algebra} of \(V\). In \(V\otimes V^{\mathrm{op}}\) we have \((a\otimes b)(c\otimes e)=ac\otimes eb\) for \(a,b,c,e\in V\), so \((-)^\sigma\) is an anti-involution of this algebra.

For \(n\geq1\) and \(a,b\in V\), the \textit{outer \(V\)-bimodule structure} on \(V^{\otimes n}\) is given by \(a\triangleright v_{[n]}\coloneqq(av_1)\otimes v_{[2,n]}\) and \(v_{[n]}\triangleleft b\coloneqq v_{[n-1]}\otimes(v_n b)\).

On \(V^{\otimes2}\), define the \textit{inner \(V\)-bimodule structure} by \(a\triangleright_1 p\coloneqq p_{(1)}\otimes a p_{(2)}\) and \(p\triangleleft_1 b\coloneqq p_{(1)}b\otimes p_{(2)}\) for \(a,b\in V\) and \(p\in V^{\otimes2}\) (cf. \cite[(2.7)]{FV23}). The cyclic permutation \((-)^\sigma\) interchanges the outer and inner \(V\)-bimodule structures.
\begin{equation}\label{eq:bimodule-actions}
(a\triangleright p\triangleleft b)^\sigma=a\triangleright_1 p^\sigma\triangleleft_1 b.
\end{equation}

\subsection{\texorpdfstring{Double and \(n\)-fold \((\boldsymbol{\lambda},\boldsymbol{z})\)-brackets}{Double and n-fold (lambda,z)-brackets}}\label{sec:double-brackets}

Let \(V\) be an associative differential-difference algebra. For two tuples \(\boldsymbol{\lambda}=(\lambda_1,\ldots,\lambda_d)\) and \(\boldsymbol{z}=(z_1,\ldots,z_r)\) of independent indeterminates, write \(\mathbb C[\boldsymbol{\lambda},\boldsymbol{z}^{\pm1}]\coloneqq \mathbb C[\lambda_1,\ldots,\lambda_d,z_1^{\pm1},\ldots,z_r^{\pm1}]\).
We call the \(\lambda_a\) \textit{additive parameters} and the \(z_b\) \textit{multiplicative parameters}. 

For \(m\geq1\), write \(V^{\otimes m}[\boldsymbol{\lambda},\boldsymbol{z}^{\pm1}]\) for the tensor product algebra \(V^{\otimes m}\otimes\mathbb C[\boldsymbol{\lambda},\boldsymbol{z}^{\pm1}]\).
Each \(\partial_a\) in \eqref{eq:tensor-actions} extends to a \(\mathbb C[\boldsymbol{\lambda},\boldsymbol{z}^{\pm1}]\)-linear derivation of \(V^{\otimes m}[\boldsymbol{\lambda},\boldsymbol{z}^{\pm1}]\). The shifts \(S_b\) and the cyclic permutation \((-)^\sigma\) extend to \(\mathbb C[\boldsymbol{\lambda},\boldsymbol{z}^{\pm1}]\)-algebra automorphisms of the same algebra.

The outer \(V\)-bimodule structure on \(V^{\otimes m}\) extends to a \(V[\boldsymbol{\lambda},\boldsymbol{z}^{\pm1}]\)-bimodule structure on \(V^{\otimes m}[\boldsymbol{\lambda},\boldsymbol{z}^{\pm1}]\). When \(m=2\), the inner action gives \(V^{\otimes2}[\boldsymbol{\lambda},\boldsymbol{z}^{\pm1}]\) a second bimodule structure over the same algebra.

\begin{notation}\label{notation:multi-indices}
Write \(\boldsymbol{\partial}\coloneqq(\partial_1,\ldots,\partial_d)\) and \(\boldsymbol{S}\coloneqq(S_1,\ldots,S_r)\). For \(\boldsymbol{\alpha}\in\mathbb Z_{\geq0}^d\) and \(\boldsymbol{\nu}\in\mathbb Z^r\), set \(\boldsymbol{\partial}^{\boldsymbol{\alpha}}\coloneqq\prod_{a=1}^d\partial_a^{\alpha_a}\) and \(\boldsymbol{S}^{\boldsymbol{\nu}}\coloneqq\prod_{b=1}^r S_b^{\nu_b}\).
Set \(\boldsymbol{\lambda}^{\boldsymbol{\alpha}}\coloneqq\prod_{a=1}^d\lambda_a^{\alpha_a}\) and \(\boldsymbol{z}^{\boldsymbol{\nu}}\coloneqq\prod_{b=1}^r z_b^{\nu_b}\).
For \(\boldsymbol\alpha\in\mathbb Z_{\geq0}^d\) and \(\boldsymbol\beta\in\mathbb Z^d\), write \(\boldsymbol\beta\leq\boldsymbol\alpha\) for the componentwise inequality and set \(\binom{\boldsymbol\alpha}{\boldsymbol\beta}\coloneqq\prod_{a=1}^d\binom{\alpha_a}{\beta_a}\), where \(\binom{\alpha_a}{\beta_a}=0\) if \(\beta_a\notin\{0,\ldots,\alpha_a\}\).
On \(V^{\otimes m}[\boldsymbol{\lambda},\boldsymbol{z}^{\pm1}]\), define the \(\mathbb C[\boldsymbol{\lambda},\boldsymbol{z}^{\pm1}]\)-linear endomorphisms
\[
(\boldsymbol{\lambda}+\boldsymbol{\partial})^{\boldsymbol{\alpha}}
\coloneqq \prod_{a=1}^{d}(\lambda_a+\partial_a)^{\alpha_a},
\qquad
(-\boldsymbol{\lambda}-\boldsymbol{\partial})^{\boldsymbol{\alpha}}
\coloneqq \prod_{a=1}^{d}(-\lambda_a-\partial_a)^{\alpha_a}.
\]
Here \(\lambda_a\) acts by multiplication and \(\partial_a\) acts on the tensor coefficients by \eqref{eq:tensor-actions}. The products and powers are taken under composition.
\end{notation}

Define a \(\mathbb C\)-linear endomorphism \(\mathsf{J}\) of \(V^{\otimes2}[\boldsymbol{\lambda},\boldsymbol{z}^{\pm1}]\) by
\begin{equation}\label{eq:coefficient-involution}
\mathsf{J}(p)\coloneqq \sum_{\boldsymbol{\alpha},\boldsymbol{\nu}}
\boldsymbol{z}^{-\boldsymbol{\nu}}
(-\boldsymbol{\lambda}-\boldsymbol{\partial})^{\boldsymbol{\alpha}}
\boldsymbol{S}^{-\boldsymbol{\nu}}p_{\boldsymbol{\alpha},\boldsymbol{\nu}}^{\sigma},
\end{equation}
where \(p=\sum_{\boldsymbol{\alpha},\boldsymbol{\nu}}\boldsymbol{\lambda}^{\boldsymbol{\alpha}} \boldsymbol{z}^{\boldsymbol{\nu}} p_{\boldsymbol{\alpha},\boldsymbol{\nu}}\), with \(p_{\boldsymbol{\alpha},\boldsymbol{\nu}}\in V^{\otimes2}\). 

The map \(\mathsf{J}\) defined in \eqref{eq:coefficient-involution} commutes with the derivations \(\partial_a\) and the shifts \(S_b\). For \(\varepsilon=\pm1\), multiplying \(p\) by \(\lambda_a\) or \(z_b^\varepsilon\) in \eqref{eq:coefficient-involution} gives
\begin{equation}\label{eq:J-identities}
\mathsf{J}(\lambda_a p)=(-\lambda_a-\partial_a)\mathsf{J}(p),\qquad
\mathsf{J}(z_b^\varepsilon p)=z_b^{-\varepsilon}S_b^{-\varepsilon}\mathsf{J}(p).
\end{equation}
For \(p\in V^{\otimes2}\), we have \(\mathsf{J}(p)=p^\sigma=p_{(2)}\otimes p_{(1)}\).

Taking \(p=1\otimes1\) in \eqref{eq:J-identities} gives \(\mathsf{J}(\lambda_a p)=-\lambda_a p\), so for \(V\ne0\) the map \(\mathsf{J}\) is not linear over \(\mathbb C[\boldsymbol{\lambda},\boldsymbol{z}^{\pm1}]\).

\begin{lemma}\label{lem:J-involution}
On \(V^{\otimes2}[\boldsymbol{\lambda},\boldsymbol{z}^{\pm1}]\), the map \(\mathsf{J}^2\) is \(\mathbb C[\boldsymbol{\lambda},\boldsymbol{z}^{\pm1}]\)-linear and \(\mathsf{J}^2=\operatorname{id}\).
\end{lemma}

\begin{proof}
The identity \(\mathsf{J}^2=\operatorname{id}\) follows by \(\mathbb C[\boldsymbol{\lambda},\boldsymbol{z}^{\pm1}]\)-linearity from \(\mathsf{J}^2(p)=(p^\sigma)^\sigma=p\) for \(p\in V^{\otimes2}\). To verify linearity, apply the identities \eqref{eq:J-identities} for multiplication by \(\lambda_a\) and \(z_b^{\pm1}\) twice, noting that \(\mathsf J\) commutes with \(\partial_a\) and \(S_b\). For \(\varepsilon=\pm1\), this gives
\begin{leftdisplay}%
\[
\begin{aligned}
\mathsf{J}^2(\lambda_a p)
&=\mathsf{J}\bigl((-\lambda_a-\partial_a)\mathsf{J}(p)\bigr)
=-\mathsf{J}\bigl(\lambda_a\mathsf{J}(p)\bigr)-\partial_a\mathsf{J}^2(p)\\
&=(\lambda_a+\partial_a)\mathsf{J}^2(p)-\partial_a\mathsf{J}^2(p)
=\lambda_a\mathsf{J}^2(p),\\
\mathsf{J}^2(z_b^\varepsilon p)
&=\mathsf{J}\bigl(z_b^{-\varepsilon}S_b^{-\varepsilon}\mathsf{J}(p)\bigr)
=z_b^\varepsilon S_b^\varepsilon S_b^{-\varepsilon}\mathsf{J}^2(p)
=z_b^\varepsilon\mathsf{J}^2(p).
\end{aligned}\qedhere
\]
\end{leftdisplay}
\end{proof}

The following definition combines the bracket identities of De Sole--Kac--Valeri \cite[Definition 3.1, \(n=2\)]{DSKV15} and Fairon--Valeri \cite[Definition 3.7]{FV23}.

\begin{definition}\label{def:double-bracket}
A \textit{double \((\boldsymbol{\lambda},\boldsymbol{z})\)-bracket} on \(V\) is a \(\mathbb C\)-linear map
\[
\{\!\{-\,{}_{\boldsymbol{\lambda},\boldsymbol{z}}\,-\}\!\}:V\otimes V\longrightarrow V^{\otimes2}[\boldsymbol{\lambda},\boldsymbol{z}^{\pm1}]
\]
satisfying the following identities for \(v_1,v_2,v_3\in V\), \(1\leq a\leq d\) and \(1\leq b\leq r\):

\noindent(i) \textit{Sesquilinearity.}
\begin{equation}\label{eq:sesquilinearity}
\begin{alignedat}{2}
\{\!\{\partial_av_1\,{}_{\boldsymbol{\lambda},\boldsymbol{z}}\,v_2\}\!\}&=-\lambda_a\{\!\{v_1\,{}_{\boldsymbol{\lambda},\boldsymbol{z}}\,v_2\}\!\}, &\quad \{\!\{v_1\,{}_{\boldsymbol{\lambda},\boldsymbol{z}}\,\partial_av_2\}\!\}&=(\lambda_a+\partial_a)\{\!\{v_1\,{}_{\boldsymbol{\lambda},\boldsymbol{z}}\,v_2\}\!\},\\
\{\!\{S_bv_1\,{}_{\boldsymbol{\lambda},\boldsymbol{z}}\,v_2\}\!\}&=z_b^{-1}\{\!\{v_1\,{}_{\boldsymbol{\lambda},\boldsymbol{z}}\,v_2\}\!\}, &\quad \{\!\{v_1\,{}_{\boldsymbol{\lambda},\boldsymbol{z}}\,S_bv_2\}\!\}&=z_bS_b\{\!\{v_1\,{}_{\boldsymbol{\lambda},\boldsymbol{z}}\,v_2\}\!\}.
\end{alignedat}
\end{equation}
We refer to the first two and the last two identities in \(\eqref{eq:sesquilinearity}\) as the \textit{additive sesquilinearity identities} and the \textit{multiplicative sesquilinearity identities}, respectively.

\noindent(ii) \textit{Left Leibniz rule.}
\begin{equation}\label{eq:left-leibniz}
\{\!\{v_1\,{}_{\boldsymbol{\lambda},\boldsymbol{z}}\,v_2v_3\}\!\}=\{\!\{v_1\,{}_{\boldsymbol{\lambda},\boldsymbol{z}}\,v_2\}\!\}\triangleleft v_3+v_2\triangleright \{\!\{v_1\,{}_{\boldsymbol{\lambda},\boldsymbol{z}}\,v_3\}\!\}.
\end{equation}

\noindent(iii) \textit{Right Leibniz rule.}
\begin{equation}\label{eq:right-leibniz}
\{\!\{v_1v_2\,{}_{\boldsymbol{\lambda},\boldsymbol{z}}\,v_3\}\!\}
=\mathsf{J}\bigl(\mathsf{J}(\{\!\{v_1\,{}_{\boldsymbol{\lambda},\boldsymbol{z}}\,v_3\}\!\})\triangleleft v_2\bigr) +\mathsf{J}\bigl(v_1\triangleright \mathsf{J}(\{\!\{v_2\,{}_{\boldsymbol{\lambda},\boldsymbol{z}}\,v_3\}\!\})\bigr).
\end{equation}
\end{definition}

\begin{lemma}\label{lem:double-bracket-exchange}
Let \(V\) be an \textup{associative differential-difference algebra} and let \(B\colon V^{\otimes2}\to V^{\otimes2}[\boldsymbol{\lambda},\boldsymbol{z}^{\pm1}]\) be a \(\mathbb C\)-linear map. If \(B\) satisfies the sesquilinearity identities \eqref{eq:sesquilinearity}, then so does the map
\begin{equation}\label{eq:skew-transpose}
v_1\otimes v_2\longmapsto-\mathsf{J}\bigl(B(v_2,v_1)\bigr).
\end{equation}
The map defined in \eqref{eq:skew-transpose} satisfies the left Leibniz rule \eqref{eq:left-leibniz} if and only if \(B\) satisfies the right Leibniz rule \eqref{eq:right-leibniz}, and likewise with left and right interchanged.
\end{lemma}

\begin{proof}
For the map defined in \eqref{eq:skew-transpose}, the sesquilinearity identities follow from those for \(B\) in \eqref{eq:sesquilinearity} and the identities \eqref{eq:J-identities} for \(\mathsf J\) and multiplication by \(\lambda_a,z_b^{\pm1}\) by direct substitution.
Write \(B'\) for the map defined in \eqref{eq:skew-transpose}. By the right Leibniz rule \eqref{eq:right-leibniz} for \(B\), for \(v_1,v_2,v_3\in V\) we have
\begin{leftdisplay}%
\[
\begin{aligned}
&B'(v_3,v_1v_2)
=\mathsf{J}^2\bigl(B'(v_3,v_1v_2)\bigr)
 =-\mathsf{J}\bigl(B(v_1v_2,v_3)\bigr)\\
&=-\mathsf{J}^2\bigl(
    \mathsf{J}(B(v_1,v_3))\triangleleft v_2
    +v_1\triangleright\mathsf{J}(B(v_2,v_3))\bigr) =B'(v_3,v_1)\triangleleft v_2
  +v_1\triangleright B'(v_3,v_2).
\end{aligned}
\]
\end{leftdisplay}
This is the left Leibniz rule \eqref{eq:left-leibniz} for \(B'\). Each step is reversible, and replacing \(B\) by \(B'\) interchanges left and right.
\end{proof}

A map \(B\) as in Lemma~\ref{lem:double-bracket-exchange} is called \textit{skewsymmetric} if, for all \(v_1,v_2\in V\),
\begin{equation}\label{eq:skewsymmetry}
B(v_1,v_2)=-\mathsf{J}\bigl(B(v_2,v_1)\bigr).
\end{equation}
For \((d,r)=(1,0)\) and \((d,r)=(0,1)\), respectively, this identity takes the form of the skewsymmetry identities in \cite[(3.8)]{DSKV15} and \cite[(3.8a)]{FV23}.
By Lemma~\ref{lem:double-bracket-exchange}, a skewsymmetric map satisfies the left Leibniz rule if and only if it satisfies the right Leibniz rule.

\begin{definition}\label{def:skewsymmetric-double-bracket}
A \textit{skewsymmetric double \((\boldsymbol{\lambda},\boldsymbol{z})\)-bracket} on \(V\) is a double \((\boldsymbol{\lambda},\boldsymbol{z})\)-bracket whose underlying map is skewsymmetric, i.e., a \(\mathbb C\)-linear map \(\{\!\{-\,{}_{\boldsymbol{\lambda},\boldsymbol{z}}\,-\}\!\}\colon V^{\otimes2}\to V^{\otimes2}[\boldsymbol{\lambda},\boldsymbol{z}^{\pm1}]\) satisfying the sesquilinearity identities \eqref{eq:sesquilinearity}, the skewsymmetry identity \eqref{eq:skewsymmetry}, and either the left Leibniz rule \eqref{eq:left-leibniz} or the right Leibniz rule \eqref{eq:right-leibniz}.
\end{definition}

\begin{lemma}\label{lem:J-conversion}
Let \(a_1,a_2\in V\) and write \(p=\sum_{\boldsymbol{\alpha},\boldsymbol{\nu}}\boldsymbol{\lambda}^{\boldsymbol{\alpha}}\boldsymbol{z}^{\boldsymbol{\nu}}p_{\boldsymbol{\alpha},\boldsymbol{\nu}}\), with \(p_{\boldsymbol{\alpha},\boldsymbol{\nu}}\in V^{\otimes2}\). Then
\begin{equation}\label{eq:J-conversion}
\mathsf{J}(a_1\triangleright\mathsf{J}(p)\triangleleft a_2)
=\sum_{\boldsymbol{\alpha},\boldsymbol{\nu}}\boldsymbol{z}^{\boldsymbol{\nu}}
(p_{\boldsymbol{\alpha},\boldsymbol{\nu}})_{(1)}\triangleright
\bigl((\boldsymbol{\lambda}+\boldsymbol{\partial})^{\boldsymbol{\alpha}}\boldsymbol{S}^{\boldsymbol{\nu}}(a_2\otimes a_1)\bigr)
\triangleleft(p_{\boldsymbol{\alpha},\boldsymbol{\nu}})_{(2)}.
\end{equation}
\end{lemma}

\begin{proof}
For \(p\in V^{\otimes2}\), by \eqref{eq:bimodule-actions},
\[
\mathsf{J}(a_1\triangleright\mathsf{J}(p)\triangleleft a_2)
=a_1\triangleright_1 p\triangleleft_1 a_2
=p_{(1)}\triangleright(a_2\otimes a_1)\triangleleft p_{(2)}.
\]
For general \(p\), \(1\leq a\leq d\), \(1\leq b\leq r\) and \(\varepsilon=\pm1\), by the identities \eqref{eq:J-identities} for \(\mathsf J(\lambda_a p)\) and \(\mathsf J(z_b^\varepsilon p)\), the Leibniz rule for \(\partial_a\) and the multiplicativity of \(S_b^\varepsilon\), we have
\begin{leftdisplay}%
\[
\begin{aligned}
\mathsf{J}(a_1\triangleright\mathsf{J}(\lambda_a p)\triangleleft a_2)
&=\lambda_a\mathsf{J}(a_1\triangleright\mathsf{J}(p)\triangleleft a_2)\\
&\quad+\mathsf{J}((\partial_a a_1)\triangleright\mathsf{J}(p)\triangleleft a_2)
+\mathsf{J}(a_1\triangleright\mathsf{J}(p)\triangleleft\partial_a a_2),\\
\mathsf{J}(a_1\triangleright\mathsf{J}(z_b^\varepsilon p)\triangleleft a_2)
&=z_b^\varepsilon\mathsf{J}(S_b^\varepsilon a_1\triangleright\mathsf{J}(p)\triangleleft S_b^\varepsilon a_2).
\end{aligned}
\]
\end{leftdisplay}
Iterating these recursions, using the actions of \(\partial_a\) and \(S_b\) on \(V^{\otimes2}\) in \eqref{eq:tensor-actions}, proves \eqref{eq:J-conversion} on monomials, and hence by \(\mathbb C\)-linearity for arbitrary \(p\).
\end{proof}

\begin{lemma}\label{lem:right-leibniz-comparison}
For \(v_1,v_2,v_3\in V\), let \(p_{\boldsymbol{\alpha},\boldsymbol{\nu}}\) and \(q_{\boldsymbol{\alpha},\boldsymbol{\nu}}\) be the coefficients of \(\boldsymbol{\lambda}^{\boldsymbol{\alpha}}\boldsymbol{z}^{\boldsymbol{\nu}}\) in \(\{\!\{v_1\,{}_{\boldsymbol{\lambda},\boldsymbol{z}}\,v_3\}\!\}\) and \(\{\!\{v_2\,{}_{\boldsymbol{\lambda},\boldsymbol{z}}\,v_3\}\!\}\), respectively. The right Leibniz rule \eqref{eq:right-leibniz} for the double \((\boldsymbol{\lambda},\boldsymbol{z})\)-bracket is equivalent to
\[
\{\!\{v_1v_2\,{}_{\boldsymbol{\lambda},\boldsymbol{z}}\,v_3\}\!\} =\sum_{\boldsymbol{\alpha},\boldsymbol{\nu}}\boldsymbol{z}^{\boldsymbol{\nu}} \Bigl(p_{\boldsymbol{\alpha},\boldsymbol{\nu}}\triangleleft_1 \bigl((\boldsymbol{\lambda}+\boldsymbol{\partial})^{\boldsymbol{\alpha}} \boldsymbol{S}^{\boldsymbol{\nu}}v_2\bigr) +\bigl((\boldsymbol{\lambda}+\boldsymbol{\partial})^{\boldsymbol{\alpha}} \boldsymbol{S}^{\boldsymbol{\nu}}v_1\bigr) \triangleright_1 q_{\boldsymbol{\alpha},\boldsymbol{\nu}}\Bigr).
\]
For \((d,r)=(1,0)\), this is the right Leibniz rule for a \(2\)-fold \(\lambda\)-bracket \cite[(3.6)]{DSKV15}. For \((d,r)=(0,1)\), it is the right Leibniz rule for a double multiplicative \(\lambda\)-bracket \cite[(3.4c)]{FV23}.
\end{lemma}

\begin{proof}
Apply the formula \eqref{eq:J-conversion} for \(\mathsf J(a_1\triangleright\mathsf J(p)\triangleleft a_2)\) with \((a_1,a_2)=(1,v_2)\) and \((v_1,1)\) to the first and second terms of the right-hand side of the right Leibniz rule \eqref{eq:right-leibniz}, respectively.

With one derivation \(\partial\), write \(\{\!\{v_1\,{}_\lambda\,v_3\}\!\}=\sum_{m\ge0}\lambda^m p_m\) and \(\{\!\{v_2\,{}_\lambda\,v_3\}\!\}=\sum_{m\ge0}\lambda^m q_m\). In the notation of De Sole--Kac--Valeri, \(\partial_\lambda\coloneqq d/d\lambda\) and the arrow \(\to\) indicates that \(\partial\) acts on \(v_2\). The right-hand side of the second identity in \cite[(3.6)]{DSKV15} expands as
\[
\makebox[\displaywidth][l]{%
\(\begin{aligned}[b]
&\{\!\{v_1\,{}_{\lambda+\partial}\,v_3\}\!\}_{\to}\star_1 v_2
 +(e^{\partial\partial_\lambda}v_1)\star_1\{\!\{v_2\,{}_\lambda\,v_3\}\!\}\\
&=\sum_{m\ge0}(p_m)_{(1)}\bigl((\lambda+\partial)^m v_2\bigr)\otimes(p_m)_{(2)}+\sum_{m\ge0}\sum_{j=0}^{m}\frac{\partial_\lambda^j(\lambda^m)}{j!}\,(q_m)_{(1)}\otimes(\partial^j v_1)(q_m)_{(2)}\\
&=\sum_{m\ge0}\sum_{j=0}^{m}\binom{m}{j}\lambda^{m-j}
 \Bigl((p_m)_{(1)}(\partial^j v_2)\otimes(p_m)_{(2)}
      +(q_m)_{(1)}\otimes(\partial^j v_1)(q_m)_{(2)}\Bigr)\\
&=\sum_{m\ge0}\Bigl(
 p_m\triangleleft_1\bigl((\lambda+\partial)^m v_2\bigr)
 +\bigl((\lambda+\partial)^m v_1\bigr)\triangleright_1 q_m\Bigr).
\end{aligned}\)}
\]

With one shift \(S\), write \(\{\!\{v_1\,{}_z\,v_3\}\!\}=\sum_{n\in\mathbb Z}z^n p_n\) and \(\{\!\{v_2\,{}_z\,v_3\}\!\}=\sum_{n\in\mathbb Z}z^n q_n\). With \(z\) in place of \(\lambda\), formula~(3.5) of Fairon--Valeri~\cite{FV23} gives the following expansion of the right-hand side of~(3.4c).
\[
\makebox[\displaywidth][l]{%
\(\begin{aligned}[b]
&\{\!\{v_1\,{}_{zx}\,v_3\}\!\} *_1 \bigl(\left.\vphantom{v}\right|_{x=S} v_2\bigr)
 +\bigl(\left.\vphantom{v}\right|_{x=S} v_1\bigr) *_1 \{\!\{v_2\,{}_{zx}\,v_3\}\!\}\\
&=\Bigl(\sum_{n\in\mathbb Z}(zx)^n p_n\Bigr) *_1 \bigl(\left.\vphantom{v}\right|_{x=S} v_2\bigr)
 +\bigl(\left.\vphantom{v}\right|_{x=S} v_1\bigr) *_1 \Bigl(\sum_{n\in\mathbb Z}(zx)^n q_n\Bigr)\\
&=\sum_{n\in\mathbb Z}z^n\Bigl(
 (p_n)_{(1)}S^n(v_2)\otimes(p_n)_{(2)}
 +(q_n)_{(1)}\otimes S^n(v_1)(q_n)_{(2)}\Bigr)\\
&=\sum_{n\in\mathbb Z}z^n\Bigl(
 p_n\triangleleft_1 S^n(v_2)+S^n(v_1)\triangleright_1 q_n\Bigr).
\end{aligned}\)\hfill\qedhere}
\]
\end{proof}

Let \(\{\!\{-\,{}_{\boldsymbol{\lambda},\boldsymbol{z}}\,-\}\!\}:V\otimes V\to V^{\otimes2}[\boldsymbol{\lambda},\boldsymbol{z}^{\pm1}]\) be any \(\mathbb C\)-linear map satisfying the sesquilinearity identities \eqref{eq:sesquilinearity}. For \(v_1,v_2\in V\), \(\boldsymbol{\alpha},\boldsymbol{\beta}\in\mathbb Z_{\geq0}^d\), and \(\boldsymbol{\nu},\boldsymbol{\kappa}\in\mathbb Z^r\), by iteration of the sesquilinearity identities \eqref{eq:sesquilinearity},
\begin{equation}\label{eq:iterated-sesquilinearity}
\{\!\{\boldsymbol{\partial}^{\boldsymbol{\alpha}} \boldsymbol{S}^{\boldsymbol{\nu}} v_1\,{}_{\boldsymbol{\lambda},\boldsymbol{z}}\,\boldsymbol{\partial}^{\boldsymbol{\beta}} \boldsymbol{S}^{\boldsymbol{\kappa}} v_2\}\!\}
=(-\boldsymbol{\lambda})^{\boldsymbol{\alpha}} \boldsymbol{z}^{\boldsymbol{\kappa}-\boldsymbol{\nu}}(\boldsymbol{\lambda}+\boldsymbol{\partial})^{\boldsymbol{\beta}} \boldsymbol{S}^{\boldsymbol{\kappa}}
\{\!\{v_1\,{}_{\boldsymbol{\lambda},\boldsymbol{z}}\,v_2\}\!\}.
\end{equation}

To extend \(\mathsf{J}\) to \(n\) tensor factors, fix \(n\geq1\) and take \(n-1\) independent pairs of tuples \((\boldsymbol{\lambda}_i,\boldsymbol{z}_i)\), \(1\leq i<n\), where \(\boldsymbol{\lambda}_i=(\lambda_{i,1},\ldots,\lambda_{i,d})\) consists of additive parameters and \(\boldsymbol{z}_i=(z_{i,1},\ldots,z_{i,r})\) of multiplicative parameters. Consider the vector space
\begin{equation}\label{eq:higher-coefficient-space}
V^{\otimes n}
[\boldsymbol{\lambda}_i,\boldsymbol{z}_i^{\pm1}]_{1\leq i<n}.
\end{equation}
For \(1\leq a\leq d\) and \(1\leq b\leq r\), define the components of \(\boldsymbol{\lambda}_n\) and \(\boldsymbol{z}_n\) as operators on the space \eqref{eq:higher-coefficient-space} by
\begin{equation}\label{eq:higher-parameter-elimination}
\lambda_{n,a}\coloneqq-\sum_{j=1}^{n-1}\lambda_{j,a}-\partial_a,
\qquad
z_{n,b}\coloneqq\left(\prod_{j=1}^{n-1}z_{j,b}\right)^{-1}S_b^{-1}.
\end{equation}

Define the \(\mathbb C\)-linear endomorphism \(\mathsf{J}_n\) of the space \eqref{eq:higher-coefficient-space} on monomials by
\[
\mathsf{J}_n\!\left(
  \left(\prod_{i=1}^{n-1}
    \boldsymbol{\lambda}_i^{\boldsymbol{\alpha}_i}
    \boldsymbol{z}_i^{\boldsymbol{\nu}_i}\right)p
\right)
\coloneqq
\left(\prod_{i=1}^{n-1}
  \boldsymbol{\lambda}_{i+1}^{\boldsymbol{\alpha}_i}
  \boldsymbol{z}_{i+1}^{\boldsymbol{\nu}_i}\right)p^\sigma,
\]
where \(p\in V^{\otimes n}\), \(\boldsymbol{\alpha}_i\in\mathbb Z_{\geq0}^{d}\), and \(\boldsymbol{\nu}_i\in\mathbb Z^{r}\). In particular, \(\mathsf{J}_n(p)=p^\sigma\). For \(n=2\), identifying \((\boldsymbol\lambda_1,\boldsymbol z_1)\) with \((\boldsymbol\lambda,\boldsymbol z)\), we have \(\mathsf J_2=\mathsf J\) by \eqref{eq:higher-parameter-elimination} and \eqref{eq:coefficient-involution}.

The cyclic permutation \((-)^\sigma\) of the tensor factors and the operators \(\lambda_{n,a},z_{n,b}\) defined in \eqref{eq:higher-parameter-elimination} commute with each \(\partial_a\) and \(S_b\), so \(\mathsf{J}_n\) does as well. Since \(\sum_{j=1}^{n}\lambda_{j,a}=-\partial_a\) and \(\prod_{j=1}^{n}z_{j,b}=S_b^{-1}\), it follows that \(\mathsf{J}_n(\lambda_{n,a}q)=\lambda_{1,a}\mathsf{J}_n(q)\) and \(\mathsf{J}_n(z_{n,b}q)=z_{1,b}\mathsf{J}_n(q)\) for every \(q\) in the space \eqref{eq:higher-coefficient-space}. Thus, for every integer \(k\geq0\),
\begin{equation}\label{eq:higher-cyclic-rotation}
\mathsf{J}_n^k\!\left(
  \left(\prod_{i=1}^{n-1}
    \boldsymbol{\lambda}_i^{\boldsymbol{\alpha}_i}
    \boldsymbol{z}_i^{\boldsymbol{\nu}_i}\right)p
\right)
=
\left(\prod_{i=1}^{n-1}
  \boldsymbol{\lambda}_{i+k}^{\boldsymbol{\alpha}_i}
  \boldsymbol{z}_{i+k}^{\boldsymbol{\nu}_i}\right)p^{\sigma^k},
\end{equation}
where each index \(i+k\) is read modulo \(n\) in \(\{1,\ldots,n\}\).
Taking \(k=n\) in \eqref{eq:higher-cyclic-rotation} gives the following identity.
\begin{lemma}\label{lem:higher-cyclic-rotation-power}
For every \(n\geq1\), \(\mathsf{J}_n^n=\operatorname{id}\) on \(V^{\otimes n}[\boldsymbol\lambda_i,\boldsymbol z_i^{\pm1}]_{1\leq i<n}\). 
\end{lemma}

\begin{remark}
For \(v_1,\ldots,v_n\in V\) and \(1\leq k<n\), we have \((v_{[n]})^{\sigma^k}=v_{[n-k+1,n]}\otimes v_{[n-k]}\). The map \(\mathsf{J}_n^k\) shifts each parameter index \(i\) to \(i+k\) modulo \(n\). The monomial \(\boldsymbol{\lambda}_{n-k}^{\boldsymbol{\alpha}_{n-k}}\boldsymbol{z}_{n-k}^{\boldsymbol{\nu}_{n-k}}\) thus moves to index \(n\) and acts on the tensor \((v_{[n]})^{\sigma^k}\) by \eqref{eq:higher-parameter-elimination}:
\begin{leftdisplay}%
\begin{equation}\label{eq:rotated-parameter-action}
\begin{aligned}
&
\boldsymbol{\lambda}_n^{\boldsymbol{\alpha}_{n-k}}\boldsymbol{z}_n^{\boldsymbol{\nu}_{n-k}}\,(v_{[n]})^{\sigma^k}\\
&{}= \left(-\sum_{j=1}^{n-1}\boldsymbol{\lambda}_j-\boldsymbol{\partial}\right)^{\boldsymbol{\alpha}_{n-k}} \left(\prod_{j=1}^{n-1}\boldsymbol{z}_j^{-\boldsymbol{\nu}_{n-k}}\right) \boldsymbol{S}^{-\boldsymbol{\nu}_{n-k}} \bigl(v_{[n-k+1,n]}\otimes v_{[n-k]}\bigr).
\end{aligned}
\end{equation}
\end{leftdisplay}
\end{remark}

\begin{lemma}\label{lem:higher-cyclic-parameter-action}
For \(n\geq1\), let \(q\in V^{\otimes n}[\boldsymbol\lambda_i,\boldsymbol z_i^{\pm1}]_{1\leq i<n}\) and let \(f\in\mathbb C[\boldsymbol{\lambda},\boldsymbol{z}^{\pm1}]\). For \(1\leq i\leq n\) and \(k\geq0\), we have
\begin{equation}\label{eq:higher-cyclic-parameter-action}
\mathsf{J}_n^k\!\left(f(\boldsymbol{\lambda}_i,\boldsymbol{z}_i)\,q\right)
=f(\boldsymbol{\lambda}_{i+k},\boldsymbol{z}_{i+k})\,\mathsf{J}_n^k(q),
\end{equation}
where \(i+k\) is read modulo \(n\) in \(\{1,\ldots,n\}\).
\end{lemma}

\begin{proof}
For \(k=1\), the relations preceding \eqref{eq:higher-cyclic-rotation} give the identity for \(f=\lambda_a\) and \(f=z_b^{\pm1}\), hence for every \(f\) by multiplication and linearity. Iteration gives the identity for all \(k\geq0\).
\end{proof}

\begin{definition}\label{def:higher-double-brackets}
An \textit{\(n\)-fold \((\boldsymbol{\lambda},\boldsymbol{z})\)-bracket} on \(V\) is a \(\mathbb C\)-linear map
\[
B_n\colon V^{\otimes n}\longrightarrow
V^{\otimes n}[\boldsymbol{\lambda}_i,\boldsymbol{z}_i^{\pm1}]_{1\leq i<n}
\]
satisfying the following conditions for \(v_1,\ldots,v_n\in V\), \(1\leq i\leq n\), \(1\leq a\leq d\), and \(1\leq b\leq r\) (cf. \cite[Definition~3.1]{DSKV15}):

\noindent(i) \textit{Sesquilinearity.}
\begin{equation}\label{eq:higher-sesquilinearity}
\begin{gathered}
B_n(v_1,\ldots,\partial_av_i,\ldots,v_n)
=-\lambda_{i,a}B_n(v_1,\ldots,v_n),\\
B_n(v_1,\ldots,S_bv_i,\ldots,v_n)
=z_{i,b}^{-1}B_n(v_1,\ldots,v_n),
\end{gathered}
\end{equation}
where \(\lambda_{n,a}\) and \(z_{n,b}\) are given by \eqref{eq:higher-parameter-elimination}. We call the first and second identities in \(\eqref{eq:higher-sesquilinearity}\) the additive and multiplicative sesquilinearity identities, respectively.

\noindent(ii) \textit{Leibniz rules.} For each \(1\leq i\leq n\) and fixed \(v_j\in V\) with \(j\ne i\), the map
\begin{equation}\label{eq:higher-leibniz-derivation}
u\longmapsto
\mathsf{J}_n^{\,n-i}\bigl(B_n(v_1,\ldots,v_{i-1},u,v_{i+1},\ldots,v_n)\bigr)
\end{equation}
is a derivation for the outer \(V\)-bimodule structure.

An \(n\)-fold \((\boldsymbol{\lambda},\boldsymbol{z})\)-bracket \(B_n\) is \textit{cyclically skew-symmetric} if
\begin{equation}\label{eq:higher-cyclic-skewsymmetry}
B_n(v_1,\ldots,v_n)
=(-1)^{n-1}\mathsf{J}_n
\bigl(B_n(v_2,\ldots,v_n,v_1)\bigr).
\end{equation}

Denote by \(\operatorname{DP}_{\lambda,z}^n(V)\) the space of cyclically skew-symmetric \(n\)-fold \((\boldsymbol{\lambda},\boldsymbol{z})\)-brackets on \(V\) (cf. \cite[Definition~2.3]{ZT}).
\end{definition}

Under cyclic skewsymmetry \eqref{eq:higher-cyclic-skewsymmetry}, the Leibniz rules in \textup{(ii)} are equivalent to the rule in the last argument. For \(v_1,\ldots,v_{n+1}\in V\),
\begin{equation}\label{eq:higher-last-leibniz}
B_n(v_1,\ldots,v_{n-1},v_n v_{n+1})
=B_n(v_1,\ldots,v_{n-1},v_n)\triangleleft v_{n+1}
+v_n\triangleright B_n(v_1,\ldots,v_{n-1},v_{n+1}).
\end{equation}
A \(2\)-fold \((\boldsymbol{\lambda},\boldsymbol{z})\)-bracket is precisely a double \((\boldsymbol{\lambda},\boldsymbol{z})\)-bracket.

\subsection{Additive-multiplicative DPVAs}\label{sec:double-pva-axioms}

Let \(V\) be an associative differential-difference algebra and let \(\{\!\{-\,{}_{\boldsymbol{\lambda},\boldsymbol{z}}\,-\}\!\}\colon V^{\otimes2}\to V^{\otimes2}[\boldsymbol{\lambda},\boldsymbol{z}^{\pm1}]\) be a \(\mathbb C\)-linear map satisfying the sesquilinearity identities \eqref{eq:sesquilinearity}. Define the \(\mathbb C\)-linear maps
\[
\{\!\{-\,{}_{\boldsymbol{\lambda},\boldsymbol{z}}\,-\}\!\}_L,\qquad \{\!\{-\,{}_{\boldsymbol{\lambda},\boldsymbol{z}}\,-\}\!\}_R
\colon V\otimes V^{\otimes2}\longrightarrow V^{\otimes3}[\boldsymbol{\lambda},\boldsymbol{z}^{\pm1}].
\]
For \(v_1,v_2,v_3\in V\), set
\begin{equation}\label{eq:second-input-extensions}
\{\!\{v_1\,{}_{\boldsymbol{\lambda},\boldsymbol{z}}\,v_2\otimes v_3\}\!\}_L
\coloneqq \{\!\{v_1\,{}_{\boldsymbol{\lambda},\boldsymbol{z}}\,v_2\}\!\}\otimes v_3,
\qquad \{\!\{v_1\,{}_{\boldsymbol{\lambda},\boldsymbol{z}}\,v_2\otimes v_3\}\!\}_R
\coloneqq v_2\otimes\{\!\{v_1\,{}_{\boldsymbol{\lambda},\boldsymbol{z}}\,v_3\}\!\}.
\end{equation}

For fixed \(v\in V\), the map \(\{\!\{v\,{}_{\boldsymbol{\lambda},\boldsymbol{z}}\,-\}\!\}_L\) is right \(V\)-linear and \(\{\!\{v\,{}_{\boldsymbol{\lambda},\boldsymbol{z}}\,-\}\!\}_R\) is left \(V\)-linear for the outer actions. If \(\{\!\{-\,{}_{\boldsymbol{\lambda},\boldsymbol{z}}\,-\}\!\}\) satisfies the left Leibniz rule \eqref{eq:left-leibniz}, then for \(v,a,b\in V\) and \(p\in V^{\otimes2}\),
\begin{equation}\label{eq:second-input-outer-actions}
\begin{aligned}
\{\!\{v\,{}_{\boldsymbol{\lambda},\boldsymbol{z}}\,(a\triangleright p)\}\!\}_L
&=a\triangleright\{\!\{v\,{}_{\boldsymbol{\lambda},\boldsymbol{z}}\,p\}\!\}_L
  +\bigl(\{\!\{v\,{}_{\boldsymbol{\lambda},\boldsymbol{z}}\,a\}\!\}\otimes1\bigr)(1\otimes p),\\
\{\!\{v\,{}_{\boldsymbol{\lambda},\boldsymbol{z}}\,(p\triangleleft b)\}\!\}_R
&=\{\!\{v\,{}_{\boldsymbol{\lambda},\boldsymbol{z}}\,p\}\!\}_R\triangleleft b
  +(p\otimes1)\bigl(1\otimes\{\!\{v\,{}_{\boldsymbol{\lambda},\boldsymbol{z}}\,b\}\!\}\bigr).
\end{aligned}
\end{equation}

Define the \(\mathbb C\)-linear maps
\[
\{\!\{-\,{}_{\boldsymbol{\lambda},\boldsymbol{z}}\,-\}\!\}_L,\qquad \{\!\{-\,{}_{\boldsymbol{\lambda},\boldsymbol{z}}\,-\}\!\}_R
\colon V^{\otimes2}\otimes V\longrightarrow V^{\otimes3}[\boldsymbol{\lambda},\boldsymbol{z}^{\pm1}].
\]
For \(v_1,v_2,v_3\in V\) and \(i=1,2\), write \(\{\!\{v_i\,{}_{\boldsymbol{\lambda},\boldsymbol{z}}\,v_3\}\!\}=\sum_{\boldsymbol{\alpha},\boldsymbol{\nu}}\boldsymbol{\lambda}^{\boldsymbol{\alpha}}\boldsymbol{z}^{\boldsymbol{\nu}}p_{i;\boldsymbol{\alpha},\boldsymbol{\nu}}\) with \(p_{i;\boldsymbol{\alpha},\boldsymbol{\nu}}\in V^{\otimes2}\), and set
\begin{equation}\label{eq:first-input-extensions}
\begin{gathered}
\{\!\{v_1\otimes v_2\,{}_{\boldsymbol{\lambda},\boldsymbol{z}}\,v_3\}\!\}_L
\coloneqq \sum_{\boldsymbol{\alpha},\boldsymbol{\nu}}\boldsymbol{z}^{\boldsymbol{\nu}} (p_{1;\boldsymbol{\alpha},\boldsymbol{\nu}})_{(1)}
\otimes((\boldsymbol{\lambda}+\boldsymbol{\partial})^{\boldsymbol{\alpha}} \boldsymbol{S}^{\boldsymbol{\nu}} v_2)\otimes (p_{1;\boldsymbol{\alpha},\boldsymbol{\nu}})_{(2)},\\
\{\!\{v_1\otimes v_2\,{}_{\boldsymbol{\lambda},\boldsymbol{z}}\,v_3\}\!\}_R
\coloneqq \sum_{\boldsymbol{\alpha},\boldsymbol{\nu}}\boldsymbol{z}^{\boldsymbol{\nu}} (p_{2;\boldsymbol{\alpha},\boldsymbol{\nu}})_{(1)}
\otimes((\boldsymbol{\lambda}+\boldsymbol{\partial})^{\boldsymbol{\alpha}} \boldsymbol{S}^{\boldsymbol{\nu}} v_1)\otimes (p_{2;\boldsymbol{\alpha},\boldsymbol{\nu}})_{(2)}.
\end{gathered}
\end{equation}
For \(p\in V^{\otimes2}\), interchanging the two tensor factors in \eqref{eq:first-input-extensions} gives \(\{\!\{p^\sigma\,{}_{\boldsymbol{\lambda},\boldsymbol{z}}\,v_3\}\!\}_L=\{\!\{p\,{}_{\boldsymbol{\lambda},\boldsymbol{z}}\,v_3\}\!\}_R\).
For the multiplicative case of \eqref{eq:second-input-extensions} and \eqref{eq:first-input-extensions}, compare \cite[(3.7a--c)]{FV23}.

\begin{lemma}\label{lem:tensor-input-sesquilinearity}
Let \(p\in V^{\otimes2}\), \(v\in V\), \(X\in\{L,R\}\) and \(\varepsilon=\pm1\). For the maps in \eqref{eq:second-input-extensions}, we have
\begin{subequations}
\begin{equation}\label{eq:second-input-extension-sesquilinearity}
\begin{alignedat}{2}
\{\!\{\partial_a v\,{}_{\boldsymbol{\lambda},\boldsymbol{z}}\,p\}\!\}_X&=-\lambda_a\{\!\{v\,{}_{\boldsymbol{\lambda},\boldsymbol{z}}\,p\}\!\}_X, &\qquad
\{\!\{v\,{}_{\boldsymbol{\lambda},\boldsymbol{z}}\,\partial_a p\}\!\}_X&=(\lambda_a+\partial_a)\{\!\{v\,{}_{\boldsymbol{\lambda},\boldsymbol{z}}\,p\}\!\}_X,\\
\{\!\{S_b^\varepsilon v\,{}_{\boldsymbol{\lambda},\boldsymbol{z}}\,p\}\!\}_X&=z_b^{-\varepsilon}\{\!\{v\,{}_{\boldsymbol{\lambda},\boldsymbol{z}}\,p\}\!\}_X, &\qquad
\{\!\{v\,{}_{\boldsymbol{\lambda},\boldsymbol{z}}\,S_b^\varepsilon p\}\!\}_X&=z_b^\varepsilon S_b^\varepsilon\{\!\{v\,{}_{\boldsymbol{\lambda},\boldsymbol{z}}\,p\}\!\}_X.
\end{alignedat}
\end{equation}

For the maps in \eqref{eq:first-input-extensions}, we have
\begin{equation}\label{eq:first-input-extension-sesquilinearity}
\begin{alignedat}{2}
\{\!\{\partial_a p\,{}_{\boldsymbol{\lambda},\boldsymbol{z}}\,v\}\!\}_X&=-\lambda_a\{\!\{p\,{}_{\boldsymbol{\lambda},\boldsymbol{z}}\,v\}\!\}_X, &\qquad
\{\!\{p\,{}_{\boldsymbol{\lambda},\boldsymbol{z}}\,\partial_a v\}\!\}_X&=(\lambda_a+\partial_a)\{\!\{p\,{}_{\boldsymbol{\lambda},\boldsymbol{z}}\,v\}\!\}_X,\\
\{\!\{S_b^\varepsilon p\,{}_{\boldsymbol{\lambda},\boldsymbol{z}}\,v\}\!\}_X&=z_b^{-\varepsilon}\{\!\{p\,{}_{\boldsymbol{\lambda},\boldsymbol{z}}\,v\}\!\}_X, &\qquad
\{\!\{p\,{}_{\boldsymbol{\lambda},\boldsymbol{z}}\,S_b^\varepsilon v\}\!\}_X&=z_b^\varepsilon S_b^\varepsilon\{\!\{p\,{}_{\boldsymbol{\lambda},\boldsymbol{z}}\,v\}\!\}_X.
\end{alignedat}
\end{equation}
\end{subequations}
\end{lemma}

\begin{proof}
Apply the sesquilinearity identities \eqref{eq:sesquilinearity} to the definitions \eqref{eq:second-input-extensions} and \eqref{eq:first-input-extensions} of the \(L\)- and \(R\)-brackets on tensor inputs, with the tensor actions \eqref{eq:tensor-actions} of \(\partial_a,S_b\); cf. the additive case \cite[Lemma~3.3(a)]{DSKV15} and the multiplicative case \cite[Lemma~3.10(a)]{FV23}.
\end{proof}

We extend the maps in \eqref{eq:second-input-extensions} and \eqref{eq:first-input-extensions} linearly over polynomial--Laurent algebras in additional independent variables, in particular over \(\mathbb C[\boldsymbol{\lambda}_2,\boldsymbol{z}_2^{\pm1}]\) when the bracket has parameters \((\boldsymbol{\lambda}_1,\boldsymbol{z}_1)\).

The \textit{Jacobiator} of \(\{\!\{-\,{}_{\boldsymbol{\lambda},\boldsymbol{z}}\,-\}\!\}\) is the \(\mathbb C\)-linear map
\[
\{\!\{-\,{}_{\boldsymbol{\lambda}_1,\boldsymbol{z}_1}\,-\,{}_{\boldsymbol{\lambda}_2,\boldsymbol{z}_2}\,-\}\!\}
\colon V^{\otimes3}\longrightarrow
V^{\otimes3}[\boldsymbol{\lambda}_1,\boldsymbol{\lambda}_2,\boldsymbol{z}_1^{\pm1},\boldsymbol{z}_2^{\pm1}]
\]
defined, for \(v_1,v_2,v_3\in V\), by
\begin{subequations}
\begin{leftdisplay}%
\begin{equation}\label{eq:jacobiator}
\begin{aligned}
\{\!\{v_1\,{}_{\boldsymbol{\lambda}_1,\boldsymbol{z}_1}\,v_2\,{}_{\boldsymbol{\lambda}_2,\boldsymbol{z}_2}\,v_3\}\!\}
\coloneqq{}&
\bigl\{\!\bigl\{v_1\,{}_{\boldsymbol{\lambda}_1,\boldsymbol{z}_1}\,\{\!\{v_2\,{}_{\boldsymbol{\lambda}_2,\boldsymbol{z}_2}\,v_3\}\!\}\bigr\}\!\bigr\}_L
-\bigl\{\!\bigl\{v_2\,{}_{\boldsymbol{\lambda}_2,\boldsymbol{z}_2}\,\{\!\{v_1\,{}_{\boldsymbol{\lambda}_1,\boldsymbol{z}_1}\,v_3\}\!\}\bigr\}\!\bigr\}_R\\
&-\left.\bigl\{\!\bigl\{\{\!\{v_1\,{}_{\boldsymbol{\lambda}_1,\boldsymbol{z}_1}\,v_2\}\!\}\,{}_{\boldsymbol{\lambda},\boldsymbol{z}}\,v_3\bigr\}\!\bigr\}_L
\right|_{\substack{\boldsymbol{\lambda}=\boldsymbol{\lambda}_1+\boldsymbol{\lambda}_2\\
                   \boldsymbol{z}=\boldsymbol{z}_1\boldsymbol{z}_2}} .
\end{aligned}
\end{equation}
\end{leftdisplay}
In the last term, the substitution is performed after applying the \(L\)-bracket on \(V^{\otimes2}\otimes V\) defined in \eqref{eq:first-input-extensions}.

\begin{definition}\label{def:double-pva}
An \textit{ad\-di\-tive-mul\-ti\-pli\-ca\-tive double Poisson vertex algebra} (additive-multiplicative DPVA) is an associative dif\-fer\-en\-tial-dif\-fer\-ence algebra \(V\) endowed with a skewsymmetric double \((\boldsymbol{\lambda},\boldsymbol{z})\)-bracket \(\{\!\{-\,{}_{\boldsymbol{\lambda},\boldsymbol{z}}\,-\}\!\}\) satisfying the \textit{double Jacobi identity}
\begin{equation}\label{eq:double-jacobi}
\{\!\{v_1\,{}_{\boldsymbol{\lambda}_1,\boldsymbol{z}_1}\,v_2\,{}_{\boldsymbol{\lambda}_2,\boldsymbol{z}_2}\,v_3\}\!\}=0
\qquad\text{for all }v_1,v_2,v_3\in V.
\end{equation}
\end{definition}
\end{subequations}

For the double Jacobi identity and the Jacobiator in the additive case, see \cite[Definition~3.2 and (3.9)--(3.10)]{DSKV15}. For the multiplicative case, see \cite[Definition~3.8 and (3.8b), (3.10)]{FV23}.

\begin{lemma}\label{lem:cyclic-first-input-extensions}
Let \(\{\!\{-\,{}_{\boldsymbol{\lambda},\boldsymbol{z}}\,-\}\!\}\colon V^{\otimes2}\to V^{\otimes2}[\boldsymbol{\lambda},\boldsymbol{z}^{\pm1}]\) be a \(\mathbb C\)-linear map satisfying \eqref{eq:sesquilinearity}. With \(\mathsf{J}_3\) as in \eqref{eq:higher-cyclic-rotation}, we have, for \(v_1,v_2,v_3\in V\),
\[
\begin{aligned}
\left.\bigl\{\!\bigl\{v_1\otimes v_2\,{}_{\boldsymbol{\lambda},\boldsymbol{z}}\,v_3\bigr\}\!\bigr\}_L
\right|_{\substack{\boldsymbol{\lambda}=\boldsymbol{\lambda}_1+\boldsymbol{\lambda}_2\\
                   \boldsymbol{z}=\boldsymbol{z}_1\boldsymbol{z}_2}}
&=\mathsf{J}_3^2\!\left(\mathsf{J}_2\bigl(\{\!\{v_1\,{}_{\boldsymbol{\lambda}_1,\boldsymbol{z}_1}\,v_3\}\!\}\bigr)\otimes v_2\right),\\
\left.\bigl\{\!\bigl\{v_1\otimes v_2\,{}_{\boldsymbol{\lambda},\boldsymbol{z}}\,v_3\bigr\}\!\bigr\}_R
\right|_{\substack{\boldsymbol{\lambda}=\boldsymbol{\lambda}_1+\boldsymbol{\lambda}_2\\
                   \boldsymbol{z}=\boldsymbol{z}_1\boldsymbol{z}_2}}
&=\mathsf{J}_3^2\!\left(\mathsf{J}_2\bigl(\{\!\{v_2\,{}_{\boldsymbol{\lambda}_1,\boldsymbol{z}_1}\,v_3\}\!\}\bigr)\otimes v_1\right).
\end{aligned}
\]
\end{lemma}

\begin{proof}
Write \(\{\!\{v_1\,{}_{\boldsymbol{\lambda}_1,\boldsymbol{z}_1}\,v_3\}\!\}=\sum_{\boldsymbol{\alpha},\boldsymbol{\nu}}\boldsymbol{\lambda}_1^{\boldsymbol{\alpha}}\boldsymbol{z}_1^{\boldsymbol{\nu}}p_{1;\boldsymbol{\alpha},\boldsymbol{\nu}}\), with \(p_{1;\boldsymbol{\alpha},\boldsymbol{\nu}}\in V^{\otimes2}\). Then
\begin{leftdisplay}%
\[
\begin{aligned}
&\mathsf{J}_3^2\!\left(
  \mathsf{J}_2\bigl(\{\!\{v_1\,{}_{\boldsymbol{\lambda}_1,\boldsymbol{z}_1}\,v_3\}\!\}\bigr)
  \otimes v_2\right) =\sum_{\boldsymbol{\alpha},\boldsymbol{\nu}}
  \mathsf{J}_3^2\!\left(
  \boldsymbol{z}_1^{-\boldsymbol{\nu}}
  (-\boldsymbol{\lambda}_1-\boldsymbol{\partial})^{\boldsymbol{\alpha}}
  \boldsymbol{S}^{-\boldsymbol{\nu}}p_{1;\boldsymbol{\alpha},\boldsymbol{\nu}}^{\sigma}
  \otimes v_2\right)\\
&=\sum_{\boldsymbol{\alpha},\boldsymbol{\nu}}
  (\boldsymbol{z}_1\boldsymbol{z}_2)^{\boldsymbol{\nu}}
  (p_{1;\boldsymbol{\alpha},\boldsymbol{\nu}})_{(1)}
  \otimes\Bigl((\boldsymbol{\lambda}_1+\boldsymbol{\lambda}_2+\boldsymbol{\partial})^{\boldsymbol{\alpha}}
  \boldsymbol{S}^{\boldsymbol{\nu}}v_2\Bigr)
  \otimes(p_{1;\boldsymbol{\alpha},\boldsymbol{\nu}})_{(2)}\\
&=\left.\bigl\{\!\bigl\{v_1\otimes v_2\,{}_{\boldsymbol{\lambda},\boldsymbol{z}}\,v_3\bigr\}\!\bigr\}_L
\right|_{\substack{\boldsymbol{\lambda}=\boldsymbol{\lambda}_1+\boldsymbol{\lambda}_2\\
                   \boldsymbol{z}=\boldsymbol{z}_1\boldsymbol{z}_2}} .
\end{aligned}
\]
\end{leftdisplay}
The first equality is the expansion of \(\mathsf J_2\) by \eqref{eq:rotated-parameter-action} with \((n,k)=(2,1)\). The second follows from the formula \eqref{eq:higher-cyclic-rotation} for \(\mathsf J_3^2\), the formula \eqref{eq:rotated-parameter-action} for the action of \(\boldsymbol\lambda_3,\boldsymbol z_3\) and the tensor actions of \(\partial_a,S_b\) in \eqref{eq:tensor-actions}. The last equality follows from the definition \eqref{eq:first-input-extensions} of the \(L\)-bracket. Interchanging \(v_1\) and \(v_2\) gives the second identity.
\end{proof}

\begin{lemma}\label{lem:exchanged-insertion}
Let \(V\) be an \textup{associative differential-difference algebra} endowed with a \textup{skewsymmetric double \((\boldsymbol{\lambda},\boldsymbol{z})\)-bracket} \(\{\!\{-\,{}_{\boldsymbol{\lambda},\boldsymbol{z}}\,-\}\!\}\). For \(v_1,v_2,v_3\in V\),
\begin{equation}\label{eq:representation-exchanged-insertion}
\left.\{\!\{\{\!\{v_2\,{}_{\boldsymbol{\lambda}_2,\boldsymbol{z}_2}\,v_1\}\!\}\,{}_{\boldsymbol{\lambda},\boldsymbol{z}}\,v_3\}\!\}_L
\right|_{\substack{\boldsymbol{\lambda}=\boldsymbol{\lambda}_1+\boldsymbol{\lambda}_2\\ \boldsymbol{z}=\boldsymbol{z}_1\boldsymbol{z}_2}} =-\left.\{\!\{\{\!\{v_1\,{}_{\boldsymbol{\lambda}_1,\boldsymbol{z}_1}\,v_2\}\!\}\,{}_{\boldsymbol{\lambda},\boldsymbol{z}}\,v_3\}\!\}_R
\right|_{\substack{\boldsymbol{\lambda}=\boldsymbol{\lambda}_1+\boldsymbol{\lambda}_2\\ \boldsymbol{z}=\boldsymbol{z}_1\boldsymbol{z}_2}}.
\end{equation}
\end{lemma}

\begin{proof}
Write \(\{\!\{v_1\,{}_{\boldsymbol{\lambda}_1,\boldsymbol{z}_1}\,v_2\}\!\}=\sum_{\boldsymbol{\alpha},\boldsymbol{\nu}}\boldsymbol{\lambda}_1^{\boldsymbol{\alpha}}\boldsymbol{z}_1^{\boldsymbol{\nu}}p_{\boldsymbol{\alpha},\boldsymbol{\nu}}\), with \(p_{\boldsymbol{\alpha},\boldsymbol{\nu}}\in V^{\otimes2}\). Applying skewsymmetry \eqref{eq:skewsymmetry} to the inner bracket and expanding \(\mathsf{J}\) by \eqref{eq:coefficient-involution}, we obtain
\[
\makebox[\displaywidth][l]{%
\(\begin{aligned}[b]
&\left.\bigl\{\!\bigl\{\{\!\{v_2\,{}_{\boldsymbol{\lambda}_2,\boldsymbol{z}_2}\,v_1\}\!\}
  \,{}_{\boldsymbol{\lambda},\boldsymbol{z}}\,v_3\bigr\}\!\bigr\}_L
  \right|_{\substack{\boldsymbol{\lambda}=\boldsymbol{\lambda}_1+\boldsymbol{\lambda}_2\\ \boldsymbol{z}=\boldsymbol{z}_1\boldsymbol{z}_2}}\\
&=-\sum_{\boldsymbol{\alpha},\boldsymbol{\nu}}\boldsymbol{z}_2^{-\boldsymbol{\nu}}
  \left.\bigl\{\!\bigl\{(-\boldsymbol{\lambda}_2-\boldsymbol{\partial})^{\boldsymbol{\alpha}}
  \boldsymbol{S}^{-\boldsymbol{\nu}}p_{\boldsymbol{\alpha},\boldsymbol{\nu}}^\sigma
  \,{}_{\boldsymbol{\lambda},\boldsymbol{z}}\,v_3\bigr\}\!\bigr\}_L
  \right|_{\substack{\boldsymbol{\lambda}=\boldsymbol{\lambda}_1+\boldsymbol{\lambda}_2\\ \boldsymbol{z}=\boldsymbol{z}_1\boldsymbol{z}_2}}\\
&=
  -\sum_{\boldsymbol{\alpha},\boldsymbol{\nu}}
  \boldsymbol{\lambda}_1^{\boldsymbol{\alpha}}\boldsymbol{z}_1^{\boldsymbol{\nu}}
  \left.\bigl\{\!\bigl\{p_{\boldsymbol{\alpha},\boldsymbol{\nu}}^\sigma
  \,{}_{\boldsymbol{\lambda},\boldsymbol{z}}\,v_3\bigr\}\!\bigr\}_L
  \right|_{\substack{\boldsymbol{\lambda}=\boldsymbol{\lambda}_1+\boldsymbol{\lambda}_2\\ \boldsymbol{z}=\boldsymbol{z}_1\boldsymbol{z}_2}}\\
&=
  -\sum_{\boldsymbol{\alpha},\boldsymbol{\nu}}
  \boldsymbol{\lambda}_1^{\boldsymbol{\alpha}}\boldsymbol{z}_1^{\boldsymbol{\nu}}
  \left.\bigl\{\!\bigl\{p_{\boldsymbol{\alpha},\boldsymbol{\nu}}
  \,{}_{\boldsymbol{\lambda},\boldsymbol{z}}\,v_3\bigr\}\!\bigr\}_R
  \right|_{\substack{\boldsymbol{\lambda}=\boldsymbol{\lambda}_1+\boldsymbol{\lambda}_2\\ \boldsymbol{z}=\boldsymbol{z}_1\boldsymbol{z}_2}}\\
&=-\left.\bigl\{\!\bigl\{\{\!\{v_1\,{}_{\boldsymbol{\lambda}_1,\boldsymbol{z}_1}\,v_2\}\!\}
  \,{}_{\boldsymbol{\lambda},\boldsymbol{z}}\,v_3\bigr\}\!\bigr\}_R
  \right|_{\substack{\boldsymbol{\lambda}=\boldsymbol{\lambda}_1+\boldsymbol{\lambda}_2\\ \boldsymbol{z}=\boldsymbol{z}_1\boldsymbol{z}_2}} .
\end{aligned}\)}
\]
In the second equality, substituting \(\boldsymbol{\lambda}=\boldsymbol{\lambda}_1+\boldsymbol{\lambda}_2\) and \(\boldsymbol{z}=\boldsymbol{z}_1\boldsymbol{z}_2\) in the sesquilinearity identities \eqref{eq:first-input-extension-sesquilinearity} in the first argument gives the factors \(-(\lambda_{1,a}+\lambda_{2,a})\) for \(\partial_a\) and \(z_{1,b}z_{2,b}\) for \(S_b^{-1}\). In the third equality, the identity following \eqref{eq:first-input-extensions} turns the \(L\)-bracket of \(p_{\boldsymbol{\alpha},\boldsymbol{\nu}}^\sigma\) into the \(R\)-bracket of \(p_{\boldsymbol{\alpha},\boldsymbol{\nu}}\).
\end{proof}

\begin{lemma}\label{lem:jacobiator-cyclicity}
Let \(V\) be an associative differential-difference algebra and let \(\{\!\{-\,{}_{\boldsymbol{\lambda},\boldsymbol{z}}\,-\}\!\}\colon V^{\otimes2}\to V^{\otimes2}[\boldsymbol{\lambda},\boldsymbol{z}^{\pm1}]\) be a \(\mathbb C\)-linear map satisfying \eqref{eq:sesquilinearity}.

(i) Its Jacobiator \eqref{eq:jacobiator} satisfies additive and multiplicative sesquilinearity in its third argument, i.e., for \(v_1,v_2,v_3\in V\), \(1\leq a\leq d\) and \(1\leq b\leq r\),
\begin{subequations}\label{eq:jacobiator-third-argument}
\begin{align}
\{\!\{v_1\,{}_{\boldsymbol{\lambda}_1,\boldsymbol{z}_1}\,v_2\,{}_{\boldsymbol{\lambda}_2,\boldsymbol{z}_2}\,\partial_av_3\}\!\}&=-\lambda_{3,a}
\{\!\{v_1\,{}_{\boldsymbol{\lambda}_1,\boldsymbol{z}_1}\,v_2\,{}_{\boldsymbol{\lambda}_2,\boldsymbol{z}_2}\,v_3\}\!\},\label{eq:jacobiator-third-argument-additive}\\
\{\!\{v_1\,{}_{\boldsymbol{\lambda}_1,\boldsymbol{z}_1}\,v_2\,{}_{\boldsymbol{\lambda}_2,\boldsymbol{z}_2}\,S_bv_3\}\!\}&=z_{3,b}^{-1}\{\!\{v_1\,{}_{\boldsymbol{\lambda}_1,\boldsymbol{z}_1}\,v_2\,{}_{\boldsymbol{\lambda}_2,\boldsymbol{z}_2}\,v_3\}\!\}.\label{eq:jacobiator-third-argument-multiplicative}
\end{align}
If the map also satisfies the left Leibniz rule \eqref{eq:left-leibniz}, then for \(v_1,v_2,v_3,v_4\in V\),
\begin{align}
\{\!\{v_1\,{}_{\boldsymbol{\lambda}_1,\boldsymbol{z}_1}\,v_2\,{}_{\boldsymbol{\lambda}_2,\boldsymbol{z}_2}\,v_3v_4\}\!\}&=\{\!\{v_1\,{}_{\boldsymbol{\lambda}_1,\boldsymbol{z}_1}\,v_2\,{}_{\boldsymbol{\lambda}_2,\boldsymbol{z}_2}\,v_3\}\!\}\triangleleft v_4
+v_3\triangleright \{\!\{v_1\,{}_{\boldsymbol{\lambda}_1,\boldsymbol{z}_1}\,v_2\,{}_{\boldsymbol{\lambda}_2,\boldsymbol{z}_2}\,v_4\}\!\}.\label{eq:jacobiator-third-argument-leibniz}
\end{align}
\end{subequations}
Here \(\boldsymbol{\lambda}_3,\boldsymbol{z}_3\) are the operators in \eqref{eq:higher-parameter-elimination} for \(n=3\).

(ii) Suppose that the map satisfies skewsymmetry \eqref{eq:skewsymmetry}. For \(v_1,v_2,v_3\in V\), with \(v_4=v_1\) and \(v_5=v_2\), its Jacobiator is given by
\begin{subequations}
\begin{equation}\label{eq:jacobiator-cyclic-form}
\{\!\{v_1\,{}_{\boldsymbol{\lambda}_1,\boldsymbol{z}_1}\,v_2\,{}_{\boldsymbol{\lambda}_2,\boldsymbol{z}_2}\,v_3\}\!\} =\sum_{i=0}^{2}\mathsf J_3^i\Bigl(\bigl\{\!\bigl\{v_{i+1}\,{}_{\boldsymbol{\lambda}_1,\boldsymbol{z}_1}\,\{\!\{v_{i+2}\,{}_{\boldsymbol{\lambda}_2,\boldsymbol{z}_2}\,v_{i+3}\}\!\}\bigr\}\!\bigr\}_L\Bigr).
\end{equation}
In particular, it satisfies the cyclic skewsymmetry identity
\begin{equation}\label{eq:jacobiator-cyclicity}
\{\!\{v_1\,{}_{\boldsymbol{\lambda}_1,\boldsymbol{z}_1}\,v_2\,{}_{\boldsymbol{\lambda}_2,\boldsymbol{z}_2}\,v_3\}\!\}
=\mathsf{J}_3\bigl(
\{\!\{v_2\,{}_{\boldsymbol{\lambda}_1,\boldsymbol{z}_1}\,v_3\,{}_{\boldsymbol{\lambda}_2,\boldsymbol{z}_2}\,v_1\}\!\}
\bigr)
\end{equation}
\end{subequations}
and sesquilinearity in all three arguments. If the map also satisfies the left Leibniz rule \eqref{eq:left-leibniz}, its Jacobiator is a cyclically skew-symmetric \(3\)-fold \((\boldsymbol{\lambda},\boldsymbol{z})\)-bracket.
\end{lemma}

For the additive case under skewsymmetry, see De Sole--Kac--Valeri \cite[Lemma~3.4]{DSKV15}. For the multiplicative case, see Fairon--Valeri \cite[Lemma~3.12]{FV23}.

\begin{proof}
(i) By the sesquilinearity identities \eqref{eq:sesquilinearity} and \eqref{eq:second-input-extension-sesquilinearity}--\eqref{eq:first-input-extension-sesquilinearity}, each of the three terms of the Jacobiator \eqref{eq:jacobiator} at \((v_1,v_2,\partial_av_3)\) equals \((\lambda_{1,a}+\lambda_{2,a}+\partial_a)\) applied to the corresponding term at \((v_1,v_2,v_3)\). By the definition of \(\lambda_{3,a}\) in \eqref{eq:higher-parameter-elimination}, \(\lambda_{1,a}+\lambda_{2,a}+\partial_a=-\lambda_{3,a}\).

Similarly, for \(S_bv_3\) the common factor is \(z_{1,b}z_{2,b}S_b=z_{3,b}^{-1}\), proving \eqref{eq:jacobiator-third-argument-multiplicative}.

Suppose that the map satisfies the left Leibniz rule \eqref{eq:left-leibniz}. For \eqref{eq:jacobiator-third-argument-leibniz}, apply the left Leibniz rule \eqref{eq:left-leibniz} at \(v_3v_4\) in the Jacobiator \eqref{eq:jacobiator}. By the identities \eqref{eq:second-input-outer-actions} for the outer actions on the second argument, the first two terms contain the product \(\bigl(\{\!\{v_1\,{}_{\boldsymbol{\lambda}_1,\boldsymbol{z}_1}\,v_3\}\!\}\otimes 1\bigr)\bigl(1\otimes\{\!\{v_2\,{}_{\boldsymbol{\lambda}_2,\boldsymbol{z}_2}\,v_4\}\!\}\bigr)\) with opposite signs. The Leibniz rule for the third term of the Jacobiator follows from that of the outer \(L\)-bracket by the left Leibniz rule \eqref{eq:left-leibniz} and the definition \eqref{eq:first-input-extensions} of the \(L\)-bracket.

(ii) Suppose the map satisfies \eqref{eq:skewsymmetry}. The following identities express the second and third terms of the Jacobiator in \eqref{eq:jacobiator} in terms of the first term with cyclically permuted arguments:
\begin{subequations}\label{eq:jacobiator-cyclic-insertions}
\begin{align}
\mathsf{J}_3\bigl(\{\!\{v_2\,{}_{\boldsymbol{\lambda}_1,\boldsymbol{z}_1}\,\{\!\{v_3\,{}_{\boldsymbol{\lambda}_2,\boldsymbol{z}_2}\,v_1\}\!\}\}\!\}_L\bigr)
&=-\{\!\{v_2\,{}_{\boldsymbol{\lambda}_2,\boldsymbol{z}_2}\,\{\!\{v_1\,{}_{\boldsymbol{\lambda}_1,\boldsymbol{z}_1}\,v_3\}\!\}\}\!\}_R,\label{eq:jacobiator-cyclic-single-rotation}\\
\mathsf{J}_3^2\bigl(\{\!\{v_3\,{}_{\boldsymbol{\lambda}_1,\boldsymbol{z}_1}\,\{\!\{v_1\,{}_{\boldsymbol{\lambda}_2,\boldsymbol{z}_2}\,v_2\}\!\}\}\!\}_L\bigr)
&=-\left.\bigl\{\!\bigl\{\{\!\{v_1\,{}_{\boldsymbol{\lambda}_1,\boldsymbol{z}_1}\,v_2\}\!\}\,{}_{\boldsymbol{\lambda},\boldsymbol{z}}\,v_3\bigr\}\!\bigr\}_L
\right|_{\substack{\boldsymbol{\lambda}=\boldsymbol{\lambda}_1+\boldsymbol{\lambda}_2\\
                    \boldsymbol{z}=\boldsymbol{z}_1\boldsymbol{z}_2}}.\label{eq:jacobiator-cyclic-double-rotation}
\end{align}
\end{subequations}
Write \(\{\!\{v_1\,{}_{\boldsymbol{\lambda}_1,\boldsymbol{z}_1}\,v_3\}\!\}=\sum_j f_j(\boldsymbol{\lambda}_1,\boldsymbol{z}_1)p_j\), with \(f_j\in\mathbb C[\boldsymbol{\lambda},\boldsymbol{z}^{\pm1}]\) and \(p_j\in V^{\otimes2}\). Then
\begin{leftdisplay}%
\[
\begin{aligned}
\text{LHS of \eqref{eq:jacobiator-cyclic-single-rotation}}
&=-\sum_j \mathsf{J}_3\!\left(
  f_j(\boldsymbol{\lambda}_3,\boldsymbol{z}_3)
  \bigl(\{\!\{v_2\,{}_{\boldsymbol{\lambda}_1,\boldsymbol{z}_1}\,(p_j)_{(2)}\}\!\}
  \otimes (p_j)_{(1)}\bigr)\right)\\
&=-\sum_j f_j(\boldsymbol{\lambda}_1,\boldsymbol{z}_1)
  \bigl((p_j)_{(1)}\otimes
  \{\!\{v_2\,{}_{\boldsymbol{\lambda}_2,\boldsymbol{z}_2}\,(p_j)_{(2)}\}\!\}\bigr)
  =\text{RHS of \eqref{eq:jacobiator-cyclic-single-rotation}}.
\end{aligned}
\]
\end{leftdisplay}
In the first equality, the inner bracket is reversed by skewsymmetry \eqref{eq:skewsymmetry}, and the factor \(f_j(\boldsymbol{\lambda}_3,\boldsymbol{z}_3)\) follows from the definition of \(\mathsf J\) in \eqref{eq:coefficient-involution} and the sesquilinearity identities \eqref{eq:second-input-extension-sesquilinearity}, with \(\boldsymbol{\lambda}_3,\boldsymbol{z}_3\) defined in \eqref{eq:higher-parameter-elimination}. The second equality follows from the identity \eqref{eq:higher-cyclic-parameter-action} for \(\mathsf J_n^k\) with \((n,i,k)=(3,3,1)\) and the cyclic permutation of the tensor factors in \eqref{eq:higher-cyclic-rotation}. The last equality follows from the definition of \(\{\!\{-\,{}_{\boldsymbol{\lambda},\boldsymbol{z}}\,-\}\!\}_R\) in \eqref{eq:second-input-extensions}.

Write \(\{\!\{v_1\,{}_{\boldsymbol{\lambda}_1,\boldsymbol{z}_1}\,v_2\}\!\}=\sum_j f_j(\boldsymbol{\lambda}_1,\boldsymbol{z}_1)(a_j\otimes b_j)\), with \(f_j\in\mathbb C[\boldsymbol{\lambda},\boldsymbol{z}^{\pm1}]\) and \(a_j,b_j\in V\). Then
\begin{leftdisplay}%
\[
\begin{aligned}
\text{RHS of \eqref{eq:jacobiator-cyclic-double-rotation}}
&=-\sum_j f_j(\boldsymbol{\lambda}_1,\boldsymbol{z}_1)\,
  \mathsf{J}_3^2\!\left(
    \mathsf{J}_2\bigl(\{\!\{a_j\,{}_{\boldsymbol{\lambda}_1,\boldsymbol{z}_1}\,v_3\}\!\}\bigr)
    \otimes b_j\right)\\
&=\sum_j\mathsf{J}_3^2\!\left(
  f_j(\boldsymbol{\lambda}_2,\boldsymbol{z}_2)
  \bigl(\{\!\{v_3\,{}_{\boldsymbol{\lambda}_1,\boldsymbol{z}_1}\,a_j\}\!\}\otimes b_j\bigr)
  \right)
  =\text{LHS of \eqref{eq:jacobiator-cyclic-double-rotation}}.
\end{aligned}
\]
\end{leftdisplay}
The first equality follows from the first identity in Lemma~\ref{lem:cyclic-first-input-extensions}. For the second equality, \(\mathsf{J}_2(\{\!\{a_j\,{}_{\boldsymbol{\lambda}_1,\boldsymbol{z}_1}\,v_3\}\!\})=-\{\!\{v_3\,{}_{\boldsymbol{\lambda}_1,\boldsymbol{z}_1}\,a_j\}\!\}\) by skewsymmetry \eqref{eq:skewsymmetry}, and the identity \eqref{eq:higher-cyclic-parameter-action} with \((n,i,k)=(3,2,2)\) moves \(f_j(\boldsymbol{\lambda}_1,\boldsymbol{z}_1)\) inside \(\mathsf{J}_3^2\) as \(f_j(\boldsymbol{\lambda}_2,\boldsymbol{z}_2)\).

Replacing the second and third terms of the Jacobiator in \eqref{eq:jacobiator} by the left-hand sides of \eqref{eq:jacobiator-cyclic-single-rotation} and \eqref{eq:jacobiator-cyclic-double-rotation}, respectively, proves \eqref{eq:jacobiator-cyclic-form}. Since \(\mathsf J_3^3=\operatorname{id}\), \eqref{eq:jacobiator-cyclic-form} implies \eqref{eq:jacobiator-cyclicity}.

By \eqref{eq:higher-cyclic-parameter-action} and \eqref{eq:jacobiator-cyclicity}, sesquilinearity in the other two arguments follows from \eqref{eq:jacobiator-third-argument-additive} and \eqref{eq:jacobiator-third-argument-multiplicative}. If the map satisfies \eqref{eq:left-leibniz}, then \eqref{eq:jacobiator-cyclicity} and \eqref{eq:jacobiator-third-argument-leibniz} imply the Leibniz rules in the other two arguments.
\end{proof}

\subsection{Relation to additive DPVAs}\label{sec:additive-comparison}

Let \(V\) be an associative differential-difference algebra. Since the shifts commute, \(\mathbb Z^r\) acts on \(V\) by \(\boldsymbol{\nu}\mapsto\boldsymbol{S}^{\boldsymbol{\nu}}=S_1^{\nu_1}\cdots S_r^{\nu_r}\). Let \(K\) be a subgroup of the kernel of this action and put \(G=\mathbb Z^r/K\). The induced action of \(G\) on \(V\) is given by \(S^{\boldsymbol{\nu}+K}=\boldsymbol{S}^{\boldsymbol{\nu}}\). Denote the basis of \(\mathbb C[G]\) by \((z^g)_{g\in G}\). There is an algebra isomorphism
\begin{equation}\label{eq:group-algebra-quotient}
\begin{aligned}
\mathbb C[\boldsymbol{z}^{\pm1}]/(\boldsymbol{z}^{\boldsymbol{\eta}}-1\mid\boldsymbol{\eta}\in K)&\xrightarrow{\ \cong\ }\mathbb C[G],\\
\boldsymbol{z}^{\boldsymbol{\nu}}&\longmapsto z^{\boldsymbol{\nu}+K}.
\end{aligned}
\end{equation}

For \(m\geq1\), the actions of \(\partial_a,S^g\) on \(V^{\otimes m}\) as in \eqref{eq:tensor-actions} extend \(\mathbb C[\boldsymbol{\lambda}]\otimes\mathbb C[G]\)-linearly to \(V^{\otimes m}[\boldsymbol{\lambda}]\otimes\mathbb C[G]\). The outer and inner \(V\)-bimodule structures on \(V^{\otimes2}\) extend by scalar extension to \(V[\boldsymbol{\lambda}]\otimes\mathbb C[G]\)-bimodule structures on \(V^{\otimes2}[\boldsymbol{\lambda}]\otimes\mathbb C[G]\).

\begin{lemma}\label{lem:group-coefficient-involution}
The involution \(\mathsf{J}\) defined in \eqref{eq:coefficient-involution} descends to a \(\mathbb C\)-linear involution on \(V^{\otimes2}[\boldsymbol{\lambda}]\otimes\mathbb C[G]\). Denoting the induced involution by \(\mathsf{J}\), we have
\begin{equation}\label{eq:group-coefficient-involution}
\mathsf{J}\left(\sum_{\boldsymbol{\alpha},g}\boldsymbol{\lambda}^{\boldsymbol{\alpha}} z^g p_{\boldsymbol{\alpha},g}\right)
=\sum_{\boldsymbol{\alpha},g}z^{-g}(-\boldsymbol{\lambda}-\boldsymbol{\partial})^{\boldsymbol{\alpha}} S^{-g}p_{\boldsymbol{\alpha},g}^{\sigma},
\end{equation}
for finite sums with \(\boldsymbol{\alpha}\in\mathbb Z_{\geq0}^d\), \(g\in G\), and \(p_{\boldsymbol{\alpha},g}\in V^{\otimes2}\).
\end{lemma}

\begin{proof}
For \(g=\boldsymbol{\nu}+K\), the factor \(\boldsymbol{z}^{-\boldsymbol{\nu}}\) in \eqref{eq:coefficient-involution} maps to \(z^{-g}\) under the algebra isomorphism \eqref{eq:group-algebra-quotient}, and \(\boldsymbol{S}^{-\boldsymbol{\nu}}=S^{-g}\) since \(K\) acts trivially on \(V\). Thus \(\mathsf{J}\) descends to the map \eqref{eq:group-coefficient-involution}, which is an involution by Lemma~\ref{lem:J-involution}.
\end{proof}

Let \(\{\!\{-\,{}_{\boldsymbol{\lambda},z}\,-\}\!\}\) be a \(\mathbb C\)-linear map from \(V\otimes V\) to \(V^{\otimes2}[\boldsymbol{\lambda}]\otimes\mathbb C[G]\). On \(V\otimes V^{\otimes2}\), formula \eqref{eq:second-input-extensions} defines two \(\mathbb C\)-linear maps \(\{\!\{-\,{}_{\boldsymbol{\lambda},z}\,-\}\!\}_L\) and \(\{\!\{-\,{}_{\boldsymbol{\lambda},z}\,-\}\!\}_R\) with values in \(V^{\otimes3}[\boldsymbol{\lambda}]\otimes\mathbb C[G]\). On \(V^{\otimes2}\otimes V\), the same notation denotes the two maps with the same target defined by \eqref{eq:first-input-extensions}, with \((\boldsymbol{\nu},\boldsymbol{z}^{\boldsymbol{\nu}},\boldsymbol{S}^{\boldsymbol{\nu}})\) replaced by \((g,z^g,S^g)\) for \(g\in G\). All four maps extend linearly over polynomial algebras in additional additive parameters and additional copies of \(\mathbb C[G]\).

\begin{definition}\label{def:group-coefficient-double-pva}
An \textit{additive-multiplicative DPVA structure} on \(V\) with values in \(V^{\otimes2}[\boldsymbol{\lambda}]\otimes\mathbb C[G]\) is a \(\mathbb C\)-linear map
\[
\{\!\{-\,{}_{\boldsymbol{\lambda},z}\,-\}\!\}\colon V\otimes V\longrightarrow V^{\otimes2}[\boldsymbol{\lambda}]\otimes\mathbb C[G]
\]
satisfying the following conditions for all \(a,b,c\in V\) and \(g\in G\): (i) the additive sesquilinearity identities in \eqref{eq:sesquilinearity} and the multiplicative sesquilinearity identities
\begin{equation}\label{eq:group-sesquilinearity}
\{\!\{S^g a\,{}_{\boldsymbol{\lambda},z}\,b\}\!\}=z^{-g}\{\!\{a\,{}_{\boldsymbol{\lambda},z}\,b\}\!\},\qquad \{\!\{a\,{}_{\boldsymbol{\lambda},z}\,S^g b\}\!\}=z^gS^g\{\!\{a\,{}_{\boldsymbol{\lambda},z}\,b\}\!\},
\end{equation}
(ii) the left and right Leibniz rules \eqref{eq:left-leibniz}--\eqref{eq:right-leibniz}, (iii) the skewsymmetry identity \eqref{eq:skewsymmetry}, with \(\mathsf{J}\) in (ii) and (iii) given by \eqref{eq:group-coefficient-involution}, and (iv) the double Jacobi identity \eqref{eq:double-jacobi}. With \(z_1^g=z^g\otimes1\) and \(z_2^g=1\otimes z^g\), the expansion \eqref{eq:jacobiator} gives the following form of (iv) in \(V^{\otimes3}[\boldsymbol{\lambda}_1,\boldsymbol{\lambda}_2]\otimes\mathbb C[G]^{\otimes2}\):
\begin{leftdisplay}%
\begin{equation}\label{eq:group-coefficient-jacobi}
\begin{aligned}
&\bigl\{\!\bigl\{a\,{}_{\boldsymbol{\lambda}_1,z_1}\,\{\!\{b\,{}_{\boldsymbol{\lambda}_2,z_2}\,c\}\!\}\bigr\}\!\bigr\}_L
-\bigl\{\!\bigl\{b\,{}_{\boldsymbol{\lambda}_2,z_2}\,\{\!\{a\,{}_{\boldsymbol{\lambda}_1,z_1}\,c\}\!\}\bigr\}\!\bigr\}_R\\
&\qquad=\left.\bigl\{\!\bigl\{\{\!\{a\,{}_{\boldsymbol{\lambda}_1,z_1}\,b\}\!\}\,{}_{\boldsymbol{\lambda},z}\,c\bigr\}\!\bigr\}_L
\right|_{\substack{\boldsymbol{\lambda}=\boldsymbol{\lambda}_1+\boldsymbol{\lambda}_2\\ z^g\mapsto z_1^g z_2^g}}.
\end{aligned}
\end{equation}
\end{leftdisplay}
\end{definition}

\begin{definition}\label{def:additive-double-pva}
An \textit{additive double Poisson vertex algebra structure} on \((V,\boldsymbol{\partial})\) is a \(\mathbb C\)-linear map
\[
\{\!\{-\,{}_{\boldsymbol{\lambda}}\,-\}\!\}\colon V\otimes V\longrightarrow V^{\otimes2}[\boldsymbol{\lambda}]
\]
satisfying, with the multiplicative parameters omitted throughout, the following conditions:
(i) the additive sesquilinearity identities in \eqref{eq:sesquilinearity}, (ii) the left and right Leibniz rules \eqref{eq:left-leibniz}--\eqref{eq:right-leibniz}, where the right Leibniz rule uses the restriction \(\mathsf{J}\) of the involution defined in \eqref{eq:coefficient-involution} to \(V^{\otimes2}[\boldsymbol{\lambda}]\),
(iii) the \textit{additive skewsymmetry identity} \eqref{eq:skewsymmetry}, and (iv) the \textit{additive Jacobi identity} \eqref{eq:double-jacobi}.

For a single derivation, conditions (i)--(ii) correspond to \cite[Definition~3.1 (\(n=2\))]{DSKV15} and conditions (iii)--(iv) to \cite[Definition~3.2]{DSKV15}.
\end{definition}

\begin{definition}\label{def:local-with-respect-to-g}
Let \(\{\!\{-\,{}_{\boldsymbol{\lambda}}\,-\}\!\}\) be an additive DPVA structure on \((V,\boldsymbol{\partial})\). The action of \(G\) preserves the bracket if, for all \(a,b\in V\) and \(g\in G\),
\begin{subequations}\label{eq:group-equivariance-locality}
\begin{equation}\label{eq:group-equivariance}
\{\!\{S^g a\,{}_{\boldsymbol{\lambda}}\,S^g b\}\!\}
=S^g\bigl(\{\!\{a\,{}_{\boldsymbol{\lambda}}\,b\}\!\}\bigr).
\end{equation}
The bracket is \textit{local with respect to \(G\)} if, for each \(a,b\in V\),
\begin{equation}\label{eq:group-locality}
\{\!\{S^g a\,{}_{\boldsymbol{\lambda}}\,b\}\!\}=0
\qquad\text{for all but finitely many }g\in G.
\end{equation}
\end{subequations}

For the corresponding definition of a local lattice double Poisson algebra, see \cite[Definition~3.13]{FV23}.
\end{definition}

For \(m\geq1\) and \(g\in G\), taking the coefficient of \(z^g\) defines a \(\mathbb C[\boldsymbol{\lambda}]\)-linear map
\(
[z^g]\colon V^{\otimes m}[\boldsymbol{\lambda}]\otimes\mathbb C[G]\longrightarrow V^{\otimes m}[\boldsymbol{\lambda}].
\)
For \(p\in V^{\otimes2}[\boldsymbol{\lambda}]\otimes\mathbb C[G]\) and \(g\in G\), the defining formula \eqref{eq:group-coefficient-involution} for \(\mathsf J\) gives
\begin{equation}\label{eq:J-group-coefficients}
[z^g]\mathsf{J}(p)=S^g\mathsf{J}\bigl([z^{-g}]p\bigr).
\end{equation}

The following proposition extends \cite[Proposition~3.14]{FV23}, which treats the case of a single automorphism without derivations. For an automorphism of finite order \(e\), the coefficient algebra \(\mathbb C[z]/(z^e-1)\simeq\mathbb C[\mathbb Z/e\mathbb Z]\) is already considered in \cite[\S~3.3.1]{FV23}.

\begin{proposition}\label{prop:group-coefficient-correspondence}
Taking the coefficient of \(z^0\) gives a bijection between the additive-multiplicative DPVA structures of Definition~\ref{def:group-coefficient-double-pva} and the additive DPVA structures on \((V,\boldsymbol{\partial})\) whose brackets are preserved by \(G\) and are local with respect to \(G\) (see \eqref{eq:group-equivariance} and \eqref{eq:group-locality}). The mutually inverse assignments are determined by the following identities, valid for all \(v_1,v_2\in V\):
\begin{subequations}\label{eq:group-coefficient-reconstruction}
\begin{equation}\label{eq:group-coefficient-extraction}
\{\!\{v_1\,{}_{\boldsymbol{\lambda}}\,v_2\}\!\}\coloneqq [z^0]\{\!\{v_1\,{}_{\boldsymbol{\lambda},z}\,v_2\}\!\},
\end{equation}
\begin{equation}\label{eq:group-coefficient-reconstruction-inverse}
\{\!\{v_1\,{}_{\boldsymbol{\lambda},z}\,v_2\}\!\}\coloneqq \sum_{g\in G}z^g\{\!\{S^gv_1\,{}_{\boldsymbol{\lambda}}\,v_2\}\!\}.
\end{equation}
\end{subequations}
In particular, when \(K=0\), taking the coefficient of \(\boldsymbol{z}^{\boldsymbol{0}}\) gives a bijection between \textup{additive-multiplicative DPVA structures} on \(V\) and \textup{additive DPVA structures} on \((V,\boldsymbol{\partial})\) whose brackets are preserved by the \(\mathbb Z^r\)-action \(\boldsymbol{\nu}\mapsto\boldsymbol{S}^{\boldsymbol{\nu}}\) and are local with respect to this action.
\end{proposition}

\begin{proof}
Let \(\{\!\{-\,{}_{\boldsymbol{\lambda},z}\,-\}\!\}\) be an additive-multiplicative DPVA structure on \(V\) as in Definition~\ref{def:group-coefficient-double-pva}, and define \(\{\!\{-\,{}_{\boldsymbol{\lambda}}\,-\}\!\}\) by \eqref{eq:group-coefficient-extraction}. For \(v_1,v_2\in V\) and \(g\in G\), taking the coefficient of \(z^0\) in the multiplicative sesquilinearity identities \eqref{eq:group-sesquilinearity} gives
\begin{equation}\label{eq:group-bracket-coefficients}
[z^0]\{\!\{S^gv_1\,{}_{\boldsymbol{\lambda},z}\,v_2\}\!\}
=[z^g]\{\!\{v_1\,{}_{\boldsymbol{\lambda},z}\,v_2\}\!\}
=\{\!\{S^gv_1\,{}_{\boldsymbol{\lambda}}\,v_2\}\!\}
\end{equation}
and shows that the action of \(G\) preserves the additive bracket, as in \eqref{eq:group-equivariance}.
The local condition \eqref{eq:group-locality} follows from the equality \eqref{eq:group-bracket-coefficients} for the coefficients of the bracket, since each value of the original bracket has finite support in \(G\).

The additive bracket \(\{\!\{-\,{}_{\boldsymbol{\lambda}}\,-\}\!\}\) satisfies the additive sesquilinearity identities and the left Leibniz rule by taking the coefficient of \(z^0\) in the corresponding identities in \eqref{eq:sesquilinearity} and \eqref{eq:left-leibniz}. Its skewsymmetry follows from the \(z^0\)-coefficient of \eqref{eq:skewsymmetry} together with \eqref{eq:J-group-coefficients} at \(g=0\).
The right Leibniz rule then follows from the left one by Lemma~\ref{lem:double-bracket-exchange} with the multiplicative parameters omitted.

The additive Jacobi identity follows by taking the coefficient of \(z_1^0z_2^0\) in the double Jacobi identity \eqref{eq:group-coefficient-jacobi}.

Conversely, let \(\{\!\{-\,{}_{\boldsymbol{\lambda}}\,-\}\!\}\) 
be an additive DPVA structure on \((V,\boldsymbol{\partial})\)
 whose bracket is preserved by \(G\) and is local with respect to \(G\).
By the local condition \eqref{eq:group-locality}, the sum in \eqref{eq:group-coefficient-reconstruction-inverse} is finite for each pair of elements of \(V\). Thus \eqref{eq:group-coefficient-reconstruction-inverse} defines a \(\mathbb C\)-linear map \(\{\!\{-\,{}_{\boldsymbol{\lambda},z}\,-\}\!\}\colon V\otimes V\to V^{\otimes2}[\boldsymbol{\lambda}]\otimes\mathbb C[G]\).

The additive sesquilinearity identities in \eqref{eq:sesquilinearity} for \(\{\!\{-\,{}_{\boldsymbol{\lambda},z}\,-\}\!\}\) follow from the formula \eqref{eq:group-coefficient-reconstruction-inverse} for the additive-multiplicative bracket and those of the additive bracket \(\{\!\{-\,{}_{\boldsymbol{\lambda}}\,-\}\!\}\), using \(S^g\partial_a=\partial_a S^g\) for the first identity.
The two equalities in \eqref{eq:group-sesquilinearity} for \(\{\!\{-\,{}_{\boldsymbol{\lambda},z}\,-\}\!\}\) follow by reindexing the sum in \eqref{eq:group-coefficient-reconstruction-inverse}, using equivariance \eqref{eq:group-equivariance} of the additive bracket \(\{\!\{-\,{}_{\boldsymbol{\lambda}}\,-\}\!\}\) in the second equality.

The left Leibniz rule \eqref{eq:left-leibniz} for \(\{\!\{-\,{}_{\boldsymbol{\lambda},z}\,-\}\!\}\) follows by applying the left Leibniz rule for \(\{\!\{-\,{}_{\boldsymbol{\lambda}}\,-\}\!\}\) term by term in \eqref{eq:group-coefficient-reconstruction-inverse}.

The bracket \(\{\!\{-\,{}_{\boldsymbol{\lambda},z}\,-\}\!\}\) satisfies the skewsymmetry identity \eqref{eq:skewsymmetry}. For \(v_1,v_2\in V\), applying \(\mathsf{J}\) to the sum in \eqref{eq:group-coefficient-reconstruction-inverse} as in \eqref{eq:group-coefficient-involution}, we have
\begin{leftdisplay}%
\[
\begin{aligned}
-\mathsf{J}\bigl(\{\!\{v_2\,{}_{\boldsymbol{\lambda},z}\,v_1\}\!\}\bigr)
&=-\sum_{g\in G}z^{-g}S^{-g}\mathsf{J}\bigl(\{\!\{S^g v_2\,{}_{\boldsymbol{\lambda}}\,v_1\}\!\}\bigr)
=\sum_{g\in G}z^{-g}S^{-g}\{\!\{v_1\,{}_{\boldsymbol{\lambda}}\,S^g v_2\}\!\}\\
&=\sum_{g\in G}z^{-g}\{\!\{S^{-g}v_1\,{}_{\boldsymbol{\lambda}}\,v_2\}\!\}
=\{\!\{v_1\,{}_{\boldsymbol{\lambda},z}\,v_2\}\!\}.
\end{aligned}
\]
\end{leftdisplay}
The second equality follows from skewsymmetry of the additive bracket \(\{\!\{-\,{}_{\boldsymbol{\lambda}}\,-\}\!\}\), and the third from the fact that the action of \(G\) preserves the additive bracket, as in \eqref{eq:group-equivariance}. The right Leibniz rule \eqref{eq:right-leibniz} for \(\{\!\{-\,{}_{\boldsymbol{\lambda},z}\,-\}\!\}\) then follows from \eqref{eq:left-leibniz} and skewsymmetry by the argument of Lemma~\ref{lem:double-bracket-exchange}.

It remains to verify the double Jacobi identity \eqref{eq:group-coefficient-jacobi}. Expanding the inner bracket by \eqref{eq:group-coefficient-reconstruction-inverse}, we can write the right-hand side as
\begin{equation}\label{eq:group-jacobi-rhs-expansion}
\sum_{s\in G}z_1^s
\left.
\bigl\{\!\bigl\{
  \{\!\{S^s v_1{}_{\boldsymbol\lambda_1}v_2\}\!\}
  {}_{\boldsymbol\lambda,z}v_3
\bigr\}\!\bigr\}_L
\right|_{\substack{\boldsymbol\lambda=\boldsymbol\lambda_1+\boldsymbol\lambda_2\\
                    z^h\mapsto z_1^hz_2^h\ (h\in G)}} .
\end{equation}
Fix \(s\in G\) and write \(\{\!\{S^s v_1{}_{\boldsymbol\lambda_1}v_2\}\!\}=\sum_i f_i(\boldsymbol\lambda_1)(a_i\otimes b_i)\), with \(f_i\in\mathbb C[\boldsymbol\lambda_1]\) and \(a_i,b_i\in V\).
\[
\bigl\{\!\bigl\{
  \{\!\{S^s v_1{}_{\boldsymbol\lambda_1}v_2\}\!\}
  {}_{\boldsymbol\lambda,z}v_3
\bigr\}\!\bigr\}_L
=
\sum_i f_i(\boldsymbol\lambda_1)
\bigl\{\!\bigl\{a_i\otimes b_i{}_{\boldsymbol\lambda,z}v_3\bigr\}\!\bigr\}_L .
\]
Write \(\{\!\{a_i{}_{\boldsymbol\lambda,z}v_3\}\!\}=\sum_{h,\boldsymbol\beta}z^h\boldsymbol\lambda^{\boldsymbol\beta}p_{i;h,\boldsymbol\beta}\), with \(p_{i;h,\boldsymbol\beta}\in V^{\otimes2}\).
\begin{leftdisplay}%
\[
\begin{aligned}
\bigl\{\!\bigl\{a_i\otimes b_i{}_{\boldsymbol\lambda,z}v_3\bigr\}\!\bigr\}_L
&=\sum_{h\in G}z^h\sum_{\boldsymbol\beta}
(p_{i;h,\boldsymbol\beta})_{(1)}
\otimes\bigl((\boldsymbol\lambda+\boldsymbol\partial)^{\boldsymbol\beta}S^h b_i\bigr)
\otimes(p_{i;h,\boldsymbol\beta})_{(2)}\\
&=\sum_{h\in G}z^h
\bigl\{\!\bigl\{S^h a_i\otimes S^h b_i{}_{\boldsymbol\lambda}v_3\bigr\}\!\bigr\}_L .
\end{aligned}
\]
\end{leftdisplay}
Here, the second equality follows from  \(\sum_{\boldsymbol\beta}\boldsymbol\lambda^{\boldsymbol\beta}p_{i;h,\boldsymbol\beta}=\{\!\{S^h a_i{}_{\boldsymbol\lambda}v_3\}\!\}\) for each \(h\in G\),  by \eqref{eq:group-coefficient-reconstruction-inverse}, and the additive version of the \(L\)-bracket defined in \eqref{eq:first-input-extensions}, applied to \(S^h a_i\otimes S^h b_i\).
By equivariance \eqref{eq:group-equivariance} of the additive bracket, \(\sum_i f_i(\boldsymbol\lambda_1)(S^h a_i\otimes S^h b_i)=S^h\bigl(\{\!\{S^s v_1{}_{\boldsymbol\lambda_1}v_2\}\!\}\bigr)=\{\!\{S^{s+h}v_1{}_{\boldsymbol\lambda_1}S^h v_2\}\!\}\). Thus
\begin{flalign*}
&\eqref{eq:group-jacobi-rhs-expansion}
=\sum_{s\in G}z_1^s\sum_i f_i(\boldsymbol\lambda_1)
  \sum_{h\in G}z_1^hz_2^h
  \bigl\{\!\bigl\{S^h a_i\otimes S^h b_i
    {}_{\boldsymbol\lambda_1+\boldsymbol\lambda_2}v_3\bigr\}\!\bigr\}_L &&\\
&=\sum_{s,h\in G}z_1^{s+h}z_2^h
  \bigl\{\!\bigl\{\{\!\{S^{s+h}v_1{}_{\boldsymbol\lambda_1}S^h v_2\}\!\}
    {}_{\boldsymbol\lambda_1+\boldsymbol\lambda_2}v_3\bigr\}\!\bigr\}_L &&\\
&=\sum_{g,h\in G}z_1^gz_2^h\Bigl(\bigl\{\!\bigl\{S^g v_1{}_{\boldsymbol\lambda_1}\{\!\{S^h v_2{}_{\boldsymbol\lambda_2}v_3\}\!\}\bigr\}\!\bigr\}_L-\bigl\{\!\bigl\{S^h v_2{}_{\boldsymbol\lambda_2}\{\!\{S^g v_1{}_{\boldsymbol\lambda_1}v_3\}\!\}\bigr\}\!\bigr\}_R\Bigr) &&\\
&=\bigl\{\!\bigl\{v_1{}_{\boldsymbol\lambda_1,z_1}\{\!\{v_2{}_{\boldsymbol\lambda_2,z_2}v_3\}\!\}\bigr\}\!\bigr\}_L
  -\bigl\{\!\bigl\{v_2{}_{\boldsymbol\lambda_2,z_2}\{\!\{v_1{}_{\boldsymbol\lambda_1,z_1}v_3\}\!\}\bigr\}\!\bigr\}_R . &&
\end{flalign*}
For the third equality, set \(g=s+h\) and apply the additive Jacobi identity at \((S^g v_1,S^h v_2,v_3)\). For the last equality, apply the formula \eqref{eq:group-coefficient-reconstruction-inverse} for the additive-multiplicative bracket first to the inner brackets and then to the outer \(L\)- and \(R\)-brackets as defined in \eqref{eq:second-input-extensions}.

Taking the coefficient of \(z^0\) in \eqref{eq:group-coefficient-reconstruction-inverse} recovers the additive bracket.
Conversely, the identity \eqref{eq:group-bracket-coefficients} shows that the formula \eqref{eq:group-coefficient-reconstruction-inverse} recovers every coefficient of the original additive-multiplicative bracket.
For \(K=0\), the algebra isomorphism \(\mathbb C[\mathbb Z^r]\cong\mathbb C[\boldsymbol{z}^{\pm1}]\), \(z^{\boldsymbol{\nu}}\mapsto\boldsymbol{z}^{\boldsymbol{\nu}}\), gives the last assertion.
\end{proof}

\section{Free differential-difference algebras and the master formula}\label{sec:free-dd-algebras}

For a positive integer \(\ell\), consider the unital free associative algebra
\[
V\coloneqq \mathbb C\left\langle u_{i,\boldsymbol{\nu}}^{(\boldsymbol{\alpha})}
\ \middle|\ 1\leq i\leq\ell,\ \boldsymbol{\alpha}\in\mathbb Z_{\geq0}^{d},\ \boldsymbol{\nu}\in\mathbb Z^r
\right\rangle.
\]
For \(1\leq a\leq d\) and \(1\leq b\leq r\), define the derivation \(\partial_a:V\to V\) and the algebra automorphism \(S_b:V\to V\) on the free associative generators by
\begin{equation}\label{eq:free-algebra-actions}
\partial_a u_{i,\boldsymbol{\nu}}^{(\boldsymbol{\alpha})}
\coloneqq u_{i,\boldsymbol{\nu}}^{(\boldsymbol{\alpha}+\boldsymbol{e}_a)},
\qquad S_bu_{i,\boldsymbol{\nu}}^{(\boldsymbol{\alpha})}
\coloneqq u_{i,\boldsymbol{\nu}+\boldsymbol{e}_b}^{(\boldsymbol{\alpha})},
\end{equation}
where \(\boldsymbol{e}_a\) and \(\boldsymbol{e}_b\) are the standard basis vectors of \(\mathbb Z^d\) and \(\mathbb Z^r\), respectively. The actions \eqref{eq:free-algebra-actions} on these generators imply the relations \eqref{eq:differential-difference-commutation}, so \(V\) is an associative differential-difference algebra.
Write \(u_i\coloneqq u_{i,\boldsymbol{0}}^{(\boldsymbol{0})}\), so that \(u_{i,\boldsymbol{\nu}}^{(\boldsymbol{\alpha})}=\boldsymbol{\partial}^{\boldsymbol{\alpha}} \boldsymbol{S}^{\boldsymbol{\nu}} u_i\). 
For \((d,r)=(1,0)\), this construction recovers the algebra of noncommutative differential polynomials of De Sole--Kac--Valeri \cite[\S 3.3]{DSKV15}. For \((d,r)=(0,1)\), it recovers the algebra of noncommutative difference polynomials of Fairon--Valeri \cite[\S 4.2]{FV23}.

Note that \(V\) is the \textit{free associative differential-difference algebra} on \(u_1,\ldots,u_\ell\). Let \(V'\) be an associative differential-difference algebra with derivations \(\partial'_a\) and shifts \(S'_b\), and let \(v_1,\ldots,v_\ell\in V'\). The assignment \(u_{i,\boldsymbol{\nu}}^{(\boldsymbol{\alpha})}\mapsto(\boldsymbol{\partial}')^{\boldsymbol{\alpha}}(\boldsymbol{S}')^{\boldsymbol{\nu}}v_i\) extends uniquely to a unital \(\mathbb C\)-algebra homomorphism \(f:V\to V'\). By the actions \eqref{eq:free-algebra-actions} on the free associative generators and the relations \eqref{eq:differential-difference-commutation} in \(V'\), \(f\partial_a=\partial'_af\) and \(fS_b=S'_bf\).

Let \(M\) be a unital \(V\)-bimodule, with left and right actions denoted by \(\triangleright\) and \(\triangleleft\), respectively. A \(\mathbb C\)-linear map \(F:V\to M\) is a \textit{derivation with values in \(M\)} if, for all \(v_1,v_2\in V\),
\(
F(v_1v_2)=F(v_1)\triangleleft v_2+v_1\triangleright F(v_2).
\)
Every map of sets from the set of free associative generators of \(V\) to \(M\) extends uniquely to a derivation \(F:V\to M\).
For a monomial \(v_1\cdots v_m\) in these generators, it is given by
\begin{equation}\label{eq:derivation-on-words}
F(v_1\cdots v_m)=\sum_{k=1}^{m}
(v_1\cdots v_{k-1})\triangleright F(v_k)\triangleleft(v_{k+1}\cdots v_m),
\end{equation}
where empty products are equal to \(1\).

\begin{definition}\label{def:double-derivation}
A \textit{double derivation} of \(V\) is a derivation \(D:V\to V\otimes V\), where \(V\otimes V\) carries the outer \(V\)-bimodule structure \(a\triangleright(v\otimes w)\triangleleft b=av\otimes wb\) of Section~\ref{sec:dd-algebras} (cf. Van den Bergh \cite[\S 2.1]{VdB08}).
\end{definition}

For \(1\leq i\leq\ell\), \(\boldsymbol{\alpha}\in\mathbb Z_{\geq0}^d\) and \(\boldsymbol{\nu}\in\mathbb Z^r\), the \textit{partial derivative} \(\partial/\partial u_{i,\boldsymbol{\nu}}^{(\boldsymbol{\alpha})}:V\to V^{\otimes2}\) on the free algebra \(V\) is the unique double derivation satisfying
\begin{equation}\label{eq:partial-derivative-generators}
\partial u_{j,\boldsymbol{\kappa}}^{(\boldsymbol{\beta})}/\partial u_{i,\boldsymbol{\nu}}^{(\boldsymbol{\alpha})}
=
\delta_{ij}\delta_{\boldsymbol{\alpha},\boldsymbol{\beta}}\delta_{\boldsymbol{\nu},\boldsymbol{\kappa}}
(1\otimes1).
\end{equation}
For a monomial \(v_1\cdots v_m\) in the free associative generators, substituting the values \eqref{eq:partial-derivative-generators} of the partial derivatives on generators into the derivation formula \eqref{eq:derivation-on-words} gives the following formula (cf. \cite[(3.21)]{DSKV15} and \cite[(4.8)]{FV23}).
\begin{equation}\label{eq:partial-derivative-word}
\partial(v_1\cdots v_m)/\partial u_{i,\boldsymbol{\nu}}^{(\boldsymbol{\alpha})}
=\sum_k v_1\cdots v_{k-1}\otimes v_{k+1}\cdots v_m,
\end{equation}
where the sum runs over \(1\leq k\leq m\) such that \(v_k=u_{i,\boldsymbol{\nu}}^{(\boldsymbol{\alpha})}\). Hence, for each \(v\in V\), the partial derivative \(\partial v/\partial u_{i,\boldsymbol{\nu}}^{(\boldsymbol{\alpha})}\) vanishes for all but finitely many triples \((i,\boldsymbol{\alpha},\boldsymbol{\nu})\).

For a double derivation \(D:V\to V^{\otimes2}\), set \(D_L\coloneqq D\otimes\operatorname{id}_V\) and \(D_R\coloneqq\operatorname{id}_V\otimes D\), both from \(V^{\otimes2}\) to \(V^{\otimes3}\).

\begin{lemma}\label{lem:partial-derivative-identities}
The partial derivatives of \(V\) satisfy the following identities for \(1\leq i,j\leq\ell\), \(\boldsymbol{\alpha},\boldsymbol{\beta}\in\mathbb Z_{\geq0}^d\) and \(\boldsymbol{\nu},\boldsymbol{\kappa}\in\mathbb Z^r\).

(i) For \(1\leq a\leq d\),
\begin{equation}\label{eq:partial-derivative-commutator}
\bigl(\partial/\partial u_{i,\boldsymbol{\nu}}^{(\boldsymbol{\alpha})}\bigr)
\circ\partial_a
-\partial_a\circ
\bigl(\partial/\partial u_{i,\boldsymbol{\nu}}^{(\boldsymbol{\alpha})}\bigr)=
\begin{cases}
\displaystyle
\partial/\partial u_{i,\boldsymbol{\nu}}^{(\boldsymbol{\alpha}-\boldsymbol{e}_a)},
&\alpha_a>0,\\[4pt]
0,&\alpha_a=0,
\end{cases}
\end{equation}
and, for \(1\leq b\leq r\),
\begin{equation}\label{eq:partial-derivative-shift}
S_b\circ
\bigl(\partial/\partial u_{i,\boldsymbol{\nu}}^{(\boldsymbol{\alpha})}\bigr)
=
\bigl(\partial/\partial u_{i,\boldsymbol{\nu}+\boldsymbol{e}_b}^{(\boldsymbol{\alpha})}\bigr)
\circ S_b.
\end{equation}

(ii) The partial derivatives \textit{strongly commute}, i.e.,
\begin{equation}\label{eq:partial-derivative-compositions}
\bigl(\partial/\partial u_{i,\boldsymbol{\nu}}^{(\boldsymbol{\alpha})}\bigr)_L
\circ \bigl(\partial/\partial u_{j,\boldsymbol{\kappa}}^{(\boldsymbol{\beta})}\bigr)
=
\bigl(\partial/\partial u_{j,\boldsymbol{\kappa}}^{(\boldsymbol{\beta})}\bigr)_R
\circ \bigl(\partial/\partial u_{i,\boldsymbol{\nu}}^{(\boldsymbol{\alpha})}\bigr).
\end{equation}
\end{lemma}

Equations \eqref{eq:partial-derivative-commutator} and \eqref{eq:partial-derivative-shift} reduce to \cite[(3.22)]{DSKV15} and \cite[(4.9)]{FV23} for \((d,r)=(1,0)\) and \((d,r)=(0,1)\), respectively. For strong commutativity in the two cases, see \cite[Lemma 3.7]{DSKV15} and \cite[Lemma 4.1]{FV23}, respectively.

\begin{proof}
(i) For every double derivation \(D:V\to V^{\otimes2}\), the maps \(D\circ\partial_a-\partial_a\circ D\) and \(S_b\circ D\circ S_b^{-1}\) are double derivations. A derivation is determined by its values on the free associative generators, as in \eqref{eq:derivation-on-words}. Thus it suffices to verify \eqref{eq:partial-derivative-commutator} and \eqref{eq:partial-derivative-shift} (the latter after composition on the right with \(S_b^{-1}\)) on these generators, where they follow from the actions of \(\partial_a,S_b\) in \eqref{eq:free-algebra-actions} and the values of the partial derivatives in \eqref{eq:partial-derivative-generators}.

(ii) By \eqref{eq:partial-derivative-word}, both sides sum over the pairs \(p<q\) in a monomial \(v_1\cdots v_m\) for which \(v_p=u_{i,\boldsymbol{\nu}}^{(\boldsymbol{\alpha})}\) and \(v_q=u_{j,\boldsymbol{\kappa}}^{(\boldsymbol{\beta})}\). The left-hand side removes \(v_q\) and then \(v_p\), while the right-hand side removes them in reverse order, yielding the same three tensor factors.
\end{proof}

\begin{samepage}
Let \(V\) be the free associative differential-difference algebra on \(u_1,\ldots,u_\ell\), and fix \(p_{ij}\in V^{\otimes2}[\boldsymbol{\lambda},\boldsymbol{z}^{\pm1}]\) for \(1\leq i,j\leq\ell\). For \(v_1,v_2\in V\), define the \(\mathbb C\)-linear map \(\{\!\{-\,{}_{\boldsymbol{\lambda},\boldsymbol{z}}\,-\}\!\}\colon V\otimes V\to V^{\otimes2}[\boldsymbol{\lambda},\boldsymbol{z}^{\pm1}]\) by the \textit{master formula} (cf. \cite[(3.24)]{DSKV15}, \cite[\S 3.3]{CW22} and \cite[(4.10)]{FV23})
\begin{leftdisplay}%
\begin{equation}\label{eq:master-formula}
\begin{aligned}
&
\{\!\{v_1\,{}_{\boldsymbol{\lambda},\boldsymbol{z}}\,v_2\}\!\}
\coloneqq \sum_{i,j,\boldsymbol{\alpha},\boldsymbol{\beta},\boldsymbol{\nu},\boldsymbol{\kappa}}
\left(\partial v_2/\partial u_{j,\boldsymbol{\kappa}}^{(\boldsymbol{\beta})}\right)_{(1)}\triangleright
\mathsf{J}\Bigg(
\left(\partial v_1/\partial u_{i,\boldsymbol{\nu}}^{(\boldsymbol{\alpha})}\right)_{(1)}\\
&{}\triangleright
\bigl((-\boldsymbol{\lambda})^{\boldsymbol{\beta}} \boldsymbol{z}^{\boldsymbol{\nu}-\boldsymbol{\kappa}}
(\boldsymbol{\lambda}+\boldsymbol{\partial})^{\boldsymbol{\alpha}} \boldsymbol{S}^{\boldsymbol{\nu}} \mathsf{J}(p_{ij})\bigr)
\triangleleft
\left(\partial v_1/\partial u_{i,\boldsymbol{\nu}}^{(\boldsymbol{\alpha})}\right)_{(2)}
\Bigg)\triangleleft
\left(\partial v_2/\partial u_{j,\boldsymbol{\kappa}}^{(\boldsymbol{\beta})}\right)_{(2)},
\end{aligned}
\end{equation}
\end{leftdisplay}
where \(\boldsymbol{\alpha},\boldsymbol{\beta}\in\mathbb Z_{\geq0}^d\) and \(\boldsymbol{\nu},\boldsymbol{\kappa}\in\mathbb Z^r\). For monomials \(v_1,v_2\), expanding the two double partial derivatives in \eqref{eq:master-formula} by \eqref{eq:partial-derivative-word} gives a sum over the factorizations \(v_1=a_1xa_2\) and \(v_2=b_1yb_2\), with \(x,y\) free associative generators of \(V\), corresponding to a choice of one position in each word. The sum is finite, since only finitely many partial derivatives are nonzero on each of \(v_1,v_2\) (see the paragraph following \eqref{eq:partial-derivative-word}).
\end{samepage}

For \(v_1=u_{i,\boldsymbol{\nu}}^{(\boldsymbol{\alpha})}\) and \(v_2=u_{j,\boldsymbol{\kappa}}^{(\boldsymbol{\beta})}\), only one summand in \eqref{eq:master-formula} survives: by \eqref{eq:partial-derivative-generators}, both partial derivatives in that summand are \(1\otimes1\). Hence
\begin{leftdisplay}%
\begin{equation}\label{eq:bracket-on-free-generators}
\begin{aligned}
\{\!\{u_{i,\boldsymbol{\nu}}^{(\boldsymbol{\alpha})}\,{}_{\boldsymbol{\lambda},\boldsymbol{z}}\,u_{j,\boldsymbol{\kappa}}^{(\boldsymbol{\beta})}\}\!\}
&=\mathsf{J}\!\left(
(-\boldsymbol{\lambda})^{\boldsymbol{\beta}}\boldsymbol{z}^{\boldsymbol{\nu}-\boldsymbol{\kappa}}
(\boldsymbol{\lambda}+\boldsymbol{\partial})^{\boldsymbol{\alpha}}\boldsymbol{S}^{\boldsymbol{\nu}}\mathsf{J}(p_{ij})
\right)\\
&=(-\boldsymbol{\lambda})^{\boldsymbol{\alpha}}\boldsymbol{z}^{\boldsymbol{\kappa}-\boldsymbol{\nu}}
(\boldsymbol{\lambda}+\boldsymbol{\partial})^{\boldsymbol{\beta}}\boldsymbol{S}^{\boldsymbol{\kappa}}p_{ij}.
\end{aligned}
\end{equation}
\end{leftdisplay}
The second equality follows from the identities \eqref{eq:J-identities} for \(\mathsf J\), the commutation of \(\mathsf{J}\) with the derivations and shifts, and \(\mathsf{J}^2=\operatorname{id}\) (Lemma~\ref{lem:J-involution}). Setting all four multi-indices to zero recovers the prescribed values \(\{\!\{u_i\,{}_{\boldsymbol{\lambda},\boldsymbol{z}}\,u_j\}\!\}=p_{ij}\).

\begin{lemma}\label{lem:master-formula-leibniz}

(i) A \(\mathbb C\)-linear map \(\{\!\{-\,{}_{\boldsymbol{\lambda},\boldsymbol{z}}\,-\}\!\}:V\otimes V\to V^{\otimes2}[\boldsymbol{\lambda},\boldsymbol{z}^{\pm1}]\) satisfies the \textup{left Leibniz rule}~\eqref{eq:left-leibniz} and the \textup{right Leibniz rule}~\eqref{eq:right-leibniz} if and only if, for all monomials \(v_1,v_2\) in the free associative generators,
\begin{equation}\label{eq:double-word-expansion}
\{\!\{v_1\,{}_{\boldsymbol{\lambda},\boldsymbol{z}}\,v_2\}\!\}
=\sum b_1\triangleright \mathsf{J}\bigl(a_1\triangleright \mathsf{J}(\{\!\{x\,{}_{\boldsymbol{\lambda},\boldsymbol{z}}\,y\}\!\})\triangleleft a_2\bigr)\triangleleft b_2,
\end{equation}
where the sum runs over all factorizations \(v_1=a_1xa_2\) and \(v_2=b_1yb_2\), with \(x,y\) free associative generators and \(a_1,a_2,b_1,b_2\) monomials, each of which may be \(1\).

(ii) The map defined by the \textup{master formula}~\eqref{eq:master-formula} is a \textup{double \((\boldsymbol{\lambda},\boldsymbol{z})\)-bracket} on \(V\).
\end{lemma}

\begin{proof}
(i) By the left Leibniz rule \eqref{eq:left-leibniz} and \eqref{eq:derivation-on-words},
\[
\{\!\{v_1\,{}_{\boldsymbol{\lambda},\boldsymbol{z}}\,v_2\}\!\}
=\sum_{v_2=b_1yb_2}
b_1\triangleright \{\!\{v_1\,{}_{\boldsymbol{\lambda},\boldsymbol{z}}\,y\}\!\}\triangleleft b_2.
\]
For a free associative generator \(y\), the right Leibniz rule \eqref{eq:right-leibniz} implies that \(\mathsf J\circ\{\!\{-\,{}_{\boldsymbol{\lambda},\boldsymbol{z}}\,y\}\!\}\) is a derivation, since \(\mathsf J^2=\operatorname{id}\) (Lemma~\ref{lem:J-involution}). Thus, by \eqref{eq:derivation-on-words},
\[
\{\!\{v_1\,{}_{\boldsymbol{\lambda},\boldsymbol{z}}\,y\}\!\}
=\sum_{v_1=a_1xa_2}
\mathsf{J}\!\left(a_1\triangleright\mathsf{J}\bigl(\{\!\{x\,{}_{\boldsymbol{\lambda},\boldsymbol{z}}\,y\}\!\}\bigr)\triangleleft a_2\right).
\]
Substitution of the latter identity into the former gives \eqref{eq:double-word-expansion}.

Conversely, \eqref{eq:double-word-expansion} with \(v_2=y\) gives the second identity above, and substitution into \eqref{eq:double-word-expansion} yields the first. Hence the left Leibniz rule follows from \eqref{eq:derivation-on-words}.

For \(p\in V^{\otimes2}[\boldsymbol{\lambda},\boldsymbol{z}^{\pm1}]\) and \(a_1,a_2,b_1,b_2\in V\), by \eqref{eq:J-conversion},
\[
\mathsf{J}(a_1\triangleright \mathsf{J}(b_1\triangleright p\triangleleft b_2)\triangleleft a_2)
=b_1\triangleright \mathsf{J}(a_1\triangleright \mathsf{J}(p)\triangleleft a_2)\triangleleft b_2.
\] Applying \(\mathsf{J}\) to \(\eqref{eq:double-word-expansion}\), we obtain
\[
\mathsf{J}(\{\!\{v_1\,{}_{\boldsymbol{\lambda},\boldsymbol{z}}\,v_2\}\!\})
=\sum
a_1\triangleright \mathsf{J}\bigl(b_1\triangleright \{\!\{x\,{}_{\boldsymbol{\lambda},\boldsymbol{z}}\,y\}\!\}\triangleleft b_2\bigr)\triangleleft a_2
=\sum_{v_1=a_1xa_2}
a_1\triangleright \mathsf{J}(\{\!\{x\,{}_{\boldsymbol{\lambda},\boldsymbol{z}}\,v_2\}\!\})\triangleleft a_2,
\]
where the first sum runs over the same factorizations as in \(\eqref{eq:double-word-expansion}\). By \eqref{eq:derivation-on-words}, \(\mathsf J\circ\{\!\{-\,{}_{\boldsymbol{\lambda},\boldsymbol{z}}\,v_2\}\!\}\) is a derivation, so \eqref{eq:right-leibniz} follows from \(\mathsf J^2=\operatorname{id}\).

(ii) For monomials \(v_1,v_2\) in the free associative generators, substituting \eqref{eq:partial-derivative-word} into the master formula \eqref{eq:master-formula} and applying \eqref{eq:bracket-on-free-generators} to the free associative generators \(x,y\) yields \eqref{eq:double-word-expansion}. Hence both Leibniz rules hold by (i). The sesquilinearity identities \eqref{eq:sesquilinearity} hold on pairs of free associative generators by the actions of \(\partial_a,S_b\) in \eqref{eq:free-algebra-actions} and the values of the bracket on these generators in \eqref{eq:bracket-on-free-generators}. For each free associative generator \(x\), these identities extend to all \(v_2\in V\), since \(\{\!\{x\,{}_{\boldsymbol{\lambda},\boldsymbol{z}}\,-\}\!\}\) is a derivation and \(\partial_a,S_b\) act on \(V^{\otimes2}\) as in \eqref{eq:tensor-actions}. For fixed \(v_2\in V\), the map \(\mathsf J\circ\{\!\{-\,{}_{\boldsymbol{\lambda},\boldsymbol{z}}\,v_2\}\!\}\) is a derivation by the right Leibniz rule. The identities \eqref{eq:J-identities} for \(\mathsf J\) and multiplication by the formal parameters then yield the corresponding extension in the first argument.
\end{proof}

\begin{theorem}\label{thm:generator-criterion}
Let \(V\) be the free associative differential-difference algebra on \(u_1,\ldots,u_\ell\), and fix \(p_{ij}\in V^{\otimes2}[\boldsymbol{\lambda},\boldsymbol{z}^{\pm1}]\) for \(1\leq i,j\leq\ell\).

\noindent(i) The master formula \eqref{eq:master-formula} defines the unique \textup{double \((\boldsymbol{\lambda},\boldsymbol{z})\)-bracket} \(\{\!\{-\,{}_{\boldsymbol{\lambda},\boldsymbol{z}}\,-\}\!\}\) on \(V\) satisfying \(\{\!\{u_i\,{}_{\boldsymbol{\lambda},\boldsymbol{z}}\,u_j\}\!\}=p_{ij}\) for all \(1\leq i,j\leq\ell\).

\noindent(ii) This double \((\boldsymbol{\lambda},\boldsymbol{z})\)-bracket is \textup{skewsymmetric} if and only if
\begin{subequations}\label{eq:generator-criterion}
\begin{equation}\label{eq:generator-criterion-skewsymmetry}
p_{ij}=-\mathsf{J}(p_{ji})
\qquad\text{for all }1\leq i,j\leq\ell .
\end{equation}

\noindent(iii) Suppose that \eqref{eq:generator-criterion-skewsymmetry} holds. Then the double \((\boldsymbol{\lambda},\boldsymbol{z})\)-bracket endows \(V\) with an \textup{additive-multiplicative DPVA structure} if and only if, for all \(1\leq i,j,k\leq\ell\),
\begin{leftdisplay}%
\begin{equation}\label{eq:generator-criterion-jacobi}
\begin{aligned}
&\bigl\{\!\bigl\{u_i\,{}_{\boldsymbol{\lambda}_1,\boldsymbol{z}_1}\,\{\!\{u_j\,{}_{\boldsymbol{\lambda}_2,\boldsymbol{z}_2}\,u_k\}\!\}\bigr\}\!\bigr\}_L
-\bigl\{\!\bigl\{u_j\,{}_{\boldsymbol{\lambda}_2,\boldsymbol{z}_2}\,\{\!\{u_i\,{}_{\boldsymbol{\lambda}_1,\boldsymbol{z}_1}\,u_k\}\!\}\bigr\}\!\bigr\}_R\\
&\qquad=\left.\bigl\{\!\bigl\{\{\!\{u_i\,{}_{\boldsymbol{\lambda}_1,\boldsymbol{z}_1}\,u_j\}\!\}\,{}_{\boldsymbol{\lambda},\boldsymbol{z}}\,u_k\bigr\}\!\bigr\}_L
\right|_{\substack{\boldsymbol{\lambda}=\boldsymbol{\lambda}_1+\boldsymbol{\lambda}_2\\
                   \boldsymbol{z}=\boldsymbol{z}_1\boldsymbol{z}_2}} .
\end{aligned}
\end{equation}
\end{leftdisplay}
\end{subequations}
For the cases \((d,r)=(1,0)\) and \((d,r)=(0,1)\), see \cite[Theorem 3.10]{DSKV15} and \cite[Theorem 4.3]{FV23}, respectively.
\end{theorem}

\begin{proof}
(i) Existence follows from the values \eqref{eq:bracket-on-free-generators} of the master formula at \(u_i,u_j\) and Lemma~\ref{lem:master-formula-leibniz}(ii). For uniqueness, sesquilinearity \eqref{eq:sesquilinearity} determines the values on pairs of free associative generators, and the values on all pairs of monomials are then determined by Lemma~\ref{lem:master-formula-leibniz}(i).

(ii) By the values \(\{\!\{u_i\,{}_{\boldsymbol{\lambda},\boldsymbol{z}}\,u_j\}\!\}=p_{ij}\), the skewsymmetry identity \eqref{eq:skewsymmetry} at \((u_i,u_j)\) is \eqref{eq:generator-criterion-skewsymmetry}. Conversely, suppose that \eqref{eq:generator-criterion-skewsymmetry} holds. By Lemma~\ref{lem:double-bracket-exchange}, the map defined in \eqref{eq:skew-transpose} is a double \((\boldsymbol{\lambda},\boldsymbol{z})\)-bracket. Its value on \(u_i\otimes u_j\) is \(-\mathsf{J}(\{\!\{u_j\,{}_{\boldsymbol{\lambda},\boldsymbol{z}}\,u_i\}\!\})=-\mathsf{J}(p_{ji})=p_{ij}\). By uniqueness in (i), it agrees with the original double \((\boldsymbol{\lambda},\boldsymbol{z})\)-bracket on \(V\otimes V\), proving skewsymmetry.

(iii) With \(v_1=u_i\), \(v_2=u_j\), and \(v_3=u_k\), the double Jacobi identity \eqref{eq:double-jacobi} takes the form \eqref{eq:generator-criterion-jacobi}. Conversely, suppose that \eqref{eq:generator-criterion-jacobi} holds. The double \((\boldsymbol{\lambda},\boldsymbol{z})\)-bracket is skewsymmetric by \eqref{eq:generator-criterion-skewsymmetry} and (ii), so its Jacobiator is a cyclically skew-symmetric \(3\)-fold \((\boldsymbol{\lambda},\boldsymbol{z})\)-bracket by Lemma~\ref{lem:jacobiator-cyclicity}(ii). By \eqref{eq:generator-criterion-jacobi} and sesquilinearity \eqref{eq:higher-sesquilinearity}, the Jacobiator vanishes on all triples of free associative generators \(u_{i,\boldsymbol{\nu}}^{(\boldsymbol{\alpha})}\). By the Leibniz rule \eqref{eq:jacobiator-third-argument-leibniz}, the Jacobiator also vanishes on monomials in the third argument. By the cyclic skewsymmetry identity \eqref{eq:jacobiator-cyclicity}, the same argument applies successively in the other two arguments. By linearity in each argument, \eqref{eq:double-jacobi} holds for all \(v_1,v_2,v_3\in V\).
\end{proof}

Theorem~\ref{thm:generator-criterion} remains valid for an arbitrary set of free differential-difference generators, since the sum in \eqref{eq:double-word-expansion} is finite for each pair of monomials.

\begin{proposition}\label{prop:locality-on-generators}
Let \(V\) be the free associative differential-difference algebra on \(u_1,\ldots,u_\ell\), and let \(\{\!\{-\,{}_{\boldsymbol{\lambda}}\,-\}\!\}\) be an \textup{additive DPVA structure} on \((V,\boldsymbol{\partial})\). Suppose that the action of \(\mathbb Z^r\) given by \(\boldsymbol{\nu}\mapsto\boldsymbol{S}^{\boldsymbol{\nu}}\) preserves the bracket as in \eqref{eq:group-equivariance}. Then the bracket is \textup{local with respect to \(\mathbb Z^r\)} if and only if, for each pair \(1\leq i,j\leq\ell\),
\begin{equation}\label{eq:locality-on-generators}
\bigl\{\boldsymbol{\nu}\in\mathbb Z^r \mid \{\!\{\boldsymbol{S}^{\boldsymbol{\nu}}u_i\,{}_{\boldsymbol{\lambda}}\,u_j\}\!\}\ne 0\bigr\}
\quad\text{is finite}.
\end{equation}
\end{proposition}

\begin{proof}
With \(a=u_i\) and \(b=u_j\), the local condition \eqref{eq:group-locality} takes the form \eqref{eq:locality-on-generators}. Conversely, suppose that \eqref{eq:locality-on-generators} holds. For free associative generators \(x=u_{i,\boldsymbol{\nu}}^{(\boldsymbol{\alpha})}\) and \(y=u_{j,\boldsymbol{\kappa}}^{(\boldsymbol{\beta})}\), by the additive sesquilinearity identities in \eqref{eq:sesquilinearity} and equivariance \eqref{eq:group-equivariance} of the additive bracket,
\begin{leftdisplay}%
\[
\begin{aligned}
\{\!\{\boldsymbol{S}^{\boldsymbol{\eta}}x\,{}_{\boldsymbol{\lambda}}\,y\}\!\}
&=(-\boldsymbol{\lambda})^{\boldsymbol{\alpha}}
  (\boldsymbol{\lambda}+\boldsymbol{\partial})^{\boldsymbol{\beta}}
  \{\!\{\boldsymbol{S}^{\boldsymbol{\eta}+\boldsymbol{\nu}}u_i\,{}_{\boldsymbol{\lambda}}\,\boldsymbol{S}^{\boldsymbol{\kappa}}u_j\}\!\}\\
&=(-\boldsymbol{\lambda})^{\boldsymbol{\alpha}}
  (\boldsymbol{\lambda}+\boldsymbol{\partial})^{\boldsymbol{\beta}}
  \boldsymbol{S}^{\boldsymbol{\kappa}}
  \{\!\{\boldsymbol{S}^{\boldsymbol{\eta}+\boldsymbol{\nu}-\boldsymbol{\kappa}}u_i\,{}_{\boldsymbol{\lambda}}\,u_j\}\!\}.
\end{aligned}
\]
\end{leftdisplay}
By \eqref{eq:locality-on-generators}, the right-hand side can be nonzero only when \(\boldsymbol{\eta}+\boldsymbol{\nu}-\boldsymbol{\kappa}\) belongs to the finite set in \eqref{eq:locality-on-generators} for the pair \(i,j\). Thus \eqref{eq:group-locality} holds for \(x,y\).

For monomials \(v_1,v_2\), apply \eqref{eq:double-word-expansion} with \(v_1\) replaced by \(\boldsymbol{S}^{\boldsymbol{\eta}}v_1\) and the multiplicative parameters omitted. The summand corresponding to the factorizations \(v_1=a_1xa_2\) and \(v_2=b_1yb_2\) vanishes whenever \(\{\!\{\boldsymbol{S}^{\boldsymbol{\eta}}x\,{}_{\boldsymbol{\lambda}}\,y\}\!\}=0\). There are only finitely many such factorizations, so \(\{\!\{\boldsymbol{S}^{\boldsymbol{\eta}}v_1\,{}_{\boldsymbol{\lambda}}\,v_2\}\!\}=0\) for all but finitely many \(\boldsymbol{\eta}\in\mathbb Z^r\). By bilinearity, \eqref{eq:group-locality} holds for all \(v_1,v_2\in V\).
\end{proof}

By Propositions~\ref{prop:group-coefficient-correspondence} (with \(K=0\)) and \ref{prop:locality-on-generators}, the additive-multiplicative DPVA structures on \(V\) correspond bijectively to equivariant additive DPVA structures on \((V,\boldsymbol\partial)\) satisfying \eqref{eq:locality-on-generators}.

\section{Representation spaces and jet algebras}\label{sec:representation-spaces}

By Theorem~\ref{thm:representation-pva}, each representation algebra \(V_N\) of an additive-multiplicative DPVA \(V\) carries an induced additive-multiplicative PVA structure. For a double Poisson algebra \(A\), the natural isomorphism between the representation algebra of its jet algebra and the commutative jet algebra of \(A_N\) preserves the additive PVA brackets. For a \(\mathbb Z^r\)-indexed free product of copies of the jet algebra, the corresponding isomorphism with the tensor product of the commutative jet algebras preserves the \((\boldsymbol{\lambda},\boldsymbol{z})\)-brackets (Theorem~\ref{thm:poisson-functorial-jet-representation}).

\subsection{Representation algebras}\label{sec:representation-algebras}

Let \(V\) be a unital associative \(\mathbb C\)-algebra and \(N\geq1\) an integer.

\begin{definition}\label{def:representation-algebra}
The \textit{\(N\)-th representation algebra} \(V_N\) of \(V\) is the commutative unital \(\mathbb C\)-algebra with generating set \(\{v_{ij}\mid v\in V,\ 1\leq i,j\leq N\}\) and the following relations for \(v,w\in V\), \(c,c'\in\mathbb C\) and \(1\leq i,j\leq N\) (see \cite[(2.8)]{BFM25}; cf. \cite[Section~7.1]{VdB08}):
\begin{equation}\label{eq:representation-relations}
1_{ij}=\delta_{ij},
\qquad (cv+c'w)_{ij}=cv_{ij}+c'w_{ij},
\qquad (vw)_{ij}=\sum_{k=1}^N v_{ik}w_{kj}.
\end{equation}
\end{definition}

For a \(\mathbb C\)-vector space \(W\), denote by \(\operatorname{Mat}_{N\times N}(W)\) the space of \(N\times N\) matrices with entries in \(W\). If \(W\) is a unital associative \(\mathbb C\)-algebra, \(\operatorname{Mat}_{N\times N}(W)\) is the corresponding matrix algebra. The \textit{universal \(N\)-dimensional representation} of \(V\) is the unital algebra homomorphism
\[
\begin{aligned}
V&\longrightarrow \operatorname{Mat}_{N\times N}(V_N),\\
v&\longmapsto(v_{ij})_{1\leq i,j\leq N}.
\end{aligned}
\]
Write \(\mathrm{Alg}_{\mathbb C}\) and \(\mathrm{CAlg}_{\mathbb C}\) for the categories of unital associative and unital commutative \(\mathbb C\)-algebras, respectively. By the defining relations \eqref{eq:representation-relations} of \(V_N\), there is a natural bijection for \(R\in\mathrm{CAlg}_{\mathbb C}\) (cf. \cite[(2.15)]{BKR13})
\begin{equation}\label{eq:representation-universal-property}
\begin{aligned}
\operatorname{Hom}_{\mathrm{CAlg}_{\mathbb C}}(V_N,R)&\xrightarrow{\sim}\operatorname{Hom}_{\mathrm{Alg}_{\mathbb C}}(V,\operatorname{Mat}_{N\times N}(R)),\\
f&\longmapsto\bigl(v\longmapsto(f(v_{ij}))_{1\leq i,j\leq N}\bigr).
\end{aligned}
\end{equation}
Its inverse sends \(g:V\to \operatorname{Mat}_{N\times N}(R)\) to the unique algebra homomorphism \(V_N\to R\), \(v_{ij}\mapsto g(v)_{ij}\).

Write \(\operatorname{Rep}_N(V)\coloneqq \operatorname{Spec}(V_N)\) for the \textit{representation scheme}.

By the defining relations \eqref{eq:representation-relations} of the representation algebras, every homomorphism \(f:V\to W\) in \(\mathrm{Alg}_{\mathbb C}\) induces a homomorphism \(V_N\to W_N\) in \(\mathrm{CAlg}_{\mathbb C}\), \(v_{ij}\mapsto(f(v))_{ij}\).

Let \(M\) be a \(V_N\)-module and regard \(\operatorname{Mat}_{N\times N}(M)\) as a \(V\)-bimodule via the universal representation. Applying the universal property \eqref{eq:representation-universal-property} of \(V_N\) to the square-zero extension \(V_N\oplus M\) and taking lifts of the identity on \(V_N\) and of the universal representation on \(V\), respectively, gives a natural isomorphism
\begin{equation}\label{eq:representation-derivations}
\begin{aligned}
\operatorname{Der}_{\mathbb C}(V_N,M)&\xrightarrow{\ \sim\ }
\operatorname{Der}_{\mathbb C}\!\left(V,\operatorname{Mat}_{N\times N}(M)\right),\\
\delta&\longmapsto
\bigl[v\longmapsto(\delta(v_{ij}))_{1\leq i,j\leq N}\bigr].
\end{aligned}
\end{equation}

A \textit{commutative differential-difference algebra} is an associative differential-difference algebra whose multiplication is commutative.

\begin{proposition}\label{prop:representation-actions}
Let \(V\) be an \textup{associative differential-difference algebra}. Then \(V_N\) has a unique structure of \textup{commutative differential-difference algebra} with derivations and automorphisms determined by
\begin{equation}\label{eq:representation-actions}
\partial_a(v_{ij})=(\partial_av)_{ij},\qquad
S_b(v_{ij})=(S_bv)_{ij}
\end{equation}
for \(v\in V\), \(1\leq i,j\leq N\), \(1\leq a\leq d\) and \(1\leq b\leq r\).

For a commutative differential-difference algebra \(R\), equip \(\operatorname{Mat}_{N\times N}(R)\) with the entrywise derivations and automorphisms. Then the natural bijection \eqref{eq:representation-universal-property} restricts to a bijection between the differential-difference algebra homomorphisms \(V_N\to R\) and \(V\to \operatorname{Mat}_{N\times N}(R)\).
\end{proposition}

\begin{proof}
For \(M=V_N\), the isomorphism \eqref{eq:representation-derivations} identifies \(v\mapsto((\partial_a v)_{ij})_{i,j}\) with the unique derivation of \(V_N\) satisfying the first equality in \eqref{eq:representation-actions}. By functoriality of \(V\mapsto V_N\), \(S_b\) and \(S_b^{-1}\) induce mutually inverse automorphisms \(v_{ij}\mapsto(S_b^{\pm1}v)_{ij}\). By the formulas \eqref{eq:representation-actions} for the actions of \(\partial_a,S_b\), the relations \eqref{eq:differential-difference-commutation} hold on the generators \(v_{ij}\), hence on \(V_N\).

Under the natural bijection \eqref{eq:representation-universal-property}, \(f\colon V_N\to R\) corresponds to \(g\colon V\to \operatorname{Mat}_{N\times N}(R)\) with \(g(v)_{ij}=f(v_{ij})\). By \eqref{eq:representation-actions}, \(g\partial_a=\partial_ag\) and \(gS_b=S_bg\) if and only if \(f\partial_a=\partial_af\) and \(fS_b=S_bf\).
\end{proof}

\subsection{\texorpdfstring{Induced \(n\)-\((\boldsymbol{\lambda},\boldsymbol{z})\)-brackets}{Induced n-(lambda,z)-brackets}}\label{sec:induced-higher-brackets}

Let \(A\) be a commutative differential-difference algebra. For \(n\geq1\), extend the multiplication map \(m_n:A^{\otimes n}\to A\) \(\mathbb C[\boldsymbol{\lambda}_i,\boldsymbol{z}_i^{\pm1}]_{1\leq i<n}\)-linearly. For \(p\in A^{\otimes n}\), by commutativity of \(A\) and \eqref{eq:tensor-actions},
\[
m_n(p^\sigma)=m_n(p),\qquad
m_n(\partial_a p)=\partial_a m_n(p),\qquad
m_n(S_b p)=S_b m_n(p).
\]
By these identities and \eqref{eq:higher-cyclic-rotation}, \(\mathsf{J}_n\) preserves \(\ker m_n\). Since \(m_n\) is surjective, \(\mathsf{J}_n\) induces a \(\mathbb C\)-linear endomorphism \(\mathsf{j}_n\) of \(A[\boldsymbol{\lambda}_i,\boldsymbol{z}_i^{\pm1}]_{1\leq i<n}\) with \(\mathsf{j}_nm_n=m_n\mathsf{J}_n\). For \(k\geq0\), \(c\in A\), and \(f\in\mathbb C[\boldsymbol{\lambda}_i,\boldsymbol{z}_i^{\pm1}]_{1\leq i<n}\), applying \(m_n\) to the formula \eqref{eq:higher-cyclic-rotation} for \(\mathsf J_n^k\) gives
\[
\mathsf{j}_n^{\,k}\!\left(
 f\bigl((\boldsymbol{\lambda}_i,\boldsymbol{z}_i)_{1\leq i<n}\bigr)c
\right)
=
 f\bigl((\boldsymbol{\lambda}_{i+k},\boldsymbol{z}_{i+k})_{1\leq i<n}\bigr)c,
\]
where \(i+k\) is read modulo \(n\) in \(\{1,\ldots,n\}\). Here \(\lambda_{n,a}=-\sum_{j=1}^{n-1}\lambda_{j,a}-\partial_a\) and \(z_{n,b}=(\prod_{j=1}^{n-1}z_{j,b})^{-1}S_b^{-1}\) act on \(c\) as in \eqref{eq:higher-parameter-elimination}. In particular, \(\mathsf{j}_n^{\,n}=\operatorname{id}\).

For \(q\in A[\boldsymbol{\lambda}_1,\boldsymbol{z}_1^{\pm1}]\), the following identity will be used in the proof of Proposition~\ref{prop:induced-bracket}\textup{(iii)}:
\begin{equation}\label{eq:scalar-j3-j2-substitution}
\mathsf{j}_3^2\bigl(\mathsf{j}_2(q)\bigr)
=\left.q\right|_{\substack{\boldsymbol{\lambda}_1\mapsto\boldsymbol{\lambda}_1+\boldsymbol{\lambda}_2\\
                            \boldsymbol{z}_1\mapsto\boldsymbol{z}_1\boldsymbol{z}_2}}.
\end{equation}
Indeed, for \(c\in A\), \(\boldsymbol{\alpha}\in\mathbb Z_{\geq0}^d\), and \(\boldsymbol{\nu}\in\mathbb Z^r\),
\begin{leftdisplay}%
\[
\begin{aligned}
&\mathsf{j}_3^2\!\bigl(\mathsf{j}_2(\boldsymbol{\lambda}_1^{\boldsymbol{\alpha}}\boldsymbol{z}_1^{\boldsymbol{\nu}}c)\bigr)=\mathsf{j}_3^2\!\bigl(\boldsymbol{z}_1^{-\boldsymbol{\nu}}(-\boldsymbol{\lambda}_1-\boldsymbol{\partial})^{\boldsymbol{\alpha}}\boldsymbol{S}^{-\boldsymbol{\nu}}c\bigr)\\
&=\boldsymbol{z}_3^{-\boldsymbol{\nu}}(-\boldsymbol{\lambda}_3-\boldsymbol{\partial})^{\boldsymbol{\alpha}}\boldsymbol{S}^{-\boldsymbol{\nu}}c=(\boldsymbol{\lambda}_1+\boldsymbol{\lambda}_2)^{\boldsymbol{\alpha}}(\boldsymbol{z}_1\boldsymbol{z}_2)^{\boldsymbol{\nu}}c,
\end{aligned}
\]
\end{leftdisplay}
where the last equality follows from the definition of \(\boldsymbol{\lambda}_3,\boldsymbol{z}_3\) in \eqref{eq:higher-parameter-elimination}.

\begin{definition}\label{def:commutative-higher-brackets}
Let \(A\) be a commutative differential-difference algebra and \(n\geq1\). An \textit{\(n\)-\((\boldsymbol{\lambda},\boldsymbol{z})\)-bracket} on \(A\) is a \(\mathbb C\)-linear map
\[
b_n\colon A^{\otimes n}\longrightarrow
A[\boldsymbol{\lambda}_i,\boldsymbol{z}_i^{\pm1}]_{1\leq i<n}
\]
satisfying the following conditions.

\noindent(i) \textit{Sesquilinearity.} The identities \eqref{eq:higher-sesquilinearity} hold for \(b_n\), with the operators \(\lambda_{n,a},z_{n,b}\) on \(A\) defined in \eqref{eq:higher-parameter-elimination}.

\noindent(ii) \textit{Leibniz rules.} For \(1\leq s\leq n\) and fixed \(x_t\in A\) with \(t\ne s\), the map
\begin{equation}\label{eq:scalar-higher-leibniz-derivation}
u\longmapsto
\mathsf{j}_n^{\,n-s}\bigl(b_n(x_1,\ldots,x_{s-1},u,x_{s+1},\ldots,x_n)\bigr)
\end{equation}
is a derivation.

An \(n\)-\((\boldsymbol{\lambda},\boldsymbol{z})\)-bracket \(b_n\) on \(A\) is \textit{cyclically skew-symmetric} if, for all \(x_1,\ldots,x_n\in A\),
\begin{subequations}
\begin{equation}\label{eq:scalar-higher-cyclic-skewsymmetry}
b_n(x_1,\ldots,x_n)
=(-1)^{n-1}\mathsf{j}_n\bigl(b_n(x_2,\ldots,x_n,x_1)\bigr).
\end{equation}
It is \textit{skewsymmetric} if, for all \(x_1,\ldots,x_n\in A\) and \(\pi\in S_n\),
\begin{equation}\label{eq:scalar-higher-skewsymmetry}
b_n(x_1,\ldots,x_n)
=\operatorname{sgn}(\pi)\,
\left.b_n(x_{\pi(1)},\ldots,x_{\pi(n)})\right|_{
(\boldsymbol{\lambda}_s,\boldsymbol{z}_s)\mapsto
(\boldsymbol{\lambda}_{\pi(s)},\boldsymbol{z}_{\pi(s)})},
\end{equation}
\end{subequations}
where the substitutions are simultaneous for \(1\leq s<n\), with \(\boldsymbol{\lambda}_n,\boldsymbol{z}_n\) acting on the coefficients by \eqref{eq:higher-parameter-elimination}.
\end{definition}

\begin{lemma}\label{lem:commutative-slot-actions}
Let \(A\) be a commutative differential-difference algebra, let \(n\geq 1\), and set
\(
R\coloneqq A[\boldsymbol{\lambda}_t,\boldsymbol{z}_t^{\pm1}]_{1\leq t<n}.
\)
For each \(1\leq s\leq n\), the rule
\begin{subequations}
\begin{equation}\label{eq:commutative-slot-action}
c\cdot_s q\coloneqq\mathsf{j}_n^{\,s}\!\left(c\,\mathsf{j}_n^{\,n-s}(q)\right),
\qquad c\in A,\quad q\in R,
\end{equation}
defines an \(A\)-module structure on \(R\). Write \(R_s\) for \(R\) with this action.
For \(s\ne t\) and \(c\in A\), the map \(q\mapsto c\cdot_s q\) is an \(A\)-linear endomorphism of \(R_t\), i.e., for all \(c'\in A\) and \(q\in R\),
\begin{equation}\label{eq:commutative-slot-actions-commute}
c\cdot_s(c'\cdot_t q)=c'\cdot_t(c\cdot_s q).
\end{equation}
\end{subequations}
\end{lemma}

\begin{proof}
Fix \(1\leq s\leq n\), \(c,c'\in A\), and \(q\in R\).
Since \(\mathsf{j}_n^{\,n}=\operatorname{id}_R\), the \(A\)-module axioms for \(\cdot_s\) follow by direct substitution.

By linearity, it suffices to take \(q=(\prod_{i=1}^{n-1}f_i(\boldsymbol\lambda_i,\boldsymbol z_i))x\), where \(f_1,\ldots,f_{n-1}\in\mathbb C[\boldsymbol\lambda,\boldsymbol z^{\pm1}]\) and \(x\in A\). By \eqref{eq:higher-parameter-elimination}, \(c\lambda_{n,a}x=\lambda_{n,a}(cx)+(\partial_ac)x\) and \(cz_{n,b}^{\varepsilon}x=z_{n,b}^{\varepsilon}((S_b^{\varepsilon}c)x)\) for \(\varepsilon\in\{1,-1\}\). Applying these identities in \eqref{eq:commutative-slot-action} and the formula for \(\mathsf j_n^k\), we obtain, for \(s<n\),
\[
c\cdot_s q=\left(\prod_{\substack{1\leq i<n\\i\ne s}}f_i(\boldsymbol\lambda_i,\boldsymbol z_i)\right)\bigl(f_s(\boldsymbol\lambda_s+\boldsymbol\partial,\boldsymbol z_s\boldsymbol S)c\bigr)x.
\]
Hence, for \(1\leq s,t<n\) with \(s\ne t\),
\[
\begin{aligned}
c\cdot_s(c'\cdot_t q)&=\left(\prod_{\substack{1\leq i<n\\i\ne s,t}}f_i(\boldsymbol\lambda_i,\boldsymbol z_i)\right)x\bigl(f_s(\boldsymbol\lambda_s+\boldsymbol\partial,\boldsymbol z_s\boldsymbol S)c\bigr)\bigl(f_t(\boldsymbol\lambda_t+\boldsymbol\partial,\boldsymbol z_t\boldsymbol S)c'\bigr)\\
&=c'\cdot_t(c\cdot_s q).
\end{aligned}
\]
Since \(c\cdot_n q=cq\), the first identity also gives \eqref{eq:commutative-slot-actions-commute} when \(s=n\) or \(t=n\).
\end{proof}

Let \(V\) be a unital associative \(\mathbb C\)-algebra and \(N\geq1\). For \(n\geq1\) and \(1\leq i_s,j_s\leq N\), \(1\leq s\leq n\), define the \(\mathbb C\)-linear map
\begin{equation}\label{eq:tensor-representation-coordinates}
V^{\otimes n}\longrightarrow V_N,\qquad p\longmapsto p_{i_1j_1,\ldots,i_nj_n}\coloneqq \prod_{s=1}^n(p_{(s)})_{i_sj_s},
\end{equation}
where \(p=p_{(1)}\otimes\cdots\otimes p_{(n)}\) in Sweedler notation (cf. \cite[before Lemma~5.2]{FV23} for \(n=2,3\)).
For \(p,q\in V^{\otimes n}\), expanding the coordinates of \(pq\) in \eqref{eq:tensor-representation-coordinates} by the multiplication relation \eqref{eq:representation-relations} gives
\begin{equation}\label{eq:tensor-coordinate-product}
(pq)_{i_1j_1,\ldots,i_nj_n}
=\sum_{k_1,\ldots,k_n=1}^{N}
p_{i_1k_1,\ldots,i_nk_n}\,q_{k_1j_1,\ldots,k_nj_n}.
\end{equation}
For the cyclic pairing of matrix indices in \eqref{eq:induced-higher-bracket-on-generators}, see \cite[proof of Theorem~4.56]{Yeung22a}.

The \(\mathbb C\)-linear maps \eqref{eq:tensor-representation-coordinates} extend to \(\mathbb C[\boldsymbol{\lambda}_s,\boldsymbol{z}_s^{\pm1}]_{1\leq s<n}\)-linear maps
\[
(-)_{i_1j_1,\ldots,i_nj_n}\colon
V^{\otimes n}[\boldsymbol{\lambda}_s,\boldsymbol{z}_s^{\pm1}]_{1\leq s<n}
\longrightarrow
V_N[\boldsymbol{\lambda}_s,\boldsymbol{z}_s^{\pm1}]_{1\leq s<n}.
\]
If \(V\) is an associative differential-difference algebra, these maps commute with each \(\partial_a\) and each \(S_b\) by the actions of \(\partial_a,S_b\) on tensor products in \eqref{eq:tensor-actions} and on the matrix entries \(v_{ij}\) in \eqref{eq:representation-actions}.
For \(t\in V^{\otimes n}\) and each integer \(k\geq0\), reindexing the product in \eqref{eq:tensor-representation-coordinates} gives \((t^{\sigma^k})_{i_1j_1,\ldots,i_nj_n}=t_{i_{1+k}j_{1+k},\ldots,i_{n+k}j_{n+k}}\),
 with  indices read modulo \(n\).
For \(p\in V^{\otimes n}[\boldsymbol{\lambda}_i,\boldsymbol{z}_i^{\pm1}]_{1\leq i<n}\) as in \eqref{eq:higher-coefficient-space}, applying the \(\mathbb C\)-linear map \((-)_{i_1j_1,\ldots,i_nj_n}\) of \eqref{eq:tensor-representation-coordinates} to \eqref{eq:higher-cyclic-rotation} and using the formula for \(\mathsf{j}_n^k\) gives
\begin{equation}\label{eq:J-representation-coordinates}
\bigl(\mathsf{J}_n^{\,k}p\bigr)_{i_1j_1,\ldots,i_nj_n}
=\mathsf{j}_n^{\,k}\!\left(p_{i_{1+k}j_{1+k},\ldots,i_{n+k}j_{n+k}}\right),
\end{equation}
where  \(\mathsf{j}_n\) is taken with \(A=V_N\).

\begin{proposition}\label{prop:induced-higher-brackets}
Let \(n,N\geq1\), and let \(B_n\) be an \(n\)-fold \((\boldsymbol{\lambda},\boldsymbol{z})\)-bracket on an associative differential-difference algebra \(V\).

(i) There is a unique \(n\)-\((\boldsymbol{\lambda},\boldsymbol{z})\)-bracket \(B_{n,N}\) on \(V_N\) satisfying, for \(v_1,\ldots,v_n\in V\) and \(1\leq i_s,j_s\leq N\), \(1\leq s\leq n\),
\begin{equation}\label{eq:induced-higher-bracket-on-generators}
B_{n,N}\bigl((v_1)_{i_1j_1},\ldots,(v_n)_{i_nj_n}\bigr)
=B_n(v_1,\ldots,v_n)_{\,i_nj_1,\,i_1j_2,\,\ldots,\,i_{n-1}j_n}.
\end{equation}
If \(B_n\) is cyclically skew-symmetric, then so is \(B_{n,N}\).

(ii) Suppose that \(B_n\) is cyclically skew-symmetric. For \(x_1,\ldots,x_n\in V_N\), set
\begin{leftdisplay}%
\begin{equation}\label{eq:higher-trace-map}
\begin{aligned}
&\operatorname{tr}_N(B_n)(x_1,\ldots,x_n)\\
&\quad\coloneqq
\sum_{\tau\in S_{n-1}}\operatorname{sgn}(\tau)\,
\left.B_{n,N}(x_{\tau(1)},\ldots,x_{\tau(n-1)},x_n)
\right|_{(\boldsymbol{\lambda}_s,\boldsymbol{z}_s)\mapsto
         (\boldsymbol{\lambda}_{\tau(s)},\boldsymbol{z}_{\tau(s)})}.
\end{aligned}
\end{equation}
\end{leftdisplay}
Then \(\operatorname{tr}_N(B_n)\) is a skewsymmetric \(n\)-\((\boldsymbol{\lambda},\boldsymbol{z})\)-bracket on \(V_N\) in the sense of \eqref{eq:scalar-higher-skewsymmetry}.
\end{proposition}

For the trace map in the case \((d,r)=(1,0)\), see \cite[Theorem~13.3, (13.6)]{FV25}.

\begin{proof}[Proof of \textup{(i)}]
\renewcommand{\qedsymbol}{}
Define \(B_{n,N}\) on generators by the formula in \textup{(i)}, and take \(A=V_N\) in Lemma~\ref{lem:commutative-slot-actions}.
Fix \(1\leq s\leq n\), and for each \(t\ne s\), fix \(v_t\in V\) and \(1\leq i_t,j_t\leq N\). For \(w\in V\) and \(1\leq i_s,j_s\leq N\), the relation \eqref{eq:J-representation-coordinates} gives, with position indices read modulo \(n\),
\[
\mathsf{j}_n^{\,n-s}\!\left(
 B_n(\ldots,w,\ldots)_{\,i_nj_1,\ldots,i_{n-1}j_n}
\right)
=
\bigl(\mathsf{J}_n^{\,n-s}B_n(\ldots,w,\ldots)\bigr)_{
  \,i_sj_{s+1},\ldots,i_{s-1}j_s}.
\]
By the derivation property \eqref{eq:higher-leibniz-derivation} in argument \(s\) and the multiplication formula \eqref{eq:tensor-coordinate-product} for the tensor coordinates, the map
\[
\begin{aligned}
V&\longrightarrow \operatorname{Mat}_{N\times N}(R),\\
w&\longmapsto
\left(
\bigl(\mathsf{J}_n^{\,n-s}B_n(\ldots,w,\ldots)\bigr)_{
  \,i_sj_{s+1},\ldots,i_{s-1}j_s}
\right)_{1\leq i_s,j_s\leq N}
\end{aligned}
\]
is a derivation. For \(c\in V_N\) and \(q\in R_s\), \eqref{eq:commutative-slot-action} gives
\(\mathsf{j}_n^{\,n-s}(c\cdot_s q)=c\,\mathsf{j}_n^{\,n-s}(q)\), so \(\mathsf{j}_n^{\,n-s}\colon R_s\to R\) is a \(V_N\)-module isomorphism.
Applying its inverse to each \((i_s,j_s)\)-entry gives the derivation \(V\to \operatorname{Mat}_{N\times N}(R_s)\) prescribed by \textup{(i)}.
Under the isomorphism \eqref{eq:representation-derivations} of derivation spaces, it corresponds to a unique derivation \(V_N\to R_s\) in argument \(s\).

Apply the isomorphism \eqref{eq:representation-derivations} of derivation spaces successively in the remaining arguments \(t\) with \(M=R_t\). By \eqref{eq:commutative-slot-actions-commute}, for \(s\ne t\) and \(c\in V_N\), the map \(c\cdot_s(-)\colon R_t\to R_t\) is \(V_N\)-linear. Hence both sides of the Leibniz rule in a previously extended argument \(s\) are derivations in argument \(t\) and agree on the generators of \(V_N\). This gives the unique \(\mathbb C\)-linear map \(B_{n,N}\colon V_N^{\otimes n}\to R\) satisfying the formula in \textup{(i)} and the Leibniz rule in each argument.

Fix \(1\leq s\leq n\) and generators of \(V_N\) in the other arguments. For \(v\in V\), \(1\leq i,j\leq N\), \(1\leq a\leq d\), and \(1\leq b\leq r\), by the actions of \(\partial_a,S_b\) on matrix entries in \eqref{eq:representation-actions} and the sesquilinearity identities \eqref{eq:higher-sesquilinearity} for \(B_n\),
\[
\begin{aligned}
B_{n,N}(\ldots,\partial_a(v_{ij}),\ldots)
&=B_{n,N}(\ldots,(\partial_a v)_{ij},\ldots)
=-\lambda_{s,a}B_{n,N}(\ldots,v_{ij},\ldots),\\
B_{n,N}(\ldots,S_b(v_{ij}),\ldots)
&=B_{n,N}(\ldots,(S_bv)_{ij},\ldots)
=z_{s,b}^{-1}B_{n,N}(\ldots,v_{ij},\ldots).
\end{aligned}
\]
The Leibniz rules for \(B_{n,N}\) extend these identities to products of generators in each argument, using the definition of \(\lambda_{n,a},z_{n,b}\) in \eqref{eq:higher-parameter-elimination}, the Leibniz rule for \(\partial_a\), and the multiplicativity of \(S_b\). By multilinearity, \(B_{n,N}\) satisfies the sesquilinearity identities \eqref{eq:higher-sesquilinearity} on \(V_N^{\otimes n}\).

If \(B_n\) is cyclically skew-symmetric, then cyclic skewsymmetry of \(B_{n,N}\) follows on generators from \eqref{eq:J-representation-coordinates} with \(k=1\) and on \(V_N^{\otimes n}\) from uniqueness of the extension.
\end{proof}

\begin{proof}[Proof of \textup{(ii)}]
For \(x_1,\ldots,x_n\in V_N\), \(\pi\in S_n\), and a \(\mathbb C\)-linear map \(b\colon V_N^{\otimes n}\to V_N[\boldsymbol{\lambda}_s,\boldsymbol{z}_s^{\pm1}]_{1\leq s<n}\), write
\[
(\pi\cdot b)(x_1,\ldots,x_n)
\coloneqq \left.b(x_{\pi(1)},\ldots,x_{\pi(n)})\right|_{(\boldsymbol{\lambda}_s,\boldsymbol{z}_s)\mapsto(\boldsymbol{\lambda}_{\pi(s)},\boldsymbol{z}_{\pi(s)})},
\]
with \(\boldsymbol{\lambda}_n,\boldsymbol{z}_n\) as in \eqref{eq:higher-parameter-elimination}. The substitutions compose as \(\pi\cdot(\rho\cdot b)=(\pi\rho)\cdot b\) for \(\pi,\rho\in S_n\).

Let \(\gamma=(1\,2\,\cdots\,n)\). By the definition of \(\mathsf{j}_n\) and the cyclic skewsymmetry identity \eqref{eq:scalar-higher-cyclic-skewsymmetry} for \(B_{n,N}\) from \textup{(i)},
\[
(\gamma\cdot B_{n,N})(x_1,\ldots,x_n)
=\mathsf{j}_n\!\left(B_{n,N}(x_2,\ldots,x_n,x_1)\right)
=(-1)^{n-1}B_{n,N}(x_1,\ldots,x_n).
\]
Each left coset of \(\langle\gamma\rangle\) contains a unique permutation fixing \(n\), so \(S_n=\bigsqcup_{\tau\in S_{n-1}}\tau\langle\gamma\rangle\). Hence
\begin{leftdisplay}%
\[
\begin{aligned}
\sum_{\pi\in S_n}\operatorname{sgn}(\pi)\,\pi\cdot B_{n,N}
&=\sum_{\tau\in S_{n-1}}\operatorname{sgn}(\tau)\,\tau\cdot
  \left(\sum_{k=0}^{n-1}(-1)^{k(n-1)}\gamma^k\cdot B_{n,N}\right)\\
&=n\sum_{\tau\in S_{n-1}}\operatorname{sgn}(\tau)\,\tau\cdot B_{n,N}
=n\,\operatorname{tr}_N(B_n)
\end{aligned}
\]
\end{leftdisplay}
by \eqref{eq:higher-trace-map}. For every \(\sigma\in S_n\), by reindexing the sum,
\begin{equation}\label{eq:higher-trace-skewsymmetry}
\sigma\cdot\operatorname{tr}_N(B_n)
=\frac1n\sum_{\pi\in S_n}\operatorname{sgn}(\pi)\,(\sigma\pi)\cdot B_{n,N}
=\operatorname{sgn}(\sigma)\operatorname{tr}_N(B_n).
\end{equation}

Each \(\tau\in S_{n-1}\) permutes the first \(n-1\) arguments together with their parameter pairs and fixes \(\boldsymbol{\lambda}_n,\boldsymbol{z}_n\) by \eqref{eq:higher-parameter-elimination}. Thus each summand in \eqref{eq:higher-trace-map} satisfies sesquilinearity \eqref{eq:higher-sesquilinearity} and the Leibniz rule in its last argument. For \(1\leq s<n\), \eqref{eq:higher-trace-skewsymmetry} with \(\sigma=\gamma^s\) gives
\[
\mathsf{j}_n^{\,n-s}\!\left(\operatorname{tr}_N(B_n)(x_1,\ldots,x_n)\right)
=(-1)^{s(n-1)}\operatorname{tr}_N(B_n)(x_{s+1},\ldots,x_n,x_1,\ldots,x_s).
\]
Since the right-hand side is a derivation in \(x_s\), so is the map \eqref{eq:scalar-higher-leibniz-derivation} for \(\operatorname{tr}_N(B_n)\).
\end{proof}

\subsection{Induced additive-multiplicative PVAs}\label{sec:induced-pva}

Let \(A\) be a commutative differ\-ential-difference algebra. For \(n=2\), write \(\mathsf{j}\coloneqq\mathsf{j}_2\) and \((\boldsymbol{\lambda},\boldsymbol{z})\coloneqq(\boldsymbol{\lambda}_1,\boldsymbol{z}_1)\).
The operator \(\mathsf{j}\) commutes with each \(\partial_a\) and \(S_b\). For \(q\in A[\boldsymbol{\lambda},\boldsymbol{z}^{\pm1}]\), \(1\leq a\leq d\), \(1\leq b\leq r\), and \(\varepsilon=\pm1\),
\begin{equation}\label{eq:scalar-J-identities}
\mathsf{j}(\lambda_a q)=(-\lambda_a-\partial_a)\mathsf{j}(q),
\qquad \mathsf{j}(z_b^\varepsilon q)=z_b^{-\varepsilon}S_b^{-\varepsilon}\mathsf{j}(q).
\end{equation}
Write \(q=\sum_{\boldsymbol{\alpha},\boldsymbol{\nu}}\boldsymbol{\lambda}^{\boldsymbol{\alpha}}\boldsymbol{z}^{\boldsymbol{\nu}}q_{\boldsymbol{\alpha},\boldsymbol{\nu}}\), with \(q_{\boldsymbol{\alpha},\boldsymbol{\nu}}\in A\). For \(c\in A\), by applying \(m_2\) to \eqref{eq:J-conversion} with \(p_{\boldsymbol{\alpha},\boldsymbol{\nu}}=q_{\boldsymbol{\alpha},\boldsymbol{\nu}}\otimes1\), \(a_1=c\) and \(a_2=1\), we have
\begin{equation}\label{eq:scalar-J-conversion}
\mathsf{j}\bigl(c\,\mathsf{j}(q)\bigr)
=\sum_{\boldsymbol{\alpha},\boldsymbol{\nu}}\boldsymbol{z}^{\boldsymbol{\nu}}
  q_{\boldsymbol{\alpha},\boldsymbol{\nu}}(\boldsymbol{\lambda}+\boldsymbol{\partial})^{\boldsymbol{\alpha}}
  \boldsymbol{S}^{\boldsymbol{\nu}}c.
\end{equation}
In particular, for fixed \(c\in A\), the map \(q\mapsto\mathsf{j}(c\,\mathsf{j}(q))\) is \(A\)-linear.

We call a \(2\)-\((\boldsymbol{\lambda},\boldsymbol{z})\)-bracket \(b_2\) on \(A\) a \textit{\((\boldsymbol{\lambda},\boldsymbol{z})\)-bracket} and write \(b_2(f,g)=\{f\,{}_{\boldsymbol{\lambda},\boldsymbol{z}}g\}\) for \(f,g\in A\). For \(f,g,h\in A\), \(1\leq a\leq d\), and \(1\leq b\leq r\), sesquilinearity takes the form
\begin{equation}\label{eq:scalar-sesquilinearity}
\begin{alignedat}{2}
\{\partial_af\,{}_{\boldsymbol{\lambda},\boldsymbol{z}}g\}
&=-\lambda_a\{f\,{}_{\boldsymbol{\lambda},\boldsymbol{z}}g\},
&\quad \{f\,{}_{\boldsymbol{\lambda},\boldsymbol{z}}\partial_ag\}
&=(\lambda_a+\partial_a)\{f\,{}_{\boldsymbol{\lambda},\boldsymbol{z}}g\},\\
\{S_bf\,{}_{\boldsymbol{\lambda},\boldsymbol{z}}g\}
&=z_b^{-1}\{f\,{}_{\boldsymbol{\lambda},\boldsymbol{z}}g\},
&\quad \{f\,{}_{\boldsymbol{\lambda},\boldsymbol{z}}S_bg\}
&=z_bS_b\{f\,{}_{\boldsymbol{\lambda},\boldsymbol{z}}g\}.
\end{alignedat}
\end{equation}
The left and right Leibniz rules become
\begin{equation}\label{eq:scalar-leibniz}
\begin{gathered}
\{f\,{}_{\boldsymbol{\lambda},\boldsymbol{z}}gh\}
=\{f\,{}_{\boldsymbol{\lambda},\boldsymbol{z}}g\}h+g\{f\,{}_{\boldsymbol{\lambda},\boldsymbol{z}}h\},\\
 \{fg\,{}_{\boldsymbol{\lambda},\boldsymbol{z}}h\}
=\mathsf{j}\bigl(\mathsf{j}(\{f\,{}_{\boldsymbol{\lambda},\boldsymbol{z}}h\})g
+f\mathsf{j}(\{g\,{}_{\boldsymbol{\lambda},\boldsymbol{z}}h\})\bigr).
\end{gathered}
\end{equation}
Cyclic skewsymmetry and skewsymmetry both reduce to \(\{f\,{}_{\boldsymbol{\lambda},\boldsymbol{z}}g\}=-\mathsf{j}\bigl(\{g\,{}_{\boldsymbol{\lambda},\boldsymbol{z}}f\}\bigr)\) for all \(f,g\in A\).
For \((d,r)=(1,0)\), see \cite[(0.1)--(0.5)]{DSKV15}. For \((d,r)=(0,1)\), see \cite[Definition~2.2]{FV23}.

Define the \textit{Jacobiator} of the \((\boldsymbol{\lambda},\boldsymbol{z})\)-bracket to be the \(\mathbb C\)-linear map
\[
\{-\,{}_{\boldsymbol{\lambda}_1,\boldsymbol{z}_1}-\,{}_{\boldsymbol{\lambda}_2,\boldsymbol{z}_2}-\}\colon
A^{\otimes3}\longrightarrow
A[\boldsymbol{\lambda}_1,\boldsymbol{\lambda}_2,\boldsymbol{z}_1^{\pm1},\boldsymbol{z}_2^{\pm1}]
\]
given, for \(f,g,h\in A\), by
\begin{leftdisplay}%
\begin{equation}\label{eq:scalar-jacobiator}
\begin{aligned}
\{f\,{}_{\boldsymbol{\lambda}_1,\boldsymbol{z}_1}g\,{}_{\boldsymbol{\lambda}_2,\boldsymbol{z}_2}h\}
\coloneqq{}&
\bigl\{f\,{}_{\boldsymbol{\lambda}_1,\boldsymbol{z}_1}\{g\,{}_{\boldsymbol{\lambda}_2,\boldsymbol{z}_2}h\}\bigr\}
-\bigl\{g\,{}_{\boldsymbol{\lambda}_2,\boldsymbol{z}_2}\{f\,{}_{\boldsymbol{\lambda}_1,\boldsymbol{z}_1}h\}\bigr\}\\
&-\left.\bigl\{\{f\,{}_{\boldsymbol{\lambda}_1,\boldsymbol{z}_1}g\}\,{}_{\boldsymbol{\lambda},\boldsymbol{z}}h\bigr\}
\right|_{\substack{\boldsymbol{\lambda}=\boldsymbol{\lambda}_1+\boldsymbol{\lambda}_2\\
                   \boldsymbol{z}=\boldsymbol{z}_1\boldsymbol{z}_2}}.
\end{aligned}
\end{equation}
\end{leftdisplay}
In the first term on the right, the outer bracket is extended by linearity over \(\mathbb C[\boldsymbol{\lambda}_2,\boldsymbol{z}_2^{\pm1}]\), and in the other two terms by linearity over \(\mathbb C[\boldsymbol{\lambda}_1,\boldsymbol{z}_1^{\pm1}]\).

\begin{definition}\label{def:commutative-pva}
An \textit{ad\-di\-tive-mul\-ti\-pli\-ca\-tive Poisson vertex algebra} (additive-multiplicative PVA) is a commutative dif\-fer\-en\-tial-dif\-fer\-ence algebra \(A\) endowed with a skewsymmetric \((\boldsymbol{\lambda},\boldsymbol{z})\)-bracket \(\{-\,{}_{\boldsymbol{\lambda},\boldsymbol{z}}\,-\}\) satisfying the \textit{Jacobi identity}
\[
\{f\,{}_{\boldsymbol{\lambda}_1,\boldsymbol{z}_1}g\,{}_{\boldsymbol{\lambda}_2,\boldsymbol{z}_2}h\}=0
\qquad\text{for all }f,g,h\in A.
\]
For \(r=0\), this defines an \textit{additive Poisson vertex algebra} (additive PVA), with \(\boldsymbol{\lambda}\)-bracket \(\{-\,{}_{\boldsymbol{\lambda}}\,-\}\colon A\otimes A\to A[\boldsymbol{\lambda}]\).
\end{definition}

\begin{numberedremark}\label{rem:poisson-h-pseudoalgebras}
Let \(H=\mathbb C[\boldsymbol{\partial}]\otimes\mathbb C[\mathbb Z^r]\) be the cocommutative Hopf algebra with coproduct \(\Delta(\partial_a)=\partial_a\otimes1+1\otimes\partial_a\) and \(\Delta(S_b)=S_b\otimes S_b\). With the given product and \(H\)-action on \(A\), additive-multiplicative PVA structures on \(A\) correspond bijectively to Poisson \(H\)-pseudoalgebra structures on \(A\) (see \cite[Definition~4.5]{BW25}) under the identification
\[
H^{\otimes2}\otimes_H A\xrightarrow{\sim}A[\boldsymbol{\lambda},\boldsymbol{z}^{\pm1}],
\]
\[
(\boldsymbol{\partial}^{\boldsymbol{\alpha}}\boldsymbol{S}^{\boldsymbol{\nu}}\otimes1)\otimes_H f
\longmapsto(-\boldsymbol{\lambda})^{\boldsymbol{\alpha}}\boldsymbol{z}^{-\boldsymbol{\nu}}f.
\]
For a representative \((h\otimes1)\otimes_H f\), the multiplication by \(c\in A\) in \cite[(4.17)]{BW25} is given by
\[
((h\otimes1)\otimes_H f)c=(h\otimes1)\otimes_H(fc).
\]
Thus (4.16) of \cite{BW25} becomes the Leibniz rule in the second argument.
\end{numberedremark}

\begin{proposition}\label{prop:induced-bracket}
Let \(V\) be an \textup{associative differential-difference algebra} endowed with a \textup{double \((\boldsymbol{\lambda},\boldsymbol{z})\)-bracket} \(\{\!\{-\,{}_{\boldsymbol{\lambda},\boldsymbol{z}}\,-\}\!\}\), and let \(N\geq1\).

(i) There is a unique \textup{\((\boldsymbol{\lambda},\boldsymbol{z})\)-bracket} \(\{-\,{}_{\boldsymbol{\lambda},\boldsymbol{z}}\,-\}\) on \(V_N\) satisfying, for \(v_1,v_2\in V\) and \(1\leq i,j,k,l\leq N\),
\begin{equation}\label{eq:induced-representation-bracket}
\{(v_1)_{ij}\,{}_{\boldsymbol{\lambda},\boldsymbol{z}}(v_2)_{kl}\}
=\{\!\{v_1\,{}_{\boldsymbol{\lambda},\boldsymbol{z}}v_2\}\!\}_{kj,il}.
\end{equation}

(ii) If the \textup{double \((\boldsymbol{\lambda},\boldsymbol{z})\)-bracket} on \(V\) is skewsymmetric, then the induced \textup{\((\boldsymbol{\lambda},\boldsymbol{z})\)-bracket} on \(V_N\) is skewsymmetric (cf. \cite[Proposition~3.20]{DSKV15} and \cite[Theorem~5.1]{FV23}).

(iii) Under the hypothesis of \textup{(ii)}, the trace map \(\operatorname{tr}_N\) in \eqref{eq:higher-trace-map} sends the Jacobiator of \(\{\!\{-\,{}_{\boldsymbol{\lambda},\boldsymbol{z}}\,-\}\!\}\) on \(V\) to the Jacobiator of \(\{-\,{}_{\boldsymbol{\lambda},\boldsymbol{z}}\,-\}\) on triples of generators of \(V_N\). For \(v_1,v_2,v_3\in V\) and \(1\leq i_s,j_s\leq N\), \(1\leq s\leq3\), we have
\begin{leftdisplay}%
\begin{equation}\label{eq:representation-jacobiator}
\begin{aligned}
&\{(v_1)_{i_1j_1}\,{}_{\boldsymbol{\lambda}_1,\boldsymbol{z}_1}(v_2)_{i_2j_2}
  \,{}_{\boldsymbol{\lambda}_2,\boldsymbol{z}_2}(v_3)_{i_3j_3}\}\\
&\quad=\operatorname{tr}_N\!\left(
  \{\!\{-\,{}_{\boldsymbol{\lambda}_1,\boldsymbol{z}_1}-\,{}_{\boldsymbol{\lambda}_2,\boldsymbol{z}_2}-\}\!\}
  \right)\bigl((v_1)_{i_1j_1},(v_2)_{i_2j_2},(v_3)_{i_3j_3}\bigr)\\
&\quad=\{\!\{v_1\,{}_{\boldsymbol{\lambda}_1,\boldsymbol{z}_1}v_2
         \,{}_{\boldsymbol{\lambda}_2,\boldsymbol{z}_2}v_3\}\!\}_{i_3j_1,i_1j_2,i_2j_3}
 -\{\!\{v_2\,{}_{\boldsymbol{\lambda}_2,\boldsymbol{z}_2}v_1
         \,{}_{\boldsymbol{\lambda}_1,\boldsymbol{z}_1}v_3\}\!\}_{i_3j_2,i_2j_1,i_1j_3}.
\end{aligned}
\end{equation}
\end{leftdisplay}
Compare \cite[Proposition~3.21]{DSKV15} and \cite[Lemma~5.2]{FV23}.
\end{proposition}

\begin{proof}
Parts \textup{(i)} and \textup{(ii)} follow from Proposition~\ref{prop:induced-higher-brackets}\textup{(i)} with \(n=2\).

By Lemma~\ref{lem:jacobiator-cyclicity}\textup{(ii)}, the Jacobiator of \(\{\!\{-\,{}_{\boldsymbol{\lambda},\boldsymbol{z}}\,-\}\!\}\) is a cyclically skew-symmetric \(3\)-fold \((\boldsymbol{\lambda},\boldsymbol{z})\)-bracket. The second equality in \eqref{eq:representation-jacobiator} follows by applying \eqref{eq:induced-higher-bracket-on-generators} to the two summands of \eqref{eq:higher-trace-map} for \(n=3\).

Recall from \eqref{eq:tensor-representation-coordinates} that, for \(a,b,c\in V\), \((a\otimes b\otimes c)_{i_1j_1,i_2j_2,i_3j_3}=a_{i_1j_1}b_{i_2j_2}c_{i_3j_3}\).
\begin{subequations}
Expanding the first term of the Jacobiator \eqref{eq:scalar-jacobiator} by the formula \eqref{eq:induced-representation-bracket} for the induced bracket and the left Leibniz rule \eqref{eq:scalar-leibniz}, we obtain, in terms of the \(L\)- and \(R\)-brackets acting on the first and second tensor factors of the second argument, respectively, as in \eqref{eq:second-input-extensions},
\begin{leftdisplay}%
\begin{equation}\label{eq:representation-jacobiator-first-expansion}
\begin{aligned}
&\bigl\{(v_1)_{i_1j_1}\,{}_{\boldsymbol{\lambda}_1,\boldsymbol{z}_1}
\{(v_2)_{i_2j_2}\,{}_{\boldsymbol{\lambda}_2,\boldsymbol{z}_2}(v_3)_{i_3j_3}\}\bigr\}\\
&\quad=\bigl(\{\!\{v_1\,{}_{\boldsymbol{\lambda}_1,\boldsymbol{z}_1}
\{\!\{v_2\,{}_{\boldsymbol{\lambda}_2,\boldsymbol{z}_2}v_3\}\!\}\}\!\}_L\bigr)_{i_3j_1,i_1j_2,i_2j_3}
\\
&\quad+\bigl(\{\!\{v_1\,{}_{\boldsymbol{\lambda}_1,\boldsymbol{z}_1}
\{\!\{v_2\,{}_{\boldsymbol{\lambda}_2,\boldsymbol{z}_2}v_3\}\!\}\}\!\}_R\bigr)_{i_3j_2,i_2j_1,i_1j_3}.
\end{aligned}
\end{equation}
\end{leftdisplay}
Interchanging subscripts \(1\) and \(2\) gives the expansion of the bracket subtracted in the second term of \eqref{eq:scalar-jacobiator}.

For the last term in \eqref{eq:scalar-jacobiator}, by \(\mathbb C[\boldsymbol{\lambda}_1,\boldsymbol{z}_1^{\pm1}]\)-linearity before substitution, it suffices to compute the term obtained by replacing \(\{\!\{v_1\,{}_{\boldsymbol{\lambda}_1,\boldsymbol{z}_1}v_2\}\!\}\) with \(a\otimes b\in V^{\otimes2}\). By the linear maps \(p\mapsto p_{i_1j_1,\ldots,i_nj_n}\) in \eqref{eq:tensor-representation-coordinates} and the formula \eqref{eq:induced-representation-bracket} for the induced bracket, we have
\begin{leftdisplay}%
\begin{equation}\label{eq:representation-jacobiator-third-expansion}
\begin{aligned}
&\left.
 \bigl\{a_{i_2j_1}b_{i_1j_2}\,{}_{\boldsymbol{\lambda},\boldsymbol{z}}(v_3)_{i_3j_3}\bigr\}
 \right|_{\substack{\boldsymbol{\lambda}=\boldsymbol{\lambda}_1+\boldsymbol{\lambda}_2\\
                    \boldsymbol{z}=\boldsymbol{z}_1\boldsymbol{z}_2}}
\\
&=\mathsf{j}_3^2\!\Bigl(
 \mathsf{j}_2\!\bigl(\{a_{i_2j_1}\,{}_{\boldsymbol{\lambda}_1,\boldsymbol{z}_1}(v_3)_{i_3j_3}\}\bigr)b_{i_1j_2}
 +a_{i_2j_1}\mathsf{j}_2\!\bigl(\{b_{i_1j_2}\,{}_{\boldsymbol{\lambda}_1,\boldsymbol{z}_1}(v_3)_{i_3j_3}\}\bigr)
 \Bigr)
\\
&=\Bigl(\mathsf{J}_3^2\!\bigl(
 \mathsf{J}_2(\{\!\{a\,{}_{\boldsymbol{\lambda}_1,\boldsymbol{z}_1}v_3\}\!\})\otimes b\bigr)\Bigr)_{i_3j_1,i_1j_2,i_2j_3}
 +\Bigl(\mathsf{J}_3^2\!\bigl(
 \mathsf{J}_2(\{\!\{b\,{}_{\boldsymbol{\lambda}_1,\boldsymbol{z}_1}v_3\}\!\})\otimes a\bigr)\Bigr)_{i_3j_2,i_2j_1,i_1j_3}
\\
&=\left.
 \Bigl[
 \bigl(\{\!\{a\otimes b\,{}_{\boldsymbol{\lambda},\boldsymbol{z}}v_3\}\!\}_L\bigr)_{i_3j_1,i_1j_2,i_2j_3}
 +\bigl(\{\!\{a\otimes b\,{}_{\boldsymbol{\lambda},\boldsymbol{z}}v_3\}\!\}_R\bigr)_{i_3j_2,i_2j_1,i_1j_3}
 \Bigr]\right|_{\substack{\boldsymbol{\lambda}=\boldsymbol{\lambda}_1+\boldsymbol{\lambda}_2\\
                          \boldsymbol{z}=\boldsymbol{z}_1\boldsymbol{z}_2}}.
\end{aligned}
\end{equation}
\end{leftdisplay}
\end{subequations}
The first equality follows from the identity \eqref{eq:scalar-j3-j2-substitution} for \(\mathsf j_3^2\mathsf j_2\) and the right Leibniz rule \eqref{eq:scalar-leibniz}, since \(\mathsf j_2^2=\operatorname{id}\). The second follows from the formula \eqref{eq:induced-representation-bracket} for the induced bracket, the tensor coordinates \eqref{eq:tensor-representation-coordinates} and the relation \eqref{eq:J-representation-coordinates} between \(\mathsf J_n,\mathsf j_n\) and the cyclic permutation of the coordinate indices, and the last from Lemma~\ref{lem:cyclic-first-input-extensions}.

Apply \eqref{eq:representation-jacobiator-third-expansion} by linearity to \(\{\!\{v_1\,{}_{\boldsymbol{\lambda}_1,\boldsymbol{z}_1}v_2\}\!\}\). For the indices \((i_3j_1,i_1j_2,i_2j_3)\), take the \(L\)-term of \eqref{eq:representation-jacobiator-first-expansion}, subtract the \(R\)-term of \eqref{eq:representation-jacobiator-first-expansion} with \(1\) and \(2\) interchanged, and subtract the \(L\)-term of \eqref{eq:representation-jacobiator-third-expansion}. By the defining formula \eqref{eq:jacobiator} for the Jacobiator of the double bracket on \(V\), this gives \(\{\!\{v_1\,{}_{\boldsymbol{\lambda}_1,\boldsymbol{z}_1}v_2\,{}_{\boldsymbol{\lambda}_2,\boldsymbol{z}_2}v_3\}\!\}_{i_3j_1,i_1j_2,i_2j_3}\).

For the indices \((i_3j_2,i_2j_1,i_1j_3)\), take the \(R\)-term of \eqref{eq:representation-jacobiator-first-expansion}, subtract its \(L\)-term with \(1\) and \(2\) interchanged, and subtract the \(R\)-term of \eqref{eq:representation-jacobiator-third-expansion}. By \eqref{eq:representation-exchanged-insertion} of Lemma~\ref{lem:exchanged-insertion}, this gives
\[
\begin{aligned}
&-\left[
  \left.\text{RHS of \eqref{eq:jacobiator}}\right|_{
    (v_1,\boldsymbol{\lambda}_1,\boldsymbol{z}_1)
    \leftrightarrow
    (v_2,\boldsymbol{\lambda}_2,\boldsymbol{z}_2)}
\right]_{i_3j_2,i_2j_1,i_1j_3}\\
&=-\{\!\{v_2\,{}_{\boldsymbol{\lambda}_2,\boldsymbol{z}_2}
       v_1\,{}_{\boldsymbol{\lambda}_1,\boldsymbol{z}_1}v_3\}\!\}_{i_3j_2,i_2j_1,i_1j_3}.
\end{aligned}
\]
Adding the two contributions gives the last member of \eqref{eq:representation-jacobiator}.
\end{proof}

\begin{lemma}\label{lem:scalar-jacobiator-reduction}
Let \(A\) be a \textup{commutative differential-difference algebra} endowed with a \textup{\((\boldsymbol{\lambda},\boldsymbol{z})\)-bracket} \(\{-\,{}_{\boldsymbol{\lambda},\boldsymbol{z}}\,-\}\).

(i) In its third argument, the \textup{Jacobiator} satisfies additive and multiplicative sesquilinearity and the Leibniz rule.

(ii) If \(\{-\,{}_{\boldsymbol{\lambda},\boldsymbol{z}}\,-\}\) is skewsymmetric, its \textup{Jacobiator} is a \textup{cyclically skew-symmetric \(3\)-\((\boldsymbol{\lambda},\boldsymbol{z})\)-bracket} on \(A\). In particular, if \(\mathcal{G}\) generates \(A\) as a unital algebra, the \textup{Jacobi identity} holds on \(A\) if and only if the Jacobiator vanishes on \(\mathcal{G}^3\).
\end{lemma}

\begin{proof}
The assertions about the Jacobiator follow as in the proof of Lemma~\ref{lem:jacobiator-cyclicity}. In \textup{(i)}, the cross terms cancel by commutativity of \(A\). In \textup{(ii)}, the two cyclic rotations act by \(\mathsf{j}_3\) and \(\mathsf{j}_3^2\). The generator criterion follows by applying the Leibniz rules successively in the three arguments.
\end{proof}

Lemma~\ref{lem:scalar-jacobiator-reduction} remains valid for the additive case \(r=0\)  and for the classical case \(d=r=0\), with \(\mathsf j_3=\operatorname{id}\) in the latter case.
\begin{theorem}\label{thm:representation-pva}
If \(V\) is an \textup{additive-multiplicative DPVA}, then, for every \(N\geq1\), \(V_N\) with the \textup{\((\boldsymbol{\lambda},\boldsymbol{z})\)-bracket} of Proposition~\ref{prop:induced-bracket}\textup{(i)} is an \textup{additive-multiplicative PVA} (cf. \cite[Theorem~3.22]{DSKV15} and \cite[Theorem~5.1]{FV23}).

\end{theorem}

\begin{proof}
By Proposition~\ref{prop:induced-bracket}\textup{(ii)}, the \((\boldsymbol{\lambda},\boldsymbol{z})\)-bracket on \(V_N\) is skewsymmetric. Proposition~\ref{prop:induced-bracket}\textup{(iii)} and the double Jacobi identity imply that its Jacobiator vanishes on triples of generators of \(V_N\). The assertion follows from Lemma~\ref{lem:scalar-jacobiator-reduction}.
\end{proof}

In particular, for \(d=r=0\), Theorem~\ref{thm:representation-pva} recovers the following result of Van den Bergh \cite[Propositions~7.5.1--7.5.2]{VdB08}; see also Fairon--Valeri \cite[Theorem~3.6, (3.3)]{FV23}.
\begin{corollary}\label{cor:ordinary-representation-poisson}
Let \(A\) be a unital double Poisson algebra over \(\mathbb C\) with double bracket \(\{\!\{-,-\}\!\}\), and let \(N\geq1\). There is a unique Poisson bracket on \(A_N\) satisfying, for all \(a,b\in A\) and \(1\leq i,j,k,l\leq N\),
\begin{equation}\label{eq:ordinary-representation-poisson}
\{a_{ij},b_{kl}\}=\{\!\{a,b\}\!\}_{kj,il}.
\end{equation}
\end{corollary}

\subsection{Jet algebras and their representation algebras}\label{sec:jet-algebras}

\begin{definition}\label{def:jet-algebra}
Let \(A\in\mathrm{Alg}_{\mathbb C}\). The \textit{associative jet algebra} \(\mathcal J_\infty^{(d)}A\) of \(A\) is the unital associative algebra with formal generators \(\boldsymbol{\partial}^{\boldsymbol{\alpha}} a\), \(a\in A\), \(\boldsymbol{\alpha}\in\mathbb Z_{\geq0}^d\), and relations
\begin{subequations}\label{eq:jet-relations}
\begin{align}
\boldsymbol{\partial}^{\boldsymbol{\alpha}}(ca+c'b)&=c\boldsymbol{\partial}^{\boldsymbol{\alpha}} a+c'\boldsymbol{\partial}^{\boldsymbol{\alpha}} b,\label{eq:jet-relations-linearity}\\
\boldsymbol{\partial}^{\boldsymbol{\alpha}}(ab)&=\sum_{\boldsymbol{\beta}\leq\boldsymbol{\alpha}}\binom{\boldsymbol{\alpha}}{\boldsymbol{\beta}}
(\boldsymbol{\partial}^{\boldsymbol{\beta}} a)(\boldsymbol{\partial}^{\boldsymbol{\alpha}-\boldsymbol{\beta}}b),\label{eq:jet-relations-product}\\
\boldsymbol{\partial}^{\boldsymbol{0}} 1&=1,\qquad \boldsymbol{\partial}^{\boldsymbol{\alpha}}1=0\quad(\boldsymbol{\alpha}\ne\boldsymbol{0}),\label{eq:jet-relations-unit}
\end{align}
\end{subequations}
where \(a,b\in A\) and \(c,c'\in\mathbb C\). For \(A\in\mathrm{CAlg}_{\mathbb C}\), the \textit{commutative jet algebra} \(\mathcal J_\infty^{(d),\mathrm{comm}}A\) is the commutative unital algebra with the same generators and relations.
\end{definition}

For the case \(d=1\), see \cite[\S~4.2, (4.5)--(4.7) and Lemma~4.4]{BFM25}.

Let \(\mathrm{DiffAlg}_{\mathbb C}^{(d)}\) and \(\mathrm{CDiffAlg}_{\mathbb C}^{(d)}\) be the categories of unital associative and commutative \(\mathbb C\)-algebras equipped with \(d\) commuting derivations, respectively, with morphisms the unital algebra homomorphisms commuting with each derivation.

\begin{proposition}\label{prop:jet-universal-property}
The algebra \(\mathcal J_\infty^{(d)}A\) has \(d\) commuting derivations determined by
\begin{equation}\label{eq:jet-derivations}
\partial_j(\boldsymbol{\partial}^{\boldsymbol{\alpha}} a)=\boldsymbol{\partial}^{\boldsymbol{\alpha}+\boldsymbol{e}_j}a,
\qquad 1\leq j\leq d.
\end{equation}
The algebra homomorphism \(A\to\mathcal J_\infty^{(d)}A\), \(a\mapsto\boldsymbol{\partial}^{\boldsymbol{0}}a\), is injective, and restriction along it induces a bijection
\begin{equation}\label{eq:jet-universal-property}
\operatorname{Hom}_{\mathrm{DiffAlg}_{\mathbb C}^{(d)}}(\mathcal J_\infty^{(d)}A,B)
\xrightarrow{\sim}
\operatorname{Hom}_{\mathrm{Alg}_{\mathbb C}}(A,B),
\end{equation}
natural in \(A\in\mathrm{Alg}_{\mathbb C}\) and \(B\in\mathrm{DiffAlg}_{\mathbb C}^{(d)}\).

For commutative \(A\), the derivations \(\eqref{eq:jet-derivations}\) descend to \(\mathcal J_\infty^{(d),\mathrm{comm}}A\), and restriction along the inclusion \(A\to\mathcal J_\infty^{(d),\mathrm{comm}}A\), \(a\mapsto\boldsymbol{\partial}^{\boldsymbol{0}}a\), induces a natural bijection
\begin{equation}\label{eq:commutative-jet-universal-property}
\operatorname{Hom}_{\mathrm{CDiffAlg}_{\mathbb C}^{(d)}}(\mathcal J_\infty^{(d),\mathrm{comm}}A,B)
\xrightarrow{\sim}
\operatorname{Hom}_{\mathrm{CAlg}_{\mathbb C}}(A,B)
\end{equation}
for \(B\in\mathrm{CDiffAlg}_{\mathbb C}^{(d)}\). Thus the \textup{jet algebra functors} are left adjoint to the respective forgetful functors.
\end{proposition}

\begin{proof}
Let \(\partial_1,\ldots,\partial_d\) be the derivations of the free associative algebra on the symbols \(\boldsymbol{\partial}^{\boldsymbol{\alpha}}a\) determined by \eqref{eq:jet-derivations}, and let \(I\) be the two-sided ideal generated by the relations \eqref{eq:jet-relations}. We write \(\equiv\) for equality modulo \(I\). The derivations preserve the relations \eqref{eq:jet-relations-linearity} and \eqref{eq:jet-relations-unit} by \eqref{eq:jet-derivations}. For \eqref{eq:jet-relations-product},
\begin{leftdisplay}%
\[
\begin{aligned}
&\partial_j\left(\sum_{\boldsymbol{\beta}\leq\boldsymbol{\alpha}}\binom{\boldsymbol{\alpha}}{\boldsymbol{\beta}}
(\boldsymbol{\partial}^{\boldsymbol{\beta}}a)(\boldsymbol{\partial}^{\boldsymbol{\alpha}-\boldsymbol{\beta}}b)\right)=\sum_{\boldsymbol{\gamma}\leq\boldsymbol{\alpha}+\boldsymbol{e}_j}
\left(\binom{\boldsymbol{\alpha}}{\boldsymbol{\gamma}-\boldsymbol{e}_j}+\binom{\boldsymbol{\alpha}}{\boldsymbol{\gamma}}\right)
(\boldsymbol{\partial}^{\boldsymbol{\gamma}}a)(\boldsymbol{\partial}^{\boldsymbol{\alpha}+\boldsymbol{e}_j-\boldsymbol{\gamma}}b)\\
&\quad=\sum_{\boldsymbol{\gamma}\leq\boldsymbol{\alpha}+\boldsymbol{e}_j}\binom{\boldsymbol{\alpha}+\boldsymbol{e}_j}{\boldsymbol{\gamma}}
(\boldsymbol{\partial}^{\boldsymbol{\gamma}}a)(\boldsymbol{\partial}^{\boldsymbol{\alpha}+\boldsymbol{e}_j-\boldsymbol{\gamma}}b)\equiv\boldsymbol{\partial}^{\boldsymbol{\alpha}+\boldsymbol{e}_j}(ab)=\partial_j(\boldsymbol{\partial}^{\boldsymbol{\alpha}}(ab)),
\end{aligned}
\]
\end{leftdisplay}
Thus \(\partial_j(I)\subseteq I\), and the derivations descend to \(\mathcal J_\infty^{(d)}A\). The commutators \([\partial_i,\partial_j]\) are derivations and vanish on the generators by \eqref{eq:jet-derivations}.

Let \(B\in\mathrm{DiffAlg}_{\mathbb C}^{(d)}\), and let \(f:A\to B\) be an algebra homomorphism. The assignment \(\widetilde f(\boldsymbol{\partial}^{\boldsymbol{\alpha}}a)=\boldsymbol{\partial}_B^{\boldsymbol{\alpha}}f(a)\) extends to an algebra homomorphism from the free associative algebra on the symbols \(\boldsymbol{\partial}^{\boldsymbol{\alpha}}a\) to \(B\). It respects \eqref{eq:jet-relations-linearity} and \eqref{eq:jet-relations-unit} by linearity and \(f(1)=1\). For \eqref{eq:jet-relations-product},
\[
\boldsymbol{\partial}_B^{\boldsymbol{\alpha}}f(ab)
=\boldsymbol{\partial}_B^{\boldsymbol{\alpha}}(f(a)f(b))
=\sum_{\boldsymbol{\beta}\leq\boldsymbol{\alpha}}\binom{\boldsymbol{\alpha}}{\boldsymbol{\beta}}
(\boldsymbol{\partial}_B^{\boldsymbol{\beta}}f(a))(\boldsymbol{\partial}_B^{\boldsymbol{\alpha}-\boldsymbol{\beta}}f(b)).
\]
Thus \(\widetilde f(I)=0\), and \(\widetilde f\) descends to an algebra homomorphism \(\mathcal J_\infty^{(d)}A\to B\) commuting with each derivation by \eqref{eq:jet-derivations}. Any differential algebra homomorphism extending \(f\) has the values \(\widetilde f(\boldsymbol{\partial}^{\boldsymbol{\alpha}}a)=\boldsymbol{\partial}_B^{\boldsymbol{\alpha}}f(a)\), so the extension is unique.

For \(B=A\) with zero derivations, the composite
\[
A\xrightarrow{a\mapsto\boldsymbol{\partial}^{\boldsymbol{0}}a}
\mathcal J_\infty^{(d)}A\xrightarrow{\boldsymbol{\partial}^{\boldsymbol{\alpha}}a\mapsto\delta_{\boldsymbol{\alpha},\boldsymbol{0}}a}A
\]
is \(\operatorname{id}_A\). For an algebra homomorphism \(g:A'\to A\), the inverse of \eqref{eq:jet-universal-property} sends \(a'\mapsto\boldsymbol{\partial}^{\boldsymbol{0}}g(a')\) to the differential algebra homomorphism \(\mathcal J_\infty^{(d)}(g):\mathcal J_\infty^{(d)}A'\to\mathcal J_\infty^{(d)}A\) given by \(\boldsymbol{\partial}^{\boldsymbol{\alpha}}a'\mapsto\boldsymbol{\partial}^{\boldsymbol{\alpha}}g(a')\). For a differential algebra homomorphism \(h:B\to B'\), uniqueness of the extension gives \(\widetilde{h\circ f\circ g}=h\circ\widetilde f\circ\mathcal J_\infty^{(d)}(g)\), proving naturality of \eqref{eq:jet-universal-property} in both variables.

If \(A\) is commutative, let \(K\subseteq\mathcal J_\infty^{(d)}A\) be the two-sided ideal generated by commutators. Since \(K\) is preserved by each derivation \(\partial_j\), Definition~\ref{def:jet-algebra} gives an isomorphism of differential algebras
\[
\mathcal J_\infty^{(d)}A/K\xrightarrow{\sim}\mathcal J_\infty^{(d),\mathrm{comm}}A,\qquad \boldsymbol{\partial}^{\boldsymbol{\alpha}}a+K\longmapsto\boldsymbol{\partial}^{\boldsymbol{\alpha}}a.
\]
For commutative \(B\), \(K\subseteq\ker\widetilde f\). The quotient map and \eqref{eq:jet-universal-property} induce natural bijections
\[
\operatorname{Hom}_{\mathrm{CDiffAlg}_{\mathbb C}^{(d)}}(\mathcal J_\infty^{(d),\mathrm{comm}}A,B)
\cong\operatorname{Hom}_{\mathrm{DiffAlg}_{\mathbb C}^{(d)}}(\mathcal J_\infty^{(d)}A,B)
\cong\operatorname{Hom}_{\mathrm{CAlg}_{\mathbb C}}(A,B).
\]
The left inverse above factors through the quotient for \(B=A\) with zero derivations.
\end{proof}

Let \(A\in\mathrm{Alg}_{\mathbb C}\) and \(N\geq1\).

\begin{proposition}\label{prop:functorial-jet-representation}
There is an isomorphism of commutative differential algebras
\begin{equation}\label{eq:functorial-jet-representation}
\begin{aligned}
\mathcal J_\infty^{(d),\mathrm{comm}}(A_N)&\xrightarrow{\sim}(\mathcal J_\infty^{(d)}A)_N,\\
\boldsymbol{\partial}^{\boldsymbol{\alpha}}(a_{pq})&\longmapsto(\boldsymbol{\partial}^{\boldsymbol{\alpha}} a)_{pq}.
\end{aligned}
\end{equation}
The isomorphism is natural in \(A\).
\end{proposition}

\begin{proof}
For \(B\in\mathrm{CDiffAlg}_{\mathbb C}^{(d)}\), equip \(\operatorname{Mat}_{N\times N}(B)\) with the entrywise derivations. The first three of the following natural bijections are \eqref{eq:commutative-jet-universal-property}, \eqref{eq:representation-universal-property} and \eqref{eq:jet-universal-property}, respectively:
\begin{leftdisplay}%
\[
\begin{aligned}
&
\operatorname{Hom}_{\mathrm{CDiffAlg}_{\mathbb C}^{(d)}}
(\mathcal J_\infty^{(d),\mathrm{comm}}(A_N),B)\cong\operatorname{Hom}_{\mathrm{CAlg}_{\mathbb C}}(A_N,B)
\\
&{}\cong\operatorname{Hom}_{\mathrm{Alg}_{\mathbb C}}(A,\operatorname{Mat}_{N\times N}(B))
\cong\operatorname{Hom}_{\mathrm{DiffAlg}_{\mathbb C}^{(d)}}
(\mathcal J_\infty^{(d)}A,\operatorname{Mat}_{N\times N}(B))\\
&{}\cong\operatorname{Hom}_{\mathrm{CDiffAlg}_{\mathbb C}^{(d)}}
((\mathcal J_\infty^{(d)}A)_N,B).
\end{aligned}
\]
\end{leftdisplay}
The last bijection follows from Proposition~\ref{prop:representation-actions} with all automorphisms taken to be the identity. For corresponding differential algebra homomorphisms \(f:\mathcal J_\infty^{(d),\mathrm{comm}}(A_N)\to B\) and \(g:(\mathcal J_\infty^{(d)}A)_N\to B\), we have
\[
f(\boldsymbol{\partial}^{\boldsymbol{\alpha}}(a_{pq}))
=\boldsymbol{\partial}_B^{\boldsymbol{\alpha}}f(\boldsymbol{\partial}^{\boldsymbol{0}}(a_{pq}))
=\boldsymbol{\partial}_B^{\boldsymbol{\alpha}}g((\boldsymbol{\partial}^{\boldsymbol{0}}a)_{pq})
=g((\boldsymbol{\partial}^{\boldsymbol{\alpha}}a)_{pq}).
\]
Taking \(B=(\mathcal J_\infty^{(d)}A)_N\) and \(g=\operatorname{id}_B\), we obtain \eqref{eq:functorial-jet-representation}, which is a natural isomorphism by the Yoneda lemma and naturality of the bijections in \(A\) and \(B\) (cf. \cite[proof of Theorem~4.7]{BFM25} for \(d=1\)).
\end{proof}

For \(R\in\mathrm{Alg}_{\mathbb C}\), let \(R[[t_1,\ldots,t_d]]\) denote the \((t_1,\ldots,t_d)\)-adic completion of \(R[t_1,\ldots,t_d]\), where the variables \(t_j\) are central and commute with each other. For \(\boldsymbol{\alpha}\in\mathbb Z_{\geq0}^d\), write \(\boldsymbol{t}^{\boldsymbol{\alpha}}\coloneqq \prod_jt_j^{\alpha_j}\) and \(\boldsymbol{\alpha}!\coloneqq \prod_j\alpha_j!\).

\begin{proposition}\label{prop:jet-formal-series}
For \(A,R\in\mathrm{Alg}_{\mathbb C}\), there is a natural bijection between \(\operatorname{Hom}_{\mathrm{Alg}_{\mathbb C}}(\mathcal J_\infty^{(d)}A,R)\) and \(\operatorname{Hom}_{\mathrm{Alg}_{\mathbb C}}(A,R[[t_1,\ldots,t_d]])\), \(f\mapsto f_{\boldsymbol{t}}\), determined by
\[
f_{\boldsymbol{t}}(a)=\sum_{\boldsymbol{\alpha}\geq\boldsymbol{0}}\frac{\boldsymbol{t}^{\boldsymbol{\alpha}}}{\boldsymbol{\alpha}!}f(\boldsymbol{\partial}^{\boldsymbol{\alpha}}a).
\]
The inverse is determined by
\[
f(\boldsymbol{\partial}^{\boldsymbol{\alpha}}a)=\boldsymbol{\alpha}![\boldsymbol{t}^{\boldsymbol{\alpha}}]f_{\boldsymbol{t}}(a).
\]
For \(A,R\in\mathrm{CAlg}_{\mathbb C}\), the same assignments induce a natural bijection between \(\operatorname{Hom}_{\mathrm{CAlg}_{\mathbb C}}(\mathcal J_\infty^{(d),\mathrm{comm}}A,R)\) and \(\operatorname{Hom}_{\mathrm{CAlg}_{\mathbb C}}(A,R[[t_1,\ldots,t_d]])\).
\end{proposition}

\begin{proof}
For a map of sets \(f_{\boldsymbol{t}}:A\to R[[t_1,\ldots,t_d]]\), let \(f\) be the algebra homomorphism from the free associative algebra on the symbols \(\boldsymbol{\partial}^{\boldsymbol{\alpha}}a\) to \(R\) determined by \(f(\boldsymbol{\partial}^{\boldsymbol{\alpha}}a)=\boldsymbol{\alpha}![\boldsymbol{t}^{\boldsymbol{\alpha}}]f_{\boldsymbol{t}}(a)\). For \(a,b\in A\) and \(c,c'\in\mathbb C\), we have \(\boldsymbol{\alpha}![\boldsymbol{t}^{\boldsymbol{\alpha}}](cf_{\boldsymbol{t}}(a)+c'f_{\boldsymbol{t}}(b))=cf(\boldsymbol{\partial}^{\boldsymbol{\alpha}}a)+c'f(\boldsymbol{\partial}^{\boldsymbol{\alpha}}b)\) and, by the Cauchy product formula,
\[
\boldsymbol{\alpha}![\boldsymbol{t}^{\boldsymbol{\alpha}}](f_{\boldsymbol{t}}(a)f_{\boldsymbol{t}}(b))
=\sum_{\boldsymbol{\beta}\leq\boldsymbol{\alpha}}\binom{\boldsymbol{\alpha}}{\boldsymbol{\beta}}
f(\boldsymbol{\partial}^{\boldsymbol{\beta}}a)f(\boldsymbol{\partial}^{\boldsymbol{\alpha}-\boldsymbol{\beta}}b).
\]
By the defining relations \eqref{eq:jet-relations} of the jet algebra and \(\boldsymbol{\alpha}![\boldsymbol{t}^{\boldsymbol{\alpha}}]1=\delta_{\boldsymbol{\alpha},\boldsymbol{0}}1\), \(f\) descends to an algebra homomorphism \(\mathcal J_\infty^{(d)}A\to R\) if and only if \(f_{\boldsymbol{t}}\) is an algebra homomorphism. The equality \(f(\boldsymbol\partial^{\boldsymbol\alpha}a)=\boldsymbol\alpha![\boldsymbol t^{\boldsymbol\alpha}]f_{\boldsymbol t}(a)\) and the identity \(\sum_{\boldsymbol{\alpha}\geq\boldsymbol{0}}\frac{\boldsymbol{t}^{\boldsymbol{\alpha}}}{\boldsymbol{\alpha}!}f(\boldsymbol{\partial}^{\boldsymbol{\alpha}}a)=f_{\boldsymbol{t}}(a)\) show that the assignments are inverse.
For algebra homomorphisms \(k:A'\to A\) and \(h:R\to R'\), with \(h[[t_1,\ldots,t_d]]\) acting coefficientwise, for \(a'\in A'\) we have
\[
\boldsymbol{\alpha}![\boldsymbol{t}^{\boldsymbol{\alpha}}](h[[t_1,\ldots,t_d]]\circ f_{\boldsymbol{t}}\circ k)(a')=h(f(\boldsymbol{\partial}^{\boldsymbol{\alpha}}k(a'))),
\]
which proves naturality in both variables. For commutative \(A\) and \(R\), every algebra homomorphism \(\mathcal J_\infty^{(d)}A\to R\) factors uniquely through \(\mathcal J_\infty^{(d),\mathrm{comm}}A\), yielding the asserted bijection in the commutative case.
\end{proof}

Equip \(\mathbb C[\partial_1,\ldots,\partial_d]\) with the Hopf algebra structure determined by \(\Delta(\partial_j)=\partial_j\otimes1+1\otimes\partial_j\), \(1\leq j\leq d\). Writing \(\blacktriangleright\) for the Sweedler product, by the defining relations \eqref{eq:jet-relations} of the jet algebra and \cite[Theorem~3.4.1]{AJ13} we have a natural isomorphism of algebras
\[
\begin{aligned}
\mathcal J_\infty^{(d)}A&\xrightarrow{\sim}\mathbb C[\partial_1,\ldots,\partial_d]\blacktriangleright A,\\
\boldsymbol{\partial}^{\boldsymbol{\alpha}}a&\longmapsto\boldsymbol{\partial}^{\boldsymbol{\alpha}}\blacktriangleright a
\end{aligned}
\]
(cf. \cite[\S~5.1.6]{AJ13} for \(d=1\)).

For an affine \(\mathbb C\)-scheme \(X=\operatorname{Spec}(A)\), set \(J_\infty^{(d)}X\coloneqq \operatorname{Spec}(\mathcal J_\infty^{(d),\mathrm{comm}}A)\). By Proposition~\ref{prop:jet-formal-series}, for every \(R\in\mathrm{CAlg}_{\mathbb C}\),
\begin{equation}\label{eq:formal-jet-points}
J_\infty^{(d)}X(R)\cong X(R[[t_1,\ldots,t_d]]).
\end{equation}
For \(d=1\), \(J_\infty^{(1)}X\) is the arc scheme of \(X\) (cf. \cite[Proposition~1.1 and (1.7)--(1.8)]{AM24} for affine schemes of finite type over \(\mathbb C\)).

\subsection{Free products of jet algebras}\label{sec:lattice-configurations}

Let \((A_{\boldsymbol{\nu}})_{\boldsymbol{\nu}\in\mathbb Z^r}\) be a family in \(\mathrm{Alg}_{\mathbb C}\). The tensor algebra \(T_{\mathbb C}(\bigoplus_{\boldsymbol{\nu}}A_{\boldsymbol{\nu}})=\bigoplus_{m\geq0}(\bigoplus_{\boldsymbol{\nu}}A_{\boldsymbol{\nu}})^{\otimes m}\) has multiplication
\[
(w_1\otimes\cdots\otimes w_m)(w'_1\otimes\cdots\otimes w'_n)
=w_1\otimes\cdots\otimes w_m\otimes w'_1\otimes\cdots\otimes w'_n
\]
for \(m,n\geq0\) and \(w_i,w'_j\in \bigoplus_{\boldsymbol{\nu}}A_{\boldsymbol{\nu}}\), and unit \(1\in (\bigoplus_{\boldsymbol{\nu}}A_{\boldsymbol{\nu}})^{\otimes0}=\mathbb C\), with the empty tensor understood as the unit. Regarding each \(A_{\boldsymbol{\nu}}\) as a subspace of the direct sum, the \textit{free product} \(*_{\boldsymbol{\nu}\in\mathbb Z^r}A_{\boldsymbol{\nu}}\) is the quotient of \(T_{\mathbb C}(\bigoplus_{\boldsymbol{\nu}}A_{\boldsymbol{\nu}})\) by the two-sided ideal generated by \(a\otimes b-ab\) and \(1_{A_{\boldsymbol{\nu}}}-1\), for \(a,b\in A_{\boldsymbol{\nu}}\) and \(\boldsymbol{\nu}\in\mathbb Z^r\), with the induced multiplication and unit. The canonical homomorphisms \(A_{\boldsymbol{\nu}}\to *_{\boldsymbol{\kappa}\in\mathbb Z^r}A_{\boldsymbol{\kappa}}\), \(a\mapsto[a]\), exhibit the free product as the coproduct in \(\mathrm{Alg}_{\mathbb C}\).

Let \((B_{\boldsymbol{\nu}})_{\boldsymbol{\nu}\in\mathbb Z^r}\) be a family in \(\mathrm{CAlg}_{\mathbb C}\). For a finite subset \(F\subseteq\mathbb Z^r\), the tensor product \(\bigotimes_{\boldsymbol{\nu}\in F}B_{\boldsymbol{\nu}}\) of the underlying \(\mathbb C\)-vector spaces is a commutative algebra with multiplication
\[
\left(\bigotimes_{\boldsymbol{\nu}\in F}b_{\boldsymbol{\nu}}\right)
\left(\bigotimes_{\boldsymbol{\nu}\in F}b'_{\boldsymbol{\nu}}\right)
=\bigotimes_{\boldsymbol{\nu}\in F}(b_{\boldsymbol{\nu}}b'_{\boldsymbol{\nu}})
\]
for \(b_{\boldsymbol{\nu}},b'_{\boldsymbol{\nu}}\in B_{\boldsymbol{\nu}}\), and unit \(\bigotimes_{\boldsymbol{\nu}\in F}1_{B_{\boldsymbol{\nu}}}\). For \(F=\varnothing\), the tensor product is \(\mathbb C\). For finite subsets \(F\subseteq F'\subseteq\mathbb Z^r\), the transition homomorphisms insert units in the factors indexed by \(F'\setminus F\). The \textit{tensor product} \(\bigotimes_{\boldsymbol{\nu}\in\mathbb Z^r}B_{\boldsymbol{\nu}}\) is the filtered colimit \(\varinjlim_F\bigotimes_{\boldsymbol{\nu}\in F}B_{\boldsymbol{\nu}}\) in \(\mathrm{CAlg}_{\mathbb C}\). The canonical homomorphisms induced by the singleton subsets exhibit it as the coproduct in \(\mathrm{CAlg}_{\mathbb C}\).

Let \(A\in\mathrm{Alg}_{\mathbb C}\) and let \(\iota_{\boldsymbol{\nu}}:\mathcal J_\infty^{(d)}A\to *_{\boldsymbol{\kappa}\in\mathbb Z^r}\mathcal J_\infty^{(d)}A\) be the canonical homomorphisms. For \(x\in\mathcal J_\infty^{(d)}A\), \(\boldsymbol{\nu}\in\mathbb Z^r\), \(1\leq a\leq d\) and \(1\leq b\leq r\), the formulas
\begin{equation}\label{eq:lattice-free-product-actions}
\partial_a\iota_{\boldsymbol{\nu}}(x)\coloneqq \iota_{\boldsymbol{\nu}}(\partial_ax),
\qquad S_b\iota_{\boldsymbol{\nu}}(x)\coloneqq \iota_{\boldsymbol{\nu}+\boldsymbol{e}_b}(x)
\end{equation}
determine an associative differential-difference algebra structure on the free product. By the Leibniz rule on each factor, the first assignment extends uniquely to a derivation of the free product. By the universal property of the free product, the second extends to an automorphism with \(S_b^{-1}\iota_{\boldsymbol{\nu}}(x)=\iota_{\boldsymbol{\nu}-\boldsymbol{e}_b}(x)\). For \(1\leq a'\leq d\) and \(1\leq b'\leq r\), we have \([\partial_a,\partial_{a'}]\iota_{\boldsymbol{\nu}}(x)=\iota_{\boldsymbol{\nu}}([\partial_a,\partial_{a'}]x)=0\) and \(S_bS_{b'}\iota_{\boldsymbol{\nu}}(x)=\iota_{\boldsymbol{\nu}+\boldsymbol{e}_b+\boldsymbol{e}_{b'}}(x)=S_{b'}S_b\iota_{\boldsymbol{\nu}}(x)\). Moreover, \(\partial_a S_b\iota_{\boldsymbol{\nu}}(x)=\iota_{\boldsymbol{\nu}+\boldsymbol{e}_b}(\partial_ax)=S_b\partial_a\iota_{\boldsymbol{\nu}}(x)\).

For \(B\in\mathrm{CAlg}_{\mathbb C}\), the formulas \eqref{eq:lattice-free-product-actions}, with the inclusions of the tensor factors in place of \(\iota_{\boldsymbol{\nu}}\), determine a commutative differential-difference algebra structure on \(\bigotimes_{\boldsymbol{\nu}\in\mathbb Z^r}\mathcal J_\infty^{(d),\mathrm{comm}}B\).

\begin{proposition}\label{prop:functorial-lattice-representation}
For \(N\geq1\), there is an isomorphism of \textup{commutative differential-difference algebras}
\begin{equation}\label{eq:functorial-lattice-representation}
\begin{aligned}
\bigotimes_{\boldsymbol{\nu}\in\mathbb Z^r}
\mathcal J_\infty^{(d),\mathrm{comm}}(A_N)&\xrightarrow{\sim}\left(*_{\boldsymbol{\nu}\in\mathbb Z^r}\mathcal J_\infty^{(d)}A\right)_N,\\
\boldsymbol{\partial}^{\boldsymbol{\alpha}}(a_{pq})&\longmapsto(\iota_{\boldsymbol{\nu}}(\boldsymbol{\partial}^{\boldsymbol{\alpha}} a))_{pq},
\end{aligned}
\end{equation}
where the generator on the left belongs to the \(\boldsymbol{\nu}\)-th factor. The isomorphism is natural in \(A\in\mathrm{Alg}_{\mathbb C}\).
\end{proposition}

\begin{proof}
The natural bijection \eqref{eq:representation-universal-property} exhibits \((-)_{N}\) as a left adjoint to \(\operatorname{Mat}_{N\times N}(-)\). Hence \((-)_{N}\) preserves coproducts. Taking the tensor product of the isomorphisms \eqref{eq:functorial-jet-representation} and composing with the isomorphism induced by the homomorphisms \((\iota_{\boldsymbol{\nu}})_N\), we obtain
\[
\bigotimes_{\boldsymbol{\nu}\in\mathbb Z^r}\mathcal J_\infty^{(d),\mathrm{comm}}(A_N)
\xrightarrow{\sim}\bigotimes_{\boldsymbol{\nu}\in\mathbb Z^r}(\mathcal J_\infty^{(d)}A)_N \xrightarrow{\sim}\left(*_{\boldsymbol{\nu}\in\mathbb Z^r}\mathcal J_\infty^{(d)}A\right)_N.
\]
The composite isomorphism is \eqref{eq:functorial-lattice-representation}. By the actions of \(\partial_a,S_b\) on matrix entries in \eqref{eq:representation-actions} and on the free product in \eqref{eq:lattice-free-product-actions}, for \(x\in\mathcal J_\infty^{(d)}A\), we have \(\partial_a((\iota_{\boldsymbol{\nu}}(x))_{pq})=(\iota_{\boldsymbol{\nu}}(\partial_ax))_{pq}\) and \(S_b((\iota_{\boldsymbol{\nu}}(x))_{pq})=(\iota_{\boldsymbol{\nu}+\boldsymbol{e}_b}(x))_{pq}\). Together with the action of the derivations on jet generators in \eqref{eq:jet-derivations}, these identities show that the isomorphism \eqref{eq:functorial-lattice-representation} commutes with the derivations and automorphisms. Naturality follows from the naturality of the isomorphism \eqref{eq:functorial-jet-representation} and of the isomorphism induced by the coproduct inclusions.
\end{proof}

Since \(\operatorname{Spec}\) sends coproducts in \(\mathrm{CAlg}_{\mathbb C}\) to products of affine \(\mathbb C\)-schemes, the isomorphism \eqref{eq:functorial-lattice-representation} induces a natural isomorphism
\begin{equation}\label{eq:functorial-lattice-scheme}
\operatorname{Rep}_N\left(*_{\boldsymbol{\nu}\in\mathbb Z^r}\mathcal J_\infty^{(d)}A\right)\xrightarrow{\sim}
\prod_{\boldsymbol{\nu}\in\mathbb Z^r}J_\infty^{(d)}(\operatorname{Rep}_N(A)).
\end{equation}

\begin{proposition}\label{prop:lattice-free-product}
Let \(V\) be the free associative differential-difference algebra on \(u_1,\ldots,u_\ell\) of Section~\ref{sec:free-dd-algebras}. Put \(A=\mathbb C\langle u_1,\ldots,u_\ell\rangle\subset V\). With the actions \eqref{eq:lattice-free-product-actions} on the free product, the following is an isomorphism of \textup{associative differential-difference algebras}.
\begin{equation}\label{eq:lattice-free-product}
\begin{aligned}
*_{\boldsymbol{\nu}\in\mathbb Z^r}\mathcal J_\infty^{(d)}A&\xrightarrow{\sim}V,\\
\iota_{\boldsymbol{\nu}}(\boldsymbol{\partial}^{\boldsymbol{\alpha}} u_i)&\longmapsto u_{i,\boldsymbol{\nu}}^{(\boldsymbol{\alpha})}.
\end{aligned}
\end{equation}
\end{proposition}

\begin{proof}
By the universal property \eqref{eq:jet-universal-property} of the associative jet algebra, the freeness of \(A\) and the construction of Section~\ref{sec:free-dd-algebras} for \(r=0\), we have an isomorphism of differential algebras
\[
\begin{gathered}
\mathcal J_\infty^{(d)}A\xrightarrow{\sim}
\mathbb C\langle u_{i,\boldsymbol{0}}^{(\boldsymbol{\alpha})}
\mid 1\leq i\leq\ell,\ \boldsymbol{\alpha}\in\mathbb Z_{\geq0}^d\rangle,\\
\boldsymbol{\partial}^{\boldsymbol{\alpha}}u_i\longmapsto u_{i,\boldsymbol{0}}^{(\boldsymbol{\alpha})}
\end{gathered}
\]
(cf. \cite[Example~5]{BFM25} for \(d=1\)). By the universal property of the free product, the source of the map in \eqref{eq:lattice-free-product} is freely generated as an associative algebra by the elements \(\iota_{\boldsymbol{\nu}}(\boldsymbol{\partial}^{\boldsymbol{\alpha}}u_i)\). Hence the map is an algebra isomorphism, and it commutes with the derivations and automorphisms by the actions of \(\partial_a,S_b\) on the free product in \eqref{eq:lattice-free-product-actions} and on \(V\) in \eqref{eq:free-algebra-actions}.
\end{proof}

For \(N\geq1\), write \(\operatorname{Mat}_{N\times N}\coloneqq\mathbb A_{\mathbb C}^{N^2}\). For \(V\) and \(A\) as in Proposition~\ref{prop:lattice-free-product}, evaluation at \(u_1,\ldots,u_\ell\) induces an isomorphism \(\operatorname{Rep}_N(A)\cong\operatorname{Mat}_{N\times N}^\ell\). By the isomorphism of affine schemes \eqref{eq:functorial-lattice-scheme} and the algebra isomorphism \eqref{eq:lattice-free-product}, we obtain an isomorphism of affine schemes
\begin{equation}\label{eq:lattice-representation-schemes}
\operatorname{Rep}_N(V)
\xrightarrow{\sim}
\prod_{\boldsymbol{\nu}\in\mathbb Z^r}
J_\infty^{(d)}(\operatorname{Mat}_{N\times N}^\ell).
\end{equation}

For \(R\in\mathrm{CAlg}_{\mathbb C}\), Proposition~\ref{prop:jet-formal-series} identifies its map on \(R\)-points with the assignment
\begin{equation}\label{eq:lattice-representation-points}
g\longmapsto(g_{\boldsymbol{\nu},i})_{\boldsymbol{\nu},i},
\qquad
g_{\boldsymbol{\nu},i}
=\sum_{\boldsymbol{\alpha}\geq\boldsymbol{0}}\frac{\boldsymbol{t}^{\boldsymbol{\alpha}}}{\boldsymbol{\alpha}!}g(u_{i,\boldsymbol{\nu}}^{(\boldsymbol{\alpha})}),
\end{equation}
where \(g:V\to \operatorname{Mat}_{N\times N}(R)\) is an algebra homomorphism. Each \(g_{\boldsymbol{\nu},i}\) belongs to \(\operatorname{Mat}_{N\times N}(R[[t_1,\ldots,t_d]])\). The inverse is determined by \(g(u_{i,\boldsymbol{\nu}}^{(\boldsymbol{\alpha})})=\boldsymbol{\alpha}![\boldsymbol{t}^{\boldsymbol{\alpha}}]g_{\boldsymbol{\nu},i}\).

\subsection{Extensions of double Poisson and Poisson brackets}\label{sec:functorial-constructions}

Let \(A\in\mathrm{Alg}_{\mathbb C}\). For \(a\in A\), \(\boldsymbol{\alpha}\in\mathbb Z_{\geq0}^d\) and \(\boldsymbol{\nu}\in\mathbb Z^r\), write \(a_{\boldsymbol{\nu}}^{(\boldsymbol{\alpha})}\in T_{\mathbb C}(\bigoplus_{\boldsymbol{\alpha},\boldsymbol{\nu}}A)\) for the image of \(a\) under the canonical linear inclusion of the \((\boldsymbol{\alpha},\boldsymbol{\nu})\)-summand. Let \(\iota:A\to T_{\mathbb C}(\bigoplus_{\boldsymbol{\alpha},\boldsymbol{\nu}}A)\), \(a\mapsto a_{\boldsymbol{0}}^{(\boldsymbol{0})}\), be the canonical linear inclusion of the \((\boldsymbol{0},\boldsymbol{0})\)-summand. As in \eqref{eq:free-algebra-actions}, for \(1\leq j\leq d\) and \(1\leq k\leq r\), the formulas \(\partial_j a_{\boldsymbol{\nu}}^{(\boldsymbol{\alpha})}=a_{\boldsymbol{\nu}}^{(\boldsymbol{\alpha}+\boldsymbol{e}_j)}\) and \(S_k a_{\boldsymbol{\nu}}^{(\boldsymbol{\alpha})}=a_{\boldsymbol{\nu}+\boldsymbol{e}_k}^{(\boldsymbol{\alpha})}\) determine an associative differential-difference algebra structure on \(T_{\mathbb C}(\bigoplus_{\boldsymbol{\alpha},\boldsymbol{\nu}}A)\).

Let \(I\subseteq T_{\mathbb C}(\bigoplus_{\boldsymbol{\alpha},\boldsymbol{\nu}}A)\) be the two-sided ideal generated by the following elements for \(a,b\in A\), \(\boldsymbol{\alpha}\in\mathbb Z_{\geq0}^d\) and \(\boldsymbol{\nu}\in\mathbb Z^r\):
\begin{equation}\label{eq:jet-relation-ideal}
\boldsymbol{\partial}^{\boldsymbol{\alpha}}\boldsymbol{S}^{\boldsymbol{\nu}}(\iota(ab)-\iota(a)\iota(b)),\qquad
\boldsymbol{\partial}^{\boldsymbol{\alpha}}\boldsymbol{S}^{\boldsymbol{\nu}}(\iota(1_A)-1).
\end{equation}
The ideal \(I\) is stable under \(\partial_j,S_k^{\pm1}\). The linearity of \(a\mapsto a_{\boldsymbol{\nu}}^{(\boldsymbol{\alpha})}\) gives the relations \eqref{eq:jet-relations-linearity}, and expanding \eqref{eq:jet-relation-ideal} by the Leibniz rule gives the relations \eqref{eq:jet-relations-product} and \eqref{eq:jet-relations-unit} for each \(\boldsymbol{\nu}\in\mathbb Z^r\). For \(\boldsymbol{\nu}\in\mathbb Z^r\), let \(\iota_{\boldsymbol{\nu}}:\mathcal J_\infty^{(d)}A\to *_{\boldsymbol{\kappa}\in\mathbb Z^r}\mathcal J_\infty^{(d)}A\) be the canonical homomorphism. By the defining relations \eqref{eq:jet-relations} of the jet algebra, the actions of \(\partial_j,S_k\) on the free product in \eqref{eq:lattice-free-product-actions} and the coproduct property, we have an isomorphism of associative differential-difference algebras
\begin{equation}\label{eq:jet-free-product-presentation}
\begin{aligned}
T_{\mathbb C}(\bigoplus_{\boldsymbol{\alpha},\boldsymbol{\nu}}A)/I&\xrightarrow{\sim}*_{\boldsymbol{\nu}\in\mathbb Z^r}\mathcal J_\infty^{(d)}A,\\
[a_{\boldsymbol{\nu}}^{(\boldsymbol{\alpha})}]&\longmapsto\iota_{\boldsymbol{\nu}}(\boldsymbol{\partial}^{\boldsymbol{\alpha}}a).
\end{aligned}
\end{equation}

For \(C\in\mathrm{CAlg}_{\mathbb C}\), write \(c_{\boldsymbol{\nu}}^{(\boldsymbol{\alpha})}\in\operatorname{Sym}_{\mathbb C}(\bigoplus_{\boldsymbol{\alpha},\boldsymbol{\nu}}C)\) for the image of \(c\in C\) under the canonical linear inclusion of the \((\boldsymbol{\alpha},\boldsymbol{\nu})\)-summand and let \(\iota:C\to\operatorname{Sym}_{\mathbb C}(\bigoplus_{\boldsymbol{\alpha},\boldsymbol{\nu}}C)\), \(c\mapsto c_{\boldsymbol{0}}^{(\boldsymbol{0})}\), be the canonical linear inclusion of the \((\boldsymbol{0},\boldsymbol{0})\)-summand. The formulas \(\partial_j c_{\boldsymbol{\nu}}^{(\boldsymbol{\alpha})}=c_{\boldsymbol{\nu}}^{(\boldsymbol{\alpha}+\boldsymbol{e}_j)}\) and \(S_k c_{\boldsymbol{\nu}}^{(\boldsymbol{\alpha})}=c_{\boldsymbol{\nu}+\boldsymbol{e}_k}^{(\boldsymbol{\alpha})}\) determine a commutative differential-difference algebra structure on \(\operatorname{Sym}_{\mathbb C}(\bigoplus_{\boldsymbol{\alpha},\boldsymbol{\nu}}C)\).

Let \(I\subseteq\operatorname{Sym}_{\mathbb C}(\bigoplus_{\boldsymbol{\alpha},\boldsymbol{\nu}}C)\) be the ideal generated by \eqref{eq:jet-relation-ideal} with \(A\) replaced by \(C\). As above, \(I\) is stable under \(\partial_j,S_k^{\pm1}\). For \(\boldsymbol{\nu}\in\mathbb Z^r\), let \(\iota_{\boldsymbol{\nu}}:\mathcal J_\infty^{(d),\mathrm{comm}}C\to\bigotimes_{\boldsymbol{\kappa}\in\mathbb Z^r}\mathcal J_\infty^{(d),\mathrm{comm}}C\) be the canonical homomorphism. By the defining relations \eqref{eq:jet-relations} of the commutative jet algebra, the actions of \(\partial_j,S_k\) on the tensor product defined as in \eqref{eq:lattice-free-product-actions} and the coproduct property of the tensor product, we have an isomorphism of commutative differential-difference algebras
\begin{equation}\label{eq:jet-tensor-product-presentation}
\begin{aligned}
\operatorname{Sym}_{\mathbb C}(\bigoplus_{\boldsymbol{\alpha},\boldsymbol{\nu}}C)/I&\xrightarrow{\sim}\bigotimes_{\boldsymbol{\nu}\in\mathbb Z^r}\mathcal J_\infty^{(d),\mathrm{comm}}C,\\
[c_{\boldsymbol{\nu}}^{(\boldsymbol{\alpha})}]&\longmapsto\iota_{\boldsymbol{\nu}}(\boldsymbol{\partial}^{\boldsymbol{\alpha}}c).
\end{aligned}
\end{equation}
For \(r=0\), the maps \eqref{eq:jet-free-product-presentation} and \eqref{eq:jet-tensor-product-presentation} are isomorphisms of differential algebras, with the shifts omitted.

\begin{lemma}\label{lem:jet-bracket-descent}
Let \(F\) be an associative differential-difference algebra generated by \(\mathcal G\) as a differential-difference algebra. For \(\mathcal R\subseteq F\), let \(I\) be the two-sided ideal of \(F\) generated by \(\{\boldsymbol{\partial}^{\boldsymbol{\alpha}}\boldsymbol{S}^{\boldsymbol{\nu}}h\mid h\in\mathcal R,\ \boldsymbol{\alpha}\in\mathbb Z_{\geq0}^d,\ \boldsymbol{\nu}\in\mathbb Z^r\}\), and let \(\pi:F\to F/I\) be the quotient homomorphism.

(i) An additive-multiplicative DPVA structure on \(F\) descends to \(F/I\) if, for all \(g\in\mathcal G\) and \(h\in\mathcal R\), \(\pi^{\otimes2}\{\!\{g\,{}_{\boldsymbol{\lambda},\boldsymbol{z}}\,h\}\!\}=0\).

(ii) If \(F\) is commutative, an additive-multiplicative PVA structure on \(F\) descends to \(F/I\) if, for all \(g\in\mathcal G\) and \(h\in\mathcal R\), \(\pi\{g\,{}_{\boldsymbol{\lambda},\boldsymbol{z}}h\}=0\).
\end{lemma}

\begin{proof}
Since \(I\) is stable under \(\partial_a,S_b^{\pm1}\), we have \(\pi\partial_a=\partial_a\pi\) and \(\pi S_b^{\pm1}=S_b^{\pm1}\pi\). Extend \(\pi^{\otimes m}\) coefficientwise over the formal parameters for \(m\geq1\).

(i) By the sesquilinearity identity \eqref{eq:iterated-sesquilinearity}, for \(g\in\mathcal G\), \(h\in\mathcal R\), \(\boldsymbol{\alpha},\boldsymbol{\beta}\in\mathbb Z_{\geq0}^d\) and \(\boldsymbol{\nu},\boldsymbol{\eta}\in\mathbb Z^r\),
\begin{equation}\label{eq:jet-bracket-relation-descent}
\pi^{\otimes2}\{\!\{\boldsymbol{\partial}^{\boldsymbol{\beta}}\boldsymbol{S}^{\boldsymbol{\eta}}g\,{}_{\boldsymbol{\lambda},\boldsymbol{z}}\,\boldsymbol{\partial}^{\boldsymbol{\alpha}}\boldsymbol{S}^{\boldsymbol{\nu}}h\}\!\}=0.
\end{equation}
By \eqref{eq:coefficient-involution}, \(\pi^{\otimes2}(\mathsf J(p))=\mathsf J(\pi^{\otimes2}(p))\) for \(p\in F^{\otimes2}[\boldsymbol{\lambda},\boldsymbol{z}^{\pm1}]\). Since \(\pi(I)=0\) and \(\pi^{\otimes2}\) preserves the bimodule actions, the right and left Leibniz rules \eqref{eq:right-leibniz} and \eqref{eq:left-leibniz} extend the vanishing of \(\pi^{\otimes2}\{\!\{-\,{}_{\boldsymbol{\lambda},\boldsymbol{z}}\,-\}\!\}\) in \eqref{eq:jet-bracket-relation-descent} successively in the first and second arguments to \(F\times I\). By skewsymmetry \eqref{eq:skewsymmetry} and \(\pi^{\otimes2}\mathsf J=\mathsf J\pi^{\otimes2}\), for \(f\in F\) and \(u\in I\),
\[
\pi^{\otimes2}\{\!\{f\,{}_{\boldsymbol{\lambda},\boldsymbol{z}}u\}\!\}=\pi^{\otimes2}\{\!\{u\,{}_{\boldsymbol{\lambda},\boldsymbol{z}}f\}\!\}=0.
\]
Hence, for \(f,g\in F\),
\[
\{\!\{\pi(f)\,{}_{\boldsymbol{\lambda},\boldsymbol{z}}\pi(g)\}\!\}\coloneqq\pi^{\otimes2}\{\!\{f\,{}_{\boldsymbol{\lambda},\boldsymbol{z}}g\}\!\}
\]
defines a skewsymmetric double \((\boldsymbol{\lambda},\boldsymbol{z})\)-bracket on \(F/I\) by the above compatibilities with \(\partial_a,S_b,\mathsf J\) and the bimodule actions. The definitions \eqref{eq:second-input-extensions} and \eqref{eq:first-input-extensions} of the \(L\)- and \(R\)-brackets, together with the compatibility of \(\pi^{\otimes2},\pi^{\otimes3}\) with the tensor actions \eqref{eq:tensor-actions} of \(\partial_a,S_b\), show that applying \(\pi^{\otimes3}\) to the double Jacobi identity on \(F\) yields the double Jacobi identity on \(F/I\).

(ii) By the definition of \(\mathsf j\), \(\pi(\mathsf j(q))=\mathsf j(\pi(q))\) for \(q\in F[\boldsymbol{\lambda},\boldsymbol{z}^{\pm1}]\). The same argument, with the scalar sesquilinearity identities \eqref{eq:scalar-sesquilinearity}, Leibniz rules \eqref{eq:scalar-leibniz} and Jacobiator \eqref{eq:scalar-jacobiator}, proves that the PVA structure descends to \(F/I\).
\end{proof}

This lemma remains valid for the additive case \(r=0\).

\begin{proposition}\label{prop:poisson-jet-extensions}
Let \(A\) be a unital double Poisson algebra. For \(\boldsymbol{\nu}\in\mathbb Z^r\), write \(\iota_{\boldsymbol{\nu}}\) also for the composite
\[
A\xrightarrow{a\mapsto\boldsymbol{\partial}^{\boldsymbol{0}}a}\mathcal J_\infty^{(d)}A\xrightarrow{\iota_{\boldsymbol{\nu}}}*_{\boldsymbol{\kappa}\in\mathbb Z^r}\mathcal J_\infty^{(d)}A.
\]

With the actions of \(\partial_a,S_b\) defined by \eqref{eq:lattice-free-product-actions}, \(*_{\boldsymbol{\nu}\in\mathbb Z^r}\mathcal J_\infty^{(d)}A\) has a unique \textup{additive-multiplicative DPVA structure} satisfying, for \(a,b\in A\), \(\boldsymbol{\nu},\boldsymbol{\kappa}\in\mathbb Z^r\) and \(\boldsymbol{\alpha},\boldsymbol{\beta}\in\mathbb Z_{\geq0}^d\),
\begin{equation}\label{eq:double-poisson-jet-extension}
\{\!\{\iota_{\boldsymbol{\nu}}(\boldsymbol{\partial}^{\boldsymbol{\alpha}}a)\,{}_{\boldsymbol{\lambda},\boldsymbol{z}}\,\iota_{\boldsymbol{\kappa}}(\boldsymbol{\partial}^{\boldsymbol{\beta}}b)\}\!\}=(-\boldsymbol{\lambda})^{\boldsymbol{\alpha}}\boldsymbol{z}^{\boldsymbol{\kappa}-\boldsymbol{\nu}}(\boldsymbol{\lambda}+\boldsymbol{\partial})^{\boldsymbol{\beta}}(\iota_{\boldsymbol{\kappa}}\otimes\iota_{\boldsymbol{\kappa}})\{\!\{a,b\}\!\}.
\end{equation}
For \(r=0\), the corresponding formula determines a unique \textup{additive DPVA structure} on \(\mathcal J_\infty^{(d)}A\).
\end{proposition}

\begin{proof}
Let \(\iota\) and \(I\) be as in the construction of \eqref{eq:jet-free-product-presentation}, and let \(\pi:T_{\mathbb C}(\bigoplus_{\boldsymbol{\alpha},\boldsymbol{\nu}}A)\to T_{\mathbb C}(\bigoplus_{\boldsymbol{\alpha},\boldsymbol{\nu}}A)/I\) be the quotient homomorphism. Via the isomorphism \eqref{eq:jet-free-product-presentation}, we apply Lemma~\ref{lem:jet-bracket-descent}(i) to \(T_{\mathbb C}(\bigoplus_{\boldsymbol{\alpha},\boldsymbol{\nu}}A)\) with
\[
\mathcal G=\iota(A),\qquad
\mathcal R=\{\iota(ab)-\iota(a)\iota(b),\ \iota(1_A)-1\mid a,b\in A\}.
\]
Choose a \(\mathbb C\)-basis of \(A\), whose image under \(\iota\) freely generates \(T_{\mathbb C}(\bigoplus_{\boldsymbol{\alpha},\boldsymbol{\nu}}A)\) as an associative differential-difference algebra. By Theorem~\ref{thm:generator-criterion}(i) and the paragraph following its proof, there is a unique double \((\boldsymbol{\lambda},\boldsymbol{z})\)-bracket on \(T_{\mathbb C}(\bigoplus_{\boldsymbol{\alpha},\boldsymbol{\nu}}A)\) satisfying, for \(a,b\in A\),
\[
\{\!\{\iota(a)\,{}_{\boldsymbol{\lambda},\boldsymbol{z}}\,\iota(b)\}\!\}=\iota^{\otimes2}\{\!\{a,b\}\!\}.
\]
By \eqref{eq:coefficient-involution} and skewsymmetry of the double Poisson bracket on \(A\),
\[
-\mathsf J(\iota^{\otimes2}\{\!\{b,a\}\!\})
=-\iota^{\otimes2}(\{\!\{b,a\}\!\}^{\sigma})
=\iota^{\otimes2}\{\!\{a,b\}\!\}.
\]
Skewsymmetry follows from Theorem~\ref{thm:generator-criterion}(ii). For \(a,b,c\in A\), by \eqref{eq:second-input-extensions} and \eqref{eq:first-input-extensions},
\[
\begin{aligned}
\bigl\{\!\bigl\{\iota(a)\,{}_{\boldsymbol{\lambda}_1,\boldsymbol{z}_1}\,\iota^{\otimes2}\{\!\{b,c\}\!\}\bigr\}\!\bigr\}_L
&=\iota^{\otimes3}\bigl\{\!\bigl\{a,\{\!\{b,c\}\!\}\bigr\}\!\bigr\}_L,\\
\bigl\{\!\bigl\{\iota(b)\,{}_{\boldsymbol{\lambda}_2,\boldsymbol{z}_2}\,\iota^{\otimes2}\{\!\{a,c\}\!\}\bigr\}\!\bigr\}_R
&=\iota^{\otimes3}\bigl\{\!\bigl\{b,\{\!\{a,c\}\!\}\bigr\}\!\bigr\}_R,\\
\bigl\{\!\bigl\{\iota^{\otimes2}\{\!\{a,b\}\!\}\,{}_{\boldsymbol{\lambda},\boldsymbol{z}}\,\iota(c)\bigr\}\!\bigr\}_L
&=\iota^{\otimes3}\bigl\{\!\bigl\{\{\!\{a,b\}\!\},c\bigr\}\!\bigr\}_L,
\end{aligned}
\]
where the brackets on the right are given by \eqref{eq:second-input-extensions} and \eqref{eq:first-input-extensions} for \(d=r=0\). Since these expressions are independent of the formal parameters, the defining formula \eqref{eq:jacobiator} for the Jacobiator and the double Jacobi identity on \(A\) give
\[
\{\!\{\iota(a)\,{}_{\boldsymbol{\lambda}_1,\boldsymbol{z}_1}\,\iota(b)\,{}_{\boldsymbol{\lambda}_2,\boldsymbol{z}_2}\,\iota(c)\}\!\}=0.
\]
By Theorem~\ref{thm:generator-criterion}(iii), \(T_{\mathbb C}(\bigoplus_{\boldsymbol{\alpha},\boldsymbol{\nu}}A)\) is an additive-multiplicative DPVA.

Since \(\pi\) annihilates the generators of \(I\) in \eqref{eq:jet-relation-ideal}, \(\pi\circ\iota\) is a unital algebra homomorphism. For \(a,b,c\in A\), the left Leibniz rules give
\[
\begin{gathered}
\pi^{\otimes2}\{\!\{\iota(c)\,{}_{\boldsymbol{\lambda},\boldsymbol{z}}\,\iota(ab)-\iota(a)\iota(b)\}\!\}\\
=(\pi\circ\iota)^{\otimes2}\bigl(\{\!\{c,ab\}\!\}-\{\!\{c,a\}\!\}\triangleleft b-a\triangleright\{\!\{c,b\}\!\}\bigr)=0.
\end{gathered}
\]
Moreover,
\[
\pi^{\otimes2}\{\!\{\iota(c)\,{}_{\boldsymbol{\lambda},\boldsymbol{z}}\,\iota(1_A)-1\}\!\} =(\pi\circ\iota)^{\otimes2}\{\!\{c,1_A\}\!\}=0.
\]
Thus \(T_{\mathbb C}(\bigoplus_{\boldsymbol{\alpha},\boldsymbol{\nu}}A)/I\) inherits an additive-multiplicative DPVA structure by Lemma~\ref{lem:jet-bracket-descent}(i). Under the isomorphism \eqref{eq:jet-free-product-presentation} with the free product of jet algebras, the sesquilinearity identity \eqref{eq:iterated-sesquilinearity} gives \eqref{eq:double-poisson-jet-extension}. Uniqueness follows from sesquilinearity and the two Leibniz rules. For \(r=0\), the same proof applies with the shifts and multiplicative parameters omitted.
\end{proof}

\begin{remark}
Recall that, for an associative differential-difference algebra \(V\), Proposition~\ref{prop:group-coefficient-correspondence} with \(K=0\) identifies additive-multiplicative DPVA structures on \(V\) with additive DPVA structures on \((V,\boldsymbol{\partial})\) whose brackets are preserved by and local with respect to the \(\mathbb Z^r\)-action, by taking the coefficient of \(\boldsymbol z^{\boldsymbol0}\). For \(A\) and \(\iota_{\boldsymbol\nu}\) as in Proposition~\ref{prop:poisson-jet-extensions}, \(x,y\in\mathcal J_\infty^{(d)}A\) and \(\boldsymbol\nu,\boldsymbol\kappa\in\mathbb Z^r\), \eqref{eq:double-poisson-jet-extension} and the additive Leibniz rules give
\[
[\boldsymbol z^{\boldsymbol0}]\{\!\{\iota_{\boldsymbol\nu}(x)\,{}_{\boldsymbol\lambda,\boldsymbol z}\,\iota_{\boldsymbol\kappa}(y)\}\!\}=\delta_{\boldsymbol\nu,\boldsymbol\kappa}(\iota_{\boldsymbol\kappa}\otimes\iota_{\boldsymbol\kappa})\{\!\{x\,{}_{\boldsymbol\lambda}\,y\}\!\},
\]
where \(\{\!\{x\,{}_{\boldsymbol\lambda}\,y\}\!\}\) is given by Proposition~\ref{prop:poisson-jet-extensions} for \(r=0\) (cf. \cite[Example~3.15, (3.20)]{FV23} for \(d=0\), \(r=1\)).
\end{remark}

\begin{lemma}\label{lem:scalar-bracket-extension}
Let \(A\) be a \textup{commutative differential-difference algebra}.

(i) Suppose that \(A\) is a polynomial algebra on a set \(\mathcal{G}\). Any assignment of values \(\{x\,{}_{\boldsymbol{\lambda},\boldsymbol{z}}\,y\}\in A[\boldsymbol{\lambda},\boldsymbol{z}^{\pm1}]\) to pairs \(x,y\in\mathcal{G}\) extends uniquely to a \(\mathbb C\)-linear map \(\{-\,{}_{\boldsymbol{\lambda},\boldsymbol{z}}\,-\}\colon A\otimes A\to A[\boldsymbol{\lambda},\boldsymbol{z}^{\pm1}]\) satisfying the \textup{Leibniz rules} \eqref{eq:scalar-leibniz}. For \(f,g\in A\),
\begin{equation}\label{eq:scalar-polynomial-extension}
\{f\,{}_{\boldsymbol{\lambda},\boldsymbol{z}}\,g\}
=\sum_{x,y\in \mathcal{G}}
\frac{\partial g}{\partial y}\,
\mathsf{j}\!\left(
\frac{\partial f}{\partial x}\,
\mathsf{j}\!\left(\{x\,{}_{\boldsymbol{\lambda},\boldsymbol{z}}\,y\}\right)\right).
\end{equation}

(ii) Let \(\mathcal{G}\) be a set of algebra generators of \(A\). A \(\mathbb C\)-linear map \(\{-\,{}_{\boldsymbol{\lambda},\boldsymbol{z}}\,-\}\colon A\otimes A\to A[\boldsymbol{\lambda},\boldsymbol{z}^{\pm1}]\) satisfying the \textup{Leibniz rules} \eqref{eq:scalar-leibniz} is uniquely determined by its values on \(\mathcal{G}\times\mathcal{G}\). For such a map, \textup{sesquilinearity} \eqref{eq:scalar-sesquilinearity} and \textup{skewsymmetry} (Definition~\ref{def:commutative-higher-brackets} with \(n=2\)) can each be checked on \(\mathcal{G}\times\mathcal{G}\).
\end{lemma}

\begin{proof}
For a map satisfying the Leibniz rules \eqref{eq:scalar-leibniz}, the maps \(\{f\,{}_{\boldsymbol{\lambda},\boldsymbol{z}}-\}\) and \(\mathsf{j}\circ\{-\,{}_{\boldsymbol{\lambda},\boldsymbol{z}}g\}\) are derivations for fixed \(f,g\in A\). This proves uniqueness in both (i) and (ii).

(i) By \eqref{eq:scalar-J-conversion}, for fixed \(c\in A\), the map \(q\mapsto\mathsf j(c\,\mathsf j(q))\) on \(A[\boldsymbol{\lambda},\boldsymbol{z}^{\pm1}]\) is \(A\)-linear. Applying \(\mathsf j\) to \eqref{eq:scalar-polynomial-extension} yields
\[
\mathsf{j}(\{f\,{}_{\boldsymbol{\lambda},\boldsymbol{z}}g\})
=\sum_{x,y\in\mathcal G}
\frac{\partial f}{\partial x}
\mathsf{j}\!\left(\frac{\partial g}{\partial y}\{x\,{}_{\boldsymbol{\lambda},\boldsymbol{z}}y\}\right).
\]
Together with \eqref{eq:scalar-polynomial-extension}, this equality proves the two Leibniz rules. For \(f,g\in\mathcal G\), \eqref{eq:scalar-polynomial-extension} recovers the given values.

(ii) By the identities \eqref{eq:scalar-J-identities} for \(\mathsf j\) and the Leibniz rules \eqref{eq:scalar-leibniz}, sesquilinearity extends successively in the second and first arguments as in the proof of Lemma~\ref{lem:master-formula-leibniz}(ii). The map \(f\otimes g\mapsto-\mathsf{j}(\{g\,{}_{\boldsymbol{\lambda},\boldsymbol{z}}f\})\) also satisfies the Leibniz rules \eqref{eq:scalar-leibniz}, so skewsymmetry follows from uniqueness.
\end{proof}

This lemma remains valid for the additive case \(r=0\).

\begin{proposition}\label{prop:commutative-poisson-jet-extensions}
Let \(C\) be a unital commutative Poisson algebra. For \(\boldsymbol{\nu}\in\mathbb Z^r\), write \(\iota_{\boldsymbol{\nu}}\) also for the composite
\[
C\xrightarrow{c\mapsto\boldsymbol{\partial}^{\boldsymbol{0}}c}\mathcal J_\infty^{(d),\mathrm{comm}}C\xrightarrow{\iota_{\boldsymbol{\nu}}}\bigotimes_{\boldsymbol{\kappa}\in\mathbb Z^r}\mathcal J_\infty^{(d),\mathrm{comm}}C.
\]

With the actions of \(\partial_a,S_b\) defined by \eqref{eq:lattice-free-product-actions}, \(\bigotimes_{\boldsymbol{\nu}\in\mathbb Z^r}\mathcal J_\infty^{(d),\mathrm{comm}}C\) has a unique \textup{additive-multiplicative PVA structure} satisfying, for \(c,c'\in C\), \(\boldsymbol{\nu},\boldsymbol{\kappa}\in\mathbb Z^r\) and \(\boldsymbol{\alpha},\boldsymbol{\beta}\in\mathbb Z_{\geq0}^d\),
\begin{equation}\label{eq:scalar-poisson-jet-extension}
\{\iota_{\boldsymbol{\nu}}(\boldsymbol{\partial}^{\boldsymbol{\alpha}}c)\,{}_{\boldsymbol{\lambda},\boldsymbol{z}}\,\iota_{\boldsymbol{\kappa}}(\boldsymbol{\partial}^{\boldsymbol{\beta}}c')\}=(-\boldsymbol{\lambda})^{\boldsymbol{\alpha}}\boldsymbol{z}^{\boldsymbol{\kappa}-\boldsymbol{\nu}}(\boldsymbol{\lambda}+\boldsymbol{\partial})^{\boldsymbol{\beta}}\iota_{\boldsymbol{\kappa}}(\{c,c'\}).
\end{equation}
For \(r=0\), the corresponding formula determines a unique \textup{additive PVA structure} on \(\mathcal J_\infty^{(d),\mathrm{comm}}C\).
\end{proposition}

\begin{proof}
The proof is analogous to that of Proposition~\ref{prop:poisson-jet-extensions}, using Lemmas~\ref{lem:scalar-bracket-extension} and \ref{lem:scalar-jacobiator-reduction}(ii) in place of Theorem~\ref{thm:generator-criterion}. Let \(\iota\) and \(I\) be as in the construction of \eqref{eq:jet-tensor-product-presentation}. Choose a \(\mathbb C\)-basis of \(C\), whose image under \(\iota\) freely generates \(\operatorname{Sym}_{\mathbb C}(\bigoplus_{\boldsymbol{\alpha},\boldsymbol{\nu}}C)\) as a commutative differential-difference algebra. The values
\[
\{\iota(c)\,{}_{\boldsymbol{\lambda},\boldsymbol{z}}\,\iota(c')\}=\iota(\{c,c'\}),\qquad c,c'\in C,
\]
together with the sesquilinearity identities \eqref{eq:scalar-sesquilinearity}, determine the values on pairs of polynomial generators for the application of Lemma~\ref{lem:scalar-bracket-extension}. By \eqref{eq:scalar-jacobiator}, the Jacobiator on \(\iota(c),\iota(c'),\iota(c'')\), for \(c,c',c''\in C\), is the image under \(\iota\) of the Jacobiator on \(C\), hence vanishes. By sesquilinearity, it vanishes on triples of polynomial generators, so the Jacobi identity follows from Lemma~\ref{lem:scalar-jacobiator-reduction}(ii). By Lemma~\ref{lem:jet-bracket-descent}(ii), with
\[
\mathcal G=\iota(C),\qquad
\mathcal R=\{\iota(ab)-\iota(a)\iota(b),\ \iota(1_C)-1\mid a,b\in C\},
\]
the resulting PVA structure descends to \(\operatorname{Sym}_{\mathbb C}(\bigoplus_{\boldsymbol{\alpha},\boldsymbol{\nu}}C)/I\), since the Poisson bracket on \(C\) satisfies the Leibniz rule. Under the isomorphism \eqref{eq:jet-tensor-product-presentation}, the bracket on the tensor product of commutative jet algebras satisfies \eqref{eq:scalar-poisson-jet-extension} by sesquilinearity \eqref{eq:scalar-sesquilinearity}. Uniqueness follows from Lemma~\ref{lem:scalar-bracket-extension}(ii). For \(r=0\), the same proof applies with the shifts and multiplicative parameters omitted.
\end{proof}

For the case \(d=1\), \(r=0\) of Propositions~\ref{prop:poisson-jet-extensions} and \ref{prop:commutative-poisson-jet-extensions}, see \cite[Lemma~4.5 and (4.4)]{BFM25}.

Denote by \(\mathtt{DPA}\) and \(\mathtt{PA}\) the categories of unital double Poisson algebras and Poisson algebras over \(\mathbb C\), respectively. For fixed \(d,r\), denote by \(\mathtt{DPVA}_{d,r}\) and \(\mathtt{PVA}_{d,r}\) the categories of additive-multiplicative DPVAs and PVAs with \(d\) specified derivations and \(r\) specified automorphisms, respectively (additive DPVAs and PVAs for \(r=0\)). The morphisms are unital \(\mathbb C\)-algebra homomorphisms preserving the respective brackets and, in \(\mathtt{DPVA}_{d,r}\) and \(\mathtt{PVA}_{d,r}\), commuting with each \(\partial_a\) and \(S_b\).

For \(N\geq1\), by Theorem~\ref{thm:representation-pva} and Corollary~\ref{cor:ordinary-representation-poisson}, we have functors
\[
(-)_N:\mathtt{DPA}\longrightarrow\mathtt{PA},
\qquad
(-)_N:\mathtt{DPVA}_{d,r}\longrightarrow\mathtt{PVA}_{d,r},
\]
with the brackets \eqref{eq:ordinary-representation-poisson} and \eqref{eq:induced-representation-bracket}, respectively. For a morphism \(f:V\to W\) in \(\mathtt{DPA}\) or \(\mathtt{DPVA}_{d,r}\), the induced homomorphism \(f_N:V_N\to W_N\), \(v_{ij}\mapsto(f(v))_{ij}\), preserves the brackets by \eqref{eq:ordinary-representation-poisson}, \eqref{eq:induced-representation-bracket} and the Leibniz rules.

Propositions~\ref{prop:poisson-jet-extensions} and \ref{prop:commutative-poisson-jet-extensions} give functors
\[
\begin{gathered}
*_{\boldsymbol\nu\in\mathbb Z^r}\mathcal J_\infty^{(d)}(-):\mathtt{DPA}\longrightarrow\mathtt{DPVA}_{d,r},\\[4pt]
\bigotimes_{\boldsymbol\nu\in\mathbb Z^r}\mathcal J_\infty^{(d),\mathrm{comm}}(-):\mathtt{PA}\longrightarrow\mathtt{PVA}_{d,r},
\end{gathered}
\]
with the brackets \eqref{eq:double-poisson-jet-extension} and \eqref{eq:scalar-poisson-jet-extension}, respectively. For morphisms \(f:A\to A'\) in \(\mathtt{DPA}\) and \(g:C\to C'\) in \(\mathtt{PA}\), the homomorphisms \(*_{\boldsymbol\nu}\mathcal J_\infty^{(d)}f\) and \(\bigotimes_{\boldsymbol\nu}\mathcal J_\infty^{(d),\mathrm{comm}}g\) preserve the brackets by \eqref{eq:double-poisson-jet-extension}, \eqref{eq:scalar-poisson-jet-extension} and the Leibniz rules.

\begin{theorem}\label{thm:poisson-functorial-jet-representation}
For \(N\geq1\), the following diagram of functors commutes up to the natural isomorphism whose component at \(A\) is \eqref{eq:functorial-lattice-representation}:
\[
\begin{array}{ccc}
\mathtt{DPVA}_{d,r}&\xleftarrow{\ *_{\boldsymbol\nu\in\mathbb Z^r}\mathcal J_\infty^{(d)}(-)\ }&\mathtt{DPA}\\[10pt]
{\scriptstyle(-)_N}\big\downarrow&&\big\downarrow{\scriptstyle(-)_N}\\[10pt]
\mathtt{PVA}_{d,r}&\xleftarrow{\ \bigotimes_{\boldsymbol\nu\in\mathbb Z^r}\mathcal J_\infty^{(d),\mathrm{comm}}(-)\ }&\mathtt{PA}.
\end{array}
\]
For \(r=0\), the natural isomorphism is given by \eqref{eq:functorial-jet-representation} (cf. \cite[Theorem~4.7]{BFM25} for \(d=1\), \(r=0\)).
\end{theorem}

\begin{proof}
Let \(A\in\mathtt{DPA}\) and denote by \(\Phi_A\) the isomorphism \eqref{eq:functorial-lattice-representation}. Extend \(\Phi_A\) \(\mathbb C[\boldsymbol{\lambda},\boldsymbol{z}^{\pm1}]\)-linearly. With \(\iota_{\boldsymbol\nu}\) as in Propositions~\ref{prop:poisson-jet-extensions} and \ref{prop:commutative-poisson-jet-extensions} for \(A\) and \(C=A_N\), respectively, for \(a,b\in A\), \(\boldsymbol\nu,\boldsymbol\kappa\in\mathbb Z^r\) and \(1\leq i_s,j_s\leq N\), \(s=1,2\), by the formula \eqref{eq:scalar-poisson-jet-extension} with \(C=A_N\) and \(\boldsymbol\alpha=\boldsymbol\beta=\boldsymbol0\), the formula \eqref{eq:ordinary-representation-poisson} for the bracket on \(A_N\), and the isomorphism \(\Phi_A\) in \eqref{eq:functorial-lattice-representation},
\[
\begin{aligned}
\Phi_A\bigl(\{\iota_{\boldsymbol\nu}(a_{i_1j_1})\,{}_{\boldsymbol\lambda,\boldsymbol z}\,\iota_{\boldsymbol\kappa}(b_{i_2j_2})\}\bigr)
&=\boldsymbol z^{\boldsymbol\kappa-\boldsymbol\nu}\Phi_A\bigl(\iota_{\boldsymbol\kappa}(\{a_{i_1j_1},b_{i_2j_2}\})\bigr)\\
&=\boldsymbol z^{\boldsymbol\kappa-\boldsymbol\nu}\bigl((\iota_{\boldsymbol\kappa}\otimes\iota_{\boldsymbol\kappa})\{\!\{a,b\}\!\}\bigr)_{i_2j_1,i_1j_2}.
\end{aligned}
\]
On the other hand, by the formula \eqref{eq:induced-representation-bracket} for the induced bracket and \eqref{eq:double-poisson-jet-extension} with \(\boldsymbol\alpha=\boldsymbol\beta=\boldsymbol0\),
\[
\{(\iota_{\boldsymbol\nu}(a))_{i_1j_1}\,{}_{\boldsymbol\lambda,\boldsymbol z}\,(\iota_{\boldsymbol\kappa}(b))_{i_2j_2}\}=\boldsymbol z^{\boldsymbol\kappa-\boldsymbol\nu}\bigl((\iota_{\boldsymbol\kappa}\otimes\iota_{\boldsymbol\kappa})\{\!\{a,b\}\!\}\bigr)_{i_2j_1,i_1j_2}.
\]
Since \(\Phi_A\) commutes with each \(\partial_a\) and \(S_b\), we have \(\Phi_A\mathsf j=\mathsf j\Phi_A\). By sesquilinearity \eqref{eq:scalar-sesquilinearity}, the Leibniz rules \eqref{eq:scalar-leibniz} and Lemma~\ref{lem:scalar-bracket-extension}(ii), \(\Phi_A\) is an isomorphism in \(\mathtt{PVA}_{d,r}\). Naturality follows from Proposition~\ref{prop:functorial-lattice-representation}. For \(r=0\), the same argument applies to \eqref{eq:functorial-jet-representation}.
\end{proof}

\section{Noncommutative Hamiltonian formalism}\label{sec:noncommutative-hamiltonian-formalism}

\subsection{Local functionals and Hamiltonian vector fields}\label{sec:local-functionals}

Let \(V\) be an associative differential-difference algebra. For \(f,g\in V\), write \([f,g]\coloneqq fg-gf\), and denote by \([V,V]\) the linear span of the commutators.

\begin{definition}\label{def:local-functionals}
The \textit{space of local functionals} of \(V\) is the quotient vector space
\begin{equation}\label{eq:local-functionals}
\mathcal F(V)\coloneqq 
\frac{V}{[V,V]+\sum_{a=1}^{d}\partial_aV+
\sum_{b=1}^{r}(S_b-\operatorname{id})V}.
\end{equation}
Denote by \(\int:V\to\mathcal F(V)\) the quotient map (cf. \cite[\S~3.2]{DSKV15} and \cite[\S\S~6.1--6.2]{FV23}).
\end{definition}

For \(f,g\in V\), \(1\leq a\leq d\) and \(1\leq b\leq r\), the equalities \(\int\partial_a(fg)=0\) and \(\int S_b(fS_b^{-1}g)=\int fS_b^{-1}g\) imply \(\int(\partial_af)g=-\int f\partial_ag\) and \(\int(S_bf)g=\int fS_b^{-1}g\). Iterating these identities, we obtain the following integration by parts formula for \(\boldsymbol\alpha\in\mathbb Z_{\geq0}^d\) and \(\boldsymbol\nu\in\mathbb Z^r\):
\begin{equation}\label{eq:mixed-integration-by-parts}
\int(\boldsymbol{\partial}^{\boldsymbol{\alpha}} \boldsymbol{S}^{\boldsymbol{\nu}} f)g
=\int f(-\boldsymbol{\partial})^{\boldsymbol{\alpha}} \boldsymbol{S}^{-\boldsymbol{\nu}}g.
\end{equation}

We next consider the action on \(\mathcal F(V)\) of the derivations of \(V\) commuting with \(\partial_a\) and \(S_b\).

\begin{definition}\label{def:evolutionary-derivation}
Let \(\operatorname{Der}_{\mathbb C}(V)\) be the Lie algebra of \(\mathbb C\)-linear derivations of \(V\). Set
\[
\operatorname{Vect}^{\boldsymbol{\partial},\boldsymbol{S}}(V)
\coloneqq \left\{X\in\operatorname{Der}_{\mathbb C}(V)\ \middle|\
\begin{aligned}
X\partial_a&=\partial_aX\quad (1\leq a\leq d),\\
XS_b&=S_bX\quad (1\leq b\leq r)
\end{aligned}\right\}.
\]
The elements of \(\operatorname{Vect}^{\boldsymbol{\partial},\boldsymbol{S}}(V)\) are called \textit{evolutionary vector fields} (cf. \cite[\S~3.4]{DSKV15} and \cite[\S~6.2]{FV23}).
\end{definition}

The evolutionary vector fields form a Lie subalgebra of \(\operatorname{Der}_{\mathbb C}(V)\) under the commutator. For each \(X\in\operatorname{Vect}^{\boldsymbol{\partial},\boldsymbol{S}}(V)\), we have \(X(\ker\int)\subseteq\ker\int\), since, for \(f,g\in V\), \(X([f,g])=[X(f),g]+[f,X(g)]\) and \(X\) commutes with \(\partial_a,S_b\). Thus there is a Lie algebra homomorphism
\begin{equation}\label{eq:evolutionary-functional-action}
\begin{aligned}
\operatorname{Vect}^{\boldsymbol{\partial},\boldsymbol{S}}(V)&\longrightarrow\operatorname{End}_{\mathbb C}(\mathcal F(V)),\\
X&\longmapsto\left(\int f\longmapsto\int X(f)\right).
\end{aligned}
\end{equation}

For the Lie algebra of local functionals and its action in the single-derivation and single-automorphism cases, respectively, see \cite[Theorem~3.6(e)--(g)]{DSKV15} and \cite[Theorem~6.2(e)--(g)]{FV23}.

Let \(m_2:V^{\otimes2}\to V\) denote multiplication, and extend \(m_2\) and \(\int\) \(\mathbb C[\boldsymbol\lambda,\boldsymbol z^{\pm1}]\)-linearly.

\begin{lemma}\label{lem:local-functional-identities}
For \(p\in V^{\otimes2}[\boldsymbol\lambda,\boldsymbol z^{\pm1}]\), we have
\begin{equation}\label{eq:local-functional-J}
\left.\int m_2\mathsf{J}(p)\right|_{\boldsymbol{\lambda}=\boldsymbol{0},\boldsymbol{z}=\boldsymbol{1}}
=\left.\int m_2(p)\right|_{\boldsymbol{\lambda}=\boldsymbol{0},\boldsymbol{z}=\boldsymbol{1}}.
\end{equation}
\end{lemma}

\begin{proof}
By \(\mathbb C\)-linearity, it suffices to consider \(p=\boldsymbol\lambda^{\boldsymbol\alpha}\boldsymbol z^{\boldsymbol\nu}(x\otimes y)\), with \(x,y\in V\). By the definition \eqref{eq:coefficient-involution} of \(\mathsf J\) and the identities \(\int\partial_a f=0\), \(\int S_b f=\int f\) and \(\int fg=\int gf\) for \(f,g\in V\) from \eqref{eq:local-functionals},
\[
\left.\int m_2\mathsf{J}(p)\right|_{\boldsymbol{\lambda}=\boldsymbol{0},\boldsymbol{z}=\boldsymbol{1}}
=\int(-\boldsymbol{\partial})^{\boldsymbol{\alpha}} \boldsymbol{S}^{-\boldsymbol{\nu}}(yx)
=\delta_{\boldsymbol{\alpha},\boldsymbol{0}}\int xy
=\left.\int m_2(p)\right|_{\boldsymbol{\lambda}=\boldsymbol{0},\boldsymbol{z}=\boldsymbol{1}}.
\]
\end{proof}

Suppose that \(V\) is endowed with a double \((\boldsymbol\lambda,\boldsymbol z)\)-bracket. Define the linear map \(\{-\,{}_{\boldsymbol\lambda,\boldsymbol z}\,-\}:V\otimes V\to V[\boldsymbol\lambda,\boldsymbol z^{\pm1}]\) by setting, for \(f,g\in V\),
\[
\{f\,{}_{\boldsymbol\lambda,\boldsymbol z}\,g\}\coloneqq m_2\{\!\{f\,{}_{\boldsymbol\lambda,\boldsymbol z}\,g\}\!\}.
\]

Since \(m_2\partial_a=\partial_am_2\) and \(m_2S_b=S_bm_2\), the sesquilinearity identities \eqref{eq:sesquilinearity} hold for \(\{-\,{}_{\boldsymbol\lambda,\boldsymbol z}\,-\}\) as well. By the left Leibniz rule \eqref{eq:left-leibniz}, for each \(f\in V\), the map \(\{f\,{}_{\boldsymbol\lambda,\boldsymbol z}\,-\}:V\to V[\boldsymbol\lambda,\boldsymbol z^{\pm1}]\) is a derivation.

\begin{lemma}\label{lem:contracted-bracket-descent}
For \(f,g,h\in V\), we have \(\{[f,g]\,{}_{\boldsymbol\lambda,\boldsymbol z}\,h\}=0\).
In particular, the map \(\{-\,{}_{\boldsymbol\lambda,\boldsymbol z}\,-\}\) induces a linear map
\[
(V/[V,V])\otimes V\longrightarrow V[\boldsymbol\lambda,\boldsymbol z^{\pm1}].
\]
\end{lemma}

\begin{proof}
For \(v\in V\) and \(p\in V^{\otimes2}[\boldsymbol\lambda,\boldsymbol z^{\pm1}]\), applying \(m_2\) to \eqref{eq:J-conversion} with \((a_1,a_2)=(1,v)\) and \((v,1)\), we have \(m_2\mathsf J(\mathsf J(p)\triangleleft v)=m_2\mathsf J(v\triangleright\mathsf J(p))\).
Hence, by the right Leibniz rule \eqref{eq:right-leibniz}, for \(f,g,h\in V\),
\begin{leftdisplay}%
\begin{align*}
\{fg\,{}_{\boldsymbol\lambda,\boldsymbol z}\,h\}
&=m_2\mathsf J\bigl(\mathsf J(\{\!\{f\,{}_{\boldsymbol\lambda,\boldsymbol z}\,h\}\!\})\triangleleft g\bigr)
+m_2\mathsf J\bigl(f\triangleright\mathsf J(\{\!\{g\,{}_{\boldsymbol\lambda,\boldsymbol z}\,h\}\!\})\bigr)\\
&=m_2\mathsf J\bigl(g\triangleright\mathsf J(\{\!\{f\,{}_{\boldsymbol\lambda,\boldsymbol z}\,h\}\!\})\bigr)
+m_2\mathsf J\bigl(\mathsf J(\{\!\{g\,{}_{\boldsymbol\lambda,\boldsymbol z}\,h\}\!\})\triangleleft f\bigr)
=\{gf\,{}_{\boldsymbol\lambda,\boldsymbol z}\,h\}.
\qedhere
\end{align*}
\end{leftdisplay}
\end{proof}

\begin{proposition}\label{prop:local-functional-action}
Let \(V\) be endowed with a \textup{double \((\boldsymbol{\lambda},\boldsymbol{z})\)-bracket}. There is a linear map given, for \(f,g\in V\), by
\begin{equation}\label{eq:local-functional-action}
\begin{aligned}
\mathcal F(V)&\longrightarrow\operatorname{Vect}^{\boldsymbol{\partial},\boldsymbol{S}}(V),\\
\int f&\longmapsto Q_{\int f},\qquad Q_{\int f}(g)\coloneqq \left.\{f\,{}_{\boldsymbol{\lambda},\boldsymbol{z}}\,g\}
\right|_{\boldsymbol{\lambda}=\boldsymbol{0},\boldsymbol{z}=\boldsymbol{1}}.
\end{aligned}
\end{equation}
The assignment \(\int f\mapsto Q_{\int f}\) in \eqref{eq:local-functional-action}, together with the action of evolutionary vector fields on \(\mathcal F(V)\) in \eqref{eq:evolutionary-functional-action}, induces a bilinear bracket
\begin{equation}\label{eq:local-functional-bracket}
\begin{aligned}
\{-,-\}:\mathcal F(V)\otimes\mathcal F(V)&\longrightarrow\mathcal F(V),\\
\int f\otimes\int g&\longmapsto\left\{\int f,\int g\right\}\coloneqq\int Q_{\int f}(g).
\end{aligned}
\end{equation}
If the \textup{double \((\boldsymbol{\lambda},\boldsymbol{z})\)-bracket} on \(V\) satisfies the \textup{skewsymmetry identity} \eqref{eq:skewsymmetry}, then the bracket \(\{-,-\}\) in \(\eqref{eq:local-functional-bracket}\) is skewsymmetric.
\end{proposition}

\begin{proof}
For \(f,g\in V\), by Lemma~\ref{lem:contracted-bracket-descent} and sesquilinearity in the first argument, \(Q_{\int f}(g)\) is independent of the representative \(f\). Since \(\{f\,{}_{\boldsymbol\lambda,\boldsymbol z}\,-\}\) is a derivation, so is \(Q_{\int f}\). By sesquilinearity in the second argument, \(Q_{\int f}\) commutes with \(\partial_a,S_b\).

Since \(Q_{\int f}\) is an evolutionary vector field, its action \eqref{eq:evolutionary-functional-action} on \(\mathcal F(V)\) implies that \(\int Q_{\int f}(g)\) is independent of the representative \(g\). Thus the bracket \eqref{eq:local-functional-bracket} is well defined. If the double \((\boldsymbol\lambda,\boldsymbol z)\)-bracket is skewsymmetric, then, by \eqref{eq:skewsymmetry} and Lemma~\ref{lem:local-functional-identities},
\begin{leftdisplay}%
\begin{align*}
\left\{\int f,\int g\right\}
&=\left.\int m_2\{\!\{f\,{}_{\boldsymbol\lambda,\boldsymbol z}\,g\}\!\}\right|_{\boldsymbol\lambda=\boldsymbol0,\boldsymbol z=\boldsymbol1}
=-\left.\int m_2\mathsf J\bigl(\{\!\{g\,{}_{\boldsymbol\lambda,\boldsymbol z}\,f\}\!\}\bigr)\right|_{\boldsymbol\lambda=\boldsymbol0,\boldsymbol z=\boldsymbol1}\\
&=-\left.\int m_2\{\!\{g\,{}_{\boldsymbol\lambda,\boldsymbol z}\,f\}\!\}\right|_{\boldsymbol\lambda=\boldsymbol0,\boldsymbol z=\boldsymbol1}
=-\left\{\int g,\int f\right\}.
\qedhere
\end{align*}
\end{leftdisplay}
\end{proof}

For \(f\in V\), extend \(\{f\,{}_{\boldsymbol\lambda,\boldsymbol z}\,-\}\) linearly to \(V^{\otimes2}\) by setting, for \(a,b\in V\),
\begin{equation}\label{eq:contracted-bracket-tensor-extension}
\{f\,{}_{\boldsymbol\lambda,\boldsymbol z}\,a\otimes b\}
\coloneqq \{f\,{}_{\boldsymbol\lambda,\boldsymbol z}\,a\}\otimes b
+a\otimes\{f\,{}_{\boldsymbol\lambda,\boldsymbol z}\,b\}.
\end{equation}
As for the maps in \eqref{eq:second-input-extensions} and \eqref{eq:first-input-extensions}, we extend \(\{\!\{-\,{}_{\boldsymbol\lambda,\boldsymbol z}\,-\}\!\}\) and \(\{-\,{}_{\boldsymbol\lambda,\boldsymbol z}\,-\}\) on \(V\otimes V\) and the map in \eqref{eq:contracted-bracket-tensor-extension} linearly over polynomial--Laurent algebras in additional independent variables.

\begin{lemma}\label{lem:hamiltonian-bracket-preservation}
Let \(V\) be an \textup{associative differential-difference algebra} endowed with a \textup{skewsymmetric double \((\boldsymbol\lambda,\boldsymbol z)\)-bracket}. For \(f,g,h\in V\),
\begin{leftdisplay}%
\begin{align}
&\bigl\{f\,{}_{\boldsymbol\lambda_1,\boldsymbol z_1}\,\{\!\{g\,{}_{\boldsymbol\lambda_2,\boldsymbol z_2}\,h\}\!\}\bigr\}
-\bigl\{\!\bigl\{g\,{}_{\boldsymbol\lambda_2,\boldsymbol z_2}\,\{f\,{}_{\boldsymbol\lambda_1,\boldsymbol z_1}\,h\}\bigr\}\!\bigr\}
-\left.\bigl\{\!\bigl\{\{f\,{}_{\boldsymbol\lambda_1,\boldsymbol z_1}\,g\}\,{}_{\boldsymbol\lambda,\boldsymbol z}\,h\bigr\}\!\bigr\}\right|_{\substack{\boldsymbol\lambda=\boldsymbol\lambda_1+\boldsymbol\lambda_2\\ \boldsymbol z=\boldsymbol z_1\boldsymbol z_2}}\notag\\
&=(m_2\otimes\operatorname{id})\{\!\{f\,{}_{\boldsymbol\lambda_1,\boldsymbol z_1}\,g\,{}_{\boldsymbol\lambda_2,\boldsymbol z_2}\,h\}\!\}
-(\operatorname{id}\otimes m_2)\{\!\{g\,{}_{\boldsymbol\lambda_2,\boldsymbol z_2}\,f\,{}_{\boldsymbol\lambda_1,\boldsymbol z_1}\,h\}\!\}.
\label{eq:contracted-bracket-jacobiator}
\end{align}
\end{leftdisplay}
\end{lemma}

For the additive and multiplicative cases, see \cite[Lemma~3.5, (3.16)]{DSKV15} and \cite[Lemma~6.1, (6.3)]{FV23}, respectively.

\begin{proof}
By the extension \eqref{eq:contracted-bracket-tensor-extension} of the bracket \(\{f\,{}_{\boldsymbol\lambda,\boldsymbol z}-\}\) to \(V^{\otimes2}\) and the \(L\)- and \(R\)-extensions of the double bracket to \(V\otimes V^{\otimes2}\) in \eqref{eq:second-input-extensions}, the first term on the left-hand side of \eqref{eq:contracted-bracket-jacobiator} is
\[
(m_2\otimes\operatorname{id})\bigl\{\!\bigl\{f\,{}_{\boldsymbol\lambda_1,\boldsymbol z_1}\,\{\!\{g\,{}_{\boldsymbol\lambda_2,\boldsymbol z_2}\,h\}\!\}\bigr\}\!\bigr\}_L
+(\operatorname{id}\otimes m_2)\bigl\{\!\bigl\{f\,{}_{\boldsymbol\lambda_1,\boldsymbol z_1}\,\{\!\{g\,{}_{\boldsymbol\lambda_2,\boldsymbol z_2}\,h\}\!\}\bigr\}\!\bigr\}_R.
\]
By the left Leibniz rule \eqref{eq:left-leibniz}, the second term is
\[
-(m_2\otimes\operatorname{id})\bigl\{\!\bigl\{g\,{}_{\boldsymbol\lambda_2,\boldsymbol z_2}\,\{\!\{f\,{}_{\boldsymbol\lambda_1,\boldsymbol z_1}\,h\}\!\}\bigr\}\!\bigr\}_R
-(\operatorname{id}\otimes m_2)\bigl\{\!\bigl\{g\,{}_{\boldsymbol\lambda_2,\boldsymbol z_2}\,\{\!\{f\,{}_{\boldsymbol\lambda_1,\boldsymbol z_1}\,h\}\!\}\bigr\}\!\bigr\}_L.
\]
By the right Leibniz rule in Lemma~\ref{lem:right-leibniz-comparison} and the \(L\)- and \(R\)-extensions of the double bracket to \(V^{\otimes2}\otimes V\) in \eqref{eq:first-input-extensions}, the third term, before the substitution of parameters, is
\[
-(m_2\otimes\operatorname{id})\bigl\{\!\bigl\{\{\!\{f\,{}_{\boldsymbol\lambda_1,\boldsymbol z_1}\,g\}\!\}\,{}_{\boldsymbol\lambda,\boldsymbol z}\,h\bigr\}\!\bigr\}_L
-(\operatorname{id}\otimes m_2)\bigl\{\!\bigl\{\{\!\{f\,{}_{\boldsymbol\lambda_1,\boldsymbol z_1}\,g\}\!\}\,{}_{\boldsymbol\lambda,\boldsymbol z}\,h\bigr\}\!\bigr\}_R.
\]
After the substitution in \eqref{eq:contracted-bracket-jacobiator}, apply Lemma~\ref{lem:exchanged-insertion} to the last \(R\)-bracket. Grouping the terms with \(m_2\otimes\operatorname{id}\) and \(\operatorname{id}\otimes m_2\), we obtain the right-hand side of \eqref{eq:contracted-bracket-jacobiator} by the defining formula \eqref{eq:jacobiator} for the Jacobiator.
\end{proof}

\begin{proposition}\label{thm:local-functional-lie-algebra}
Let \(V\) be an \textup{additive-multiplicative DPVA}. The bracket \eqref{eq:local-functional-bracket} is a Lie bracket on \(\mathcal F(V)\), and the map \(\int f\mapsto Q_{\int f}\) in \eqref{eq:local-functional-action} is a Lie algebra homomorphism, i.e., for \(f,g\in V\),
\begin{equation}\label{eq:local-functional-lie-action}
[Q_{\int f},Q_{\int g}]=Q_{\{\int f,\int g\}}.
\end{equation}
\end{proposition}

\begin{proof}
By the double Jacobi identity \eqref{eq:double-jacobi}, the right-hand side of \eqref{eq:contracted-bracket-jacobiator} vanishes. For \(f,g,h\in V\), evaluating \eqref{eq:contracted-bracket-jacobiator} at \((\boldsymbol\lambda_1,\boldsymbol z_1)=(\boldsymbol0,\boldsymbol1)\), so that \((\boldsymbol\lambda,\boldsymbol z)=(\boldsymbol\lambda_2,\boldsymbol z_2)\) in its third term, we obtain from the definition \eqref{eq:local-functional-action} of \(Q_{\int f}\) and the extension \eqref{eq:contracted-bracket-tensor-extension} of the bracket to \(V^{\otimes2}\),
\[
(Q_{\int f}\otimes\operatorname{id}+\operatorname{id}\otimes Q_{\int f})
\{\!\{g\,{}_{\boldsymbol\lambda_2,\boldsymbol z_2}\,h\}\!\}
=\{\!\{Q_{\int f}(g)\,{}_{\boldsymbol\lambda_2,\boldsymbol z_2}\,h\}\!\}
+\{\!\{g\,{}_{\boldsymbol\lambda_2,\boldsymbol z_2}\,Q_{\int f}(h)\}\!\}.
\]
Applying \(m_2\) to this identity and evaluating at \((\boldsymbol\lambda_2,\boldsymbol z_2)=(\boldsymbol0,\boldsymbol1)\), since \(Q_{\int f}\) is a derivation, we have
\[
[Q_{\int f},Q_{\int g}](h)=Q_{\int Q_{\int f}(g)}(h)=Q_{\{\int f,\int g\}}(h).
\]
Applying \(\int\) to this identity proves the Jacobi identity for \eqref{eq:local-functional-bracket}. Skewsymmetry follows from Proposition~\ref{prop:local-functional-action}.
\end{proof}

For an additive-multiplicative DPVA \(V\) and \(\int f\in\mathcal F(V)\), the evolutionary vector field \(Q_{\int f}\) in \eqref{eq:local-functional-action} is called the \textit{Hamiltonian vector field} of \(\int f\).

\subsection{Evolutionary vector fields and variational derivatives}\label{sec:evolutionary-derivations}

Let \(V\) be the free associative differential-difference algebra on \(u_1,\ldots,u_\ell\) of Section~\ref{sec:free-dd-algebras}. On the free algebra, evolutionary vector fields are determined by their values on \(u_1,\ldots,u_\ell\), and the variational differential \eqref{eq:variational-differential} expresses their action on \(\mathcal F(V)\). For \(\boldsymbol{P}=(P_i)_{i=1}^{\ell}\in V^\ell\), let \(X_{\boldsymbol{P}}\) be the unique derivation of \(V\) determined, for \(1\leq i\leq\ell\), \(\boldsymbol{\alpha}\in\mathbb Z_{\geq0}^d\) and \(\boldsymbol{\nu}\in\mathbb Z^r\), by
\[
X_{\boldsymbol{P}}(u_{i,\boldsymbol{\nu}}^{(\boldsymbol{\alpha})})=\boldsymbol{\partial}^{\boldsymbol{\alpha}}\boldsymbol{S}^{\boldsymbol{\nu}}P_i.
\]

For \(\boldsymbol{P}\in V^\ell\) and \(f\in V\), applying \eqref{eq:derivation-on-words} to \(X_{\boldsymbol P}\) and substituting \eqref{eq:partial-derivative-word} for the partial derivatives yields
\begin{equation}\label{eq:evolutionary-derivation-word}
X_{\boldsymbol{P}}(f)=\sum_{i,\boldsymbol{\alpha},\boldsymbol{\nu}}
\left(\partial f/\partial u_{i,\boldsymbol{\nu}}^{(\boldsymbol{\alpha})}\right)_{(1)}
(\boldsymbol{\partial}^{\boldsymbol{\alpha}}\boldsymbol{S}^{\boldsymbol{\nu}}P_i)
\left(\partial f/\partial u_{i,\boldsymbol{\nu}}^{(\boldsymbol{\alpha})}\right)_{(2)}.
\end{equation}

\begin{proposition}\label{prop:free-evolutionary-derivations}
The assignment
\[
\begin{aligned}
V^\ell&\longrightarrow\operatorname{Vect}^{\boldsymbol{\partial},\boldsymbol{S}}(V),\\
\boldsymbol{P}&\longmapsto X_{\boldsymbol{P}}
\end{aligned}
\]
is an isomorphism of vector spaces. Under this isomorphism, the commutator bracket corresponds to the Lie bracket on \(V^\ell\) given, for \(\boldsymbol{P},\boldsymbol{Q}\in V^\ell\) and \(1\leq i\leq\ell\), by
\begin{equation}\label{eq:characteristic-lie-bracket}
[\boldsymbol{P},\boldsymbol{Q}]_i=X_{\boldsymbol{P}}(Q_i)-X_{\boldsymbol{Q}}(P_i).
\end{equation}
\end{proposition}

\begin{proof}
By the actions of \(\partial_a,S_b\) on the free associative generators in \eqref{eq:free-algebra-actions}, for \(1\leq a\leq d\) and \(1\leq b\leq r\), the derivations \([X_{\boldsymbol{P}},\partial_a]\) and \(S_b^{-1}X_{\boldsymbol{P}}S_b-X_{\boldsymbol{P}}\) vanish on these generators. Hence \(X_{\boldsymbol{P}}\in\operatorname{Vect}^{\boldsymbol{\partial},\boldsymbol{S}}(V)\). The assignment \(\boldsymbol{P}\mapsto X_{\boldsymbol{P}}\) is linear, with inverse \(X\mapsto(X(u_i))_{i=1}^{\ell}\). For \(\boldsymbol{P},\boldsymbol{Q}\in V^\ell\) and \(1\leq i\leq\ell\),
\[
[X_{\boldsymbol{P}},X_{\boldsymbol{Q}}](u_i)=X_{\boldsymbol{P}}(Q_i)-X_{\boldsymbol{Q}}(P_i).
\qedhere
\]
\end{proof}

For an evolutionary vector field \(X\), the tuple \(\boldsymbol{P}=(X(u_i))_{i=1}^{\ell}\) is called its \textit{characteristic}. Recall that \(u_i=u_{i,\boldsymbol{0}}^{(\boldsymbol{0})}\) and \(u_{i,\boldsymbol{\nu}}^{(\boldsymbol{\alpha})}=\boldsymbol{\partial}^{\boldsymbol{\alpha}}\boldsymbol{S}^{\boldsymbol{\nu}}u_i\).

For \(\boldsymbol{P},\boldsymbol{F}\in V^\ell\), write \(\boldsymbol{P}\cdot \boldsymbol{F}\coloneqq \sum_{i=1}^{\ell}P_iF_i\). By the cyclicity of \(\int\), we have \(\int\boldsymbol{P}\cdot\boldsymbol{F}=\int\boldsymbol{F}\cdot\boldsymbol{P}\).

\begin{definition}\label{def:variational-derivative}
For \(1\leq i\leq\ell\), the \textit{variational derivative} \(\delta/\delta u_i:V\to V^{\otimes2}\) is the linear map
\begin{equation}\label{eq:variational-derivative}
\frac{\delta f}{\delta u_i}
\coloneqq 
\sum_{\boldsymbol{\alpha},\boldsymbol{\nu}}
(-\boldsymbol{\partial})^{\boldsymbol{\alpha}} \boldsymbol{S}^{-\boldsymbol{\nu}}
\bigl(\partial f/\partial u_{i,\boldsymbol{\nu}}^{(\boldsymbol{\alpha})}\bigr)
\end{equation}
for \(f\in V\) (cf. \cite[(3.35)]{DSKV15} and \cite[(6.15)]{FV23}). The derivations and shifts act diagonally on \(V^{\otimes2}\) as in \eqref{eq:tensor-actions}. The sum over \(\boldsymbol{\alpha}\in\mathbb Z_{\geq0}^d\) and \(\boldsymbol{\nu}\in\mathbb Z^r\) is finite, since \(f\) is a finite linear combination of words, each involving only finitely many free associative generators (see \eqref{eq:partial-derivative-word}).
\end{definition}

\begin{proposition}\label{prop:variational-derivative-descent}
There is a linear map \(\boldsymbol{\delta}:\mathcal F(V)\to V^\ell\) satisfying
\begin{equation}\label{eq:variational-differential}
\boldsymbol{\delta}\left(\int f\right)
=
\left(
m_2\left(
\left(\frac{\delta f}{\delta u_i}\right)^\sigma
\right)
\right)_{i=1}^{\ell}
\end{equation}
for \(f\in V\) (cf. \cite[(3.46)]{DSKV15} and \cite[(6.25)]{FV23}). We call \(\boldsymbol{\delta}\) the \textit{variational differential} and write \(\boldsymbol{\delta} f\coloneqq \boldsymbol{\delta}(\int f)\). For a monomial \(f\) in the free associative generators,
\begin{equation}\label{eq:variational-word}
(\boldsymbol{\delta} f)_i=\sum_{f=a_1u_{i,\boldsymbol{\nu}}^{(\boldsymbol{\alpha})}a_2}
(-\boldsymbol{\partial})^{\boldsymbol{\alpha}} \boldsymbol{S}^{-\boldsymbol{\nu}}(a_2a_1),
\end{equation}
where the sum runs over all such factorizations with \(a_1,a_2\) monomials, each of which may be \(1\). Moreover, for \(\boldsymbol{P}\in V^\ell\) and \(f\in V\),
\begin{equation}\label{eq:variational-identity}
\int X_{\boldsymbol{P}}(f)=\int \boldsymbol{P}\cdot\boldsymbol{\delta} f.
\end{equation}
\end{proposition}

\begin{proof}
By the definition \eqref{eq:local-functionals} of \(\mathcal F(V)\), to prove that the map \(\boldsymbol{\delta}\) in \eqref{eq:variational-differential} is well defined, it suffices to verify the following identities for \(f,g\in V\), \(1\leq i\leq\ell\), \(1\leq a\leq d\) and \(1\leq b\leq r\):
\[
\frac{\delta(\partial_a f)}{\delta u_i}=0,\qquad
\frac{\delta(S_b f)}{\delta u_i}=\frac{\delta f}{\delta u_i},\qquad
m_2\left(\left(\frac{\delta[f,g]}{\delta u_i}\right)^\sigma\right)=0.
\]
The first two identities follow from the relations \eqref{eq:partial-derivative-commutator} and \eqref{eq:partial-derivative-shift} between the partial derivatives and \(\partial_a,S_b\), respectively, by reindexing the sums defining the variational derivatives in \eqref{eq:variational-derivative}. For every double derivation \(D:V\to V^{\otimes2}\), the Leibniz rule implies \(m_2(D([f,g])^\sigma)=0\). Since \(m_2\circ(-)^\sigma\) intertwines the actions of \(\partial_a,S_b\) in \eqref{eq:tensor-actions}, the third identity follows from the definition \eqref{eq:variational-derivative} of \(\delta/\delta u_i\).

Substituting \eqref{eq:partial-derivative-word} into the variational derivative \eqref{eq:variational-derivative} and applying \(m_2\circ(-)^\sigma\) as in \eqref{eq:variational-differential} yields \eqref{eq:variational-word}.

For \(\boldsymbol P\in V^\ell\) and \(f\in V\), applying the cyclicity of \(\int\) and the integration by parts formula \eqref{eq:mixed-integration-by-parts} to the expression \eqref{eq:evolutionary-derivation-word} for \(X_{\boldsymbol P}(f)\), we obtain
\[
\int X_{\boldsymbol P}(f)=\sum_{i,\boldsymbol\alpha,\boldsymbol\nu}\int P_i(-\boldsymbol\partial)^{\boldsymbol\alpha}\boldsymbol S^{-\boldsymbol\nu}m_2\left(\left(\frac{\partial f}{\partial u_{i,\boldsymbol\nu}^{(\boldsymbol\alpha)}}\right)^\sigma\right)=\int\boldsymbol P\cdot\boldsymbol\delta f.
\]
The last equality follows from the definition \eqref{eq:variational-derivative} of the variational derivative and the expression \eqref{eq:variational-differential} for \(\boldsymbol\delta f\).
\end{proof}

\subsection{Differential-difference operators}\label{sec:differential-difference-operators}
Let \(V\) be an associative differential-difference algebra. The maps \(\partial_a,S_b\) in \eqref{eq:tensor-actions} are derivations and automorphisms of \(V\otimes V^{\mathrm{op}}\), respectively.

\begin{definition}[{cf. \cite[\S~4.1]{FV23}}]\label{def:differential-difference-operators}
Let \(\mathbb C[\boldsymbol{\partial},\boldsymbol{S}^{\pm1}]\) be the polynomial--Laurent algebra on the commuting formal generators \(\partial_a,S_b^{\pm1}\). The algebra of \textit{scalar differential-difference operators} over \(V\), denoted by \((V\otimes V^{\mathrm{op}})[\boldsymbol{\partial},\boldsymbol{S}^{\pm1}]\), is the quotient of the free product \((V\otimes V^{\mathrm{op}})*\mathbb C[\boldsymbol{\partial},\boldsymbol{S}^{\pm1}]\) over \(\mathbb C\) by the following relations for \(c\in V\otimes V^{\mathrm{op}}\), \(1\leq a\leq d\) and \(1\leq b\leq r\):
\begin{equation}\label{eq:operator-relations}
\partial_ac=c\partial_a+\partial_a(c),\qquad
S_bc=S_b(c)S_b.
\end{equation}
\end{definition}

The relations \eqref{eq:operator-relations} imply \(S_b^{-1}c=S_b^{-1}(c)S_b^{-1}\). Iterating these relations, for \(c,e\in V\otimes V^{\mathrm{op}}\), \(\boldsymbol\alpha,\boldsymbol\beta\in\mathbb Z_{\geq0}^d\) and \(\boldsymbol\nu,\boldsymbol\kappa\in\mathbb Z^r\), we have
\begin{equation}\label{eq:operator-product}
(c\boldsymbol{\partial}^{\boldsymbol{\alpha}}\boldsymbol{S}^{\boldsymbol{\nu}})(e\boldsymbol{\partial}^{\boldsymbol{\beta}}\boldsymbol{S}^{\boldsymbol{\kappa}})=\sum_{\boldsymbol{\gamma}\leq\boldsymbol{\alpha}}\binom{\boldsymbol{\alpha}}{\boldsymbol{\gamma}}
c(\boldsymbol{\partial}^{\boldsymbol{\gamma}}\boldsymbol{S}^{\boldsymbol{\nu}}(e))\boldsymbol{\partial}^{\boldsymbol{\alpha}+\boldsymbol{\beta}-\boldsymbol{\gamma}}\boldsymbol{S}^{\boldsymbol{\nu}+\boldsymbol{\kappa}}.
\end{equation}

There is an algebra homomorphism
\begin{equation}\label{eq:operator-polynomial-action}
(V\otimes V^{\mathrm{op}})[\boldsymbol{\partial},\boldsymbol{S}^{\pm1}]
\longrightarrow\operatorname{End}_{\mathbb C}\bigl((V\otimes V^{\mathrm{op}})[\boldsymbol{\lambda},\boldsymbol{z}^{\pm1}]\bigr)
\end{equation}
determined by \(c\mapsto(p\mapsto cp)\), \(\partial_a\mapsto\lambda_a+\partial_a\) and \(S_b^{\pm1}\mapsto z_b^{\pm1}S_b^{\pm1}\). By the relations \eqref{eq:differential-difference-commutation}, the images of the formal generators commute, with \(z_bS_b\) and \(z_b^{-1}S_b^{-1}\) mutually inverse. The identities \((\lambda_a+\partial_a)(cp)=c(\lambda_a+\partial_a)(p)+\partial_a(c)p\) and \(z_bS_b(cp)=S_b(c)z_bS_b(p)\) verify the defining relations \eqref{eq:operator-relations}.

\begin{lemma}\label{prop:operator-normal-form}
Evaluation at \(1\otimes1\) under the action \eqref{eq:operator-polynomial-action} is an isomorphism of vector spaces
\begin{equation}\label{eq:operator-symbol}
\begin{aligned}
(V\otimes V^{\mathrm{op}})[\boldsymbol{\partial},\boldsymbol{S}^{\pm1}]&\xrightarrow{\sim}V^{\otimes2}[\boldsymbol{\lambda},\boldsymbol{z}^{\pm1}],\\
A(\boldsymbol{\partial},\boldsymbol{S})&\longmapsto A(\boldsymbol{\lambda},\boldsymbol{z})\coloneqq A(\boldsymbol{\partial},\boldsymbol{S})(1\otimes1).
\end{aligned}
\end{equation}
\end{lemma}

\begin{proof}
By the multiplication formula \eqref{eq:operator-product}, the linear span of the elements \(c\boldsymbol{\partial}^{\boldsymbol{\alpha}}\boldsymbol{S}^{\boldsymbol{\nu}}\) is a unital subalgebra containing the images of both factors of the free product, and hence is the whole algebra.

For \(A(\boldsymbol{\partial},\boldsymbol{S})=\sum_{\boldsymbol\alpha,\boldsymbol\nu}c_{\boldsymbol\alpha,\boldsymbol\nu}\boldsymbol{\partial}^{\boldsymbol{\alpha}}\boldsymbol{S}^{\boldsymbol{\nu}}\), since \(\partial_a(1\otimes1)=0\) and \(S_b(1\otimes1)=1\otimes1\), the action \eqref{eq:operator-polynomial-action} yields
\[
A(\boldsymbol{\lambda},\boldsymbol{z})=\sum_{\boldsymbol\alpha,\boldsymbol\nu}\boldsymbol{\lambda}^{\boldsymbol{\alpha}}\boldsymbol{z}^{\boldsymbol{\nu}}c_{\boldsymbol\alpha,\boldsymbol\nu}.
\]
Every element of \(V^{\otimes2}[\boldsymbol{\lambda},\boldsymbol{z}^{\pm1}]\) has this form. Thus the map \(A(\boldsymbol\partial,\boldsymbol S)\mapsto A(\boldsymbol\lambda,\boldsymbol z)\) is surjective.

If \(\sum_{\boldsymbol\alpha,\boldsymbol\nu}\boldsymbol{\lambda}^{\boldsymbol{\alpha}}\boldsymbol{z}^{\boldsymbol{\nu}}c_{\boldsymbol\alpha,\boldsymbol\nu}=0\), then \(c_{\boldsymbol\alpha,\boldsymbol\nu}=0\) for all \(\boldsymbol\alpha,\boldsymbol\nu\) by comparing coefficients. Hence the map is injective.
\end{proof}

By Lemma~\ref{prop:operator-normal-form}, every scalar differential-difference operator has a unique expression as a finite sum \(A(\boldsymbol{\partial},\boldsymbol{S})=\sum_{\boldsymbol{\alpha},\boldsymbol{\nu}}c_{\boldsymbol{\alpha},\boldsymbol{\nu}}\boldsymbol{\partial}^{\boldsymbol{\alpha}}\boldsymbol{S}^{\boldsymbol{\nu}}\), where \(c_{\boldsymbol{\alpha},\boldsymbol{\nu}}\in V\otimes V^{\mathrm{op}}\). The element \(A(\boldsymbol{\lambda},\boldsymbol{z})\) in \eqref{eq:operator-symbol} is called the \textit{symbol} of \(A(\boldsymbol{\partial},\boldsymbol{S})\).

The action \eqref{eq:operator-polynomial-action} induces an algebra homomorphism
\[
\begin{aligned}
(V\otimes V^{\mathrm{op}})[\boldsymbol{\partial},\boldsymbol{S}^{\pm1}]&\longrightarrow\operatorname{End}_{\mathbb C}(V),\\
A(\boldsymbol{\partial},\boldsymbol{S})&\longmapsto
\left(v\mapsto\left.m_2\big(A(\boldsymbol{\partial},\boldsymbol{S})(v\otimes1)\big)\right|_{\boldsymbol{\lambda}=\boldsymbol{0},\boldsymbol{z}=\boldsymbol{1}}\right).
\end{aligned}
\]
Indeed, the kernel of the surjection \(p\mapsto\left.m_2(p)\right|_{\boldsymbol{\lambda}=\boldsymbol{0},\boldsymbol{z}=\boldsymbol{1}}\) is invariant under the action \eqref{eq:operator-polynomial-action} by the identities \(m_2(ce)=c_{(1)}m_2(e)c_{(2)}\), \(m_2\partial_a=\partial_am_2\) and \(m_2S_b=S_bm_2\).

For \(v\in V\), we have
\begin{equation}\label{eq:operator-action}
A(\boldsymbol{\partial},\boldsymbol{S})(v)=\sum_{\boldsymbol{\alpha},\boldsymbol{\nu}}(c_{\boldsymbol{\alpha},\boldsymbol{\nu}})_{(1)}(\boldsymbol{\partial}^{\boldsymbol{\alpha}}\boldsymbol{S}^{\boldsymbol{\nu}}v)(c_{\boldsymbol{\alpha},\boldsymbol{\nu}})_{(2)}.
\end{equation}

There is an anti-involution of the algebra \((V\otimes V^{\mathrm{op}})[\boldsymbol{\partial},\boldsymbol{S}^{\pm1}]\), called the \textit{formal adjoint} and denoted by \(A\mapsto A^*\), satisfying the following identities for \(c\in V\otimes V^{\mathrm{op}}\):
\begin{equation}\label{eq:operator-adjoint}
c^*=c^\sigma,\qquad
\partial_a^*=-\partial_a,\qquad
S_b^*=S_b^{-1}.
\end{equation}
By the universal property of the free product, the anti-involution \((-)^\sigma\) of the algebra \(V\otimes V^{\mathrm{op}}\) extends to an anti-involution of the algebra \((V\otimes V^{\mathrm{op}})*\mathbb C[\boldsymbol{\partial},\boldsymbol{S}^{\pm1}]\) satisfying \eqref{eq:operator-adjoint}. Since \((-)^\sigma\) commutes with \(\partial_a,S_b\), the defining relations \eqref{eq:operator-relations} imply \(c^\sigma(-\partial_a)=(-\partial_a)c^\sigma+(\partial_a(c))^\sigma\) and \(c^\sigma S_b^{-1}=S_b^{-1}(S_b(c))^\sigma\). Hence the anti-involution descends to the quotient. For \(A=\sum_{\boldsymbol{\alpha},\boldsymbol{\nu}}c_{\boldsymbol{\alpha},\boldsymbol{\nu}}\boldsymbol{\partial}^{\boldsymbol{\alpha}}\boldsymbol{S}^{\boldsymbol{\nu}}\), the identities \eqref{eq:operator-adjoint} yield
\begin{equation}\label{eq:operator-adjoint-expansion}
A^*=\sum_{\boldsymbol{\alpha},\boldsymbol{\nu}}(-\boldsymbol{\partial})^{\boldsymbol{\alpha}}\boldsymbol{S}^{-\boldsymbol{\nu}}c_{\boldsymbol{\alpha},\boldsymbol{\nu}}^\sigma.
\end{equation}

\begin{lemma}\label{prop:formal-adjoint}
For every \textup{scalar differential-difference operator} \(A\) and \(f,g\in V\),
\begin{align}
\int fA(g)&=\int A^*(f)g,\label{eq:operator-integration-by-parts}\\
(A^*)(\boldsymbol{\lambda},\boldsymbol{z})&=\mathsf{J}(A(\boldsymbol{\lambda},\boldsymbol{z})).\label{eq:operator-adjoint-symbol}
\end{align}
\end{lemma}

\begin{proof}
By Lemma~\ref{prop:operator-normal-form} and linearity, it suffices to consider \(A=c\boldsymbol{\partial}^{\boldsymbol{\alpha}}\boldsymbol{S}^{\boldsymbol{\nu}}\), where \(c\in V\otimes V^{\mathrm{op}}\).
By the formula \eqref{eq:operator-adjoint-expansion} for \(A^*\), the action \eqref{eq:operator-action}, the cyclicity of \(\int\) and the integration by parts formula \eqref{eq:mixed-integration-by-parts},
\[
\int fA(g)=\int c_{(2)}fc_{(1)}(\boldsymbol{\partial}^{\boldsymbol{\alpha}}\boldsymbol{S}^{\boldsymbol{\nu}}g) =\int\big((-\boldsymbol{\partial})^{\boldsymbol{\alpha}}\boldsymbol{S}^{-\boldsymbol{\nu}}(c_{(2)}fc_{(1)})\big)g=\int A^*(f)g.
\]
By the action \eqref{eq:operator-polynomial-action} and the isomorphism \eqref{eq:operator-symbol},
\[
(A^*)(\boldsymbol{\lambda},\boldsymbol{z})=A^*(1\otimes1)=(-\boldsymbol{\lambda}-\boldsymbol{\partial})^{\boldsymbol{\alpha}}\boldsymbol{z}^{-\boldsymbol{\nu}}\boldsymbol{S}^{-\boldsymbol{\nu}}(c^\sigma)=\mathsf{J}(A(\boldsymbol{\lambda},\boldsymbol{z})),
\]
where the last equality follows from the definition \eqref{eq:coefficient-involution} of \(\mathsf J\).
\end{proof}

For \(\ell\geq1\), the algebra of \textit{matrix differential-difference operators} over \(V\) is \(\operatorname{Mat}_{\ell\times\ell}((V\otimes V^{\mathrm{op}})[\boldsymbol{\partial},\boldsymbol{S}^{\pm1}])\).
For a matrix differential-difference operator \(A=(A_{ij})\), the isomorphism \eqref{eq:operator-symbol} induces the following isomorphism of vector spaces:
\begin{subequations}\label{eq:matrix-operator-symbol-adjoint}
\begin{equation}\label{eq:matrix-operator-symbol}
\begin{aligned}
\operatorname{Mat}_{\ell\times\ell}((V\otimes V^{\mathrm{op}})[\boldsymbol{\partial},\boldsymbol{S}^{\pm1}])&\xrightarrow{\sim}\operatorname{Mat}_{\ell\times\ell}(V^{\otimes2}[\boldsymbol{\lambda},\boldsymbol{z}^{\pm1}]),\\
A&\longmapsto A(\boldsymbol{\lambda},\boldsymbol{z})\coloneqq(A_{ij}(\boldsymbol{\lambda},\boldsymbol{z})).
\end{aligned}
\end{equation}
The image \(A(\boldsymbol{\lambda},\boldsymbol{z})\) is called the \textit{symbol} of \(A\). The scalar formal adjoint induces an anti-involution of the algebra \(\operatorname{Mat}_{\ell\times\ell}((V\otimes V^{\mathrm{op}})[\boldsymbol{\partial},\boldsymbol{S}^{\pm1}])\) (cf. \cite[\S~4.1]{FV23} and \cite[Remark~3.11]{DSKV15}) determined by
\begin{equation}\label{eq:matrix-operator-adjoint}
A\longmapsto A^*\coloneqq(A_{ji}^*).
\end{equation}
\end{subequations}
The action \eqref{eq:operator-action} induces an algebra homomorphism \(\operatorname{Mat}_{\ell\times\ell}((V\otimes V^{\mathrm{op}})[\boldsymbol{\partial},\boldsymbol{S}^{\pm1}])\to\operatorname{End}_{\mathbb C}(V^\ell)\), where for \(A=(A_{ij})\) and \(\boldsymbol F\in V^\ell\),
\begin{equation}\label{eq:matrix-operator-action}
(A\boldsymbol F)_i=\sum_{j=1}^{\ell}A_{ij}(F_j).
\end{equation}
For \(\boldsymbol P,\boldsymbol F\in V^\ell\), the integration by parts formula \eqref{eq:operator-integration-by-parts} yields
\begin{equation}\label{eq:matrix-operator-integration-by-parts}
\int\boldsymbol P\cdot A\boldsymbol F=\int(A^*\boldsymbol P)\cdot\boldsymbol F.
\end{equation}

\subsection{Poisson structures}\label{sec:poisson-structures}
Let \(V\) be the free associative differential-difference algebra of Section~\ref{sec:free-dd-algebras}.

\begin{proposition}\label{prop:bracket-operator-matrix}
There is an isomorphism of vector spaces from the space of \textup{double \((\boldsymbol{\lambda},\boldsymbol{z})\)-brackets} on \(V\), viewed as a subspace of \(\operatorname{Hom}_{\mathbb C}(V^{\otimes2},V^{\otimes2}[\boldsymbol{\lambda},\boldsymbol{z}^{\pm1}])\), to \(\operatorname{Mat}_{\ell\times\ell}((V\otimes V^{\mathrm{op}})[\boldsymbol{\partial},\boldsymbol{S}^{\pm1}])\), sending a double \((\boldsymbol{\lambda},\boldsymbol{z})\)-bracket to the matrix differential-difference operator \(H(\boldsymbol{\partial},\boldsymbol{S})\) determined by the following identities for \(1\leq i,j\leq\ell\):
\begin{equation}\label{eq:bracket-operator-matrix}
H_{ij}(\boldsymbol{\lambda},\boldsymbol{z})
=\{\!\{u_j\,{}_{\boldsymbol{\lambda},\boldsymbol{z}}\,u_i\}\!\}.
\end{equation}
Under this isomorphism, the \textup{double \((\boldsymbol{\lambda},\boldsymbol{z})\)-bracket} is skewsymmetric if and only if \(H^*=-H\).
\end{proposition}

\begin{proof}
Since the sesquilinearity identities \eqref{eq:sesquilinearity} and the Leibniz rules \eqref{eq:left-leibniz}--\eqref{eq:right-leibniz} are linear in the bracket, the double \((\boldsymbol{\lambda},\boldsymbol{z})\)-brackets on \(V\) form a vector subspace of \(\operatorname{Hom}_{\mathbb C}(V^{\otimes2},V^{\otimes2}[\boldsymbol{\lambda},\boldsymbol{z}^{\pm1}])\).
By Theorem~\ref{thm:generator-criterion}(i), the linear map
\[
\{\!\{-\,{}_{\boldsymbol{\lambda},\boldsymbol{z}}\,-\}\!\}
\longmapsto(\{\!\{u_j\,{}_{\boldsymbol{\lambda},\boldsymbol{z}}\,u_i\}\!\})_{i,j}
\]
is bijective onto \(\operatorname{Mat}_{\ell\times\ell}(V^{\otimes2}[\boldsymbol{\lambda},\boldsymbol{z}^{\pm1}])\). The asserted isomorphism is the composition of this map with the inverse of the symbol map \(A\mapsto A(\boldsymbol{\lambda},\boldsymbol{z})\) in \eqref{eq:matrix-operator-symbol}.

For \(1\leq i,j\leq\ell\), by \eqref{eq:matrix-operator-adjoint}, \eqref{eq:operator-adjoint-symbol} and \eqref{eq:bracket-operator-matrix},
\[
(H^*)_{ij}(\boldsymbol{\lambda},\boldsymbol{z})=\mathsf J(H_{ji}(\boldsymbol{\lambda},\boldsymbol{z}))=\mathsf J(\{\!\{u_i\,{}_{\boldsymbol{\lambda},\boldsymbol{z}}\,u_j\}\!\}).
\]

Since the symbol map \(A\mapsto A(\boldsymbol{\lambda},\boldsymbol{z})\) is injective, \(H^*=-H\) is equivalent to the skewsymmetry identities \eqref{eq:generator-criterion-skewsymmetry} on the generators, hence to skewsymmetry of the double bracket by Theorem~\ref{thm:generator-criterion}(ii).
\end{proof}

\begin{definition}\label{def:poisson-structure}
Let \(H(\boldsymbol{\partial},\boldsymbol{S})\) be a matrix differential-difference operator over \(V\), and let \(\{\!\{-\,{}_{\boldsymbol{\lambda},\boldsymbol{z}}\,-\}\!\}\) be the corresponding double \((\boldsymbol{\lambda},\boldsymbol{z})\)-bracket under the isomorphism of Proposition~\ref{prop:bracket-operator-matrix}. The operator \(H(\boldsymbol{\partial},\boldsymbol{S})\) is called a \textit{Poisson structure} on \(V\) if the following conditions hold, with (ii) required for all \(1\leq i_1,i_2,i_3\leq\ell\) (cf. \cite[Definition~3.12]{DSKV15} and \cite[Definition~4.5]{FV23}):
\begin{equation}\label{eq:poisson-structure}
\textup{(i)}\;H^*=-H,\qquad
\textup{(ii)}\;\{\!\{u_{i_1}\,{}_{\boldsymbol{\lambda}_1,\boldsymbol{z}_1}\,u_{i_2}\,{}_{\boldsymbol{\lambda}_2,\boldsymbol{z}_2}\,u_{i_3}\}\!\}=0.
\end{equation}
\end{definition}

By Proposition~\ref{prop:bracket-operator-matrix} and Theorem~\ref{thm:generator-criterion}(iii), the isomorphism determined by \eqref{eq:bracket-operator-matrix} restricts to a bijection between additive-multiplicative DPVA structures on \(V\) and Poisson structures on \(V\).

The terms of the Jacobiator in \eqref{eq:poisson-structure}\textup{(ii)} can be expressed in terms of \(H(\boldsymbol{\lambda},\boldsymbol{z})\) by the master formula \eqref{eq:master-formula}. For \(1\leq i_1,i_2,i_3,h\leq\ell\), \(\boldsymbol{\alpha}\in\mathbb Z_{\geq0}^d\) and \(\boldsymbol{\nu}\in\mathbb Z^r\), write \(p=\left(\frac{\partial}{\partial u_{h,\boldsymbol{\nu}}^{(\boldsymbol{\alpha})}}\right)_L H_{i_3i_2}(\boldsymbol{\lambda}_2,\boldsymbol{z}_2)\), with the partial derivative extended linearly over \(\mathbb C[\boldsymbol{\lambda}_2,\boldsymbol{z}_2^{\pm1}]\). Then (cf. \cite[(3.27)]{DSKV15})
\begin{equation}\label{eq:poisson-jacobiator-matrix-term}
\begin{gathered}
\bigl\{\!\bigl\{u_{i_1}\,{}_{\boldsymbol{\lambda}_1,\boldsymbol{z}_1}\,H_{i_3i_2}(\boldsymbol{\lambda}_2,\boldsymbol{z}_2)\bigr\}\!\bigr\}_L\\
=\sum_{h,\boldsymbol{\alpha},\boldsymbol{\nu}}
\Bigl(p_{(1)}\triangleright\boldsymbol{z}_1^{\boldsymbol{\nu}}
(\boldsymbol{\lambda}_1+\boldsymbol{\partial})^{\boldsymbol{\alpha}}
\boldsymbol{S}^{\boldsymbol{\nu}}H_{hi_1}(\boldsymbol{\lambda}_1,\boldsymbol{z}_1)
\triangleleft p_{(2)}\Bigr)\otimes p_{(3)}.
\end{gathered}
\end{equation}

For \(H^*=-H\), the corresponding double bracket is skewsymmetric by Proposition~\ref{prop:bracket-operator-matrix}. For \(1\leq i_1,i_2,i_3\leq\ell\), set \(i_4=i_1\) and \(i_5=i_2\). By the cyclic expression \eqref{eq:jacobiator-cyclic-form} for the Jacobiator and the identities \eqref{eq:bracket-operator-matrix} for the entries of \(H(\boldsymbol{\lambda},\boldsymbol{z})\), the vanishing of the Jacobiator in \eqref{eq:poisson-structure}\textup{(ii)} is equivalent to
\begin{equation}\label{eq:poisson-jacobiator-cyclic-form}
\sum_{s=0}^{2}\mathsf J_3^s\Bigl(\bigl\{\!\bigl\{u_{i_{s+1}}\,{}_{\boldsymbol{\lambda}_1,\boldsymbol{z}_1}\,H_{i_{s+3},i_{s+2}}(\boldsymbol{\lambda}_2,\boldsymbol{z}_2)\bigr\}\!\bigr\}_L\Bigr)=0.
\end{equation}
The expansion \eqref{eq:poisson-jacobiator-matrix-term} applies to each \(L\)-bracket in \eqref{eq:poisson-jacobiator-cyclic-form}.

\subsection{Hamiltonian equations}\label{sec:hamiltonian-equations}
Let \(V\) be the free associative differential-difference algebra of Section~\ref{sec:free-dd-algebras} endowed with a double \((\boldsymbol{\lambda},\boldsymbol{z})\)-bracket, and let \(H(\boldsymbol{\partial},\boldsymbol{S})\) be the corresponding matrix differential-difference operator with symbol determined by \eqref{eq:bracket-operator-matrix}.

\begin{proposition}\label{prop:hamiltonian-operator-action}
For \(f\in V\), let \(Q_{\int f}\in\operatorname{Vect}^{\boldsymbol{\partial},\boldsymbol{S}}(V)\) and \(\boldsymbol{\delta}f\in V^\ell\) be as in \eqref{eq:local-functional-action} and \eqref{eq:variational-differential}, respectively. Under the isomorphism \(\boldsymbol{P}\mapsto X_{\boldsymbol{P}}\) of Proposition~\ref{prop:free-evolutionary-derivations}, we have
\begin{equation}\label{eq:hamiltonian-operator-action}
Q_{\int f}=X_{H(\boldsymbol{\partial},\boldsymbol{S})\boldsymbol{\delta} f}.
\end{equation}
For \(g\in V\), with \(\boldsymbol{\delta}g\in V^\ell\) as in \eqref{eq:variational-differential}, the bracket \eqref{eq:local-functional-bracket} satisfies
\begin{equation}\label{eq:hamiltonian-matrix-bracket}
\left\{\int f,\int g\right\}
=\int\boldsymbol{\delta} g\cdot(H(\boldsymbol{\partial},\boldsymbol{S})\boldsymbol{\delta} f).
\end{equation}
\end{proposition}

\begin{proof}
For a scalar differential-difference operator \(A(\boldsymbol{\partial},\boldsymbol{S})\) and \(a_1,a_2\in V\), by the identity \eqref{eq:J-conversion} and the action \eqref{eq:operator-polynomial-action},
\[
\mathsf J\bigl(a_1\triangleright\mathsf J(A(\boldsymbol{\lambda},\boldsymbol{z}))\triangleleft a_2\bigr)
=A(\boldsymbol{\partial},\boldsymbol{S})(a_2\otimes a_1).
\]
Since the surjection \(p\mapsto\left.m_2(p)\right|_{\boldsymbol\lambda=\boldsymbol0,\boldsymbol z=\boldsymbol1}\) intertwines the action \eqref{eq:operator-polynomial-action} with that on \(V\),
\begin{equation}\label{eq:hamiltonian-operator-contraction}
\left.m_2\mathsf J\bigl(a_1\triangleright\mathsf J(A(\boldsymbol{\lambda},\boldsymbol{z}))\triangleleft a_2\bigr)\right|_{\boldsymbol{\lambda}=\boldsymbol{0},\boldsymbol{z}=\boldsymbol{1}}
=A(\boldsymbol{\partial},\boldsymbol{S})(a_2a_1).
\end{equation}

For a monomial \(f\) in the free associative generators and \(1\leq j\leq\ell\), we sum over \(1\leq i\leq\ell\) and the factorizations of \(f\) as in \eqref{eq:variational-word}. Substituting \eqref{eq:bracket-on-free-generators} and \eqref{eq:bracket-operator-matrix} into \eqref{eq:double-word-expansion} with \(v_1=f\) and \(v_2=u_j\), we obtain
\begin{equation}\label{eq:hamiltonian-word-expansion}
\{\!\{f\,{}_{\boldsymbol{\lambda},\boldsymbol{z}}\,u_j\}\!\}
=\sum_{f=a_1u_{i,\boldsymbol{\nu}}^{(\boldsymbol{\alpha})}a_2}
\mathsf J\bigl(a_1\triangleright\mathsf J((-\boldsymbol{\lambda})^{\boldsymbol{\alpha}}\boldsymbol{z}^{-\boldsymbol{\nu}}H_{ji}(\boldsymbol{\lambda},\boldsymbol{z}))\triangleleft a_2\bigr).
\end{equation}

By \eqref{eq:operator-symbol} and the \(\mathbb C[\boldsymbol{\lambda},\boldsymbol{z}^{\pm1}]\)-linearity of the action \eqref{eq:operator-polynomial-action}, the symbol of \(H_{ji}(\boldsymbol{\partial},\boldsymbol{S})(-\boldsymbol{\partial})^{\boldsymbol{\alpha}}\boldsymbol{S}^{-\boldsymbol{\nu}}\) is \((-\boldsymbol{\lambda})^{\boldsymbol{\alpha}}\boldsymbol{z}^{-\boldsymbol{\nu}}H_{ji}(\boldsymbol{\lambda},\boldsymbol{z})\). Applying \(m_2\) to \eqref{eq:hamiltonian-word-expansion} and evaluating at \((\boldsymbol{\lambda},\boldsymbol{z})=(\boldsymbol{0},\boldsymbol{1})\), we obtain by \eqref{eq:local-functional-action} and \eqref{eq:hamiltonian-operator-contraction}
\[
\begin{aligned}
Q_{\int f}(u_j)
&=\sum_{f=a_1u_{i,\boldsymbol{\nu}}^{(\boldsymbol{\alpha})}a_2}
H_{ji}(\boldsymbol{\partial},\boldsymbol{S})
\bigl((-\boldsymbol{\partial})^{\boldsymbol{\alpha}}\boldsymbol{S}^{-\boldsymbol{\nu}}(a_2a_1)\bigr)\\
&=\sum_{i=1}^{\ell}H_{ji}(\boldsymbol{\partial},\boldsymbol{S})((\boldsymbol{\delta} f)_i)
=(H(\boldsymbol{\partial},\boldsymbol{S})\boldsymbol{\delta} f)_j.
\end{aligned}
\]
The last two equalities follow from \eqref{eq:variational-word} and the matrix action \eqref{eq:matrix-operator-action}, respectively. By linearity and Proposition~\ref{prop:free-evolutionary-derivations}, this proves \eqref{eq:hamiltonian-operator-action}.

By the definition \eqref{eq:local-functional-bracket} of the bracket on \(\mathcal F(V)\) and \eqref{eq:hamiltonian-operator-action},
\[
\left\{\int f,\int g\right\}
=\int X_{H(\boldsymbol{\partial},\boldsymbol{S})\boldsymbol{\delta} f}(g) =\int(H(\boldsymbol{\partial},\boldsymbol{S})\boldsymbol{\delta} f)\cdot\boldsymbol{\delta} g =\int\boldsymbol{\delta} g\cdot(H(\boldsymbol{\partial},\boldsymbol{S})\boldsymbol{\delta} f),
\]
where the second equality follows from the variational identity \eqref{eq:variational-identity} and the last from the cyclicity of \(\int\).
\end{proof}

Suppose now that \(H(\boldsymbol{\partial},\boldsymbol{S})\) is a Poisson structure on \(V\).

\begin{definition}\label{def:hamiltonian-equation}
For \(\int h\in\mathcal F(V)\), let \(Q_{\int h}\) be its Hamiltonian vector field as in \eqref{eq:local-functional-action}. The \textit{Hamiltonian equation} with \textit{Hamiltonian functional} \(\int h\) is the equation for \(d/dt\in\operatorname{Vect}^{\boldsymbol{\partial},\boldsymbol{S}}(V)\) given, for \(f\in V\), by
\[
\frac{df}{dt}=Q_{\int h}(f).
\]

For \(f\in V\), the local functional \(\int f\) is an \textit{integral of motion} if \(\int Q_{\int h}(f)=0\), or equivalently, by \(\eqref{eq:local-functional-bracket}\), if \(\{\int h,\int f\}=0\) (cf. \cite[(3.33)--(3.38)]{DSKV15} and \cite[(6.13)--(6.17)]{FV23}).
\end{definition}

By Proposition~\ref{prop:free-evolutionary-derivations} and \eqref{eq:hamiltonian-operator-action}, the Hamiltonian equation is equivalent to the following system for \(1\leq i\leq\ell\):
\begin{equation}\label{eq:hamiltonian-equations}
\frac{du_i}{dt}=(H(\boldsymbol{\partial},\boldsymbol{S})\boldsymbol{\delta} h)_i.
\end{equation}

For \(f,g\in V\), the Hamiltonian vector fields \(Q_{\int f}\) and \(Q_{\int g}\) commute if and only if \(Q_{\{\int f,\int g\}}=0\) by \eqref{eq:local-functional-lie-action}. In particular, the Hamiltonian vector fields of local functionals in involution commute.

\section{Graded Lie algebras and Poisson cohomology}\label{sec:poisson-cohomology}

Let \(V\) be an associative differential-difference algebra.

\subsection{Coefficient spaces and module structures}\label{sec:module-structures}

Recall that the derivations \(\partial_a:V\to V\) and the automorphisms \(S_b:V\to V\) act diagonally on \(V^{\otimes m}\) as in \eqref{eq:tensor-actions}. For \(1\leq k\leq m\), let \(\partial_a^{(k)}\) and \(S_b^{(k)}\) denote the operators on \(V^{\otimes m}\) acting by \(\partial_a\) and \(S_b\), respectively, on the \(k\)-th tensor factor and by the identity on the other factors. Thus, on \(V^{\otimes m}\), \(\partial_a=\sum_{k=1}^m\partial_a^{(k)}\) and \(S_b=\prod_{k=1}^m S_b^{(k)}\). Take independent tuples \(\boldsymbol\lambda_k,\boldsymbol z_k\), \(1\leq k\leq m\), and set \(R_m=\mathbb C[\boldsymbol\lambda_k,\boldsymbol z_k^{\pm1}]_{1\leq k\leq m}\). Extend \(\partial_a^{(k)},S_b^{(k)}\) and \(\partial_a,S_b\) \(R_m\)-linearly to \(V^{\otimes m}[\boldsymbol\lambda_k,\boldsymbol z_k^{\pm1}]_{1\leq k\leq m}\).

For the Hopf algebra \(H=\mathbb C[\boldsymbol\partial]\otimes\mathbb C[\mathbb Z^r]\) of Remark~\ref{rem:poisson-h-pseudoalgebras}, the assignments \(\partial_a\mapsto-\lambda_{k,a}\) and \(S_b\mapsto z_{k,b}^{-1}\) on the \(k\)-th tensor factor of \(H^{\otimes m}\) define an algebra isomorphism \(H^{\otimes m}\xrightarrow{\sim}R_m\).

\begin{definition}\label{def:higher-coefficient-quotient}
For \(m\geq1\), set \(\boldsymbol\Lambda\coloneqq\sum_{k=1}^m\boldsymbol\lambda_k\) and \(\boldsymbol Z\coloneqq\prod_{k=1}^m\boldsymbol z_k\). Define the subspace \(\mathcal I_m(V)\) of \(V^{\otimes m}[\boldsymbol\lambda_k,\boldsymbol z_k^{\pm1}]_{1\leq k\leq m}\) and the quotient \(C_{m-1}^{\lambda,z}(V)\) by
\begin{equation}\label{eq:higher-coefficient-quotient}
\begin{aligned}
\mathcal I_m(V)&\coloneqq
\sum_{a=1}^d\operatorname{im}(\Lambda_a+\partial_a)
+\sum_{b=1}^r\operatorname{im}(Z_bS_b-\operatorname{id})\subseteq V^{\otimes m}[\boldsymbol\lambda_k,\boldsymbol z_k^{\pm1}]_{1\leq k\leq m},\\
C_{m-1}^{\lambda,z}(V)&\coloneqq
\frac{V^{\otimes m}[\boldsymbol\lambda_k,\boldsymbol z_k^{\pm1}]_{1\leq k\leq m}}{\mathcal I_m(V)}.
\end{aligned}
\end{equation}
Write \([p]\) for the class of \(p\in V^{\otimes m}[\boldsymbol\lambda_k,\boldsymbol z_k^{\pm1}]_{1\leq k\leq m}\).
\end{definition}

The coefficientwise extensions of \(\partial_a,S_b\) commute with multiplication by elements of \(R_m\). Hence \(\Lambda_a+\partial_a\) and \(Z_bS_b-\operatorname{id}\) are \(R_m\)-linear, so \(\mathcal I_m(V)\) is an \(R_m\)-submodule and \(C_{m-1}^{\lambda,z}(V)\) inherits an \(R_m\)-module structure.

For \(1\leq k\leq m\), the operators \(\partial_a^{(k)},S_b^{(k)}\) are \(R_m\)-linear and commute pairwise and with the endomorphisms defining \(\mathcal I_m(V)\). Hence they preserve \(\mathcal I_m(V)\) and induce commuting \(R_m\)-module endomorphisms of \(C_{m-1}^{\lambda,z}(V)\).

On \(C_{m-1}^{\lambda,z}(V)\),
\begin{equation}\label{eq:higher-quotient-parameter-relations}
\boldsymbol\Lambda=-\boldsymbol\partial,\qquad \boldsymbol Z=\boldsymbol S^{-1}.
\end{equation}

\begin{lemma}\label{lem:higher-arbitrary-parameter-elimination}
For \(1\leq s\leq m\), the map
\begin{equation}\label{eq:higher-coefficient-identification}
V^{\otimes m}[\boldsymbol\lambda_k,\boldsymbol z_k^{\pm1}]_{k\ne s}\longrightarrow C_{m-1}^{\lambda,z}(V),\qquad p\longmapsto[p],
\end{equation}
is an isomorphism of \(\mathbb C[\boldsymbol\lambda_k,\boldsymbol z_k^{\pm1}]_{k\ne s}\)-modules. For \(f\in\mathbb C[\boldsymbol\lambda,\boldsymbol z^{\pm1}]\) and \(p\in V^{\otimes m}[\boldsymbol\lambda_k,\boldsymbol z_k^{\pm1}]_{k\ne s}\), its inverse is
\begin{equation}\label{eq:higher-arbitrary-parameter-elimination}
[f(\boldsymbol\lambda_s,\boldsymbol z_s)p]\longmapsto
f\left(-\sum_{k\ne s}\boldsymbol\lambda_k-\boldsymbol\partial,\left(\prod_{k\ne s}\boldsymbol z_k\right)^{-1}\boldsymbol S^{-1}\right)p,
\end{equation}
where the sum and product range over \(1\leq k\leq m\), \(k\ne s\).
\end{lemma}
\begin{proof}
By the change of variables \(\boldsymbol\lambda_s=\boldsymbol\Lambda-\sum_{k\ne s}\boldsymbol\lambda_k\) and \(\boldsymbol z_s=\boldsymbol Z(\prod_{k\ne s}\boldsymbol z_k)^{-1}\), we have
\(R_m=\mathbb C[\boldsymbol\lambda_k,\boldsymbol z_k^{\pm1}]_{k\ne s}[\boldsymbol\Lambda,\boldsymbol Z^{\pm1}]\), with the indicated variables algebraically independent.

Under this identification, the following assignment, extended linearly, defines a \(\mathbb C[\boldsymbol\lambda_k,\boldsymbol z_k^{\pm1}]_{k\ne s}\)-linear map:
\[
\begin{aligned}
V^{\otimes m}[\boldsymbol\lambda_k,\boldsymbol z_k^{\pm1}]_{1\leq k\leq m}&\longrightarrow V^{\otimes m}[\boldsymbol\lambda_k,\boldsymbol z_k^{\pm1}]_{k\ne s},\\
F(\boldsymbol\Lambda,\boldsymbol Z)p&\longmapsto F(-\boldsymbol\partial,\boldsymbol S^{-1})p,
\end{aligned}
\]
for \(F\in\mathbb C[\boldsymbol\Lambda,\boldsymbol Z^{\pm1}]\) and \(p\in V^{\otimes m}[\boldsymbol\lambda_k,\boldsymbol z_k^{\pm1}]_{k\ne s}\). This map intertwines the coefficientwise actions of \(\partial_a,S_b\) and annihilates the images of \(\Lambda_a+\partial_a\) and \(Z_bS_b-\operatorname{id}\), so it descends to \(C_{m-1}^{\lambda,z}(V)\). The induced map sends \([p]\) to \(p\), while \eqref{eq:higher-quotient-parameter-relations} implies \([F(\boldsymbol\Lambda,\boldsymbol Z)p]=[F(-\boldsymbol\partial,\boldsymbol S^{-1})p]\). Hence it is inverse to \eqref{eq:higher-coefficient-identification}. Substituting \eqref{eq:higher-quotient-parameter-relations} into the expressions for \(\boldsymbol\lambda_s,\boldsymbol z_s\) yields \eqref{eq:higher-arbitrary-parameter-elimination}.
\end{proof}

By \eqref{eq:higher-arbitrary-parameter-elimination}, the isomorphism \eqref{eq:higher-coefficient-identification} with \(s=m\) satisfies, for \(p\in V^{\otimes m}[\boldsymbol\lambda_j,\boldsymbol z_j^{\pm1}]_{1\leq j<m}\), \(f\in\mathbb C[\boldsymbol\lambda,\boldsymbol z^{\pm1}]\) and \(1\leq k\leq m\),
\begin{equation}\label{eq:higher-quotient-parameter-action}
f(\boldsymbol\lambda_k,\boldsymbol z_k)[p]=[f(\boldsymbol\lambda_k,\boldsymbol z_k)p],
\end{equation}
where \(\boldsymbol\lambda_m,\boldsymbol z_m\) on the RHS act by \eqref{eq:higher-parameter-elimination}.

For \(m\geq1\), let \(C_m=\langle\sigma_m\rangle\) act on \(V^{\otimes m}\) by \(w\mapsto w^\sigma\) and on \(R_m\) by \((\boldsymbol\lambda_k,\boldsymbol z_k)\mapsto(\boldsymbol\lambda_{k+1},\boldsymbol z_{k+1})\), with \(k+1\) read modulo \(m\) in \(\{1,\ldots,m\}\). The tensor product of these actions commutes with \(\Lambda_a+\partial_a\) and \(Z_bS_b-\operatorname{id}\), and hence induces a \(C_m\)-action on \(C_{m-1}^{\lambda,z}(V)\) given, for \(f_1,\ldots,f_m\in\mathbb C[\boldsymbol\lambda,\boldsymbol z^{\pm1}]\) and \(w\in V^{\otimes m}\), by
\begin{equation}\label{eq:higher-quotient-cyclic-action}
\sigma_m\cdot\left[\left(\prod_{k=1}^m f_k(\boldsymbol\lambda_k,\boldsymbol z_k)\right)w\right]=\left[\left(\prod_{k=1}^m f_k(\boldsymbol\lambda_{k+1},\boldsymbol z_{k+1})\right)w^\sigma\right].
\end{equation}
For \(p\in V^{\otimes m}[\boldsymbol\lambda_k,\boldsymbol z_k^{\pm1}]_{1\leq k<m}\), \eqref{eq:higher-quotient-cyclic-action} with \(f_m=1\) gives, by \eqref{eq:higher-quotient-parameter-action} and \eqref{eq:higher-cyclic-rotation},
\begin{equation}\label{eq:cyclic-module-actions}
\sigma_m\cdot[p]=[\mathsf J_m(p)].
\end{equation}

\subsection{Sesquilinear maps}\label{sec:sesquilinear-maps}

For \(m\geq1\), regard \(V^{\otimes m}\) as an \(R_m\)-module with \(\lambda_{k,a}\) acting by \(-\partial_a^{(k)}\) and \(z_{k,b}\) by \((S_b^{(k)})^{-1}\). For composable maps, write \(fg\coloneqq f\circ g\).

\begin{definition}\label{def:sesquilinear-maps}
For \(m\geq1\), set \(\widetilde{\mathcal E}_H^m(V)\coloneqq\operatorname{Hom}_{\mathbb C}(V^{\otimes m},C_{m-1}^{\lambda,z}(V))\) and define
\[
\mathcal E_H^m(V)\coloneqq\operatorname{Hom}_{R_m}(V^{\otimes m},C_{m-1}^{\lambda,z}(V))\subseteq\widetilde{\mathcal E}_H^m(V).
\]
Under the identification \(H^{\otimes m}\simeq R_m\), these are \(H^{\otimes m}\)-module homomorphisms (cf. \cite[\S~3]{BDK01}). A map \(P_m\in\widetilde{\mathcal E}_H^m(V)\) belongs to \(\mathcal E_H^m(V)\) if and only if, for \(1\leq k\leq m\), \(1\leq a\leq d\) and \(1\leq b\leq r\),
\begin{subequations}\label{eq:higher-sesquilinear-map-identities}
\begin{align}
P_m\partial_a^{(k)}&=-\lambda_{k,a}P_m,\label{eq:higher-sesquilinear-map-additive}\\
P_m S_b^{(k)}&=z_{k,b}^{-1}P_m.\label{eq:higher-sesquilinear-map-multiplicative}
\end{align}
\end{subequations}
\end{definition}

The \(R_m\)-module structure on \(C_{m-1}^{\lambda,z}(V)\) induces an \(R_m\)-module structure on \(\widetilde{\mathcal E}_H^m(V)\) by postcomposition, given for \(P_m\in\widetilde{\mathcal E}_H^m(V)\), \(f\in\mathbb C[\boldsymbol\lambda,\boldsymbol z^{\pm1}]\), \(1\leq k\leq m\) and \(v_1,\ldots,v_m\in V\) by
\begin{equation}\label{eq:higher-quotient-hom-action}
(f(\boldsymbol\lambda_k,\boldsymbol z_k)P_m)(v_{[m]})=f(\boldsymbol\lambda_k,\boldsymbol z_k)P_m(v_{[m]}).
\end{equation}
Since \(R_m\) is commutative, \(\mathcal E_H^m(V)\) is an \(R_m\)-submodule of \(\widetilde{\mathcal E}_H^m(V)\). It is also stable under postcomposition with the \(R_m\)-module endomorphisms \(\partial_a^{(k)},S_b^{(k)}\) of \(C_{m-1}^{\lambda,z}(V)\).

In arity zero, set \(\mathcal E_H^0(V)\coloneqq V/(\sum_{a=1}^d\partial_a V+\sum_{b=1}^r(S_b-\operatorname{id})V)\). By \eqref{eq:local-functionals}, the quotient map \(\int:V\to\mathcal F(V)\) induces a surjective linear map \(\mathcal E_H^0(V)\to\mathcal F(V)\), whose kernel is the image of \([V,V]\) in \(\mathcal E_H^0(V)\).

The actions of \(C_m\) on \(V^{\otimes m}\) and \(C_{m-1}^{\lambda,z}(V)\) induce a \(C_m\)-action on \(\widetilde{\mathcal E}_H^m(V)\) by \(\sigma_m\cdot P_m=\sigma_m P_m\sigma_m^{-1}\). By \eqref{eq:higher-quotient-cyclic-action}, for \(P_m\in\widetilde{\mathcal E}_H^m(V)\), \(f\in\mathbb C[\boldsymbol\lambda,\boldsymbol z^{\pm1}]\) and \(1\leq k\leq m\),
\begin{equation}\label{eq:cyclic-quotient-hom-compatibility}
\sigma_m\cdot(f(\boldsymbol\lambda_k,\boldsymbol z_k)P_m)=f(\boldsymbol\lambda_{k+1},\boldsymbol z_{k+1})(\sigma_m\cdot P_m).
\end{equation}
Thus the \(C_m\)-action on \(\widetilde{\mathcal E}_H^m(V)\) is semilinear with respect to \((\boldsymbol\lambda_k,\boldsymbol z_k)\mapsto(\boldsymbol\lambda_{k+1},\boldsymbol z_{k+1})\) in \(R_m\).

On \(V^{\otimes m}\), cyclic permutation of the tensor factors gives \(\sigma_m f(\boldsymbol\lambda_k,\boldsymbol z_k)\sigma_m^{-1}=f(\boldsymbol\lambda_{k+1},\boldsymbol z_{k+1})\), with indices read modulo \(m\). Together with the corresponding identity \eqref{eq:higher-quotient-cyclic-action} on \(C_{m-1}^{\lambda,z}(V)\) and the \(R_m\)-linearity of \(P_m\in\mathcal E_H^m(V)\), this gives
\[
\begin{aligned}
(\sigma_m\cdot P_m)f(\boldsymbol\lambda_k,\boldsymbol z_k)
&=\sigma_m P_m f(\boldsymbol\lambda_{k-1},\boldsymbol z_{k-1})\sigma_m^{-1}\\
&=\sigma_m f(\boldsymbol\lambda_{k-1},\boldsymbol z_{k-1})P_m\sigma_m^{-1}\\
&=f(\boldsymbol\lambda_k,\boldsymbol z_k)(\sigma_m\cdot P_m).
\end{aligned}
\]
Thus \(\mathcal E_H^m(V)\) is \(C_m\)-invariant.

For \(m\geq1\), define the subspace
\[
\mathcal E_{\lambda,z}^m(V)\subseteq\operatorname{Hom}_{\mathbb C}\left(V^{\otimes m},V^{\otimes m}[\boldsymbol\lambda_k,\boldsymbol z_k^{\pm1}]_{1\leq k<m}\right)
\]
by requiring its elements to satisfy the sesquilinearity identities \eqref{eq:higher-sesquilinear-map-identities} (cf. \eqref{eq:higher-sesquilinearity}), where \(\boldsymbol\lambda_m,\boldsymbol z_m\) act by the operators in \eqref{eq:higher-parameter-elimination}.

Postcomposition with the \(R_m\)-action on \(V^{\otimes m}[\boldsymbol\lambda_k,\boldsymbol z_k^{\pm1}]_{1\leq k<m}\) makes \(\mathcal E_{\lambda,z}^m(V)\) an \(R_m\)-module. By \eqref{eq:higher-quotient-parameter-action} and the sesquilinearity identities \eqref{eq:higher-sesquilinear-map-identities}, composition with the isomorphism \eqref{eq:higher-coefficient-identification} at \(s=m\) induces an isomorphism of \(R_m\)-modules
\begin{equation}\label{eq:higher-sesquilinear-hom-identification}
\mathcal E_{\lambda,z}^m(V)\xrightarrow{\sim}\mathcal E_H^m(V),\qquad P_m\longmapsto(v_{[m]}\mapsto[P_m(v_{[m]})]).
\end{equation}
For \(p\in V^{\otimes m}[\boldsymbol\lambda_j,\boldsymbol z_j^{\pm1}]_{1\leq j<m}\), \(\partial_a^{(k)}[p]=[\partial_a^{(k)}p]\) and \(S_b^{(k)}[p]=[S_b^{(k)}p]\). In particular, \(\partial_a^{(k)}P_m,S_b^{(k)}P_m\in\mathcal E_{\lambda,z}^m(V)\) for \(P_m\in\mathcal E_{\lambda,z}^m(V)\). By \eqref{eq:higher-sesquilinear-map-identities} and \eqref{eq:higher-quotient-parameter-relations} (or \eqref{eq:higher-parameter-elimination}), for \(P_m\in\mathcal E_H^m(V)\) or \(P_m\in\mathcal E_{\lambda,z}^m(V)\),
\begin{equation}\label{eq:higher-sesquilinear-total-equivariance}
P_m\partial_a=-\sum_{k=1}^m\lambda_{k,a}P_m=\partial_aP_m,\qquad P_m S_b=\left(\prod_{k=1}^m z_{k,b}^{-1}\right)P_m=S_bP_m.
\end{equation}

By \eqref{eq:cyclic-module-actions}, the \(C_m\)-action on \(\mathcal E_{\lambda,z}^m(V)\) induced by \eqref{eq:higher-sesquilinear-hom-identification} is given, for \(P_m\in\mathcal E_{\lambda,z}^m(V)\) and \(v_{[m]}\in V^{\otimes m}\), by
\begin{equation}\label{eq:cyclic-hom-action}
(\sigma_m\cdot P_m)(v_{[m]})=\mathsf J_m\bigl(P_m(v_{[2,m]},v_1)\bigr).
\end{equation}
Consequently, cyclic skewsymmetry \eqref{eq:higher-cyclic-skewsymmetry} for \(P_m\in\mathcal E_{\lambda,z}^m(V)\) is equivalent to
\begin{equation}\label{eq:higher-cyclic-skewsymmetry-eigenvalue}
\sigma_m\cdot P_m=(-1)^{m-1}P_m.
\end{equation}

\subsection{Insertion operations and the graded Lie bracket}\label{sec:insertion-operations}

For compositions in properads and ribbon dioperads, see \cite{MV09} and \cite[\S~3]{Yeung22b}, respectively. For \(P_m\in\mathcal E_H^m(V)\) and \(q\in C_{n-1}^{\lambda,z}(V)\), the basic insertion \(P_m\,{}_m\circ_1q\) contracts the last input of \(P_m\) with the first tensor factor of a representative of \(q\). For \(Q_n\in\mathcal E_H^n(V)\), \(P_m\,{}_m\circ_1Q_n\) is defined by inserting the values of \(Q_n\); the other insertion positions are obtained by cyclic permutation. The insertion induced by \eqref{eq:higher-sesquilinear-hom-identification} and \eqref{eq:higher-coefficient-identification} is given by \eqref{eq:higher-parameter-basic-insertion}.

For \(m,n\geq1\), set \(N=m+n-1\), and take \(1\leq i\leq m\) and \(1\leq j\leq n\). The indices \(j-1\) and \(j+h\) of the \(n\) factors are read modulo \(n\) in \(\{1,\ldots,n\}\). Write \(\boldsymbol\partial^{(k)}=(\partial_a^{(k)})_{a=1}^d\) and \(\boldsymbol S^{(k)}=(S_b^{(k)})_{b=1}^r\).

\begin{definition}\label{def:higher-insertions}
Define the linear map
\[
{}_m\circ_1:\mathcal E_H^m(V)\otimes C_{n-1}^{\lambda,z}(V)\longrightarrow\operatorname{Hom}_{\mathbb C}(V^{\otimes(m-1)},C_{N-1}^{\lambda,z}(V))
\]
as follows. For \(P_m\in\mathcal E_H^m(V)\), \(v_{[m-1]}\in V^{\otimes(m-1)}\) and \(q=\left[\left(\prod_{k=1}^n g_k(\boldsymbol\lambda_k,\boldsymbol z_k)\right)q^v_{[n]}\right]\in C_{n-1}^{\lambda,z}(V)\), write \(P_m(v_{[m-1]},q^v_1)=\sum\left[\left(\prod_{k=1}^m f_k(\boldsymbol\lambda_k,\boldsymbol z_k)\right)p^v_{[m]}\right]\), where \(f_k,g_h\in\mathbb C[\boldsymbol\lambda,\boldsymbol z^{\pm1}]\) and \(p_1^v,\ldots,p_m^v,q_1^v,\ldots,q_n^v\in V\). The substitution into \(f_m\) in \eqref{eq:higher-balanced-basic-insertion} is well defined on \(C_{N-1}^{\lambda,z}(V)\) since \(\lambda_{k,a},z_{k,b},\partial_a^{(k)},S_b^{(k)}\) commute and \(z_{k,b},S_b^{(k)}\) are invertible. Set
\begin{leftdisplay}%
\begin{equation}\label{eq:higher-balanced-basic-insertion}
\begin{aligned}
&(P_m\,{}_m\circ_1q)(v_{[m-1]})\coloneqq\sum\biggl[\left(\prod_{k=1}^{m-1}f_k(\boldsymbol\lambda_k,\boldsymbol z_k)\right)\left(\prod_{h=1}^n g_h(\boldsymbol\lambda_{m+h-1},\boldsymbol z_{m+h-1})\right)\\
&\qquad\cdot f_m\left(\sum_{k=m}^N\boldsymbol\lambda_k+\sum_{k=m+1}^N\boldsymbol\partial^{(k)},\left(\prod_{k=m}^N\boldsymbol z_k\right)\left(\prod_{k=m+1}^N\boldsymbol S^{(k)}\right)\right)(p^v_{[m]}\otimes q^v_{[2,n]})\biggr].
\end{aligned}
\end{equation}
\end{leftdisplay}
\end{definition}

\begin{lemma}\label{lem:higher-insertion-model-comparison}
The expression in \eqref{eq:higher-balanced-basic-insertion} is independent of the representatives of \(P_m(v_{[m-1]},q_1^v)\) and \(q\).
\end{lemma}
\begin{proof}
By \eqref{eq:higher-quotient-parameter-relations} at arity \(N\), on \(C_{N-1}^{\lambda,z}(V)\),
\begin{equation}\label{eq:higher-insertion-outer-parameters}
\begin{aligned}
\sum_{k=m}^N\boldsymbol\lambda_k+\sum_{k=m+1}^N\boldsymbol\partial^{(k)}&=-\sum_{k=1}^{m-1}\boldsymbol\lambda_k-\sum_{k=1}^{m}\boldsymbol\partial^{(k)},\\
\left(\prod_{k=m}^N\boldsymbol z_k\right)\left(\prod_{k=m+1}^N\boldsymbol S^{(k)}\right)&=\left(\prod_{k=1}^{m-1}\boldsymbol z_k\right)^{-1}\left(\prod_{k=1}^m\boldsymbol S^{(k)}\right)^{-1}.
\end{aligned}
\end{equation}
By \eqref{eq:higher-insertion-outer-parameters}, the substitution into \(f_m\) in \eqref{eq:higher-balanced-basic-insertion} is precisely the substitution in \eqref{eq:higher-arbitrary-parameter-elimination} with \(s=m\), acting on \(p^v_{[m]}\) before tensoring with \(q^v_{[2,n]}\). Thus, for a fixed representative of \(q\), \eqref{eq:higher-balanced-basic-insertion} depends on \(P_m(v_{[m-1]},q_1^v)\) only through its image under \eqref{eq:higher-arbitrary-parameter-elimination}. In particular, one may take \(f_m=1\) in each summand of \eqref{eq:higher-balanced-basic-insertion}.

For fixed \(P_m\) and \(v_{[m-1]}\), the RHS of \eqref{eq:higher-balanced-basic-insertion} now defines a linear map from \(V^{\otimes n}[\boldsymbol\lambda_h,\boldsymbol z_h^{\pm1}]_{1\leq h\leq n}\) to \(C_{N-1}^{\lambda,z}(V)\). Multiplication by \(\lambda_{h,a}\) and \(z_{h,b}\) in its domain corresponds to multiplication by \(\lambda_{m+h-1,a}\) and \(z_{m+h-1,b}\), respectively, in its target. To show that this map annihilates \(\mathcal I_n(V)\), it remains to compare the actions of \(\partial_a,S_b\) on \(q^v_{[n]}\) with those of \(\sum_{k=m}^N\lambda_{k,a},\prod_{k=m}^N z_{k,b}\) on its image.

By the tensor actions \eqref{eq:tensor-actions} on \(q^v_{[n]}=q^v_1\otimes q^v_{[2,n]}\) and the sesquilinearity identity \eqref{eq:higher-sesquilinear-map-additive} at \(k=m\), with the substitution in \eqref{eq:higher-balanced-basic-insertion}, for \(1\leq a\leq d\), replacing \(q^v_{[n]}\) by \(\partial_a q^v_{[n]}\) gives
\begin{leftdisplay}%
\[
\begin{aligned}
&\left.\text{RHS of \eqref{eq:higher-balanced-basic-insertion}}\right|_{q^v_{[n]}\mapsto\partial_a q^v_{[n]}}\\
&=\left(-\sum_{k=m}^N\lambda_{k,a}-\sum_{k=m+1}^N\partial_a^{(k)}+\sum_{k=m+1}^N\partial_a^{(k)}\right)\text{RHS of \eqref{eq:higher-balanced-basic-insertion}}\\
&=-\sum_{k=m}^N\lambda_{k,a}\cdot\text{RHS of \eqref{eq:higher-balanced-basic-insertion}},
\end{aligned}
\]
\end{leftdisplay}
Similarly, by \eqref{eq:higher-sesquilinear-map-multiplicative} at \(k=m\), for \(1\leq b\leq r\), replacing \(q^v_{[n]}\) by \(S_bq^v_{[n]}\) gives
\begin{leftdisplay}%
\[
\begin{aligned}
&\left.\text{RHS of \eqref{eq:higher-balanced-basic-insertion}}\right|_{q^v_{[n]}\mapsto S_b q^v_{[n]}}\\
&=\left(\prod_{k=m}^Nz_{k,b}\right)^{-1}\left(\prod_{k=m+1}^NS_b^{(k)}\right)^{-1}\left(\prod_{k=m+1}^NS_b^{(k)}\right)\text{RHS of \eqref{eq:higher-balanced-basic-insertion}}\\
&=\left(\prod_{k=m}^Nz_{k,b}\right)^{-1}\text{RHS of \eqref{eq:higher-balanced-basic-insertion}}.
\end{aligned}
\]
\end{leftdisplay}
Hence the map annihilates the images of \(\Lambda_a+\partial_a\) and \(Z_bS_b-\operatorname{id}\) defining \(\mathcal I_n(V)\), so it descends to \(C_{n-1}^{\lambda,z}(V)\).
\end{proof}

With the convention \(\sigma_0=\operatorname{id}_{\mathbb C}\), for \(P_m\in\mathcal E_H^m(V)\) and \(q\in C_{n-1}^{\lambda,z}(V)\), set
\begin{equation}\label{eq:higher-hopf-indexed-tensor-insertion}
P_m\,{}_i\circ_j q\coloneqq\sigma_N^{i-m}\Bigl((\sigma_m^{m-i}\cdot P_m)\,{}_m\circ_1(\sigma_n^{1-j}\cdot q)\Bigr)\sigma_{m-1}^{1-i}.
\end{equation}
By the tensor--Hom adjunction, regard \(P_m\,{}_m\circ_1(-)\) as a linear map \(V^{\otimes(m-1)}\otimes C_{n-1}^{\lambda,z}(V)\to C_{N-1}^{\lambda,z}(V)\). For \(Q_n\in\mathcal E_H^n(V)\), set
\begin{subequations}\label{eq:higher-hopf-map-insertions}
\begin{align}
P_m\,{}_m\circ_1 Q_n&\coloneqq(P_m\,{}_m\circ_1(-))(\operatorname{id}\otimes Q_n)\in\widetilde{\mathcal E}_H^N(V),\label{eq:higher-hopf-basic-map-insertion}\\
P_m\,{}_i\circ_j Q_n&\coloneqq\sigma_N^{i-m}\cdot\Bigl((\sigma_m^{m-i}\cdot P_m)\,{}_m\circ_1(\sigma_n^{1-j}\cdot Q_n)\Bigr).\label{eq:higher-hopf-indexed-map-insertion}
\end{align}
By \eqref{eq:higher-hopf-indexed-tensor-insertion} and \eqref{eq:higher-hopf-basic-map-insertion}--\eqref{eq:higher-hopf-indexed-map-insertion}, for \(v_{[N]}\in V^{\otimes N}\),
\begin{equation}\label{eq:higher-hopf-indexed-map-insertion-values}
(P_m\,{}_i\circ_j Q_n)(v_{[N]})=\Bigl(P_m\,{}_i\circ_j Q_n(v_{[i+n-j+1,i+n-1]},v_{[i,i+n-j]})\Bigr)(v_{[i-1]},v_{[i+n,N]}).
\end{equation}
\end{subequations}

The following lemma expresses the values of \(P_m\,{}_i\circ_j q\) in \(C_{N-1}^{\lambda,z}(V)\) and those of \(P_m\,{}_m\circ_1q\) in \(V^{\otimes N}[\boldsymbol\lambda_k,\boldsymbol z_k^{\pm1}]_{1\leq k<N}\).

\begin{lemma}\label{lem:higher-indexed-insertion-model-comparison}
\noindent\textup{(i)} Let \(P_m\in\mathcal E_H^m(V)\), \(v_{[m-1]}\in V^{\otimes(m-1)}\) and \(q=[(\prod_{h=1}^n g_h(\boldsymbol\lambda_h,\boldsymbol z_h))\allowbreak q^v_{[n]}]\allowbreak\in C_{n-1}^{\lambda,z}(V)\). Write \(P_m(v_{[i-1]},q^v_j,v_{[i,m-1]})=\sum\allowbreak[(\prod_{k=1}^m f_k(\boldsymbol\lambda_k,\boldsymbol z_k))\allowbreak p^v_{[m]}]\), with \(f_i=1\) in each summand. Then
\begin{leftdisplay}%
\begin{equation}\label{eq:higher-balanced-indexed-insertion-normalized}
\begin{aligned}
&(P_m\,{}_i\circ_jq)(v_{[m-1]})=\sum\biggl[\left(\prod_{k=1}^{i-1}f_k(\boldsymbol\lambda_k,\boldsymbol z_k)\right)\left(\prod_{h=0}^{n-1}g_{j+h}(\boldsymbol\lambda_{i+h},\boldsymbol z_{i+h})\right)\\
&\qquad\cdot\left(\prod_{k=i+1}^mf_k(\boldsymbol\lambda_{k+n-1},\boldsymbol z_{k+n-1})\right)\cdot(p^v_{[i]}\otimes q^v_{[j+1,n]}\otimes q^v_{[j-1]}\otimes p^v_{[i+1,m]})\biggr].
\end{aligned}
\end{equation}
\end{leftdisplay}
For \(j=1\), we have \(q^v_{[j-1]}=1\) and \(g_{j-1}=g_n\). If \(g_{j-1}=1\), the RHS of \eqref{eq:higher-balanced-indexed-insertion-normalized} without the brackets is the representative of \((P_m\,{}_i\circ_jq)(v_{[m-1]})\) in \(V^{\otimes N}[\boldsymbol\lambda_k,\boldsymbol z_k^{\pm1}]_{1\leq k\leq N,\ k\ne i+n-1}\).

\noindent\textup{(ii)} Let \(P_m\in\mathcal E_{\lambda,z}^m(V)\) and \(v_{[m-1]}\in V^{\otimes(m-1)}\). For \(q=\sum\allowbreak\left(\prod_{h=1}^{n-1}g_h(\boldsymbol\lambda_h,\boldsymbol z_h)\right)\allowbreak q^v_{[n]}\in V^{\otimes n}[\boldsymbol\lambda_h,\boldsymbol z_h^{\pm1}]_{1\leq h<n}\), denote by \(P_m\,{}_m\circ_1q\) the insertion induced by \eqref{eq:higher-sesquilinear-hom-identification} and \eqref{eq:higher-coefficient-identification}, with values in \(V^{\otimes N}[\boldsymbol\lambda_k,\boldsymbol z_k^{\pm1}]_{1\leq k<N}\). Then
\begin{equation}\label{eq:higher-parameter-basic-insertion}
(P_m\,{}_m\circ_1q)(v_{[m-1]})=\sum\left(\prod_{h=1}^{n-1}g_h(\boldsymbol\lambda_{m+h-1},\boldsymbol z_{m+h-1})\right)\cdot\bigl(P_m(v_{[m-1]},q^v_1)\otimes q^v_{[2,n]}\bigr).
\end{equation}
For \(Q_n\in\mathcal E_{\lambda,z}^n(V)\) and \(v_{[N]}\in V^{\otimes N}\), the value of the induced insertion \((P_m\,{}_m\circ_1Q_n)(v_{[N]})\) is given by \eqref{eq:higher-parameter-basic-insertion} with \(q=Q_n(v_{[m,N]})\).
\end{lemma}
\begin{proof}
\noindent\textup{(i)} By the cyclic permutation of the tensor factors,
\[
\sigma_m^{i-m}\left(\sigma_{m-1}^{1-i}v_{[m-1]}\otimes q_j^v\right)=v_{[i-1]}\otimes q_j^v\otimes v_{[i,m-1]}.
\]
Since \(f_i=1\), the representative of \((\sigma_m^{m-i}\cdot P_m)(\sigma_{m-1}^{1-i}v_{[m-1]},q_j^v)\) obtained by \eqref{eq:higher-quotient-cyclic-action} is independent of \(\boldsymbol\lambda_m,\boldsymbol z_m\). Thus no substitution for \(\boldsymbol\lambda_m,\boldsymbol z_m\) is needed in \eqref{eq:higher-balanced-basic-insertion}. By \eqref{eq:higher-hopf-indexed-tensor-insertion}, \eqref{eq:higher-balanced-basic-insertion} and \eqref{eq:higher-quotient-cyclic-action},
\begin{leftdisplay}%
\[
\begin{aligned}
&(P_m\,{}_i\circ_jq)(v_{[m-1]})\\
&\quad=\sigma_N^{i-m}\cdot\sum\biggl[\left(\prod_{k=1}^{i-1}f_k(\boldsymbol\lambda_{m-i+k},\boldsymbol z_{m-i+k})\right)\left(\prod_{h=0}^{n-1}g_{j+h}(\boldsymbol\lambda_{m+h},\boldsymbol z_{m+h})\right)\\
&\qquad\cdot\left(\prod_{k=i+1}^mf_k(\boldsymbol\lambda_{k-i},\boldsymbol z_{k-i})\right)\cdot(p^v_{[i+1,m]}\otimes p^v_{[i]}\otimes q^v_{[j+1,n]}\otimes q^v_{[j-1]})\biggr].
\end{aligned}
\]
\end{leftdisplay}
This is the RHS of \eqref{eq:higher-balanced-indexed-insertion-normalized}, since \(\sigma_N^{i-m}\) moves \(p^v_{[i+1,m]}\) to the end of the tensor product and sends \((\boldsymbol\lambda_k,\boldsymbol z_k)\) to \((\boldsymbol\lambda_{k+i-m},\boldsymbol z_{k+i-m})\), with indices read modulo \(N\) in \(\{1,\ldots,N\}\). If \(g_{j-1}=1\), the representative on the RHS of \eqref{eq:higher-balanced-indexed-insertion-normalized} is independent of \(\boldsymbol\lambda_{i+n-1},\allowbreak\boldsymbol z_{i+n-1}\).

\noindent\textup{(ii)} By \eqref{eq:higher-sesquilinear-hom-identification}, taking \(i=m\), \(j=1\) and \(g_n=1\) in \textup{(i)} gives \eqref{eq:higher-parameter-basic-insertion} by linearity. The formula with \(q=Q_n(v_{[m,N]})\) follows from \eqref{eq:higher-hopf-basic-map-insertion}.
\end{proof}

The following lemma describes the compatibility of \({}_i\circ_j\) with the \(R_m\)-action on \(\mathcal E_H^m(V)\) and the \(R_n\)-action on \(C_{n-1}^{\lambda,z}(V)\).

\begin{lemma}\label{lem:higher-insertion-parameters}
For \(P_m\in\mathcal E_H^m(V)\), \(q\in C_{n-1}^{\lambda,z}(V)\) and \(f\in\mathbb C[\boldsymbol\lambda,\boldsymbol z^{\pm1}]\), we have
\begin{subequations}
\begin{equation}\label{eq:higher-indexed-remaining-parameters}
(f(\boldsymbol\lambda_k,\boldsymbol z_k)P_m)\,{}_i\circ_jq=\begin{cases}
f(\boldsymbol\lambda_k,\boldsymbol z_k)(P_m\,{}_i\circ_jq),&1\leq k<i,\\
f(\boldsymbol\lambda_{k+n-1},\boldsymbol z_{k+n-1})(P_m\,{}_i\circ_jq),&i<k\leq m,
\end{cases}
\end{equation}
\begin{equation}\label{eq:higher-indexed-insertion-parameters}
\begin{aligned}
(\lambda_{i,a}P_m)\,{}_i\circ_jq&=\left(\sum_{h=i}^{i+n-1}\lambda_{h,a}+\sum_{h=i+1}^{i+n-1}\partial_a^{(h)}\right)(P_m\,{}_i\circ_jq),\\
(z_{i,b}P_m)\,{}_i\circ_jq&=\left(\prod_{h=i}^{i+n-1}z_{h,b}\right)\left(\prod_{h=i+1}^{i+n-1}S_b^{(h)}\right)(P_m\,{}_i\circ_jq),
\end{aligned}
\end{equation}
\end{subequations}
and, for \(0\leq h<n\),
\begin{equation}\label{eq:higher-insertion-inner-parameters}
P_m\,{}_i\circ_j\bigl(f(\boldsymbol\lambda_{j+h},\boldsymbol z_{j+h})q\bigr)=f(\boldsymbol\lambda_{i+h},\boldsymbol z_{i+h})(P_m\,{}_i\circ_jq).
\end{equation}
\end{lemma}
\begin{proof}
Equations \eqref{eq:higher-indexed-remaining-parameters} and \eqref{eq:higher-insertion-inner-parameters} follow from \eqref{eq:higher-balanced-indexed-insertion-normalized}. For \(i=m\) and \(j=1\), \eqref{eq:higher-indexed-insertion-parameters} follows from \eqref{eq:higher-quotient-hom-action} and \eqref{eq:higher-balanced-basic-insertion} by replacing \(f_m\) by \(\lambda_a f_m\) and \(z_b f_m\), respectively. The general case follows from \eqref{eq:higher-hopf-indexed-tensor-insertion}, \eqref{eq:higher-quotient-cyclic-action}, \eqref{eq:cyclic-quotient-hom-compatibility} and the identities \(\sigma_N\partial_a^{(h)}\sigma_N^{-1}=\partial_a^{(h+1)}\) and \(\sigma_NS_b^{(h)}\sigma_N^{-1}=S_b^{(h+1)}\) on \(C_{N-1}^{\lambda,z}(V)\), with \(h+1\) read modulo \(N\).
\end{proof}

\begin{lemma}\label{lem:higher-insertion-closure}
For \(P_m\in\mathcal E_H^m(V)\) and \(Q_n\in\mathcal E_H^n(V)\), we have \(P_m\,{}_i\circ_jQ_n\in\mathcal E_H^N(V)\).
\end{lemma}
\begin{proof}
By \eqref{eq:higher-hopf-indexed-map-insertion} and the \(C_k\)-invariance of \(\mathcal E_H^k(V)\), it suffices to consider \(i=m\) and \(j=1\). For \(f\in\mathbb C[\boldsymbol\lambda,\boldsymbol z^{\pm1}]\) and \(1\leq k\leq N\), by \eqref{eq:higher-hopf-basic-map-insertion} and the module linearity of \(P_m,Q_n\),
\begin{leftdisplay}%
\[
\begin{aligned}
(P_m\,{}_m\circ_1Q_n)f(\boldsymbol\lambda_k,\boldsymbol z_k)&=\begin{cases}
(f(\boldsymbol\lambda_k,\boldsymbol z_k)P_m)\,{}_m\circ_1Q_n,&k<m,\\
P_m\,{}_m\circ_1(f(\boldsymbol\lambda_{k-m+1},\boldsymbol z_{k-m+1})Q_n),&k\geq m,
\end{cases}\\
&=f(\boldsymbol\lambda_k,\boldsymbol z_k)(P_m\,{}_m\circ_1Q_n),
\end{aligned}
\]
\end{leftdisplay}
where the last equality follows from \eqref{eq:higher-indexed-remaining-parameters} and \eqref{eq:higher-insertion-inner-parameters}.
\end{proof}

By Lemma~\ref{lem:higher-insertion-closure} and \eqref{eq:higher-sesquilinear-hom-identification}, we have linear maps
\[
{}_i\circ_j:\mathcal E_{\lambda,z}^m(V)\otimes\mathcal E_{\lambda,z}^n(V)\longrightarrow\mathcal E_{\lambda,z}^N(V).
\]

The following identities for iterated insertions will be used to prove graded Lie-admissibility (cf. \cite[Theorem~4.14]{Yeung22b}).

\begin{lemma}\label{lem:higher-double-insertions}
Let \(m,n,\ell\geq1\), \(P_m\in\mathcal E_H^m(V)\), \(Q_n\in\mathcal E_H^n(V)\), \(R_\ell\in\mathcal E_H^\ell(V)\), and set \(N=m+n+\ell-2\).
\begin{subequations}\label{eq:higher-double-insertion-identities}

\noindent\textup{(i)} For \(1\leq i\leq m\) and \(1\leq k\leq n\),
\begin{equation}\label{eq:higher-nested-insertion}
(P_m\,{}_i\circ_1 Q_n)\,{}_{i+k-1}\circ_1 R_\ell
=P_m\,{}_i\circ_1(Q_n\,{}_k\circ_1 R_\ell).
\end{equation}

\noindent\textup{(ii)} For \(1\leq i<k\leq m\),
\begin{equation}\label{eq:higher-disjoint-input-insertion}
(P_m\,{}_i\circ_1 Q_n)\,{}_{k+n-1}\circ_1 R_\ell
=(P_m\,{}_k\circ_1 R_\ell)\,{}_i\circ_1 Q_n.
\end{equation}

\noindent\textup{(iii)} For \(2\leq j\leq\ell\),
\begin{equation}\label{eq:higher-disjoint-output-insertion}
P_m\,{}_m\circ_{n+j-1}(Q_n\,{}_n\circ_1 R_\ell)=\sigma_N^{m+\ell-j}\cdot\Bigl(Q_n\,{}_n\circ_{m+\ell-j+1}(P_m\,{}_m\circ_j R_\ell)\Bigr).
\end{equation}
\end{subequations}
\par\noindent
\begin{minipage}{\linewidth}
The labels \(h\to k\) in the following diagrams indicate the insertion of the \(h\)-th tensor factor into the \(k\)-th argument.
\begin{center}
\setlength{\tabcolsep}{3pt}
\begin{tabular}{@{}ccc@{}}
\begin{tikzpicture}[x=1cm,y=1cm,baseline=(current bounding box.center),>=stealth,
  map/.style={draw,rounded corners=1pt,minimum width=10mm,minimum height=6mm,inner sep=2pt},
  every edge/.style={draw,->,semithick}]
  \path[use as bounding box] (-1.60,-0.03) rectangle (1.60,2.72);
  \node[map] (P) at (0,2.39) {$P_m$};
  \node[map] (Q) at (0,1.35) {$Q_n$};
  \node[map] (R) at (0,0.31) {$R_\ell$};
  \path (Q) edge node[right,font=\scriptsize] {$1\to i$} (P)
        (R) edge node[right,font=\scriptsize] {$1\to k$} (Q);
\end{tikzpicture}&
\begin{tikzpicture}[x=1cm,y=1cm,baseline=(current bounding box.center),>=stealth,
  map/.style={draw,rounded corners=1pt,minimum width=10mm,minimum height=6mm,inner sep=2pt},
  every edge/.style={draw,->,semithick}]
  \path[use as bounding box] (-1.60,-0.03) rectangle (1.60,2.72);
  \node[map] (P) at (0,2.39) {$P_m$};
  \node[map] (Q) at (-0.91,0.31) {$Q_n$};
  \node[map] (R) at (0.91,0.31) {$R_\ell$};
  \path (Q) edge node[left,font=\scriptsize] {$1\to i$} (P)
        (R) edge node[right,font=\scriptsize] {$1\to k$} (P);
\end{tikzpicture}&
\begin{tikzpicture}[x=1cm,y=1cm,baseline=(current bounding box.center),>=stealth,
  map/.style={draw,rounded corners=1pt,minimum width=10mm,minimum height=6mm,inner sep=2pt},
  every edge/.style={draw,->,semithick}]
  \path[use as bounding box] (-1.60,-0.03) rectangle (1.60,2.72);
  \node[map] (Q) at (-0.91,2.39) {$Q_n$};
  \node[map] (P) at (0.91,2.39) {$P_m$};
  \node[map] (R) at (0,0.31) {$R_\ell$};
  \path (R) edge node[left,font=\scriptsize] {$1\to n$} (Q)
        (R) edge node[right,font=\scriptsize] {$j\to m$} (P);
\end{tikzpicture}\\[-1pt]
\textup{(i)}&\textup{(ii)}&\textup{(iii)}
\end{tabular}
\end{center}
\end{minipage}
\end{lemma}

\begin{proof}
Write the values of \(P_m,Q_n,R_\ell\) in the forms
\[
\textstyle
\textup{(a)}\,\sum[(\prod\limits_{t=1}^m f_t(\boldsymbol\lambda_t,\boldsymbol z_t))p^v_{[m]}],\;
\textup{(b)}\,\sum[(\prod\limits_{t=1}^n g_t(\boldsymbol\lambda_t,\boldsymbol z_t))q^v_{[n]}],\;
\textup{(c)}\,\sum[(\prod\limits_{t=1}^\ell h_t(\boldsymbol\lambda_t,\boldsymbol z_t))r^v_{[\ell]}],
\]
respectively, where \(f_t,g_t,h_t\in\mathbb C[\boldsymbol\lambda,\boldsymbol z^{\pm1}]\). The sums below run over the successive summands of these expressions.

\noindent\textup{(i)} For \(v_{[N]}\in V^{\otimes N}\), write \(R_\ell(v_{[i+k-1,i+k+\ell-2]})\) as in \textup{(c)}, \(Q_n(v_{[i,i+k-2]},r_1^v,\allowbreak v_{[i+k+\ell-1,i+n+\ell-2]})\) as in \textup{(b)}, and \(P_m(v_{[i-1]},q_1^v,v_{[i+n+\ell-1,N]})\) as in \textup{(a)}.

By Lemma~\ref{lem:higher-arbitrary-parameter-elimination}, take \(f_i=g_k=1\) in each summand. By \eqref{eq:higher-hopf-indexed-map-insertion-values} and \eqref{eq:higher-balanced-indexed-insertion-normalized} applied to \(Q_n\,{}_k\circ_1R_\ell\) and \(P_m\,{}_i\circ_1Q_n\),
\begin{leftdisplay}%
\[
\begin{aligned}
&(Q_n\,{}_k\circ_1R_\ell)(v_{[i,i+n+\ell-2]})=\sum\biggl[\left(\prod_{t=1}^{k-1}g_t(\boldsymbol\lambda_t,\boldsymbol z_t)\right)\left(\prod_{t=1}^\ell h_t(\boldsymbol\lambda_{k+t-1},\boldsymbol z_{k+t-1})\right)\\
&\qquad\cdot\left(\prod_{t=k+1}^ng_t(\boldsymbol\lambda_{t+\ell-1},\boldsymbol z_{t+\ell-1})\right)(q^v_{[k]}\otimes r^v_{[2,\ell]}\otimes q^v_{[k+1,n]})\biggr].
\end{aligned}
\]
\end{leftdisplay}
For each summand in the expansion of \(R_\ell(v_{[i+k-1,i+k+\ell-2]})\), we also have
\begin{leftdisplay}%
\[
\begin{aligned}
&(P_m\,{}_i\circ_1Q_n)(v_{[i+k-2]},r_1^v,v_{[i+k+\ell-1,N]})\\
&\quad=\sum\biggl[\left(\prod_{t=1}^{i-1}f_t(\boldsymbol\lambda_t,\boldsymbol z_t)\right)\left(\prod_{t=1}^ng_t(\boldsymbol\lambda_{i+t-1},\boldsymbol z_{i+t-1})\right)\\
&\qquad\cdot\left(\prod_{t=i+1}^mf_t(\boldsymbol\lambda_{t+n-1},\boldsymbol z_{t+n-1})\right)(p^v_{[i]}\otimes q^v_{[2,n]}\otimes p^v_{[i+1,m]})\biggr].
\end{aligned}
\]
\end{leftdisplay}
Since \(g_k(\boldsymbol\lambda_{i+k-1},\boldsymbol z_{i+k-1})=1\) in the latter representative, \eqref{eq:higher-balanced-indexed-insertion-normalized} also applies to \((P_m\,{}_i\circ_1Q_n)\,{}_{i+k-1}\circ_1R_\ell\). By \eqref{eq:higher-hopf-indexed-map-insertion-values} and \eqref{eq:higher-balanced-indexed-insertion-normalized},
\begin{leftdisplay}%
\[
\begin{aligned}
&(\text{RHS of \eqref{eq:higher-nested-insertion}})(v_{[N]}) =\Bigl(P_m\,{}_i\circ_1(Q_n\,{}_k\circ_1R_\ell)(v_{[i,i+n+\ell-2]})\Bigr)(v_{[i-1]},v_{[i+n+\ell-1,N]})\\
&=\sum\biggl[\left(\prod_{t=1}^{i-1}f_t(\boldsymbol\lambda_t,\boldsymbol z_t)\right)\left(\prod_{t=1}^{k-1}g_t(\boldsymbol\lambda_{i+t-1},\boldsymbol z_{i+t-1})\right)\\
&\cdot \left(\prod_{t=1}^\ell h_t(\boldsymbol\lambda_{i+k+t-2},\boldsymbol z_{i+k+t-2})\right)\cdot\left(\prod_{t=k+1}^n g_t(\boldsymbol\lambda_{i+t+\ell-2},\boldsymbol z_{i+t+\ell-2})\right)\\
&\cdot \left(\prod_{t=i+1}^m f_t(\boldsymbol\lambda_{t+n+\ell-2},\boldsymbol z_{t+n+\ell-2})\right)\cdot(p^v_{[i]}\otimes q^v_{[2,k]}\otimes r^v_{[2,\ell]}\otimes q^v_{[k+1,n]}\otimes p^v_{[i+1,m]})\biggr]\\
&=\Bigl((P_m\,{}_i\circ_1Q_n)\,{}_{i+k-1}\circ_1R_\ell(v_{[i+k-1,i+k+\ell-2]})\Bigr)(v_{[i+k-2]},v_{[i+k+\ell-1,N]})\\
&=(\text{LHS of \eqref{eq:higher-nested-insertion}})(v_{[N]}).
\end{aligned}
\]
\end{leftdisplay}

\noindent\textup{(ii)} For \(v_{[N]}\in V^{\otimes N}\), write \(Q_n(v_{[i,i+n-1]})\) as in \textup{(b)} and \(R_\ell(v_{[k+n-1,k+n+\ell-2]})\) as in \textup{(c)}. Write \(P_m(v_{[i-1]},q_1^v,v_{[i+n,k+n-2]},r_1^v,v_{[k+n+\ell-1,N]})\) as in \textup{(a)}.

By Lemma~\ref{lem:higher-arbitrary-parameter-elimination}, take \(f_k=1\) in each summand. Since \(i<k\), the insertion of \(R_\ell\) at position \(k+n-1\) on the LHS of \eqref{eq:higher-disjoint-input-insertion} leaves \(\boldsymbol\lambda_t,\boldsymbol z_t\), \(i\leq t\leq i+n-1\), and \(q^v_{[2,n]}\) unchanged. On the RHS, the insertion of \(R_\ell\) at position \(k\) leaves \(f_i(\boldsymbol\lambda_i,\boldsymbol z_i)\) unchanged. Thus the substitution into \(f_i\) in the following expression is the same on both sides of \eqref{eq:higher-disjoint-input-insertion}. By \eqref{eq:higher-balanced-basic-insertion}, \eqref{eq:higher-hopf-indexed-tensor-insertion} and \eqref{eq:higher-balanced-indexed-insertion-normalized}, with \(\boldsymbol\partial,\boldsymbol S\) in the argument of \(f_i\) acting diagonally on \(q^v_{[2,n]}\in V^{\otimes(n-1)}\) as in \eqref{eq:tensor-actions} (with \(\partial_a=0\) and \(S_b=\operatorname{id}_{\mathbb C}\) for \(n=1\)),
\begin{leftdisplay}%
\[
\begin{aligned}
&(\text{LHS of \eqref{eq:higher-disjoint-input-insertion}})(v_{[N]})=\sum\biggl[\left(\prod_{t=1}^{i-1}f_t(\boldsymbol\lambda_t,\boldsymbol z_t)\right)\left(\prod_{t=1}^n g_t(\boldsymbol\lambda_{i+t-1},\boldsymbol z_{i+t-1})\right)\\
&\quad \cdot\left(\prod_{t=i+1}^{k-1}f_t(\boldsymbol\lambda_{t+n-1},\boldsymbol z_{t+n-1})\right)\left(\prod_{t=1}^\ell h_t(\boldsymbol\lambda_{k+n+t-2},\boldsymbol z_{k+n+t-2})\right)\\
&\quad \cdot\left(\prod_{t=k+1}^{m}f_t(\boldsymbol\lambda_{t+n+\ell-2},\boldsymbol z_{t+n+\ell-2})\right)\\
&\quad\cdot\Bigg(p^v_{[i]}\otimes f_i\left(\sum_{t=i}^{i+n-1}\boldsymbol\lambda_t+\boldsymbol\partial,\left(\prod_{t=i}^{i+n-1}\boldsymbol z_t\right)\boldsymbol S\right)q^v_{[2,n]}\\
&\qquad\otimes p^v_{[i+1,k]}\otimes r^v_{[2,\ell]}\otimes p^v_{[k+1,m]}\Bigg)\biggr]=(\text{RHS of \eqref{eq:higher-disjoint-input-insertion}})(v_{[N]}).
\end{aligned}
\]
\end{leftdisplay}
The tensor products in this expression are taken coefficientwise, with the polynomial--Laurent coefficients multiplied in \(R_N\).

\noindent\textup{(iii)} For \(v_{[m-1]}\in V^{\otimes(m-1)}\), \(x_{[n-1]}\in V^{\otimes(n-1)}\) and \(u_{[\ell]}\in V^{\otimes\ell}\), write \(R_\ell(u_{[\ell]})\) as in \textup{(c)}. Write \(P_m(v_{[m-1]},r_j^v)\) as in \textup{(a)} and \(Q_n(x_{[n-1]},r_1^v)\) as in \textup{(b)}.

By Lemma~\ref{lem:higher-arbitrary-parameter-elimination}, we may take \(f_m=g_n=1\) in each summand. By \eqref{eq:higher-balanced-indexed-insertion-normalized} and \eqref{eq:higher-hopf-indexed-map-insertion-values}, we have
\begin{leftdisplay}%
\[
\begin{aligned}
&(\text{LHS of \eqref{eq:higher-disjoint-output-insertion}})(v_{[m-1]},u_{[j,\ell]},x_{[n-1]},u_{[j-1]})=\sum\biggl[\left(\prod_{t=1}^{m-1}f_t(\boldsymbol\lambda_t,\boldsymbol z_t)\right)\\
&\quad \cdot \left(\prod_{t=j}^\ell h_t(\boldsymbol\lambda_{m+t-j},\boldsymbol z_{m+t-j})\right)\cdot\left(\prod_{t=1}^{n-1}g_t(\boldsymbol\lambda_{m+\ell-j+t},\boldsymbol z_{m+\ell-j+t})\right)\\
&\quad \cdot \left(\prod_{t=1}^{j-1}h_t(\boldsymbol\lambda_{m+n+\ell-j+t-1},\boldsymbol z_{m+n+\ell-j+t-1})\right)\cdot(p^v_{[m]}\otimes r^v_{[j+1,\ell]}\otimes q^v_{[n]}\otimes r^v_{[2,j-1]})\biggr],
\end{aligned}
\]
\end{leftdisplay}
and
\begin{leftdisplay}%
\[
\begin{aligned}
&\bigl(Q_n\,{}_n\circ_{m+\ell-j+1}(P_m\,{}_m\circ_jR_\ell)\bigr)(x_{[n-1]},u_{[j-1]},v_{[m-1]},u_{[j,\ell]})=\sum\biggl[\left(\prod_{t=1}^{n-1}g_t(\boldsymbol\lambda_t,\boldsymbol z_t)\right)\\
&\quad \cdot \left(\prod_{t=1}^{j-1}h_t(\boldsymbol\lambda_{n+t-1},\boldsymbol z_{n+t-1})\right)\cdot\left(\prod_{t=1}^{m-1}f_t(\boldsymbol\lambda_{n+j+t-2},\boldsymbol z_{n+j+t-2})\right)\\
&\quad \cdot \left(\prod_{t=j}^{\ell}h_t(\boldsymbol\lambda_{m+n+t-2},\boldsymbol z_{m+n+t-2})\right)\cdot(q^v_{[n]}\otimes r^v_{[2,j-1]}\otimes p^v_{[m]}\otimes r^v_{[j+1,\ell]})\biggr].
\end{aligned}
\]
\end{leftdisplay}
The permutation \(\sigma_N^{m+\ell-j}\) moves \(p^v_{[m]}\otimes r^v_{[j+1,\ell]}\) to the front and sends \((\boldsymbol\lambda_t,\boldsymbol z_t)\) to \((\boldsymbol\lambda_{t+m+\ell-j},\boldsymbol z_{t+m+\ell-j})\), with indices read modulo \(N\) in \(\{1,\ldots,N\}\). Thus, by \eqref{eq:higher-quotient-cyclic-action}, the RHS of the first equality is obtained from the RHS of the second by applying \(\sigma_N^{m+\ell-j}\). The same permutation moves \(v_{[m-1]},u_{[j,\ell]}\) to the front of the second list of arguments, giving the first list. Hence \eqref{eq:higher-disjoint-output-insertion} follows from the \(C_N\)-action on \(\mathcal E_H^N(V)\) defined by \(\sigma_N\cdot P_N=\sigma_N P_N\sigma_N^{-1}\) in Subsection~\ref{sec:sesquilinear-maps}.
\end{proof}

For \(m\geq1\), the norm operator \(\mathsf N_m\) on \(\mathcal E_H^m(V)\) and \(\mathcal E_{\lambda,z}^m(V)\) is given by (cf. \cite[\S~4.6.3]{Loday98})
\[
\mathsf N_m=\sum_{k=0}^{m-1}(-1)^{(m-1)k}\sigma_m^k.
\]
By cyclic reindexing, for \(k\in\mathbb Z\),
\begin{equation}\label{eq:higher-norm-cyclic-action}
\mathsf N_m\sigma_m^k=\sigma_m^k\mathsf N_m=(-1)^{(m-1)k}\mathsf N_m.
\end{equation}

For \(m,n\geq1\), set \(N=m+n-1\). Consider the linear maps
\[
\begin{aligned}
\circ,\ [-,-]&:\mathcal E_H^m(V)\otimes\mathcal E_H^n(V)\longrightarrow\mathcal E_H^N(V),\\
\circ,\ [-,-]&:\mathcal E_{\lambda,z}^m(V)\otimes\mathcal E_{\lambda,z}^n(V)\longrightarrow\mathcal E_{\lambda,z}^N(V),
\end{aligned}
\]
where the second pair is induced by \eqref{eq:higher-sesquilinear-hom-identification}. For \(P_m,Q_n\) in the respective factors, set (cf. \cite[(3.4)]{ZT} and \cite[Definition~2.39 and Proposition~2.40]{LV25})
\begin{subequations}\label{eq:higher-cyclic-product}
\begin{equation}\label{eq:higher-cyclic-product-definition}
P_m\circ Q_n\coloneqq\mathsf N_N(P_m\,{}_m\circ_1Q_n).
\end{equation}
For \(P_m\in\mathcal E_{\lambda,z}^m(V)\), \(Q_n\in\mathcal E_{\lambda,z}^n(V)\) and \(v_{[N]}\in V^{\otimes N}\), by \eqref{eq:cyclic-hom-action},
\begin{equation}\label{eq:higher-cyclic-product-values}
(P_m\circ Q_n)(v_{[N]})=\sum_{k=0}^{N-1}(-1)^{(N-1)k}\mathsf J_N^k\bigl((P_m\,{}_m\circ_1Q_n)(v_{[k+1,k+N]})\bigr),
\end{equation}
where the indices of \(v_k\) are read modulo \(N\) in \(\{1,\ldots,N\}\).
\end{subequations}
In both cases, set (cf. \cite[(3.5)]{ZT})
\begin{equation}\label{eq:higher-dpv-commutator}
[P_m,Q_n]\coloneqq P_m\circ Q_n-(-1)^{(m-1)(n-1)}Q_n\circ P_m.
\end{equation}
Both operations have degree zero on \(\bigl(\bigoplus_{m\geq1}\mathcal E_H^m(V)\bigr)[1]\) and \(\bigl(\bigoplus_{m\geq1}\mathcal E_{\lambda,z}^m(V)\bigr)[1]\), with the \(m\)-th summands in degree \(m-1\).

The products \((P_m\circ Q_n)\circ R_\ell\) and \(P_m\circ(Q_n\circ R_\ell)\) admit the following expressions.

\begin{lemma}\label{lem:higher-triple-composition}
Let \(m,n,\ell\geq1\), \(P_m\in\mathcal E_H^m(V)\), \(Q_n\in\mathcal E_H^n(V)\) and \(R_\ell\in\mathcal E_H^\ell(V)\), and set \(N=m+n+\ell-2\). Then
\begin{subequations}\label{eq:higher-triple-composition}
\begin{equation}\label{eq:higher-left-triple-composition}
(P_m\circ Q_n)\circ R_\ell=\mathsf N_N\left(\sum_{i=1}^{m+n-1}(-1)^{(\ell-1)(m+n-1-i)}(P_m\,{}_m\circ_1 Q_n)\,{}_i\circ_1 R_\ell\right),
\end{equation}
\begin{equation}\label{eq:higher-right-triple-composition}
P_m\circ(Q_n\circ R_\ell)=\mathsf N_N\left(\sum_{j=1}^{n+\ell-1}(-1)^{(n+\ell-2)(j-1)}P_m\,{}_m\circ_j(Q_n\,{}_n\circ_1 R_\ell)\right).
\end{equation}
\end{subequations}
\end{lemma}
\begin{proof}
By \eqref{eq:higher-hopf-indexed-map-insertion}, for \(1\leq i\leq m+n-1\),
\[
\bigl(\sigma_{m+n-1}^{m+n-1-i}\cdot(P_m\,{}_m\circ_1Q_n)\bigr)\,{}_{m+n-1}\circ_1R_\ell =\sigma_N^{m+n-1-i}\cdot\bigl((P_m\,{}_m\circ_1Q_n)\,{}_i\circ_1R_\ell\bigr),
\]
and, for \(1\leq j\leq n+\ell-1\),
\[
P_m\,{}_m\circ_1\bigl(\sigma_{n+\ell-1}^{1-j}\cdot(Q_n\,{}_n\circ_1R_\ell)\bigr)=P_m\,{}_m\circ_j(Q_n\,{}_n\circ_1R_\ell).
\]
Expanding \(P_m\circ Q_n\) by \eqref{eq:higher-cyclic-product-definition} and applying \eqref{eq:higher-norm-cyclic-action} to the first identity yields \eqref{eq:higher-left-triple-composition}, since \(m+n-2+N-1\equiv\ell-1\pmod2\). Expanding \(Q_n\circ R_\ell\) in the powers \(\sigma_{n+\ell-1}^{1-j}\) yields \eqref{eq:higher-right-triple-composition} by the second identity.
\end{proof}

For \(m\geq1\), set
\[
\operatorname{DLie}_H^m(V)\coloneqq\{P_m\in\mathcal E_H^m(V)\mid\sigma_m\cdot P_m=(-1)^{m-1}P_m\},
\]
and denote by \(\operatorname{DLie}_{\lambda,z}^m(V)\) the subspace of \(\mathcal E_{\lambda,z}^m(V)\) consisting of the maps satisfying \eqref{eq:higher-cyclic-skewsymmetry}. By \eqref{eq:higher-cyclic-skewsymmetry-eigenvalue}, the isomorphism \eqref{eq:higher-sesquilinear-hom-identification} restricts to an isomorphism \(\operatorname{DLie}_{\lambda,z}^m(V)\xrightarrow{\sim}\operatorname{DLie}_H^m(V)\). Set \(\operatorname{DLie}_H(V)\coloneqq\bigoplus_{m\geq1}\operatorname{DLie}_H^m(V)\) and \(\operatorname{DLie}_{\lambda,z}(V)\coloneqq\bigoplus_{m\geq1}\operatorname{DLie}_{\lambda,z}^m(V)\), both graded by arity.

By \eqref{eq:higher-norm-cyclic-action}, \eqref{eq:higher-cyclic-product-definition} and \eqref{eq:higher-dpv-commutator},
\begin{equation}\label{eq:higher-composition-image}
\circ,\ [-,-]:\mathcal E_H^m(V)\otimes\mathcal E_H^n(V)\longrightarrow\operatorname{DLie}_H^{m+n-1}(V).
\end{equation}

The following criterion for graded Lie-admissibility follows from the argument of \cite[Proposition~4]{MV09}; cf. \cite[Lemma~4.2]{Yeung22b}.

\begin{lemma}\label{lem:graded-lie-admissibility-criterion}
Let \(L\) be a graded vector space equipped with a degree-zero bilinear product \(\circ\). Suppose that there exist degree-zero trilinear maps \(A,B:L^{\otimes3}\to L\) satisfying, for homogeneous \(x,y,z\in L\),
\[
\begin{gathered}
(x\circ y)\circ z-x\circ(y\circ z)=A(x,y,z)-B(x,y,z),\\
A(x,y,z)=(-1)^{|y||z|}A(x,z,y),\qquad B(x,y,z)=(-1)^{|x||y|}B(y,x,z).
\end{gathered}
\]
Then the product \(\circ\) is graded Lie-admissible, i.e., \([x,y]\coloneqq x\circ y-(-1)^{|x||y|}y\circ x\) defines a graded Lie bracket on \(L\).
\end{lemma}

\begin{proof}
For homogeneous \(x,y,z\in L\),
\begin{leftdisplay}%
\[
\begin{aligned}
\sum_{\mathrm{cyc}}(-1)^{|x||z|}[[x,y],z]
&=\sum_{\mathrm{cyc}}(-1)^{|x||z|}\bigl(A(x,y,z)-(-1)^{|x||y|}A(y,x,z)\bigr)\\
&\quad-\sum_{\mathrm{cyc}}(-1)^{|x||z|}\bigl(B(x,y,z)-(-1)^{|x||y|}B(y,x,z)\bigr)=0,
\end{aligned}
\]
\end{leftdisplay}
where the first sum on the RHS vanishes by cyclic reindexing and the identity for \(A\), and the second vanishes termwise by the identity for \(B\).
\end{proof}

\begin{proposition}\label{prop:higher-lie-admissibility}
On \(\operatorname{DLie}_H(V)[1]\) and \(\operatorname{DLie}_{\lambda,z}(V)[1]\), the product \(\circ\) in \eqref{eq:higher-cyclic-product-definition} is graded Lie-admissible. In particular, \([-,-]\) in \eqref{eq:higher-dpv-commutator} is a graded Lie bracket on both spaces.
\end{proposition}
Compare \cite{MV09}, \cite[Proposition~2.40]{LV25} and \cite[Theorems~4.14 and 4.16]{Yeung22b}.

\begin{proof}
Let \(m,n,\ell\geq1\), \(P_m\in\operatorname{DLie}_H^m(V)\), \(Q_n\in\operatorname{DLie}_H^n(V)\) and \(R_\ell\in\operatorname{DLie}_H^\ell(V)\), and set \(a=m-1\), \(b=n-1\), \(c=\ell-1\) and \(N=m+n+\ell-2\).
By \eqref{eq:higher-nested-insertion}, \eqref{eq:higher-hopf-indexed-map-insertion} and cyclic skewsymmetry of \(Q_n\), for \(1\leq k\leq n\),
\[
\begin{aligned}
(P_m\,{}_m\circ_1 Q_n)\,{}_{m+k-1}\circ_1 R_\ell
&=(-1)^{b(n-k)}P_m\,{}_m\circ_1\bigl(\sigma_{n+\ell-1}^{k-n}\cdot(Q_n\,{}_n\circ_1R_\ell)\bigr)\\
&=(-1)^{b(n-k)}P_m\,{}_m\circ_{n-k+1}(Q_n\,{}_n\circ_1R_\ell).
\end{aligned}
\]
For \(i=m+k-1\) and \(j=n-k+1\), we have \(c(m+n-1-i)+b(n-k)=(b+c)(j-1)\). Hence the terms with \(m\leq i\leq m+n-1\) in \eqref{eq:higher-left-triple-composition} cancel with those with \(1\leq j\leq n\) in \eqref{eq:higher-right-triple-composition}, and
\begin{equation}\label{eq:higher-associator-decomposition}
(P_m\circ Q_n)\circ R_\ell-P_m\circ(Q_n\circ R_\ell)=A(P_m,Q_n,R_\ell)-B(P_m,Q_n,R_\ell),
\end{equation}
where
\[
A(P_m,Q_n,R_\ell)\coloneqq\mathsf N_N\left(\sum_{i=1}^{m-1}(-1)^{c(m+n-1-i)}(P_m\,{}_m\circ_1 Q_n)\,{}_i\circ_1 R_\ell\right),
\]
\[
B(P_m,Q_n,R_\ell)\coloneqq\mathsf N_N\left(\sum_{j=n+1}^{n+\ell-1}(-1)^{(b+c)(j-1)}P_m\,{}_m\circ_j(Q_n\,{}_n\circ_1 R_\ell)\right).
\]
By \eqref{eq:higher-norm-cyclic-action}, \(A(P_m,Q_n,R_\ell),B(P_m,Q_n,R_\ell)\in\operatorname{DLie}_H^N(V)\), where \(N-1=a+b+c\).
The cancellation in passing from \eqref{eq:higher-triple-composition} to \eqref{eq:higher-associator-decomposition} corresponds to diagram~\textup{(i)} in Lemma~\ref{lem:higher-double-insertions}. The summands defining \(A(P_m,Q_n,R_\ell)\) and \(B(P_m,Q_n,R_\ell)\) correspond to diagrams~\textup{(ii)} and \textup{(iii)}, respectively, where \eqref{eq:higher-disjoint-input-insertion} interchanges \(Q_n,R_\ell\) and \eqref{eq:higher-disjoint-output-insertion} interchanges \(P_m,Q_n\), up to cyclic permutations.

By \eqref{eq:higher-disjoint-input-insertion}, \eqref{eq:higher-hopf-indexed-map-insertion} and cyclic skewsymmetry of \(P_m\), for \(1\leq i<m\),
\[
\begin{aligned}
(P_m\,{}_m\circ_1 Q_n)\,{}_i\circ_1 R_\ell
&=(-1)^{a(m-i)}\bigl(\sigma_{m+\ell-1}^{i-m}\cdot(P_m\,{}_m\circ_1R_\ell)\bigr)\,{}_{m+\ell-1}\circ_1Q_n\\
&=(-1)^{a(m-i)}\sigma_N^{i+\ell-1}\cdot\bigl((P_m\,{}_m\circ_1R_\ell)\,{}_{m-i}\circ_1Q_n\bigr).
\end{aligned}
\]
In the last equality, \(\sigma_{m+\ell-1}^{i-m}=\sigma_{m+\ell-1}^{i+\ell-1}\), and \eqref{eq:higher-hopf-indexed-map-insertion} is applied to \((P_m\,{}_m\circ_1R_\ell)\,{}_{m-i}\circ_1Q_n\).
Since
\[
c(m+n-1-i)+a(m-i)+(N-1)(i+\ell-1)\equiv b(i+\ell-1)+bc\pmod2,
\]
by \eqref{eq:higher-norm-cyclic-action} and the reindexing \(i\mapsto m-i\), we obtain
\begin{subequations}\label{eq:higher-associator-symmetries}
\begin{equation}\label{eq:higher-associator-input-symmetry}
A(P_m,Q_n,R_\ell)=(-1)^{bc}A(P_m,R_\ell,Q_n).
\end{equation}
Applying \eqref{eq:higher-disjoint-output-insertion} with its index replaced by \(j-n+1\), for \(n+1\leq j\leq n+\ell-1\), we have
\[
\begin{aligned}
P_m\,{}_m\circ_j(Q_n\,{}_n\circ_1 R_\ell)
&=\sigma_N^{N+1-j}\cdot\Bigl(Q_n\,{}_n\circ_{N+2-j}(P_m\,{}_m\circ_{j-n+1}R_\ell)\Bigr)\\
&=(-1)^{c(j-n)}\sigma_N^{N+1-j}\cdot\Bigl(Q_n\,{}_n\circ_{N+2-j}(P_m\,{}_m\circ_1R_\ell)\Bigr),
\end{aligned}
\]
where the last equality follows from \eqref{eq:higher-hopf-indexed-map-insertion} and cyclic skewsymmetry of \(R_\ell\).
Since
\[
(b+c)(j-1)+c(j-n)+(N-1)(N+1-j)\equiv(a+c)(N+1-j)+ab\pmod2,
\]
by \eqref{eq:higher-norm-cyclic-action} and the reindexing \(j\mapsto N+2-j\), we obtain
\begin{equation}\label{eq:higher-associator-output-symmetry}
B(P_m,Q_n,R_\ell)=(-1)^{ab}B(Q_n,P_m,R_\ell).
\end{equation}
\end{subequations}
The result on \(\operatorname{DLie}_H(V)[1]\) follows from \eqref{eq:higher-associator-decomposition}, \eqref{eq:higher-associator-symmetries} and Lemma~\ref{lem:graded-lie-admissibility-criterion}, and hence also holds on \(\operatorname{DLie}_{\lambda,z}(V)[1]\) by \eqref{eq:higher-sesquilinear-hom-identification}.
\end{proof}

\begin{lemma}\label{lem:higher-mc-jacobiator}
Equip \(\operatorname{DLie}_H(V)[1]\) and \(\operatorname{DLie}_{\lambda,z}(V)[1]\) with zero differentials.

\noindent\textup{(i)} For \(p\in\operatorname{DLie}_H^2(V)\), we have
\begin{subequations}\label{eq:higher-mc-jacobiator}
\begin{equation}\label{eq:higher-mc-hopf}
\frac12[p,p]=p\circ p=\sum_{k=0}^2\sigma_3^k\cdot(p\,{}_2\circ_1p).
\end{equation}
In particular, \(p\) is a Maurer--Cartan element if and only if the RHS of \eqref{eq:higher-mc-hopf} vanishes.

\noindent\textup{(ii)} For \(p\in\operatorname{DLie}_{\lambda,z}^2(V)\), write \(\{\!\{v_1\,{}_{\boldsymbol{\lambda},\boldsymbol{z}}\,v_2\}\!\}\coloneqq p(v_1,v_2)\) for \(v_1,v_2\in V\). Its Jacobiator \eqref{eq:jacobiator} satisfies, for \(v_1,v_2,v_3\in V\),
\begin{equation}\label{eq:higher-mc-parameters}
\frac12[p,p](v_1,v_2,v_3)=(p\circ p)(v_1,v_2,v_3)=\{\!\{v_1\,{}_{\boldsymbol{\lambda}_1,\boldsymbol{z}_1}\,v_2\,{}_{\boldsymbol{\lambda}_2,\boldsymbol{z}_2}\,v_3\}\!\},
\end{equation}
\end{subequations}
In particular, \(p\) is a Maurer--Cartan element if and only if its Jacobiator vanishes.
\end{lemma}

\begin{proof}
Identity \eqref{eq:higher-mc-hopf} follows from \eqref{eq:higher-cyclic-product-definition} and \eqref{eq:higher-dpv-commutator}. For \(p\in\operatorname{DLie}_{\lambda,z}^2(V)\) and \(v_1,v_2,v_3\in V\), by \eqref{eq:higher-parameter-basic-insertion} and \eqref{eq:second-input-extensions},
\[
(p\,{}_2\circ_1p)(v_1,v_2,v_3)=\{\!\{v_1\,{}_{\boldsymbol{\lambda}_1,\boldsymbol{z}_1}\,\{\!\{v_2\,{}_{\boldsymbol{\lambda}_2,\boldsymbol{z}_2}\,v_3\}\!\}\}\!\}_L.
\]
Since \(p\) satisfies \eqref{eq:sesquilinearity} and \eqref{eq:skewsymmetry}, identity \eqref{eq:higher-mc-parameters} follows from \eqref{eq:higher-dpv-commutator}, \eqref{eq:higher-cyclic-product-values} and \eqref{eq:jacobiator-cyclic-form}.
\end{proof}

When \(d=r=0\), the Maurer--Cartan elements of \(\operatorname{DLie}_H(V)[1]\) correspond to double Lie algebra structures on the underlying vector space of \(V\) (see \cite[\S~2]{GK18}). In this case, for finite-dimensional \(V\), under the identification \(\operatorname{DLie}_H^m(V)=C_{\mathrm{dL}}^{m-1}(V)\), the product \eqref{eq:higher-cyclic-product-definition} and the bracket \eqref{eq:higher-dpv-commutator} coincide with those of \cite[(1) and (6)]{XB26}, respectively. For the character \(\sigma_m\mapsto(-1)^{m-1}\) occurring in the description of the Koszul dual of the double Lie protoperad, see \cite[Proposition~5.7]{Ler20}. For the properadic interpretation of these cochains and the change-of-basis action of \(\operatorname{End}_{\mathbb C}(V)\) in degree zero, see \cite[Proposition~2.15 and Theorem~2.17]{XB26}.

\subsection{Cyclic modules and insertions in arity zero}\label{sec:zero-insertion-operations}

The face and degeneracy maps below are defined in terms of the multiplication and unit of \(V\), respectively, together with the counit and coproduct of \(H\). Together with the cyclic action \(\sigma_m\) from Subsection~\ref{sec:module-structures}, they endow \(C_\bullet^{\lambda,z}(V)\) with a cyclic module structure (cf. \cite[Proposition~2.5.4 and Definition~2.5.1]{Loday98}); related constructions in invariant cyclic homology appear in \cite{KR03}. The maps \({}_i\circ_0\) insert a class in \(\mathcal E_H^0(V)\) into the \(i\)-th input of \(P_m\in\mathcal E_H^m(V)\). For the spaces \(\operatorname{DP}_H^m(V)\) defined in Subsection~\ref{sec:higher-leibniz-rules}, Lemma~\ref{lem:hopf-zero-leibniz-closure} shows that the product \(\circ\) induces a linear map \(\operatorname{DP}_H^m(V)\otimes\mathcal F(V)\xrightarrow{\circ}\operatorname{DP}_H^{m-1}(V)\) for \(m\geq1\).

For \(m\geq1\), extend the outer \(V\)-bimodule structure on \(V^{\otimes m}\) coefficientwise to \(V^{\otimes m}[\boldsymbol\lambda_k,\boldsymbol z_k^{\pm1}]_{1\leq k<m}\). For \(a,b\in V\), \(p\in V^{\otimes m}[\boldsymbol\lambda_k,\boldsymbol z_k^{\pm1}]_{1\leq k<m}\), \(\boldsymbol\alpha\in\mathbb Z_{\geq0}^d\) and \(\boldsymbol\nu\in\mathbb Z^r\), set
\begin{equation}\label{eq:hopf-cyclic-outer-actions}
a\triangleright[\boldsymbol\lambda_m^{\boldsymbol\alpha}\boldsymbol z_m^{\boldsymbol\nu}p]\triangleleft b\coloneqq\sum_{\boldsymbol\beta+\boldsymbol\gamma+\boldsymbol\delta=\boldsymbol\alpha}\tbinom{\boldsymbol\alpha}{\boldsymbol\beta}\tbinom{\boldsymbol\alpha-\boldsymbol\beta}{\boldsymbol\delta}\cdot\bigl[\boldsymbol\lambda_m^{\boldsymbol\gamma}\boldsymbol z_m^{\boldsymbol\nu}((\boldsymbol\partial^{\boldsymbol\beta}\boldsymbol S^{\boldsymbol\nu}a)\triangleright p\triangleleft(\boldsymbol\partial^{\boldsymbol\delta}\boldsymbol S^{\boldsymbol\nu}b))\bigr],
\end{equation}
where the sum is over \(\boldsymbol\beta,\boldsymbol\gamma,\boldsymbol\delta\in\mathbb Z_{\geq0}^d\). For an arbitrary class in \(C_{m-1}^{\lambda,z}(V)\), extend the RHS of \eqref{eq:hopf-cyclic-outer-actions} linearly in a representative of the class.

\begin{lemma}\label{lem:hopf-cyclic-outer-actions}
The actions \eqref{eq:hopf-cyclic-outer-actions} are well defined on \(C_{m-1}^{\lambda,z}(V)\), and the map \(p\mapsto[p]\) from \(V^{\otimes m}[\boldsymbol\lambda_k,\boldsymbol z_k^{\pm1}]_{1\leq k<m}\) to \(C_{m-1}^{\lambda,z}(V)\) is an isomorphism of \(V\)-bimodules.
\end{lemma}
\begin{proof}
By \eqref{eq:higher-coefficient-identification} with \(s=m\), the outer \(V\)-bimodule structure on \(V^{\otimes m}[\boldsymbol\lambda_k,\boldsymbol z_k^{\pm1}]_{1\leq k<m}\) induces a \(V\)-bimodule structure on \(C_{m-1}^{\lambda,z}(V)\) via the isomorphism \(p\mapsto[p]\). We show that these actions are given by \eqref{eq:hopf-cyclic-outer-actions}.

For \(p\in V^{\otimes m}[\boldsymbol\lambda_k,\boldsymbol z_k^{\pm1}]_{1\leq k<m}\), \(a,b\in V\), \(1\leq j\leq d\), \(1\leq k\leq r\) and \(\varepsilon\in\{1,-1\}\), by \eqref{eq:tensor-actions} and \eqref{eq:higher-parameter-elimination},
\[
\begin{aligned}
a\triangleright(\lambda_{m,j}p)\triangleleft b&=\lambda_{m,j}(a\triangleright p\triangleleft b)+(\partial_ja)\triangleright p\triangleleft b+a\triangleright p\triangleleft(\partial_jb),\\
a\triangleright(z_{m,k}^{\varepsilon}p)\triangleleft b&=z_{m,k}^{\varepsilon}((S_k^{\varepsilon}a)\triangleright p\triangleleft(S_k^{\varepsilon}b)).
\end{aligned}
\]
Applying these identities successively to \(a\triangleright(\boldsymbol\lambda_m^{\boldsymbol\alpha}\boldsymbol z_m^{\boldsymbol\nu}p)\triangleleft b\), and then applying \eqref{eq:higher-quotient-parameter-action}, gives \eqref{eq:hopf-cyclic-outer-actions}.
\end{proof}

For \(m\geq1\), write \(p=(\prod_{k=1}^mf_k(\boldsymbol\lambda_k,\boldsymbol z_k))w_{[m]}\), with \(f_k\in\mathbb C[\boldsymbol\lambda,\boldsymbol z^{\pm1}]\) and \(w_k\in V\).
For \(m\geq2\) and \(1\leq i<m\), define the linear maps
\[
d_i\colon V^{\otimes m}[\boldsymbol\lambda_k,\boldsymbol z_k^{\pm1}]_{1\leq k\leq m}
\longrightarrow V^{\otimes(m-1)}[\boldsymbol\lambda_k,\boldsymbol z_k^{\pm1}]_{1\leq k<m}
\]
and, for \(m\geq1\) and \(1\leq i\leq m\),
\[
s_i\colon V^{\otimes m}[\boldsymbol\lambda_k,\boldsymbol z_k^{\pm1}]_{1\leq k\leq m}
\longrightarrow V^{\otimes(m+1)}[\boldsymbol\lambda_k,\boldsymbol z_k^{\pm1}]_{1\leq k\leq m+1},
\]
by
\begin{subequations}\label{eq:hopf-cyclic-module-maps}
\begin{equation}\label{eq:hopf-cyclic-faces}
\begin{aligned}
d_i(p)&\coloneqq f_i(\boldsymbol0,\boldsymbol1)\left(\prod_{k=1}^{i-1}f_k(\boldsymbol\lambda_k,\boldsymbol z_k)\right)\left(\prod_{k=i+1}^mf_k(\boldsymbol\lambda_{k-1},\boldsymbol z_{k-1})\right)\\
&\qquad\cdot(w_{[i-1]}\otimes w_iw_{i+1}\otimes w_{[i+2,m]}).
\end{aligned}
\end{equation}
For \(m\geq1\) and \(1\leq i\leq m\), set
\begin{equation}\label{eq:hopf-cyclic-degeneracies}
\begin{aligned}
s_i(p)&\coloneqq \left(\prod_{k=1}^{i-1}f_k(\boldsymbol\lambda_k,\boldsymbol z_k)\right)f_i(\boldsymbol\lambda_i+\boldsymbol\lambda_{i+1},\boldsymbol z_i\boldsymbol z_{i+1})\\
&\qquad\cdot\left(\prod_{k=i+1}^mf_k(\boldsymbol\lambda_{k+1},\boldsymbol z_{k+1})\right)(w_{[i]}\otimes1\otimes w_{[i+1,m]}).
\end{aligned}
\end{equation}
\end{subequations}

\begin{lemma}\label{lem:hopf-cyclic-module}
The maps \eqref{eq:hopf-cyclic-faces} and \eqref{eq:hopf-cyclic-degeneracies} induce the face maps \(d_i:C_{m-1}^{\lambda,z}(V)\to C_{m-2}^{\lambda,z}(V)\) and the degeneracy maps \(s_i:C_{m-1}^{\lambda,z}(V)\to C_m^{\lambda,z}(V)\), respectively. Set \(d_m\coloneqq d_1\sigma_m\) for \(m\geq2\). The spaces \(C_\bullet^{\lambda,z}(V)\), together with \(d_i,s_i\) and \(\sigma_m\), form a cyclic module.
\end{lemma}
\begin{proof}
By \eqref{eq:tensor-actions}, the maps \eqref{eq:hopf-cyclic-faces} and \eqref{eq:hopf-cyclic-degeneracies} commute with \(\partial_a,S_b\). Moreover,
\[
\begin{gathered}
d_i\left(\sum_{k=1}^m\lambda_{k,a}p\right)=\sum_{k=1}^{m-1}\lambda_{k,a}d_i(p),\qquad s_i\left(\sum_{k=1}^m\lambda_{k,a}p\right)=\sum_{k=1}^{m+1}\lambda_{k,a}s_i(p),\\
d_i\left(\left(\prod_{k=1}^mz_{k,b}\right)p\right)=\left(\prod_{k=1}^{m-1}z_{k,b}\right)d_i(p),\qquad s_i\left(\left(\prod_{k=1}^mz_{k,b}\right)p\right)=\left(\prod_{k=1}^{m+1}z_{k,b}\right)s_i(p).
\end{gathered}
\]
Hence \(d_i,s_i\) descend to the quotients \eqref{eq:higher-coefficient-quotient}.

By \eqref{eq:higher-quotient-cyclic-action} and \eqref{eq:hopf-cyclic-faces}, \(d_m=d_1\sigma_m\) evaluates \(f_m\) at \((\boldsymbol0,\boldsymbol1)\) and leaves \(f_1,\ldots,f_{m-1}\) unchanged. Both \(s_i s_i\) and \(s_{i+1}s_i\) substitute \(f_i(\boldsymbol\lambda_i+\boldsymbol\lambda_{i+1}+\boldsymbol\lambda_{i+2},\boldsymbol z_i\boldsymbol z_{i+1}\boldsymbol z_{i+2})\) for \(f_i(\boldsymbol\lambda_i,\boldsymbol z_i)\). The identities \(d_i s_i=d_{i+1}s_i=\operatorname{id}\) follow directly from \eqref{eq:hopf-cyclic-module-maps} (with \(d_{m+1}=d_1\sigma_{m+1}\) for \(i=m\)).
Under the identification \(H^{\otimes m}\simeq R_m\), the coefficient parts of \eqref{eq:hopf-cyclic-faces} and \eqref{eq:hopf-cyclic-degeneracies} are the face and degeneracy maps of the cyclic right \(H\)-module \(H^{\otimes(\bullet+1)}\) of \cite[arXiv version, Proposition~3.1(a), (d)]{JS06}. The remaining simplicial identities on \(R_m\) follow from the functoriality of the tensor product, since the corresponding maps act on distinct tensor factors. On \(R_m\otimes V^{\otimes m}\), the maps \(d_i,s_i\) are the tensor products of the corresponding maps on \(R_m\) and the face and degeneracy maps of the cyclic module \(V^{\otimes(\bullet+1)}\) (cf. \cite[Proposition~2.5.4]{Loday98}). Hence \(d_i,s_i\) satisfy the simplicial identities on \(C_\bullet^{\lambda,z}(V)\). In particular, for \(m\geq3\) and \(1\leq i<j\leq m\),
\begin{equation}\label{eq:hopf-cyclic-face-identities}
d_i d_j=d_{j-1}d_i.
\end{equation}
By \eqref{eq:higher-quotient-cyclic-action} and \eqref{eq:hopf-cyclic-module-maps}, for \(m\geq2\), \(d_1\sigma_m=d_m\) and \(d_i\sigma_m=\sigma_{m-1}d_{i-1}\) (\(2\leq i\leq m\)), and for \(m\geq1\), \(s_1\sigma_m=\sigma_{m+1}^2s_m\) and \(s_i\sigma_m=\sigma_{m+1}s_{i-1}\) (\(2\leq i\leq m\)).
Together with \(\sigma_m^m=\operatorname{id}\), these are the cyclic identities (cf. \cite[Definition~2.5.1]{Loday98}).
\end{proof}

\begin{corollary}\label{cor:hopf-cyclic-parameter-maps}
For \(m\geq1\), let \(p\in V^{\otimes m}[\boldsymbol\lambda_k,\boldsymbol z_k^{\pm1}]_{1\leq k<m}\). Under the isomorphisms \(p\mapsto[p]\) in \eqref{eq:higher-coefficient-identification}, for \(m\geq2\) and \(1\leq i<m\), with \(m_2:V^{\otimes2}\to V\) denoting multiplication, we have
\begin{subequations}\label{eq:hopf-cyclic-parameter-maps}
\begin{equation}\label{eq:hopf-cyclic-parameter-faces}
d_i(p)=(\operatorname{id}^{\otimes(i-1)}\otimes m_2\otimes\operatorname{id}^{\otimes(m-i-1)})\left.p\right|_{\boldsymbol\lambda_i=\boldsymbol0,\,\boldsymbol z_i=\boldsymbol1},
\end{equation}
where the evaluation is followed by the simultaneous substitutions \((\boldsymbol\lambda_k,\boldsymbol z_k)\mapsto(\boldsymbol\lambda_{k-1},\boldsymbol z_{k-1})\) for \(i<k<m\), and
\begin{equation}\label{eq:hopf-cyclic-parameter-boundary}
d_m(p)=d_1\mathsf J_m(p).
\end{equation}
For \(p=(\prod_{k=1}^{m-1}f_k(\boldsymbol\lambda_k,\boldsymbol z_k))w_{[m]}\), where \(f_k\in\mathbb C[\boldsymbol\lambda,\boldsymbol z^{\pm1}]\) and \(w_1,\ldots,w_m\in V\), we have
\begin{equation}\label{eq:hopf-cyclic-parameter-degeneracies}
\begin{aligned}
s_i(p)={}&\left(\prod_{k=1}^{i-1}f_k(\boldsymbol\lambda_k,\boldsymbol z_k)\right)f_i(\boldsymbol\lambda_i+\boldsymbol\lambda_{i+1},\boldsymbol z_i\boldsymbol z_{i+1})\\
&\cdot\left(\prod_{k=i+1}^{m-1}f_k(\boldsymbol\lambda_{k+1},\boldsymbol z_{k+1})\right)(w_{[i]}\otimes1\otimes w_{[i+1,m]}),
\end{aligned}
\end{equation}
for \(1\leq i<m\), and
\begin{equation}\label{eq:hopf-cyclic-parameter-last-degeneracy}
s_m(p)=p\otimes1.
\end{equation}
\end{subequations}
\end{corollary}
\begin{proof}
In \eqref{eq:hopf-cyclic-module-maps}, take \(f_m=1\). For \(1\leq i<m\), the representative of \(d_i([p])\) given by \eqref{eq:hopf-cyclic-faces} is independent of \(\boldsymbol\lambda_{m-1},\boldsymbol z_{m-1}\), while for \(1\leq i\leq m\), the representative of \(s_i([p])\) given by \eqref{eq:hopf-cyclic-degeneracies} is independent of \(\boldsymbol\lambda_{m+1},\boldsymbol z_{m+1}\). This gives \eqref{eq:hopf-cyclic-parameter-faces}, \eqref{eq:hopf-cyclic-parameter-degeneracies} and \eqref{eq:hopf-cyclic-parameter-last-degeneracy} by \eqref{eq:higher-coefficient-identification}. By \eqref{eq:cyclic-module-actions}, \(d_m([p])=d_1[\mathsf J_m(p)]\), which gives \eqref{eq:hopf-cyclic-parameter-boundary}.
\end{proof}

For \(m\geq2\), \(t\in C_{m-1}^{\lambda,z}(V)\) and \(a,b\in V\), we have
\begin{subequations}\label{eq:hopf-cyclic-face-outer-actions}
\begin{align}
d_i(a\triangleright t\triangleleft b)&=a\triangleright d_i(t)\triangleleft b,\qquad 1\leq i<m,\label{eq:hopf-cyclic-internal-face-outer-actions}\\
d_m(t\triangleleft a)&=d_m(a\triangleright t).\label{eq:hopf-cyclic-boundary-face-outer-actions}
\end{align}
\end{subequations}
For \(1\leq i<m\), the map \(d_i\) in \eqref{eq:hopf-cyclic-parameter-faces} commutes with the outer \(V\)-actions by Lemma~\ref{lem:hopf-cyclic-outer-actions}, giving \eqref{eq:hopf-cyclic-internal-face-outer-actions}.

For \(t=[(\prod_{k=1}^{m-1}f_k(\boldsymbol\lambda_k,\boldsymbol z_k))w_{[m]}]\), where \(f_k\in\mathbb C[\boldsymbol\lambda,\boldsymbol z^{\pm1}]\) and \(w_1,\ldots,w_m\in V\), by \eqref{eq:hopf-cyclic-outer-actions}, \eqref{eq:higher-quotient-cyclic-action} and \eqref{eq:hopf-cyclic-faces},
\[
d_m(t\triangleleft a)=\left[\left(\prod_{k=1}^{m-1}f_k(\boldsymbol\lambda_k,\boldsymbol z_k)\right)(w_maw_1\otimes w_{[2,m-1]})\right]=d_m(a\triangleright t).
\]

For \(m\geq2\), define the differentials \(b,b':C_{m-1}^{\lambda,z}(V)\to C_{m-2}^{\lambda,z}(V)\) by
\begin{equation}\label{eq:hopf-cyclic-differentials}
b\coloneqq\sum_{i=1}^{m}(-1)^{i-1}d_i,\qquad b'\coloneqq\sum_{i=1}^{m-1}(-1)^{i-1}d_i.
\end{equation}
Set \(C_{-1}^{\lambda,z}(V)=0\), with \(b,b'\) zero on \(C_0^{\lambda,z}(V)\). For \(m\geq1\), denote also by \(\mathsf N_m\) the norm operator \(\sum_{k=0}^{m-1}(-1)^{(m-1)k}\sigma_m^k\) on \(C_{m-1}^{\lambda,z}(V)\).
By Lemma~\ref{lem:hopf-cyclic-module}, applied with the signed cyclic operators \((-1)^{m-1}\sigma_m\), we have \(b^2=(b')^2=0\) and \(b'\mathsf N_m=\mathsf N_{m-1}b\) for \(m\geq2\) (cf. \cite[\S~2.5.5]{Loday98}).
For \(d=r=0\), \(C_{m-1}^{\lambda,z}(V)=V^{\otimes m}\), and \(b\) is the Hochschild differential of \(V\).

\begin{proposition}\label{prop:hopf-cyclic-local-functionals}
Under the isomorphism \(V\to C_0^{\lambda,z}(V)\), \(v\mapsto[v]\), given by \eqref{eq:higher-coefficient-identification}, the quotient map \(\int:V\to\mathcal F(V)\) induces an isomorphism
\begin{equation}\label{eq:hopf-cyclic-local-functionals}
H_0(C_\bullet^{\lambda,z}(V),b)\xrightarrow{\sim}\mathcal F(V).
\end{equation}
\end{proposition}
\begin{proof}
By \eqref{eq:higher-coefficient-identification}, \(C_1^{\lambda,z}(V)\) is spanned by classes \([f(\boldsymbol\lambda_1,\boldsymbol z_1)(u\otimes v)]\), where \(f\in\mathbb C[\boldsymbol\lambda,\boldsymbol z^{\pm1}]\) and \(u,v\in V\). Under \(C_0^{\lambda,z}(V)\simeq V\), by \eqref{eq:hopf-cyclic-faces}, \eqref{eq:higher-quotient-cyclic-action} and \eqref{eq:higher-quotient-parameter-relations},
\[
b([f(\boldsymbol\lambda_1,\boldsymbol z_1)(u\otimes v)])=f(\boldsymbol0,\boldsymbol1)uv-f(-\boldsymbol\partial,\boldsymbol S^{-1})(vu).
\]
By \eqref{eq:local-functionals}, \(\int f(-\boldsymbol\partial,\boldsymbol S^{-1})(vu)=f(\boldsymbol0,\boldsymbol1)\int uv\), so \(\operatorname{im}b\subseteq\ker\int\). Taking \(f=1\), and then \(u=1\) with \(f=\lambda_a,z_b^{-1}\), gives \([u,v],\partial_av,v-S_bv\in\operatorname{im}b\), respectively. Thus \(\operatorname{im}b=\ker\int\).
\end{proof}

The identity \(\int b=0\) is used in the proof of Lemma~\ref{lem:hopf-jacobi-two-zero} for \(m=2\).

For \(m\geq2\), \(P_m\in\mathcal E_H^m(V)\) and \(f,v_1,\ldots,v_{m-1}\in V\), set
\begin{subequations}\label{eq:hopf-zero-insertions}
\begin{equation}\label{eq:hopf-basic-zero-contraction}
(P_m\,{}_{m-1}\circ_0 f)(v_{[m-1]})\coloneqq d_{m-1}P_m(v_{[m-2]},f,v_{m-1}).
\end{equation}
For \(1\leq i\leq m\), set
\begin{equation}\label{eq:hopf-indexed-zero-contraction}
P_m\,{}_i\circ_0 f\coloneqq
\begin{cases}
\sigma_{m-1}^{i-m+1}\cdot\bigl((\sigma_m^{m-i-1}\cdot P_m)\,{}_{m-1}\circ_0 f\bigr),&1\leq i<m,\\
(\sigma_m^{m-1}\cdot P_m)\,{}_{m-1}\circ_0 f,&i=m.
\end{cases}
\end{equation}
For \(P_1\in\mathcal E_H^1(V)\), regard \(P_1\) as an endomorphism of \(V\) via the isomorphism \(V\xrightarrow{\sim}C_0^{\lambda,z}(V)\), \(v\mapsto[v]\), in \eqref{eq:higher-coefficient-identification}. For \(f\in V\), set
\begin{equation}\label{eq:hopf-unary-zero-contraction}
P_1\,{}_1\circ_0 f\coloneqq[P_1(f)]\in\mathcal E_H^0(V),
\end{equation}
where the brackets in \eqref{eq:hopf-unary-zero-contraction} denote the class in \(\mathcal E_H^0(V)\).
\end{subequations}

\begin{lemma}\label{lem:hopf-zero-contraction}
For \(m\geq1\) and \(1\leq i\leq m\), the insertion \({}_i\circ_0\) induces a linear map
\[
{}_i\circ_0:\mathcal E_H^m(V)\otimes\mathcal E_H^0(V)\longrightarrow\mathcal E_H^{m-1}(V).
\]
For \(m\geq2\), \(1\leq i<m\), \(P_m\in\mathcal E_H^m(V)\) and \(f,v_1,\ldots,v_{m-1}\in V\),
\begin{equation}\label{eq:hopf-zero-face-formula}
(P_m\,{}_i\circ_0 f)(v_{[m-1]})=d_iP_m(v_{[i-1]},f,v_{[i,m-1]}),
\end{equation}
where on the LHS \(f\) denotes its class in \(\mathcal E_H^0(V)\).
\end{lemma}
\begin{proof}
For \(m\geq2\), \(P_m\in\mathcal E_H^m(V)\), \(f\in V\) and \(g\in\mathbb C[\boldsymbol\lambda,\boldsymbol z^{\pm1}]\), by \eqref{eq:higher-sesquilinear-map-identities}, \eqref{eq:hopf-cyclic-faces} and \eqref{eq:hopf-basic-zero-contraction},
\[
P_m\,{}_{m-1}\circ_0(g(-\boldsymbol\partial,\boldsymbol S^{-1})f)=(g(\boldsymbol\lambda_{m-1},\boldsymbol z_{m-1})P_m)\,{}_{m-1}\circ_0 f =g(\boldsymbol0,\boldsymbol1)(P_m\,{}_{m-1}\circ_0 f).
\]
Taking \(g=-\lambda_a\) and \(g=z_b^{-1}-1\), respectively, we see that \(P_m\,{}_{m-1}\circ_0(-)\) vanishes on \(\partial_aV\) and \((S_b-\operatorname{id})V\). Hence it factors through \(\mathcal E_H^0(V)\).

Moreover, for \(1\leq k\leq m-1\),
\begin{leftdisplay}%
\[
\begin{aligned}
(P_m\,{}_{m-1}\circ_0 f)g(\boldsymbol\lambda_k,\boldsymbol z_k)&=\begin{cases}
(g(\boldsymbol\lambda_k,\boldsymbol z_k)P_m)\,{}_{m-1}\circ_0 f,&k<m-1,\\
(g(\boldsymbol\lambda_m,\boldsymbol z_m)P_m)\,{}_{m-1}\circ_0 f,&k=m-1,
\end{cases}\\
&=g(\boldsymbol\lambda_k,\boldsymbol z_k)(P_m\,{}_{m-1}\circ_0 f),
\end{aligned}
\]
\end{leftdisplay}
where the first equality follows from \eqref{eq:hopf-basic-zero-contraction} and the \(R_m\)-linearity of \(P_m\), and the second from \eqref{eq:hopf-cyclic-faces}. Thus \(P_m\,{}_{m-1}\circ_0 f\in\mathcal E_H^{m-1}(V)\). The assertions for \({}_i\circ_0\) follow from \eqref{eq:hopf-indexed-zero-contraction} and the cyclic group invariance of \(\mathcal E_H^m(V)\) and \(\mathcal E_H^{m-1}(V)\).

For \(m=1\), by \eqref{eq:higher-sesquilinear-total-equivariance}, \(P_1\) commutes with \(\partial_a,S_b\), hence \eqref{eq:hopf-unary-zero-contraction} factors through \(\mathcal E_H^0(V)\).

For \(1\leq i<m\), the cyclic identities of Lemma~\ref{lem:hopf-cyclic-module} give \(d_{m-1}\sigma_m^{m-i-1}=\sigma_{m-1}^{m-i-1}d_i\). Thus \eqref{eq:hopf-zero-face-formula} follows from \eqref{eq:hopf-basic-zero-contraction} and \eqref{eq:hopf-indexed-zero-contraction}.
\end{proof}

\begin{corollary}\label{cor:parameter-zero-contraction}
For \(m\geq2\) and \(1\leq i\leq m\), the isomorphisms \eqref{eq:higher-sesquilinear-hom-identification} induce linear maps
\[
{}_i\circ_0:\mathcal E_{\lambda,z}^m(V)\otimes\mathcal E_H^0(V)\longrightarrow\mathcal E_{\lambda,z}^{m-1}(V).
\]
Let \(1\leq i<m\), \(P_m\in\mathcal E_{\lambda,z}^m(V)\) and \(f,v_1,\ldots,v_{m-1}\in V\). Write \(P_m(v_{[i-1]},\allowbreak f,v_{[i,m-1]})=\sum\allowbreak(\prod_{k=1}^{m-1}\boldsymbol\lambda_k^{\boldsymbol\alpha_k}\allowbreak\boldsymbol z_k^{\boldsymbol\nu_k})\allowbreak w_{[m]}\), where in each summand \(\boldsymbol\alpha_k\in\mathbb Z_{\geq0}^d\), \(\boldsymbol\nu_k\in\mathbb Z^r\) and \(w_1,\ldots,w_m\in V\). Then
\begin{leftdisplay}%
\begin{equation}\label{eq:indexed-zero-contraction}
\begin{aligned}
&(P_m\,{}_i\circ_0 f)(v_{[m-1]})\\
&=\sum_{\boldsymbol\alpha_i=\boldsymbol0}\left(\prod_{k=1}^{i-1}\boldsymbol\lambda_k^{\boldsymbol\alpha_k}\boldsymbol z_k^{\boldsymbol\nu_k}\right)\left(\prod_{k=i+1}^{m-1}\boldsymbol\lambda_{k-1}^{\boldsymbol\alpha_k}\boldsymbol z_{k-1}^{\boldsymbol\nu_k}\right)(w_{[i-1]}\otimes w_iw_{i+1}\otimes w_{[i+2,m]}).
\end{aligned}
\end{equation}
\end{leftdisplay}
Here \(f\) on the LHS denotes its class in \(\mathcal E_H^0(V)\).
\end{corollary}
\begin{proof}
The linear maps are well defined by Lemma~\ref{lem:hopf-zero-contraction}. Equation~\eqref{eq:indexed-zero-contraction} follows from \eqref{eq:hopf-zero-face-formula} and \eqref{eq:hopf-cyclic-parameter-faces} by evaluation at \(\boldsymbol\lambda_i=\boldsymbol0,\boldsymbol z_i=\boldsymbol1\).
\end{proof}

For \(m\geq2\), \(P_m\in\mathcal E_H^m(V)\) and \(f,v_1,\ldots,v_{m-1}\in V\), by \eqref{eq:hopf-basic-zero-contraction}, \eqref{eq:hopf-indexed-zero-contraction} and the cyclic identity \(d_{m-1}\sigma_m^{-1}=\sigma_{m-1}^{-1}d_m\) of Lemma~\ref{lem:hopf-cyclic-module},
\begin{equation}\label{eq:hopf-zero-cyclic-boundary}
\begin{aligned}
\bigl(\sigma_{m-1}\cdot(P_m\,{}_m\circ_0 f)\bigr)(v_{[m-1]})&=\sigma_{m-1}d_{m-1}\sigma_m^{-1}P_m(v_{[m-1]},f)\\
&=d_mP_m(v_{[m-1]},f),
\end{aligned}
\end{equation}
where on the LHS \(f\) denotes its class in \(\mathcal E_H^0(V)\).

For \(m\geq2\), \(P_m\in\mathcal E_H^m(V)\) and \(f\in\mathcal E_H^0(V)\), by \eqref{eq:hopf-indexed-zero-contraction}, for \(0\leq k<m\),
\begin{equation}\label{eq:zero-contraction-rotation}
(\sigma_m^k\cdot P_m)\,{}_{m-1}\circ_0 f=
\begin{cases}
\sigma_{m-1}^k\cdot(P_m\,{}_{m-k-1}\circ_0 f),&0\leq k\leq m-2,\\
P_m\,{}_m\circ_0 f,&k=m-1.
\end{cases}
\end{equation}
For \(m\geq2\), \(P_m\in\mathcal E_H^m(V)\) and \(f\in\mathcal E_H^0(V)\), extend the product \(\circ\) in \eqref{eq:higher-cyclic-product-definition} by
\begin{equation}\label{eq:hopf-zero-composition}
P_m\circ f\coloneqq\mathsf N_{m-1}(P_m\,{}_{m-1}\circ_0 f)\in\operatorname{DLie}_H^{m-1}(V),
\end{equation}
where the inclusion follows from Lemma~\ref{lem:hopf-zero-contraction} and \eqref{eq:higher-norm-cyclic-action}. For \(P_1\in\mathcal E_H^1(V)\), set \(P_1\circ f=P_1\,{}_1\circ_0 f\in\mathcal E_H^0(V)\). For \(m\geq1\), \(P_m\in\mathcal E_H^m(V)\) and \(f,g\in\mathcal E_H^0(V)\), set \(f\circ P_m=f\circ g=0\), with \(\mathcal E_H^{-1}(V)=0\). The bracket \eqref{eq:higher-dpv-commutator} extends to arity zero by
\begin{equation}\label{eq:hopf-zero-bracket}
[P_m,f]=P_m\circ f,\qquad [f,P_m]=(-1)^mP_m\circ f,\qquad [f,g]=0.
\end{equation}
By \eqref{eq:higher-sesquilinear-hom-identification}, \eqref{eq:hopf-unary-zero-contraction} and Corollary~\ref{cor:parameter-zero-contraction}, the same formulas define the operations for \(P_m\in\mathcal E_{\lambda,z}^m(V)\).

For \(m\geq2\), \(P_m\in\operatorname{DLie}_H^m(V)\) or \(\operatorname{DLie}_{\lambda,z}^m(V)\), \(f\in\mathcal E_H^0(V)\) and \(1\leq i\leq m\), by \eqref{eq:zero-contraction-rotation} and \eqref{eq:higher-sesquilinear-hom-identification},
\begin{subequations}\label{eq:zero-contraction-skew-composition}
\begin{equation}\label{eq:zero-contraction-cyclic-skewsymmetry}
P_m\,{}_i\circ_0 f=
\begin{cases}
(-1)^{(m-1)(m-i-1)}\sigma_{m-1}^{i+1-m}\cdot(P_m\,{}_{m-1}\circ_0 f),&1\leq i<m,\\
(-1)^{m-1}P_m\,{}_{m-1}\circ_0 f,&i=m.
\end{cases}
\end{equation}
In the sum in \eqref{eq:hopf-zero-composition}, take \(k\equiv i-m+1\pmod{m-1}\) with \(1\leq i<m\). Since \((m-2)(i+1-m)+(m-1)(m-i-1)=m-i-1\), \eqref{eq:zero-contraction-cyclic-skewsymmetry} gives
\begin{equation}\label{eq:hopf-zero-composition-indexed}
P_m\circ f=\sum_{i=1}^{m-1}(-1)^{m-i-1}P_m\,{}_i\circ_0 f.
\end{equation}
\end{subequations}

The following identities compare the two orders of insertion when at least one of the inserted elements belongs to \(\mathcal E_H^0(V)\).

\begin{lemma}\label{lem:hopf-mixed-zero-insertions}
Let \(m,n\geq1\), \(P_m\in\mathcal E_H^m(V)\), \(Q_n\in\mathcal E_H^n(V)\) and \(f,g\in\mathcal E_H^0(V)\).
\begin{subequations}\label{eq:mixed-zero-insertion-identities}
\noindent\textup{(i)} For \(m\geq3\) and \(1\leq i<j\leq m-1\),
\begin{equation}\label{eq:mixed-zero-double-contraction}
(P_m\,{}_i\circ_0 f)\,{}_{j-1}\circ_0 g=(P_m\,{}_j\circ_0 g)\,{}_i\circ_0 f.
\end{equation}
\noindent\textup{(ii)} For \(1\leq i\leq m-1\),
\begin{equation}\label{eq:mixed-zero-disjoint-input}
(P_m\,{}_m\circ_1 Q_n)\,{}_i\circ_0 f=(P_m\,{}_i\circ_0 f)\,{}_{m-1}\circ_1 Q_n.
\end{equation}
\noindent\textup{(iii)} For \(2\leq j\leq n-1\),
\begin{equation}\label{eq:mixed-zero-disjoint-output}
(P_m\,{}_m\circ_1 Q_n)\,{}_{m+j-1}\circ_0 f=P_m\,{}_m\circ_1(Q_n\,{}_j\circ_0 f).
\end{equation}
\end{subequations}
\end{lemma}
\begin{proof}
Choose representatives of \(f,g\) in \(V\), denoted by the same letters.

(i) By \eqref{eq:hopf-zero-face-formula}, for \(v_{[m-2]}\in V^{\otimes(m-2)}\), the difference of the two sides of \eqref{eq:mixed-zero-double-contraction} evaluated at \(v_{[m-2]}\) is
\[
(d_{j-1}d_i-d_i d_j)P_m(v_{[i-1]},f,v_{[i,j-2]},g,v_{[j-1,m-2]})=0
\]
by \eqref{eq:hopf-cyclic-face-identities}.

For (ii) and (iii), via \eqref{eq:higher-sesquilinear-hom-identification}, take \(P_m\in\mathcal E_{\lambda,z}^m(V)\) and \(Q_n\in\mathcal E_{\lambda,z}^n(V)\). Set \(N=m+n-1\) and take \(v_{[N-1]}\in V^{\otimes(N-1)}\). Write the values of \(P_m,Q_n\) in the forms
\[
\textstyle
\textup{(a)}\,\sum\left(\prod\limits_{t=1}^{m-1}f_t(\boldsymbol\lambda_t,\boldsymbol z_t)\right)p^v_{[m]},\qquad
\textup{(b)}\,\sum\left(\prod\limits_{t=1}^{n-1}g_t(\boldsymbol\lambda_t,\boldsymbol z_t)\right)q^v_{[n]},
\]
respectively, where \(f_t,g_t\in\mathbb C[\boldsymbol\lambda,\boldsymbol z^{\pm1}]\). The sums below run over the successive summands of these expressions.

(ii) Write \(Q_n(v_{[m-1,N-1]})\) as in \textup{(b)} and \(P_m(v_{[i-1]},f,v_{[i,m-2]},q_1^v)\) as in \textup{(a)}. Since \(i<m\), the insertion of \(Q_n\) by \eqref{eq:higher-parameter-basic-insertion} leaves \(f_i(\boldsymbol\lambda_i,\boldsymbol z_i)\), \(p_i^v\) and \(p_{i+1}^v\) unchanged. Hence, by \eqref{eq:higher-parameter-basic-insertion} and \eqref{eq:indexed-zero-contraction},
\begin{leftdisplay}%
\[
\begin{aligned}
&(\text{LHS of \eqref{eq:mixed-zero-disjoint-input}})(v_{[N-1]})=\sum f_i(\boldsymbol0,\boldsymbol1)\left(\prod_{t=1}^{i-1}f_t(\boldsymbol\lambda_t,\boldsymbol z_t)\right)\left(\prod_{t=i+1}^{m-1}f_t(\boldsymbol\lambda_{t-1},\boldsymbol z_{t-1})\right)\\
&\qquad\cdot\left(\prod_{t=1}^{n-1}g_t(\boldsymbol\lambda_{m+t-2},\boldsymbol z_{m+t-2})\right)(p^v_{[i-1]}\otimes p_i^vp_{i+1}^v\otimes p^v_{[i+2,m]}\otimes q^v_{[2,n]})\\
&=(\text{RHS of \eqref{eq:mixed-zero-disjoint-input}})(v_{[N-1]}).
\end{aligned}
\]
\end{leftdisplay}

(iii) Write \(Q_n(v_{[m,m+j-2]},f,v_{[m+j-1,N-1]})\) as in \textup{(b)} and \(P_m(v_{[m-1]},q_1^v)\) as in \textup{(a)}. Since \(j\geq2\), applying \(d_j\) in \eqref{eq:hopf-cyclic-parameter-faces} to \(Q_n(v_{[m,m+j-2]},f,v_{[m+j-1,N-1]})\) does not change the argument \(q_1^v\) of \(P_m(v_{[m-1]},q_1^v)\). By \eqref{eq:higher-parameter-basic-insertion} and \eqref{eq:indexed-zero-contraction},
\begin{leftdisplay}%
\[
\begin{aligned}
&(\text{LHS of \eqref{eq:mixed-zero-disjoint-output}})(v_{[N-1]})=\sum g_j(\boldsymbol0,\boldsymbol1)\left(\prod_{t=1}^{m-1}f_t(\boldsymbol\lambda_t,\boldsymbol z_t)\right)\\
&\quad\cdot\left(\prod_{t=1}^{j-1}g_t(\boldsymbol\lambda_{m+t-1},\boldsymbol z_{m+t-1})\right)\left(\prod_{t=j+1}^{n-1}g_t(\boldsymbol\lambda_{m+t-2},\boldsymbol z_{m+t-2})\right)\\
&\quad\cdot(p^v_{[m]}\otimes q^v_{[2,j-1]}\otimes q_j^vq_{j+1}^v\otimes q^v_{[j+2,n]})=(\text{RHS of \eqref{eq:mixed-zero-disjoint-output}})(v_{[N-1]}).
\end{aligned}
\]
\end{leftdisplay}
\end{proof}

\subsection{Leibniz rules and graded Lie algebras}\label{sec:higher-leibniz-rules}

For cyclic multiderivations in the context of shifted double Poisson structures, see \cite[Definitions~2.6 and 2.7]{Pridham25}.

For \(m\geq1\), denote by \(\operatorname{DP}_H^m(V)\) the subspace of \(\operatorname{DLie}_H^m(V)\) consisting of maps \(P_m\) satisfying, for \(v_1,\ldots,v_{m-1},a,b\in V\),
\begin{equation}\label{eq:hopf-last-leibniz}
P_m(v_{[m-1]},ab)=P_m(v_{[m-1]},a)\triangleleft b+a\triangleright P_m(v_{[m-1]},b).
\end{equation}
By Lemma~\ref{lem:hopf-cyclic-outer-actions} and \eqref{eq:higher-last-leibniz}, the isomorphism \eqref{eq:higher-sesquilinear-hom-identification} restricts to an isomorphism
\[
\operatorname{DP}_{\lambda,z}^m(V)\xrightarrow{\sim}\operatorname{DP}_H^m(V).
\]
For \(m=1\), the Leibniz rule \eqref{eq:higher-last-leibniz} reduces to the usual derivation rule under the identification \(C_0^{\lambda,z}(V)\simeq V\) in \eqref{eq:higher-coefficient-identification}, while the sesquilinearity identities \eqref{eq:higher-sesquilinear-map-identities}, with \(\lambda_{1,a}=-\partial_a\) and \(z_{1,b}=S_b^{-1}\) by \eqref{eq:higher-parameter-elimination}, reduce to commutation with \(\partial_a,S_b\). Thus \(\operatorname{DP}_{\lambda,z}^1(V)=\operatorname{Vect}^{\boldsymbol\partial,\boldsymbol S}(V)\).
Set \(\operatorname{DP}_H^0(V)=\operatorname{DP}_{\lambda,z}^0(V)\coloneqq\mathcal F(V)\). The spaces \(\operatorname{DP}_H^\bullet(V)\coloneqq\bigoplus_{m\geq0}\operatorname{DP}_H^m(V)\) and \(\operatorname{DP}_{\lambda,z}^\bullet(V)\coloneqq\bigoplus_{m\geq0}\operatorname{DP}_{\lambda,z}^m(V)\) are graded by arity.

To prove the Leibniz rule for the bracket \eqref{eq:higher-dpv-commutator}, we compute the difference between the two sides of \eqref{eq:hopf-last-leibniz} for the summands of the cyclic product \eqref{eq:higher-cyclic-product-definition}.

\begin{lemma}\label{lem:hopf-insertion-leibniz}
Let \(m,n\geq1\), \(P_m\in\operatorname{DP}_H^m(V)\), \(Q_n\in\operatorname{DP}_H^n(V)\), and set \(N=m+n-1\).

\noindent\textup{(i)} For \(0\leq k<N\) with \(k\notin\{0,n-1\}\), the map \(\sigma_N^k\cdot(P_m\,{}_m\circ_1Q_n)\) satisfies the Leibniz rule \eqref{eq:hopf-last-leibniz} in the last argument.

\noindent\textup{(ii)} Let \(n\geq2\) and \(v_1,\ldots,v_{N-1},a,b\in V\). Write the values of \(P_m,Q_n\) in the forms
\[
\textstyle
\textup{(a)}\,\sum\left[\left(\prod\limits_{t=1}^{m-1}f_t(\boldsymbol\lambda_t,\boldsymbol z_t)\right)p^v_{[m]}\right],\qquad
\textup{(b)}\,\sum\left[\left(\prod\limits_{t=1}^{n-1}g_t(\boldsymbol\lambda_t,\boldsymbol z_t)\right)q^v_{[n]}\right],
\]
respectively, where \(f_t,g_t\in\mathbb C[\boldsymbol\lambda,\boldsymbol z^{\pm1}]\) and \(p_1^v,\ldots,p_m^v,q_1^v,\ldots,q_n^v\in V\) in each summand. Write \(P_m(v_{[m-1]},a)\) as in \textup{(a)} and \(Q_n(v_{[m,N-1]},b)\) as in \textup{(b)}. Then
\begin{subequations}\label{eq:hopf-insertion-leibniz-boundary}
\begin{leftdisplay}%
\begin{align}
&(P_m\,{}_m\circ_1Q_n)(v_{[N-1]},ab)-(P_m\,{}_m\circ_1Q_n)(v_{[N-1]},a)\triangleleft b\notag\\
&\quad-a\triangleright(P_m\,{}_m\circ_1Q_n)(v_{[N-1]},b)\label{eq:hopf-insertion-leibniz-first}\\
&=\sum\biggl[\left(\prod_{t=1}^{m-1}f_t(\boldsymbol\lambda_t,\boldsymbol z_t)\right)\left(\prod_{t=1}^{n-1}g_t(\boldsymbol\lambda_{m+t-1},\boldsymbol z_{m+t-1})\right)(p^v_{[m-1]}\otimes p^v_mq^v_1\otimes q^v_{[2,n]})\biggr].\notag
\end{align}
\end{leftdisplay}
Write \(Q_n(v_{[n-1]},a)\) as in \textup{(b)} and \(P_m(v_{[n,N-1]},b)\) as in \textup{(a)}. Then
\begin{leftdisplay}%
\begin{align}
&\bigl(\sigma_N^{n-1}\cdot(P_m\,{}_m\circ_1Q_n)\bigr)(v_{[N-1]},ab)-\bigl(\sigma_N^{n-1}\cdot(P_m\,{}_m\circ_1Q_n)\bigr)(v_{[N-1]},a)\triangleleft b\notag\\
&\quad-a\triangleright\bigl(\sigma_N^{n-1}\cdot(P_m\,{}_m\circ_1Q_n)\bigr)(v_{[N-1]},b)\label{eq:hopf-insertion-leibniz-last}\\
&=(-1)^{n-1}\sum\biggl[\left(\prod_{t=1}^{n-1}g_t(\boldsymbol\lambda_t,\boldsymbol z_t)\right)\left(\prod_{t=1}^{m-1}f_t(\boldsymbol\lambda_{n+t-1},\boldsymbol z_{n+t-1})\right)\notag\\
&\qquad\cdot(q^v_{[n-1]}\otimes q^v_np^v_1\otimes p^v_{[2,m]})\biggr].\notag
\end{align}
\end{leftdisplay}
\end{subequations}

\noindent\textup{(iii)} For \(n=1\), identify \(C_0^{\lambda,z}(V)\) with \(V\) by \eqref{eq:higher-coefficient-identification}. Then \(Q_1\) is a derivation of \(V\) by \eqref{eq:hopf-last-leibniz}, and for \(v_1,\ldots,v_{m-1},a,b\in V\),
\begin{leftdisplay}%
\begin{equation}\label{eq:hopf-insertion-leibniz-unary}
\begin{aligned}
&P_m(v_{[m-1]},Q_1(ab))-P_m(v_{[m-1]},Q_1(a))\triangleleft b-a\triangleright P_m(v_{[m-1]},Q_1(b))\\
&=P_m(v_{[m-1]},a)\triangleleft Q_1(b)+Q_1(a)\triangleright P_m(v_{[m-1]},b).
\end{aligned}
\end{equation}
\end{leftdisplay}
\end{lemma}

\begin{proof}
For \(0\leq k<N\) and \(v_1,\ldots,v_N\in V\), we distinguish two cases according to whether \(v_N\) is an argument of \(P_m\) outside the insertion or an argument of \(Q_n\) in \((\sigma_N^k\cdot(P_m\,{}_m\circ_1Q_n))(v_{[N]})\).

\noindent\textit{Case 1.} \(n\leq k<N\). Set \(i=k-n+1\). By \eqref{eq:higher-hopf-indexed-map-insertion} and cyclic skewsymmetry of \(P_m\),
\[
\sigma_N^k\cdot(P_m\,{}_m\circ_1Q_n)=(-1)^{(m-1)(N-k)}P_m\,{}_i\circ_1Q_n.
\]
By Lemma~\ref{lem:higher-arbitrary-parameter-elimination}, take \(f_i=1\) in \eqref{eq:higher-balanced-indexed-insertion-normalized}. Since \(i<m\), the first and last tensor factors on the RHS of \eqref{eq:higher-balanced-indexed-insertion-normalized} are \(p_1^v,p_m^v\), and \(f_m(\boldsymbol\lambda_m,\boldsymbol z_m)\) is replaced by \(f_m(\boldsymbol\lambda_N,\boldsymbol z_N)\). By \eqref{eq:hopf-cyclic-outer-actions}, for each summand of \(Q_n(v_{[i,k]})\), the insertion in \eqref{eq:higher-balanced-indexed-insertion-normalized} commutes with the outer \(V\)-actions on the values of \(P_m\). The last argument of \(P_m\) in \(P_m\,{}_i\circ_1Q_n\) is \(v_N\), and \(Q_n(v_{[i,k]})\) is independent of \(v_N\). Hence the Leibniz rule for \(P_m\) proves \eqref{eq:hopf-last-leibniz} for \(P_m\,{}_i\circ_1Q_n\), and thus for \(\sigma_N^k\cdot(P_m\,{}_m\circ_1Q_n)\).

\noindent\textit{Case 2.} \(n\geq2\) and \(0\leq k<n\). Write \(Q_n(v_{[k]},v_{[k+m,N]})\) as in \textup{(b)} and, for each summand, \(P_m(v_{[k+1,k+m-1]},q^v_{k+1})\) as in \textup{(a)}. By cyclic skewsymmetry of \(Q_n\), \eqref{eq:higher-quotient-cyclic-action}, \eqref{eq:higher-hopf-indexed-map-insertion-values} and \eqref{eq:higher-balanced-indexed-insertion-normalized},
\begin{leftdisplay}%
\begin{align}
&\bigl(\sigma_N^k\cdot(P_m\,{}_m\circ_1Q_n)\bigr)(v_{[N]})=(-1)^{(n-1)k}\sum\biggl[\left(\prod_{t=1}^k g_t(\boldsymbol\lambda_t,\boldsymbol z_t)\right)\label{eq:hopf-insertion-leibniz-rotated}\\
&\qquad\cdot\left(\prod_{t=1}^{m-1}f_t(\boldsymbol\lambda_{k+t},\boldsymbol z_{k+t})\right)\left(\prod_{t=k+1}^{n-1}g_t(\boldsymbol\lambda_{m+t-1},\boldsymbol z_{m+t-1})\right)(q^v_{[k]}\otimes p^v_{[m]}\otimes q^v_{[k+2,n]})\biggr].\notag
\end{align}
\end{leftdisplay}
The sum is over the successive summands of \textup{(b)} and \textup{(a)}. For \(0<k<n-1\), neither \(\boldsymbol\lambda_N\) nor \(\boldsymbol z_N\) occurs on the RHS of \eqref{eq:hopf-insertion-leibniz-rotated}. By Lemma~\ref{lem:hopf-cyclic-outer-actions}, the outer \(V\)-actions replace \(q_1^v,q_n^v\) by \(aq_1^v,q_n^vb\), respectively, just as in \textup{(b)}, without changing \(q_{k+1}^v\) in \(P_m(v_{[k+1,k+m-1]},q_{k+1}^v)\). Since \(v_N\) is the last argument of \(Q_n\) in this expansion, the Leibniz rule for \(Q_n\) proves \eqref{eq:hopf-last-leibniz} for \(\sigma_N^k\cdot(P_m\,{}_m\circ_1Q_n)\).

For \(k=0\), apply the Leibniz rule to \(Q_n(v_{[m,N-1]},ab)\) in \eqref{eq:hopf-insertion-leibniz-rotated}. With \(q_1^v\) from \(Q_n(v_{[m,N-1]},b)\) as in \textup{(b)}, by \eqref{eq:hopf-last-leibniz},
\[
P_m(v_{[m-1]},aq^v_1)=P_m(v_{[m-1]},a)\triangleleft q^v_1+a\triangleright P_m(v_{[m-1]},q^v_1).
\]
Similarly, for \(k=n-1\), with \(q_n^v\) from \(Q_n(v_{[n-1]},a)\) as in \textup{(b)},
\[
P_m(v_{[n,N-1]},q^v_nb)=P_m(v_{[n,N-1]},q^v_n)\triangleleft b+q^v_n\triangleright P_m(v_{[n,N-1]},b).
\]
Substitution in \eqref{eq:hopf-insertion-leibniz-rotated} at \(k=0\) and \(k=n-1\) gives \eqref{eq:hopf-insertion-leibniz-first} and \eqref{eq:hopf-insertion-leibniz-last}, respectively.

For \(n=1\), equation \eqref{eq:hopf-insertion-leibniz-unary} follows from \(Q_1(ab)=Q_1(a)b+aQ_1(b)\) and the Leibniz rule for \(P_m\).
\end{proof}

\begin{lemma}\label{lem:hopf-bracket-leibniz}
For \(m,n\geq1\), \(P_m\in\operatorname{DP}_H^m(V)\) and \(Q_n\in\operatorname{DP}_H^n(V)\), we have \([P_m,Q_n]\in\operatorname{DP}_H^{m+n-1}(V)\).
\end{lemma}
\begin{proof}
Set \(N=m+n-1\) and take \(v_1,\ldots,v_{N-1},a,b\in V\). By \eqref{eq:higher-composition-image}, \([P_m,Q_n]\in\operatorname{DLie}_H^{N}(V)\). It remains to verify the Leibniz rule \eqref{eq:hopf-last-leibniz}.

The expression on the RHS of \eqref{eq:hopf-insertion-leibniz-first} also makes sense for \(n=1\), with the empty products and tensors equal to \(1\). Expanding \(\mathsf N_N\) in \eqref{eq:higher-cyclic-product-definition}, for \(n\geq2\), only the summands with \(k=0\) and \(k=n-1\) can contribute to the difference between the two sides of \eqref{eq:hopf-last-leibniz} for \(P_m\circ Q_n\), by Lemma~\ref{lem:hopf-insertion-leibniz}(i). The contribution of \(k=0\) is the RHS of \eqref{eq:hopf-insertion-leibniz-first}. By \eqref{eq:hopf-insertion-leibniz-last} and the equality
\[
(-1)^{(N-1)(n-1)+n-1}=(-1)^{(m-1)(n-1)},
\]
the contribution of \(k=n-1\) is \((-1)^{(m-1)(n-1)}\) times the RHS of \eqref{eq:hopf-insertion-leibniz-first} with \((m,P_m)\) and \((n,Q_n)\) interchanged.

For \(n=1\), only the summand with \(k=0\) can contribute, and by \eqref{eq:hopf-insertion-leibniz-unary} the difference is
\[
P_m(v_{[m-1]},a)\triangleleft Q_1(b) +Q_1(a)\triangleright P_m(v_{[m-1]},b).
\]
These two terms are the RHS of \eqref{eq:hopf-insertion-leibniz-first} for \((P_m,Q_1)\) and \((Q_1,P_m)\), respectively.

In either case, interchanging \((m,P_m)\) and \((n,Q_n)\) multiplies the difference by \((-1)^{(m-1)(n-1)}\). Hence \([P_m,Q_n]\) satisfies \eqref{eq:hopf-last-leibniz} by \eqref{eq:higher-dpv-commutator}.
\end{proof}

By Proposition~\ref{prop:higher-lie-admissibility} and Lemma~\ref{lem:hopf-bracket-leibniz}, \(\bigl(\bigoplus_{m\geq1}\operatorname{DP}_H^m(V)\bigr)[1]\) is a graded Lie algebra. To extend the bracket to \(\operatorname{DP}_H^\bullet(V)[1]\), we first show that the insertions of elements of \(\mathcal E_H^0(V)\) into maps in \(\operatorname{DP}_H^m(V)\) factor through \(\mathcal F(V)\).

\begin{lemma}\label{lem:hopf-zero-leibniz-closure}
For \(m\geq2\) and \(1\leq i\leq m\), the insertion \({}_i\circ_0\) induces a linear map
\[
{}_i\circ_0:\operatorname{DP}_H^m(V)\otimes\mathcal F(V)\longrightarrow\mathcal E_H^{m-1}(V).
\]
For \(m\geq1\), the product \(\circ\) induces a linear map
\[
\circ:\operatorname{DP}_H^m(V)\otimes\mathcal F(V)\longrightarrow\operatorname{DP}_H^{m-1}(V).
\]
\end{lemma}
\begin{proof}
Let \(m\geq2\), \(P_m\in\operatorname{DP}_H^m(V)\) and \(v_1,\ldots,v_{m-1},a,b\in V\). By the Leibniz rule \eqref{eq:hopf-last-leibniz} and the identity \(d_m(t\triangleleft a)=d_m(a\triangleright t)\) in \eqref{eq:hopf-cyclic-boundary-face-outer-actions}, we have \(d_mP_m(v_{[m-1]},ab)=d_mP_m(v_{[m-1]},ba)\).
By \eqref{eq:hopf-zero-cyclic-boundary}, \(P_m\,{}_m\circ_0(ab-ba)=0\), and \eqref{eq:zero-contraction-cyclic-skewsymmetry} implies that \(P_m\,{}_i\circ_0(ab-ba)=0\) for all \(1\leq i<m\). Since the kernel of the quotient map \(\mathcal E_H^0(V)\to\mathcal F(V)\) is the image of \([V,V]\), the first assertion follows from Lemma~\ref{lem:hopf-zero-contraction}.

For \(1\leq i<m\) and \(f\in V\), the map \(P_m\,{}_i\circ_0 f\) satisfies the Leibniz rule in the last argument by \eqref{eq:hopf-zero-face-formula}, since \(d_i\) is a \(V\)-bimodule homomorphism by \eqref{eq:hopf-cyclic-internal-face-outer-actions}. By \eqref{eq:hopf-zero-composition-indexed}, the product \(P_m\circ f\) also satisfies the Leibniz rule and factors through \(\mathcal F(V)\). Together with \(P_m\circ f\in\operatorname{DLie}_H^{m-1}(V)\) in \eqref{eq:hopf-zero-composition}, this proves the second assertion for \(m\geq2\).

For \(m=1\), regard \(P_1\in\operatorname{DP}_H^1(V)\) as a derivation of \(V\) under \eqref{eq:higher-coefficient-identification}. By Lemma~\ref{lem:hopf-zero-contraction}, \(P_1\) induces an endomorphism of \(\mathcal E_H^0(V)\). By the derivation rule, \(P_1\) preserves \([V,V]\) and hence induces an endomorphism of \(\mathcal F(V)\) given by \(P_1\circ\int f=\int P_1(f)\) for \(f\in V\).
\end{proof}

It remains to prove the graded Jacobi identities involving local functionals. The following identity supplements those of Lemma~\ref{lem:hopf-mixed-zero-insertions}.

\begin{lemma}\label{lem:hopf-mixed-zero-insertion-leibniz}
Let \(m\geq1\), \(n\geq2\), \(P_m\in\mathcal E_H^m(V)\) satisfying \eqref{eq:hopf-last-leibniz}, \(Q_n\in\operatorname{DLie}_H^n(V)\) and \(f\in\mathcal E_H^0(V)\). Set \(N=m+n-1\). Then
\begin{leftdisplay}%
\begin{equation}\label{eq:hopf-mixed-zero-insertion-leibniz}
\begin{aligned}
P_m\,{}_m\circ_1(Q_n\,{}_1\circ_0 f)&=(P_m\,{}_m\circ_1Q_n)\,{}_m\circ_0 f\\
&\quad+(-1)^{n-1}\sigma_{N-1}\cdot\bigl((P_m\,{}_m\circ_1Q_n)\,{}_N\circ_0 f\bigr).
\end{aligned}
\end{equation}
\end{leftdisplay}
\end{lemma}
\begin{proof}
Fix \(v_1,\ldots,v_{N-1}\in V\), and write \(f\) also for a representative in \(V\). By Lemma~\ref{lem:higher-arbitrary-parameter-elimination}, write \(Q_n(f,v_{[m,N-1]})=\sum\allowbreak\left[\left(\prod_{t=2}^n g_t(\boldsymbol\lambda_t,\boldsymbol z_t)\right)\allowbreak q^v_{[n]}\right]\), where \(g_t\in\mathbb C[\boldsymbol\lambda,\boldsymbol z^{\pm1}]\) and \(q_1^v,\ldots,q_n^v\in V\) in each summand. By \eqref{eq:hopf-zero-face-formula} and the formula \eqref{eq:hopf-cyclic-faces} for \(d_1\),
\[
(Q_n\,{}_1\circ_0 f)(v_{[m,N-1]})=\sum\left[\left(\prod_{t=2}^n g_t(\boldsymbol\lambda_{t-1},\boldsymbol z_{t-1})\right)(q_1^vq_2^v\otimes q^v_{[3,n]})\right].
\]
By the Leibniz rule \eqref{eq:hopf-last-leibniz},
\[
P_m(v_{[m-1]},q_1^vq_2^v)=P_m(v_{[m-1]},q_1^v)\triangleleft q_2^v+q_1^v\triangleright P_m(v_{[m-1]},q_2^v).
\]
For each summand of \(Q_n(f,v_{[m,N-1]})\), write each of the values \(P_m(v_{[m-1]},q_1^v)\) and \(P_m(v_{[m-1]},q_2^v)\) in the form \(\sum[(\prod_{t=1}^{m-1}f_t(\boldsymbol\lambda_t,\boldsymbol z_t))p^v_{[m]}]\), where \(f_t\in\mathbb C[\boldsymbol\lambda,\boldsymbol z^{\pm1}]\) and \(p_1^v,\ldots,p_m^v\in V\) in each summand. Substituting into \eqref{eq:higher-balanced-basic-insertion}, with the outer \(V\)-actions \eqref{eq:hopf-cyclic-outer-actions}, we obtain
\begin{leftdisplay}%
\[
\begin{aligned}
&\bigl(P_m\,{}_m\circ_1(Q_n\,{}_1\circ_0 f)\bigr)(v_{[N-1]})\\
&=\sum\biggl[\left(\prod_{t=1}^{m-1}f_t(\boldsymbol\lambda_t,\boldsymbol z_t)\right)\left(\prod_{t=2}^n g_t(\boldsymbol\lambda_{m+t-2},\boldsymbol z_{m+t-2})\right)(p^v_{[m-1]}\otimes p_m^vq_2^v\otimes q^v_{[3,n]})\biggr]\\
&\quad+\sum\biggl[\left(\prod_{t=1}^{m-1}f_t(\boldsymbol\lambda_t,\boldsymbol z_t)\right)\left(\prod_{t=2}^n g_t(\boldsymbol\lambda_{m+t-2},\boldsymbol z_{m+t-2})\right)(q_1^vp_1^v\otimes p^v_{[2,m]}\otimes q^v_{[3,n]})\biggr],
\end{aligned}
\]
\end{leftdisplay}
where the first and second sums use the expansions of \(P_m(v_{[m-1]},q_1^v)\) and \(P_m(v_{[m-1]},q_2^v)\), respectively.

By \eqref{eq:higher-balanced-basic-insertion} and the formula \eqref{eq:hopf-cyclic-faces} for \(d_m\), the first sum equals
\[
d_m(P_m\,{}_m\circ_1Q_n)(v_{[m-1]},f,v_{[m,N-1]}).
\]
By \eqref{eq:hopf-zero-face-formula}, this is the value of the first term on the RHS of \eqref{eq:hopf-mixed-zero-insertion-leibniz} at \(v_{[N-1]}\).

By cyclic skewsymmetry of \(Q_n\) and \eqref{eq:higher-quotient-cyclic-action},
\[
Q_n(v_{[m,N-1]},f)=(-1)^{n-1}\sum\left[\left(\prod_{t=2}^n g_t(\boldsymbol\lambda_{t-1},\boldsymbol z_{t-1})\right)(q^v_{[2,n]}\otimes q_1^v)\right].
\]
In each summand of the representative obtained by \eqref{eq:higher-balanced-basic-insertion} using the expansion of \(P_m(v_{[m-1]},q_2^v)\), the tensor is \(p^v_{[m]}\otimes q^v_{[3,n]}\otimes q_1^v\), and neither \(\boldsymbol\lambda_N\) nor \(\boldsymbol z_N\) occurs. Thus \(d_N=d_1\sigma_N\) replaces this tensor by \(q_1^vp_1^v\otimes p^v_{[2,m]}\otimes q^v_{[3,n]}\) and leaves the coefficient in \(R_{N-1}\) unchanged. The second sum therefore equals
\[
(-1)^{n-1}d_N(P_m\,{}_m\circ_1Q_n)(v_{[N-1]},f).
\]
By \eqref{eq:hopf-zero-cyclic-boundary}, this is the value of the second term on the RHS of \eqref{eq:hopf-mixed-zero-insertion-leibniz} at \(v_{[N-1]}\).
\end{proof}

\begin{lemma}\label{lem:hopf-zero-composition-comparison}
Let \(m,n\geq1\), \(P_m\in\operatorname{DP}_H^m(V)\), \(Q_n\in\operatorname{DLie}_H^n(V)\) and \(f\in\mathcal E_H^0(V)\). Then
\begin{equation}\label{eq:hopf-zero-composition-comparison}
(P_m\circ Q_n)\circ f=P_m\circ(Q_n\circ f)+(-1)^{n-1}(P_m\circ f)\circ Q_n.
\end{equation}
\end{lemma}
\begin{proof}
Set \(N=m+n-1\). For \(N\geq2\), expanding the two products \(\circ\) by \eqref{eq:higher-cyclic-product-definition} and \eqref{eq:hopf-zero-composition}, and applying the rotation identity \eqref{eq:zero-contraction-rotation} and the norm identity \eqref{eq:higher-norm-cyclic-action}, we obtain
\begin{leftdisplay}%
\begin{equation}\label{eq:hopf-zero-composition-expansion}
\begin{aligned}
(P_m\circ Q_n)\circ f
&=\mathsf N_{N-1}\Bigg(\sum_{i=1}^{N-1}(-1)^{N-i-1}(P_m\,{}_m\circ_1Q_n)\,{}_i\circ_0 f\\
&\qquad+(-1)^{N-1}(P_m\,{}_m\circ_1Q_n)\,{}_N\circ_0 f\Bigg).
\end{aligned}
\end{equation}
\end{leftdisplay}
Suppose that \(n\geq2\). For \(1\leq i<m\), by \eqref{eq:mixed-zero-disjoint-input},
\[
(P_m\,{}_m\circ_1Q_n)\,{}_i\circ_0 f=(P_m\,{}_i\circ_0 f)\,{}_{m-1}\circ_1Q_n.
\]
For \(m+1\leq i\leq N-1\), set \(j=i-m+1\). By \eqref{eq:mixed-zero-disjoint-output},
\[
(P_m\,{}_m\circ_1Q_n)\,{}_i\circ_0 f=P_m\,{}_m\circ_1(Q_n\,{}_j\circ_0 f),
\]
where \(N-i-1=n-j-1\).

For \(i=m\), solving \eqref{eq:hopf-mixed-zero-insertion-leibniz} for \((P_m\,{}_m\circ_1Q_n)\,{}_m\circ_0 f\) and applying \eqref{eq:higher-norm-cyclic-action} to the term containing \(\sigma_{N-1}\), the coefficient of \((P_m\,{}_m\circ_1Q_n)\,{}_N\circ_0 f\) inside \(\mathsf N_{N-1}\) becomes
\[
(-1)^{N-1}-(-1)^{n-2+n-1+N-2}=0.
\]
Thus the terms with \(i=m,N\) in \eqref{eq:hopf-zero-composition-expansion} reduce to
\[
(-1)^{n-2}\mathsf N_{N-1}\bigl(P_m\,{}_m\circ_1(Q_n\,{}_1\circ_0 f)\bigr).
\]
Consequently,
\begin{leftdisplay}%
\[
\begin{aligned}
(P_m\circ Q_n)\circ f&=\mathsf N_{N-1}\Bigg(\sum_{i=1}^{m-1}(-1)^{N-i-1}(P_m\,{}_i\circ_0 f)\,{}_{m-1}\circ_1Q_n\\
&\qquad+\sum_{j=1}^{n-1}(-1)^{n-j-1}P_m\,{}_m\circ_1(Q_n\,{}_j\circ_0 f)\Bigg)\\
&=(-1)^{n-1}(P_m\circ f)\circ Q_n+P_m\circ(Q_n\circ f),
\end{aligned}
\]
\end{leftdisplay}
where the last equality follows from \eqref{eq:hopf-zero-composition-indexed} and the definition \eqref{eq:higher-cyclic-product-definition} of \(\circ\). For \(m=1\), the first sum is empty and \((P_1\circ f)\circ Q_n=0\).

For \(n=1\) and \(m\geq2\), by \eqref{eq:higher-balanced-basic-insertion}, \eqref{eq:hopf-unary-zero-contraction} and \eqref{eq:hopf-zero-cyclic-boundary},
\[
(P_m\,{}_m\circ_1Q_1)\,{}_m\circ_0 f=P_m\,{}_m\circ_0(Q_1\circ f)=(-1)^{m-1}P_m\,{}_{m-1}\circ_0(Q_1\circ f),
\]
where the last equality follows from \eqref{eq:zero-contraction-cyclic-skewsymmetry}. Substituting this equality and \eqref{eq:mixed-zero-disjoint-input} into \eqref{eq:hopf-zero-composition-expansion}, we obtain, by \eqref{eq:hopf-zero-composition-indexed},
\[
\begin{aligned}
(P_m\circ Q_1)\circ f&=\mathsf N_{m-1}\bigl((P_m\circ f)\,{}_{m-1}\circ_1Q_1+P_m\,{}_{m-1}\circ_0(Q_1\circ f)\bigr)\\
&=(P_m\circ f)\circ Q_1+P_m\circ(Q_1\circ f),
\end{aligned}
\]
where the last equality follows from the definitions of \(\circ\) in \eqref{eq:higher-cyclic-product-definition} and \eqref{eq:hopf-zero-composition}.
For \(m=n=1\), by \eqref{eq:higher-cyclic-product-definition} and \eqref{eq:hopf-unary-zero-contraction}, we have \((P_1\circ Q_1)\circ f=P_1\circ(Q_1\circ f)\), while \((P_1\circ f)\circ Q_1=0\).
\end{proof}

By Lemmas~\ref{lem:hopf-bracket-leibniz} and \ref{lem:hopf-zero-leibniz-closure}, the brackets \eqref{eq:higher-dpv-commutator} and \eqref{eq:hopf-zero-bracket} induce a graded skew-symmetric bracket of degree zero on \(\operatorname{DP}_H^\bullet(V)[1]\).

\begin{lemma}\label{lem:hopf-jacobi-one-zero}
For \(m,n\geq1\), \(P_m\in\operatorname{DP}_H^m(V)\), \(Q_n\in\operatorname{DP}_H^n(V)\) and \(f\in V\), we have
\begin{equation}\label{eq:hopf-jacobi-one-zero}
[[P_m,Q_n],\textstyle\int f]=[P_m,[Q_n,\textstyle\int f]]-(-1)^{(m-1)(n-1)}[Q_n,[P_m,\textstyle\int f]].
\end{equation}
\end{lemma}
\begin{proof}
Write \(f\) also for its class in \(\mathcal E_H^0(V)\). Applying \eqref{eq:hopf-zero-composition-comparison} to \((P_m,Q_n,f)\) and \((Q_n,P_m,f)\), by the definition \eqref{eq:higher-dpv-commutator} of the bracket and its extension \eqref{eq:hopf-zero-bracket} to arity zero, we have
\[
[P_m,Q_n]\circ f=[P_m,Q_n\circ f]-(-1)^{(m-1)(n-1)}[Q_n,P_m\circ f].
\]
Passing from \(\mathcal E_H^0(V)\) to \(\mathcal F(V)\) by Lemma~\ref{lem:hopf-zero-leibniz-closure} proves \eqref{eq:hopf-jacobi-one-zero}.
\end{proof}

\begin{lemma}\label{lem:hopf-jacobi-two-zero}
For \(m\geq1\), \(P_m\in\operatorname{DP}_H^m(V)\) and \(f,g\in V\), we have
\begin{equation}\label{eq:hopf-jacobi-two-zero}
[[P_m,\textstyle\int f],\textstyle\int g]+[[P_m,\textstyle\int g],\textstyle\int f]=0.
\end{equation}
\end{lemma}
\begin{proof}
For \(m\geq3\), write \(f,g\) also for their classes in \(\mathcal E_H^0(V)\). By \eqref{eq:hopf-zero-composition}, we have \(P_m\circ f,P_m\circ g\in\operatorname{DLie}_H^{m-1}(V)\). Expanding both products by \eqref{eq:hopf-zero-composition-indexed} and grouping the summands according to the two insertion positions \(1\leq i<j\leq m-1\), we have
\begin{leftdisplay}%
\begin{equation}\label{eq:hopf-two-zero-composition}
\begin{aligned}
(P_m\circ f)\circ g&=\sum_{1\leq i<j\leq m-1}(-1)^{i+j}\Bigl((P_m\,{}_i\circ_0 f)\,{}_{j-1}\circ_0 g-(P_m\,{}_j\circ_0 f)\,{}_i\circ_0 g\Bigr)\\
&=-(P_m\circ g)\circ f,
\end{aligned}
\end{equation}
\end{leftdisplay}
where the last equality follows from \eqref{eq:mixed-zero-double-contraction}. By the definition \eqref{eq:hopf-zero-bracket} of the bracket and Lemma~\ref{lem:hopf-zero-leibniz-closure}, this proves \eqref{eq:hopf-jacobi-two-zero}.

For \(m=2\), identify \(C_0^{\lambda,z}(V)\) with \(V\) by \eqref{eq:higher-coefficient-identification}. By the definition \eqref{eq:hopf-zero-bracket} of the bracket, the definition \eqref{eq:hopf-zero-composition} of \(P_2\circ f\) with \(\mathsf N_1=\operatorname{id}\), and the insertion formulas \eqref{eq:hopf-basic-zero-contraction} and \eqref{eq:hopf-unary-zero-contraction}, we have
\begin{leftdisplay}%
\[
\begin{aligned}
[[P_2,\textstyle\int f],\textstyle\int g]+[[P_2,\textstyle\int g],\textstyle\int f]&=\int d_1P_2(f,g)+\int d_1P_2(g,f)\\
&=\int(d_1-d_2)P_2(f,g)=\int bP_2(f,g)=0.
\end{aligned}
\]
\end{leftdisplay}
The second equality follows from cyclic skewsymmetry of \(P_2\) and \(d_1\sigma_2=d_2\). The last two equalities follow from the definition \eqref{eq:hopf-cyclic-differentials} of \(b\) and Proposition~\ref{prop:hopf-cyclic-local-functionals}, respectively.

For \(m=1\), both terms in \eqref{eq:hopf-jacobi-two-zero} vanish by \eqref{eq:hopf-zero-bracket}.
\end{proof}

\begin{theorem}\label{thm:mixed-all-arity-graded-lie}
The brackets \eqref{eq:higher-dpv-commutator} and \eqref{eq:hopf-zero-bracket} induce a graded Lie bracket on \(\operatorname{DP}_H^\bullet(V)[1]\). The restrictions of \eqref{eq:higher-sesquilinear-hom-identification} to \(\operatorname{DP}_{\lambda,z}^m(V)\) for \(m\geq1\), together with the identity on \(\mathcal F(V)\), induce an isomorphism of graded Lie algebras
\[
\operatorname{DP}_{\lambda,z}^\bullet(V)[1]\xrightarrow{\sim}\operatorname{DP}_H^\bullet(V)[1].
\]
\end{theorem}
\begin{proof}
By Lemmas~\ref{lem:hopf-bracket-leibniz} and \ref{lem:hopf-zero-leibniz-closure}, the bracket on \(\operatorname{DP}_H^\bullet(V)[1]\) is well defined. The graded Jacobi identity for three elements of positive arity follows from Proposition~\ref{prop:higher-lie-admissibility}, and for one or two elements of arity zero from Lemmas~\ref{lem:hopf-jacobi-one-zero} and \ref{lem:hopf-jacobi-two-zero}, respectively. For three elements of arity zero, all terms vanish by \eqref{eq:hopf-zero-bracket}.

For positive arities, the isomorphisms \(\operatorname{DP}_{\lambda,z}^m(V)\xrightarrow{\sim}\operatorname{DP}_H^m(V)\) intertwine the products \(\circ\) by their definition preceding \eqref{eq:higher-cyclic-product-definition}, and hence preserve the brackets \eqref{eq:higher-dpv-commutator}.

For \(m\geq2\) and \(f\in\mathcal E_H^0(V)\), the isomorphisms \eqref{eq:higher-sesquilinear-hom-identification} in arities \(m\) and \(m-1\) intertwine the maps \(P_m\mapsto P_m\circ f\) by Corollary~\ref{cor:parameter-zero-contraction} and \eqref{eq:hopf-zero-composition-indexed}. For \(m=1\), the same assertion follows from \eqref{eq:hopf-unary-zero-contraction}. By Lemma~\ref{lem:hopf-zero-leibniz-closure}, these products factor through \(\mathcal F(V)\). Thus the stated isomorphism also preserves the brackets involving elements of arity zero by \eqref{eq:hopf-zero-bracket}.
\end{proof}

\begin{corollary}\label{cor:hopf-dp-mc}
Equip \(\operatorname{DP}_H^\bullet(V)[1]\) with zero differential.

\noindent\textup{(i)} An element \(p\in\mathcal E_H^2(V)\) is a Maurer--Cartan element of \(\operatorname{DP}_H^\bullet(V)[1]\) if and only if the following identities hold for all \(v,a,b\in V\):
\begin{subequations}\label{eq:hopf-dp-mc}
\begin{equation}\label{eq:hopf-dp-mc-skew}
\sigma_2\cdot p=-p,
\end{equation}
\begin{equation}\label{eq:hopf-dp-mc-leibniz}
p(v,ab)=p(v,a)\triangleleft b+a\triangleright p(v,b),
\end{equation}
\begin{equation}\label{eq:hopf-dp-mc-jacobi}
\sum_{k=0}^2\sigma_3^k\cdot(p\,{}_2\circ_1p)=0.
\end{equation}
\end{subequations}

\noindent\textup{(ii)} The isomorphism \eqref{eq:higher-sesquilinear-hom-identification} at \(m=2\) restricts to a bijection from the set of additive-multiplicative DPVA structures on \(V\) to the set of Maurer--Cartan elements of \(\operatorname{DP}_H^\bullet(V)[1]\).
\end{corollary}
\begin{proof}
By the definition of \(\operatorname{DLie}_H^2(V)\) and the Leibniz rule \eqref{eq:hopf-last-leibniz}, identities \eqref{eq:hopf-dp-mc-skew} and \eqref{eq:hopf-dp-mc-leibniz} characterize the elements of \(\operatorname{DP}_H^2(V)\). For such \(p\), identity \eqref{eq:hopf-dp-mc-jacobi} is equivalent to \([p,p]=0\) by \eqref{eq:higher-mc-hopf}. This proves \textup{(i)}.

By Theorem~\ref{thm:mixed-all-arity-graded-lie}, the isomorphism \eqref{eq:higher-sesquilinear-hom-identification} at \(m=2\) restricts to a bijection between the Maurer--Cartan elements in the two models. By Definition~\ref{def:higher-double-brackets} with \(n=2\), the elements of \(\operatorname{DP}_{\lambda,z}^2(V)\) are precisely the skewsymmetric double \((\boldsymbol\lambda,\boldsymbol z)\)-brackets on \(V\). By \eqref{eq:higher-mc-parameters}, the equation \([p,p]=0\) is equivalent to the double Jacobi identity \eqref{eq:double-jacobi}, and hence to the condition in Definition~\ref{def:double-pva}.
\end{proof}

\subsection{Poisson cohomology and deformations}\label{sec:dpva-cohomology}

Fix an additive-multiplicative DPVA structure \(p\in\operatorname{DP}_{\lambda,z}^2(V)\) on \(V\). By Theorem~\ref{thm:mixed-all-arity-graded-lie} and Corollary~\ref{cor:hopf-dp-mc}, \(p\) is a Maurer--Cartan element of the graded Lie algebra \(\operatorname{DP}_{\lambda,z}^\bullet(V)[1]\) equipped with zero differential. Its twist by \(p\), with differential \(d_p\coloneqq[p,-]\), is the differential graded Lie algebra
\[
\bigl(\operatorname{DP}_{\lambda,z}^\bullet(V)[1],d_p,[-,-]\bigr).
\]
By the graded Jacobi identity, \(d_p^2=\frac12[[p,p],-]=0\).

\begin{definition}\label{def:poisson-cohomology}
For \(m\geq0\), the \textit{Poisson cohomology} of \((V,p)\) in degree \(m\) is defined by
\begin{equation}\label{eq:hopf-poisson-differential}
H^m(V,p)\coloneqq H^{m-1}(\operatorname{DP}_{\lambda,z}^\bullet(V)[1],d_p).
\end{equation}
Equivalently, \(H^m(V,p)\) is the \(m\)-th cohomology group of \((\operatorname{DP}_{\lambda,z}^\bullet(V),d_p)\) with the arity grading.
\end{definition}

For \(f,v\in V\), by \eqref{eq:hopf-zero-bracket} and \eqref{eq:hopf-zero-composition-indexed} at \(m=2\), the bracket \([p,\int f]\) is induced by \(p\,{}_1\circ_0 f\). Thus \eqref{eq:indexed-zero-contraction} yields
\begin{equation}\label{eq:hopf-poisson-differential-zero}
(d_p(\textstyle\int f))(v)=\left.m_2p(f,v)\right|_{\boldsymbol\lambda=\boldsymbol0,\,\boldsymbol z=\boldsymbol1}.
\end{equation}
For \(q\in\operatorname{DP}_{\lambda,z}^1(V)=\operatorname{Vect}^{\boldsymbol\partial,\boldsymbol S}(V)\), extend \(q\otimes\operatorname{id}_V\) and \(\operatorname{id}_V\otimes q\) \(\mathbb C[\boldsymbol\lambda,\boldsymbol z^{\pm1}]\)-linearly to \(V^{\otimes2}[\boldsymbol\lambda,\boldsymbol z^{\pm1}]\). Since \(q\) commutes with \(\partial_a,S_b\), by \eqref{eq:coefficient-involution}, \(\mathsf J(q\otimes\operatorname{id}_V)=(\operatorname{id}_V\otimes q)\mathsf J\). For \(v_1,v_2\in V\), by \eqref{eq:higher-parameter-basic-insertion}, \eqref{eq:higher-cyclic-product-values}, skewsymmetry of \(p\) and the above identity for \(\mathsf J\),
\[
\begin{aligned}
(p\circ q)(v_1,v_2)&=p(q(v_1),v_2)+p(v_1,q(v_2)),\\
(q\circ p)(v_1,v_2)&=(q\otimes\operatorname{id}_V+\operatorname{id}_V\otimes q)p(v_1,v_2).
\end{aligned}
\]
Hence, by \eqref{eq:higher-dpv-commutator},
\begin{equation}\label{eq:hopf-poisson-differential-one}
(d_pq)(v_1,v_2)=p(q(v_1),v_2)+p(v_1,q(v_2))-(q\otimes\operatorname{id}_V+\operatorname{id}_V\otimes q)p(v_1,v_2).
\end{equation}

For \(f,g\in V\), equations \eqref{eq:hopf-poisson-differential-zero} and \eqref{eq:local-functional-action} give the first identity below, while \eqref{eq:hopf-unary-zero-contraction}, \eqref{eq:hopf-zero-bracket} and \eqref{eq:local-functional-bracket} give the second:
\begin{equation}\label{eq:arity-two-local-functionals}
[p,\textstyle\int f]=Q_{\int f},\qquad [[p,\textstyle\int f],\textstyle\int g]=\int Q_{\int f}(g)=\left\{\textstyle\int f,\textstyle\int g\right\}.
\end{equation}
Thus \(H^0(V,p)\) consists of the local functionals \(\int f\) with \(Q_{\int f}=0\), and \(H^1(V,p)\) is the space of evolutionary vector fields \(q\) satisfying \(d_pq=0\), modulo the Hamiltonian vector fields.

For \(n\geq2\), equip \(V\otimes\mathbb C[t]/(t^n)\) with the multiplication, derivations \(\partial_a\) and automorphisms \(S_b\) obtained from those of \(V\) by scalar extension. A deformation of \(p\) over \(\mathbb C[t]/(t^n)\) is an element \(p(t)=p+\sum_{i=1}^{n-1}t^ip_i\), with \(p_i\in\operatorname{DP}_{\lambda,z}^2(V)\), satisfying \([p(t),p(t)]=0\) modulo \(t^n\). Equivalently, \(p(t)-p\) is a Maurer--Cartan element of the differential graded Lie algebra
\[
\left(\bigoplus_{m\geq1}\operatorname{DP}_{\lambda,z}^m(V)\right)[1]\otimes t\mathbb C[t]/(t^n),
\]
obtained by tensoring the nonnegative-degree dg Lie subalgebra of the twist by \(p\) with \(t\mathbb C[t]/(t^n)\) (cf. \cite[\S\S~1--2]{Manetti07}).

For \(n=2\), the condition is \(d_pp_1=0\). The \(\mathbb C[t]/(t^2)\)-algebra automorphisms of \(V\otimes\mathbb C[t]/(t^2)\) commuting with \(\partial_a,S_b\) and reducing to \(\operatorname{id}_V\) modulo \(t\) are precisely \(\operatorname{id}_V+tq\), with \(q\in\operatorname{DP}_{\lambda,z}^1(V)\). By \eqref{eq:hopf-poisson-differential-one}, with tensor powers taken over \(\mathbb C[t]/(t^2)\),
\[
(\operatorname{id}_V+tq)^{\otimes2}(p+tp_1)(\operatorname{id}_V-tq)^{\otimes2}=p+t(p_1-d_pq).
\]
Thus \(H^2(V,p)\) parametrizes infinitesimal deformations of \(p\) up to these automorphisms.

For a deformation \(p(t)\) modulo \(t^n\), regard \(p(t)=p+\sum_{i=1}^{n-1}t^ip_i\) as a polynomial in \(t\). The coefficient of \(t^n\) in \(\frac12[p(t)+t^np_n,p(t)+t^np_n]\), with \(p_n\in\operatorname{DP}_{\lambda,z}^2(V)\), yields the condition for an extension modulo \(t^{n+1}\):
\[
d_pp_n+\frac12\sum_{\substack{i+j=n\\i,j\geq1}}[p_i,p_j]=0.
\]
By the graded Jacobi identity of Theorem~\ref{thm:mixed-all-arity-graded-lie}, \([p(t),[p(t),p(t)]]=0\). Since \([p(t),p(t)]\) vanishes modulo \(t^n\), the coefficient of \(t^n\) gives
\[
d_p\left(\frac12\sum_{\substack{i+j=n\\i,j\geq1}}[p_i,p_j]\right)=0.
\]
Hence \(p(t)\) extends modulo \(t^{n+1}\) if and only if the class of \(\frac12\sum_{i+j=n,\,i,j\geq1}[p_i,p_j]\) vanishes in \(H^3(V,p)\).

\subsection{Comparison with the additive case}\label{sec:additive-higher-double-brackets}
In the additive constructions, regard \(V\) as the differential algebra \((V,\boldsymbol\partial)\). In positive arities, the comparison is based on taking constant Laurent coefficients, as in Proposition~\ref{prop:group-coefficient-correspondence} with \(K=0\). For the comparison of polylinear maps over a Hopf algebra and its smash product with a group algebra, see \cite[Theorem~5.1 and Remark~5.2]{BDK01}.

For \(m\geq1\), by \eqref{eq:higher-cyclic-rotation}, \(\mathsf J_m\) preserves \(V^{\otimes m}[\boldsymbol\lambda_k]_{1\leq k<m}\). Its restriction is also denoted by \(\mathsf J_m\).

\begin{definition}\label{def:additive-higher-double-brackets}
For \(m\geq1\), define the subspaces
\[
\operatorname{DP}_{\lambda}^m(V)\subseteq\operatorname{DLie}_{\lambda}^m(V)\subseteq\operatorname{Hom}_{\mathbb C}\bigl(V^{\otimes m},V^{\otimes m}[\boldsymbol\lambda_k]_{1\leq k<m}\bigr)
\]
by the following conditions: \(\operatorname{DLie}_{\lambda}^m(V)\) consists of the maps \(P_m\) satisfying the additive sesquilinearity identity \(P_m\partial_a^{(k)}=-\lambda_{k,a}P_m\) in \eqref{eq:higher-sesquilinearity} for \(1\leq k\leq m\) and \(1\leq a\leq d\), with \(\lambda_{m,a}\) given by \eqref{eq:higher-parameter-elimination}, and the cyclic skewsymmetry identity \eqref{eq:higher-cyclic-skewsymmetry}; \(\operatorname{DP}_{\lambda}^m(V)\) consists of the maps in \(\operatorname{DLie}_{\lambda}^m(V)\) satisfying also the Leibniz rule \eqref{eq:higher-last-leibniz} in the last argument.
\end{definition}

For \(d=1\), \(\operatorname{DP}_{\lambda}^m(V)\) is the space defined in \cite[Definition~2.3]{ZT}.

The constructions and proofs in Subsections~\ref{sec:module-structures}--\ref{sec:higher-leibniz-rules} apply to \((V,\boldsymbol\partial)\) with the multiplicative parameters and shifts omitted and \(H=\mathbb C[\boldsymbol\partial]\). In particular, the subspace \(\mathcal I_m(V)\) in \eqref{eq:higher-coefficient-quotient} is then \(\sum_{a=1}^d\operatorname{im}(\sum_{k=1}^m\lambda_{k,a}+\partial_a)\). Denote the resulting operations on the additive spaces by the same symbols. By Proposition~\ref{prop:higher-lie-admissibility} and Theorem~\ref{thm:mixed-all-arity-graded-lie}, both \((\bigoplus_{m\geq1}\operatorname{DLie}_{\lambda}^m(V))[1]\) and \((\bigoplus_{m\geq1}\operatorname{DP}_{\lambda}^m(V))[1]\) are graded Lie algebras.

\begin{definition}\label{def:higher-shift-equivariance-locality}
Let \(m\geq1\) and \(P_m\colon V^{\otimes m}\to V^{\otimes m}[\boldsymbol\lambda_k]_{1\leq k<m}\) be a linear map (cf. Definition~\ref{def:local-with-respect-to-g}). The map \(P_m\) is \textit{equivariant with respect to \(\boldsymbol S\)} if, for \(v_1,\ldots,v_m\in V\) and \(\boldsymbol\eta\in\mathbb Z^r\),
\begin{equation}\label{eq:higher-shift-equivariance}
P_m(\boldsymbol S^{\boldsymbol\eta}v_1,\ldots,\boldsymbol S^{\boldsymbol\eta}v_m)=\boldsymbol S^{\boldsymbol\eta}P_m(v_{[m]}),
\end{equation}
where \(\boldsymbol S^{\boldsymbol\eta}\) on the RHS acts on the tensor coefficients as in \eqref{eq:tensor-actions}. The map \(P_m\) is \textit{local with respect to \(\boldsymbol S\)} if, for each \(v_1,\ldots,v_m\in V\),
\begin{equation}\label{eq:higher-shift-locality}
P_m(\boldsymbol S^{\boldsymbol\nu_1}v_1,\ldots,\boldsymbol S^{\boldsymbol\nu_{m-1}}v_{m-1},v_m)=0
\end{equation}
for all but finitely many \((\boldsymbol\nu_1,\ldots,\boldsymbol\nu_{m-1})\in(\mathbb Z^r)^{m-1}\). For \(m=1\), locality is automatic.
\end{definition}

For \(\boldsymbol{\nu}_k\in\mathbb Z^r\), \(1\leq k<m\), taking the coefficient of \(\prod_{k=1}^{m-1}\boldsymbol{z}_k^{\boldsymbol{\nu}_k}\) determines a \(\mathbb C[\boldsymbol{\lambda}_k]_{1\leq k<m}\)-linear map
\[
[\boldsymbol{z}_1^{\boldsymbol{\nu}_1}\cdots \boldsymbol{z}_{m-1}^{\boldsymbol{\nu}_{m-1}}]\colon
V^{\otimes m}[\boldsymbol{\lambda}_k,\boldsymbol{z}_k^{\pm1}]_{1\leq k<m}
\longrightarrow V^{\otimes m}[\boldsymbol{\lambda}_k]_{1\leq k<m}.
\]
For \(m=1\), this map is \(\operatorname{id}_V\).

\begin{lemma}\label{lem:higher-coefficient-rotation}
For \(m\geq1\), we have
\begin{equation}\label{eq:higher-coefficient-rotation}
[\boldsymbol{z}_1^{\boldsymbol{0}}\cdots \boldsymbol{z}_{m-1}^{\boldsymbol{0}}] \mathsf{J}_m=\mathsf{J}_m [\boldsymbol{z}_1^{\boldsymbol{0}}\cdots \boldsymbol{z}_{m-1}^{\boldsymbol{0}}].
\end{equation}
\end{lemma}
\begin{proof}
For \(m=1\), both sides are \(\operatorname{id}_V\). For \(m\geq2\), \(t\in V^{\otimes m}[\boldsymbol{\lambda}_k]_{1\leq k<m}\) and \(\boldsymbol{\nu}_j\in\mathbb Z^r\), \(1\leq j<m\), the parameter action \eqref{eq:higher-cyclic-parameter-action} of \(\mathsf J_m\) and the identities \eqref{eq:higher-parameter-elimination} for \(\boldsymbol z_m\) yield
\begin{leftdisplay}%
\[
\begin{aligned}
\mathsf{J}_m\!\left(\left(\prod_{j=1}^{m-1}\boldsymbol{z}_j^{\boldsymbol{\nu}_j}\right)t\right)
&=\left(\prod_{j=1}^{m-1}\boldsymbol{z}_{j+1}^{\boldsymbol{\nu}_j}\right)\mathsf{J}_m(t)\\
&=\boldsymbol{z}_1^{-\boldsymbol{\nu}_{m-1}}\left(\prod_{j=2}^{m-1}\boldsymbol{z}_j^{\boldsymbol{\nu}_{j-1}-\boldsymbol{\nu}_{m-1}}\right)\boldsymbol{S}^{-\boldsymbol{\nu}_{m-1}}\mathsf{J}_m(t).
\end{aligned}
\]
\end{leftdisplay}
Taking the constant Laurent coefficient on both sides proves \eqref{eq:higher-coefficient-rotation} by linearity.
\end{proof}

\begin{lemma}\label{lem:higher-local-reconstruction}
For \(m\geq1\), taking the constant Laurent coefficient induces an isomorphism of vector spaces from the space of linear maps \(P_m\colon V^{\otimes m}\to V^{\otimes m}[\boldsymbol{\lambda}_k,\boldsymbol{z}_k^{\pm1}]_{1\leq k<m}\) satisfying the multiplicative sesquilinearity identity in \eqref{eq:higher-sesquilinearity} in the first \(m-1\) arguments onto the space of linear maps \(P_{m,\boldsymbol{0}}\colon V^{\otimes m}\to V^{\otimes m}[\boldsymbol{\lambda}_k]_{1\leq k<m}\) local with respect to \(\boldsymbol S\):
\begin{equation}\label{eq:higher-coefficient-extraction}
P_m\longmapsto P_{m,\boldsymbol{0}}\coloneqq [\boldsymbol{z}_1^{\boldsymbol{0}}\cdots \boldsymbol{z}_{m-1}^{\boldsymbol{0}}] P_m.
\end{equation}

Its inverse is determined, for \(v_1,\ldots,v_m\in V\), by
\begin{equation}\label{eq:higher-local-reconstruction}
P_m(v_{[m]})=
\sum_{\boldsymbol{\nu}_1,\ldots,\boldsymbol{\nu}_{m-1}\in\mathbb Z^r}
\left(\prod_{k=1}^{m-1}\boldsymbol{z}_k^{\boldsymbol{\nu}_k}\right)
P_{m,\boldsymbol{0}}(\boldsymbol{S}^{\boldsymbol{\nu}_1}v_1,\ldots,\boldsymbol{S}^{\boldsymbol{\nu}_{m-1}}v_{m-1},v_m).
\end{equation}
Under this isomorphism, \(P_m\) satisfies multiplicative sesquilinearity in its last argument if and only if \(P_{m,\boldsymbol{0}}\) is equivariant with respect to \(\boldsymbol S\).
\end{lemma}
\begin{proof}
By multiplicative sesquilinearity \eqref{eq:higher-sesquilinearity} in the first \(m-1\) arguments and the definition \eqref{eq:higher-coefficient-extraction} of \(P_{m,\boldsymbol{0}}\), for \(v_1,\ldots,v_m\in V\) and \(\boldsymbol\nu_k\in\mathbb Z^r\), \(1\leq k<m\), we have
\begin{equation}\label{eq:higher-laurent-coefficients}
[\boldsymbol{z}_1^{\boldsymbol{\nu}_1}\cdots \boldsymbol{z}_{m-1}^{\boldsymbol{\nu}_{m-1}}]P_m(v_{[m]})=P_{m,\boldsymbol{0}}(\boldsymbol{S}^{\boldsymbol{\nu}_1}v_1,\ldots,\boldsymbol{S}^{\boldsymbol{\nu}_{m-1}}v_{m-1},v_m).
\end{equation}
Since \(P_m(v_{[m]})\) is a Laurent polynomial in \(\boldsymbol z_1,\ldots,\boldsymbol z_{m-1}\), \eqref{eq:higher-laurent-coefficients} implies locality of \(P_{m,\boldsymbol0}\) and the reconstruction formula \eqref{eq:higher-local-reconstruction}.

Conversely, let \(P_{m,\boldsymbol0}\) be local with respect to \(\boldsymbol S\). By \eqref{eq:higher-shift-locality}, the sum in \eqref{eq:higher-local-reconstruction} is finite for each \(v_{[m]}\) and defines a linear map \(P_m\) with constant Laurent coefficient \(P_{m,\boldsymbol0}\). For \(1\leq j<m\) and \(\boldsymbol\eta\in\mathbb Z^r\), changing the summation index from \(\boldsymbol\nu_j\) to \(\boldsymbol\nu_j+\boldsymbol\eta\) in \eqref{eq:higher-local-reconstruction} gives
\[
P_m(v_{[j-1]},\boldsymbol S^{\boldsymbol\eta}v_j,v_{[j+1,m]})=\boldsymbol z_j^{-\boldsymbol\eta}P_m(v_{[m]}).
\]

For \(v_1,\ldots,v_m\in V\) and \(\boldsymbol\eta\in\mathbb Z^r\), multiplicative sesquilinearity in the first \(m-1\) arguments implies
\[
P_m(\boldsymbol{S}^{\boldsymbol{\eta}}v_{[m]})=\left(\prod_{k=1}^{m-1}\boldsymbol{z}_k^{-\boldsymbol{\eta}}\right)P_m(v_{[m-1]},\boldsymbol{S}^{\boldsymbol{\eta}}v_m).
\]
Since \(z_{m,b}=(\prod_{k=1}^{m-1}z_{k,b})^{-1}S_b^{-1}\) by \eqref{eq:higher-parameter-elimination}, multiplicative sesquilinearity in the last argument is therefore equivalent to \(P_m\boldsymbol S^{\boldsymbol\eta}=\boldsymbol S^{\boldsymbol\eta}P_m\) for all \(\boldsymbol\eta\in\mathbb Z^r\).

Since the shifts commute by \eqref{eq:differential-difference-commutation}\textup{(ii)}, both \(P_m\boldsymbol S^{\boldsymbol\eta}\) and \(\boldsymbol S^{\boldsymbol\eta}P_m\) satisfy multiplicative sesquilinearity in the first \(m-1\) arguments. Taking their constant Laurent coefficients, we have
\[
(P_m \boldsymbol{S}^{\boldsymbol{\eta}})_{\boldsymbol{0}}=P_{m,\boldsymbol{0}} \boldsymbol{S}^{\boldsymbol{\eta}},\qquad (\boldsymbol{S}^{\boldsymbol{\eta}} P_m)_{\boldsymbol{0}}=\boldsymbol{S}^{\boldsymbol{\eta}} P_{m,\boldsymbol{0}}.
\]
By the injectivity of the map \eqref{eq:higher-coefficient-extraction}, \(P_m\boldsymbol S^{\boldsymbol\eta}=\boldsymbol S^{\boldsymbol\eta}P_m\) if and only if \(P_{m,\boldsymbol0}\boldsymbol S^{\boldsymbol\eta}=\boldsymbol S^{\boldsymbol\eta}P_{m,\boldsymbol0}\).
\end{proof}

For \(m=2\), the assignments \eqref{eq:higher-coefficient-extraction} and \eqref{eq:higher-local-reconstruction} reduce to \eqref{eq:group-coefficient-extraction} and \eqref{eq:group-coefficient-reconstruction-inverse} with \(K=0\), respectively.

\begin{proposition}\label{prop:higher-local-reconstruction}
For \(m\geq1\), the map \(P_m\mapsto P_{m,\boldsymbol{0}}\) in \eqref{eq:higher-coefficient-extraction} restricts to isomorphisms of vector spaces from \(\operatorname{DLie}_{\lambda,z}^m(V)\) and \(\operatorname{DP}_{\lambda,z}^m(V)\) onto the respective subspaces of \(\operatorname{DLie}_{\lambda}^m(V)\) and \(\operatorname{DP}_{\lambda}^m(V)\) consisting of maps equivariant and local with respect to \(\boldsymbol S\).
\end{proposition}
\begin{proof}
Let \(P_m\) and \(P_{m,\boldsymbol0}\) correspond under the isomorphism of Lemma~\ref{lem:higher-local-reconstruction}, with \(P_{m,\boldsymbol0}\) equivariant with respect to \(\boldsymbol S\). Then \(P_m\) satisfies multiplicative sesquilinearity in all its arguments.

Taking the constant Laurent coefficient commutes with multiplication by \(\lambda_{j,a}\), \(1\leq j<m\), and with \(\partial_a\), hence also with \(\lambda_{m,a}=-\sum_{j=1}^{m-1}\lambda_{j,a}-\partial_a\) by \eqref{eq:higher-parameter-elimination}. Thus \eqref{eq:higher-coefficient-extraction} preserves additive sesquilinearity, as does its inverse \eqref{eq:higher-local-reconstruction} by the commutation relations \eqref{eq:differential-difference-commutation}\textup{(iii)}.

Suppose that \(P_m\) satisfies additive sesquilinearity, so that \(P_m\in\mathcal E_{\lambda,z}^m(V)\). By \eqref{eq:cyclic-hom-action} and \eqref{eq:higher-coefficient-rotation},
\[
(\sigma_m\cdot P_m)_{\boldsymbol0}=\mathsf J_m P_{m,\boldsymbol0}\sigma_m^{-1}=\sigma_m\cdot P_{m,\boldsymbol0}.
\]
Since \(\sigma_m\cdot P_m\in\mathcal E_{\lambda,z}^m(V)\), the injectivity of \eqref{eq:higher-coefficient-extraction} and the identity \eqref{eq:higher-cyclic-skewsymmetry-eigenvalue} imply that \(P_m\) satisfies cyclic skewsymmetry \eqref{eq:higher-cyclic-skewsymmetry} if and only if \(P_{m,\boldsymbol0}\) does.

Taking the constant Laurent coefficient commutes with the outer \(V\)-bimodule actions \(\triangleright,\triangleleft\), so \eqref{eq:higher-coefficient-extraction} preserves the Leibniz rule \eqref{eq:higher-last-leibniz}. Its inverse \eqref{eq:higher-local-reconstruction} also preserves this rule, since the shifts act only on the first \(m-1\) arguments.
\end{proof}

\begin{proposition}\label{prop:higher-local-product-comparison}
For \(m,n\geq1\), \(P_m\in\operatorname{DLie}_{\lambda,z}^m(V)\) and \(Q_n\in\operatorname{DLie}_{\lambda,z}^n(V)\),
\begin{equation}\label{eq:higher-local-product-comparison}
(P_m\circ Q_n)_{\boldsymbol{0}}=P_{m,\boldsymbol{0}}\circ Q_{n,\boldsymbol{0}}.
\end{equation}
Moreover, for any \(P_{m,\boldsymbol{0}}\in\operatorname{DLie}_{\lambda}^m(V)\) and \(Q_{n,\boldsymbol{0}}\in\operatorname{DLie}_{\lambda}^n(V)\) equivariant and local with respect to \(\boldsymbol S\), the product \(P_{m,\boldsymbol{0}}\circ Q_{n,\boldsymbol{0}}\) is also equivariant and local with respect to \(\boldsymbol S\).
\end{proposition}
\begin{proof}
Set \(N=m+n-1\) and take \(v_{[N]}\in V^{\otimes N}\). In the insertion formula \eqref{eq:higher-parameter-basic-insertion} with \(q=Q_n(v_{[m,N]})\), the values of \(P_m\) involve only the multiplicative parameters \(\boldsymbol z_1,\ldots,\boldsymbol z_{m-1}\), whereas those of \(q\) are relabelled as \(\boldsymbol z_m,\ldots,\boldsymbol z_{N-1}\). Taking the constant Laurent coefficient in each of these two sets of parameters yields
\[
[\boldsymbol z_1^{\boldsymbol0}\cdots\boldsymbol z_{N-1}^{\boldsymbol0}](P_m\,{}_m\circ_1Q_n)(v_{[N]})=(P_{m,\boldsymbol0}\,{}_m\circ_1Q_{n,\boldsymbol0})(v_{[N]}).
\]
Since taking the constant Laurent coefficient commutes with the powers of \(\mathsf J_N\) by \eqref{eq:higher-coefficient-rotation}, the formula \eqref{eq:higher-cyclic-product-values} for \(P_m\circ Q_n\) implies \eqref{eq:higher-local-product-comparison}.

For the second assertion, let \(P_m\) and \(Q_n\) be the inverse images of \(P_{m,\boldsymbol0}\) and \(Q_{n,\boldsymbol0}\) under the isomorphisms of Proposition~\ref{prop:higher-local-reconstruction}. By \eqref{eq:higher-composition-image} and the isomorphism \eqref{eq:higher-sesquilinear-hom-identification}, \(P_m\circ Q_n\in\operatorname{DLie}_{\lambda,z}^{N}(V)\). Thus \eqref{eq:higher-local-product-comparison} and Proposition~\ref{prop:higher-local-reconstruction} imply that \(P_{m,\boldsymbol0}\circ Q_{n,\boldsymbol0}\) is equivariant and local with respect to \(\boldsymbol S\).
\end{proof}

For \(P_m,Q_n\) as in the first assertion of Proposition~\ref{prop:higher-local-product-comparison}, by the definition \eqref{eq:higher-dpv-commutator} of the bracket and \eqref{eq:higher-local-product-comparison},
\begin{equation}\label{eq:higher-local-bracket-comparison}
([P_m,Q_n])_{\boldsymbol0}=[P_{m,\boldsymbol0},Q_{n,\boldsymbol0}].
\end{equation}

\begin{theorem}\label{thm:positive-mixed-graded-lie}
The map \(p\mapsto p_{\boldsymbol0}\) in \eqref{eq:higher-coefficient-extraction} induces an embedding of graded Lie algebras
\[
\left(\bigoplus_{m\geq1}\operatorname{DP}_{\lambda,z}^m(V)\right)[1]\hookrightarrow\left(\bigoplus_{m\geq1}\operatorname{DP}_{\lambda}^m(V)\right)[1].
\]
In arity \(m\), its image consists precisely of the maps in \(\operatorname{DP}_{\lambda}^m(V)\) that are equivariant and local with respect to \(\boldsymbol S\) in the sense of \eqref{eq:higher-shift-equivariance} and \eqref{eq:higher-shift-locality}.
\end{theorem}
\begin{proof}
By Proposition~\ref{prop:higher-local-reconstruction}, the map is injective in each arity and has the stated image. By \eqref{eq:higher-local-bracket-comparison}, it preserves the brackets.
\end{proof}

For \(p\in\operatorname{DP}_{\lambda,z}^2(V)\) with \([p,p]=0\), we have \([p_{\boldsymbol0},p_{\boldsymbol0}]=0\) by \eqref{eq:higher-local-bracket-comparison}. Set \(d_{p_{\boldsymbol0}}\coloneqq[p_{\boldsymbol0},-]\) on \(\bigoplus_{m\geq1}\operatorname{DP}_{\lambda}^m(V)\). The embedding of Theorem~\ref{thm:positive-mixed-graded-lie} intertwines \(d_p\) and \(d_{p_{\boldsymbol0}}\): for \(m\geq1\) and \(q\in\operatorname{DP}_{\lambda,z}^m(V)\), by \eqref{eq:higher-local-bracket-comparison},
\[
(d_pq)_{\boldsymbol0}=[p_{\boldsymbol0},q_{\boldsymbol0}]=d_{p_{\boldsymbol0}}q_{\boldsymbol0}.
\]

The space of local functionals for \((V,\boldsymbol\partial)\) is
\[
\operatorname{DP}_{\lambda}^0(V)\coloneqq V/\left([V,V]+\sum_{a=1}^d\partial_aV\right).
\]
Write \([f]_{\mathrm{add}}\) for the class of \(f\in V\) in this quotient. Set \(\operatorname{DP}_{\lambda}^\bullet(V)\coloneqq\bigoplus_{m\geq0}\operatorname{DP}_{\lambda}^m(V)\), graded by arity. By Theorem~\ref{thm:mixed-all-arity-graded-lie} applied to \((V,\boldsymbol\partial)\), \(\operatorname{DP}_{\lambda}^\bullet(V)[1]\) is a graded Lie algebra. Since the shifts commute with \(\partial_a\) and preserve \([V,V]\), they induce an action of \(\mathbb Z^r\) on \(\operatorname{DP}_{\lambda}^0(V)\). By \eqref{eq:local-functionals}, the identity on \(V\) induces an isomorphism of vector spaces
\[
\bigl(\operatorname{DP}_{\lambda}^0(V)\bigr)_{\mathbb Z^r}\xrightarrow{\sim}\mathcal F(V),
\]
where \(\bigl(\operatorname{DP}_{\lambda}^0(V)\bigr)_{\mathbb Z^r}\) is the quotient of \(\operatorname{DP}_{\lambda}^0(V)\) by the span of \([\boldsymbol S^{\boldsymbol\nu}f-f]_{\mathrm{add}}\), for \(f\in V\) and \(\boldsymbol\nu\in\mathbb Z^r\).

\begin{lemma}\label{lem:mixed-zero-additive-comparison}
For \(m\geq2\), \(p\in\operatorname{DP}_{\lambda,z}^m(V)\) and \(f\in V\), we have
\begin{equation}\label{eq:mixed-zero-additive-comparison}
([p,\textstyle\int f])_{\boldsymbol0}=\sum_{\boldsymbol\nu\in\mathbb Z^r}[p_{\boldsymbol0},[\boldsymbol S^{\boldsymbol\nu}f]_{\mathrm{add}}],
\end{equation}
where only finitely many summands are nonzero at each \(v_{[m-1]}\in V^{\otimes(m-1)}\).
\end{lemma}
\begin{proof}
By Lemma~\ref{lem:hopf-zero-leibniz-closure} and \eqref{eq:higher-sesquilinear-hom-identification}, the insertions \({}_i\circ_0\) in \eqref{eq:indexed-zero-contraction} factor through \(\mathcal F(V)\) and \(\operatorname{DP}_{\lambda}^0(V)\) in the mixed and additive cases, respectively.

For \(1\leq i<m\) and \(v_1,\ldots,v_{m-1}\in V\), expand \(p(v_{[i-1]},f,v_{[i,m-1]})\) by \eqref{eq:higher-local-reconstruction}. By \eqref{eq:indexed-zero-contraction}, setting \(\boldsymbol z_i=\boldsymbol1\) and taking the constant Laurent coefficient in the remaining variables retains precisely the summands with \(\boldsymbol\nu_k=\boldsymbol0\) for \(k\ne i\), before renumbering the variables. Evaluating at \(\boldsymbol\lambda_i=\boldsymbol0\) and multiplying \(w_i,w_{i+1}\) as in \eqref{eq:indexed-zero-contraction}, we obtain
\[
\bigl((p\,{}_i\circ_0\textstyle\int f)_{\boldsymbol0}\bigr)(v_{[m-1]})=\sum_{\boldsymbol\nu\in\mathbb Z^r}\bigl(p_{\boldsymbol0}\,{}_i\circ_0[\boldsymbol S^{\boldsymbol\nu}f]_{\mathrm{add}}\bigr)(v_{[m-1]}).
\]
The sum is finite by \eqref{eq:higher-shift-locality}. Applying \eqref{eq:hopf-zero-bracket} and \eqref{eq:hopf-zero-composition-indexed} in both the mixed and additive cases gives \eqref{eq:mixed-zero-additive-comparison}.
\end{proof}

\section*{Acknowledgements}

The author would like to thank Professor Xiaojun Chen for his support.

\section*{Funding}

This work was supported by the National Natural
Science Foundation of China (grant numbers
12271377, 12690015 and W2612040).

\section*{Declaration of generative AI and AI-assisted technologies in the manuscript preparation process}

During the preparation of this work, the author used ChatGPT (OpenAI) to explore extensions proposed by the author, develop and examine candidate mathematical arguments, and assist with reference checking, manuscript preparation and revision. The author critically reviewed, verified and revised the resulting material and takes full responsibility for the content of the published article.

\end{document}